%% file: manuscript.tex
\documentclass[11pt]{article}
\input{preamble}

\title{Closed-string reconstruction of SYZ mirrors}
\author{Yoel Groman}
\date{31 December 2026}
\begin{document}
\maketitle
\vspace{-11pt}
\begin{abstract}
    Given a proper singular Maslov-zero Lagrangian torus
    fibration on an open subset of a symplectic Calabi--Yau
    manifold, we construct a non-Archimedean analytic mirror
    together with an SYZ fibration over the same base.
    We assume collapse of the locality spectral sequence near
    one regular fiber and impose local geometric and
    cohomological conditions on polyhedral neighborhoods
    of the singular fibers. Both the analytic structure of
    the mirror and its projection to the base are recovered
    from relative symplectic cohomology and its restriction
    maps.
    
    Over the regular locus, quantitative deformation estimates
    and a rigidity argument give a local identification with
    the semi-flat mirror. To extend the construction across
    the discriminant, we establish a restriction theorem in
    local Floer cohomology which allows the topology of the
    periodic orbit families to change and identifies the
    resulting maps with restriction in ordinary cohomology.
    We use this to show that every analytic function over
    the edge graph of a polyhedral chart extends uniquely
    over the entire chart.
    
    A further ingredient is the introduction of a class of
    polyhedral neighborhoods admitting arbitrarily fine
    subdivisions by cuts for which Floer restriction realizes
    analytic localization. The resulting affinoid covers
    determine the projection of the mirror to the base.
    
    The mirror is normal and Gorenstein. Its Berkovich
    realization maps properly onto the base, recovering
    the original integral affine structure over the regular
    locus. On charts satisfying an invariant-cycle condition,
    graded relative symplectic cohomology identifies with
    reflexive polyvector fields as a Gerstenhaber algebra.
    Compatible normalized BV-closed top classes determine
    a volume form for which the BV operator is divergence.
    
    We verify the local hypotheses for models of generic,
    positive and negative singularities in dimension three
    and, in arbitrary dimension, for suitable Lagrangian
    realizations of unimodular Gross--Siebert hypersurface
    models. We discuss the relation to the Gross--Siebert
    program and potential applications to enumerative and
    homological mirror symmetry.
    \end{abstract}

\setcounter{tocdepth}{1}
\begingroup
\footnotesize\setlength{\parskip}{0pt}
\setlength{\baselineskip}{10.6pt}
\enlargethispage{1.7\baselineskip}
\makeatletter
\renewcommand*\l@section[2]{\vskip .15pt\@dottedtocline{1}{0pt}{1.9em}{#1}{#2}}
\makeatother
\tableofcontents
\endgroup\clearpage
\input{intro}
\input{inputs}
\input{geometry}
\input{rigidity}
\input{directed}
\input{algebra}
\input{gluing}
\input{symbol}
\input{examples}

\input{references}
\end{document}

%% file: preamble.tex
\usepackage[T1]{fontenc}
\usepackage{lmodern,amsmath,amssymb,amsthm,mathtools}
\usepackage[margin=1.05in]{geometry}
\usepackage{microtype,enumitem,booktabs,longtable,array}
\usepackage{tikz}
\usepackage[hidelinks]{hyperref}
\hypersetup{pdftitle={Closed-string reconstruction of SYZ mirrors},pdfauthor={Yoel Groman}}
\setlist{topsep=4pt,itemsep=3pt}
\newtheorem{theorem}{Theorem}[section]
\newtheorem{proposition}[theorem]{Proposition}
\newtheorem{lemma}[theorem]{Lemma}
\newtheorem{corollary}[theorem]{Corollary}
\newtheorem*{conjecture}{Conjecture}
\theoremstyle{definition}
\newtheorem{definition}[theorem]{Definition}

\newtheorem*{question}{Question}

\theoremstyle{remark}
\newtheorem{remark}[theorem]{Remark}
\newcommand{\F}{\mathcal F}
\newcommand{\OO}{\mathcal O}
\newcommand{\SH}{\operatorname{SH}}
\newcommand{\Sp}{\operatorname{Sp}}

\newcommand{\Der}{\operatorname{Der}}
\newcommand{\Hom}{\operatorname{Hom}}

\newcommand{\reg}{\mathrm{reg}}

\newcommand{\PV}{\operatorname{PV}}

\newcommand{\kk}{\mathbf k}
\newcommand{\Z}{\mathbb Z}
\newcommand{\R}{\mathbb R}
\newcommand{\Q}{\mathbb Q}
\newcommand{\N}{\mathbb N}

%% file: intro.tex
\section{Introduction}\label{sec:intro}

Let $\pi:M_B\to B$ be a proper singular Lagrangian torus
fibration on an open subset of a symplectic manifold $M$.
In this paper we study the reconstruction of the mirror
together with its non-Archimedean SYZ fibration over $B$.

For a compact subset $P\subset B$ put $K_P=\pi^{-1}(P)$.
We use the degree-zero algebras of relative symplectic
cohomology and their restriction maps
\[
       A_P=\SH_M^0(K_P;\Lambda),\qquad
       \operatorname{res}_{PQ}:A_P\longrightarrow A_Q
       \quad (Q\subset P\text{ compact}).
\]
Under the local geometric and cohomological hypotheses of
Section~\ref{subsec:reconstruction} and assuming collapse of the
locality spectral sequence of \cite{Deformation} near one regular
fiber, we find a basis of polyhedral neighborhoods $P$
for which $A_P$ is affinoid. The affinoids $\Sp A_P$ glue to a
normal Gorenstein analytic space $Y$ over the Novikov field
$\Lambda$. The projection $p:Y^{\rm Berk}\to B$ is a proper
surjection characterized by $p^{-1}(P)=(\Sp A_P)^{\rm Berk}$ for all these
neighborhoods.

The main difficulty is to construct charts around nonisolated
singularities. In dimension three, for example, the legs of the
discriminant at a trivalent vertex must cross the boundary of
any small polytope surrounding it. In our models we can arrange
that they miss all the edges. There the mirror is locally given
by the dual torus fibration of Strominger--Yau--Zaslow \cite{SYZ}.

In any dimension, let $\Gamma$ be the edge graph of such a
chart $P$ and $U_\Gamma$ the analytic domain over $\Gamma$
in the mirror constructed over the regular locus.
We prove that Floer restriction gives an isometric isomorphism
\[
       A_P\xrightarrow{\ \sim\ }\Gamma(U_\Gamma,\OO)
       \qquad\text{(Theorem~\ref{thm:affinoid}).}
\]
Thus every analytic function over the edges extends uniquely
over $P$, even when the discriminant meets its boundary.

Over the regular locus we use quantitative estimates in Floer
theory \cite{Deformation} and a rigidity argument to construct
local torus charts. To extend across the discriminant we
compute restriction maps in local Floer cohomology. We extend
the theory developed in \cite{Indicator} to comparisons in
which the topology of the periodic orbit families changes.
A further ingredient is the choice of polyhedral neighborhoods that can be cut into
arbitrarily small pieces while retaining control of these maps.
It is by following a point of the mirror through such
subdivisions that we recover the SYZ fibration.

\subsection{The reconstruction theorem}\label{subsec:reconstruction}

Let $(M^{2n},\omega)$, $n\geq1$, be a closed or geometrically
finite-type symplectic manifold with a fixed trivialization of
its canonical bundle. Section~\ref{sec:inputs} specifies the
Floer setting and the finite-type assumption. We assume that
$\pi:M_B\to B$ as above has connected fibers and that $B$ is
Hausdorff, locally compact and second countable. We assume
that the set $B_{\reg}$ of regular values is connected and dense.
We orient the regular vertical Lagrangian distribution and
assume that the induced grading extends to the chosen ambient grading. In particular
the regular fibers are Maslov zero.

We take $\Lambda$ to be the universal Novikov field over $\Q$,
with $|T^a|=e^{-a}$. The groups
$\F^q(P)=\SH_M^q(K_P;\Lambda)$ are taken in $M$, also when
$M_B\ne M$. Thus $\F^0(P)=A_P$. Restriction preserves the
product and the BV operator $\Delta$ \cite{Framed}.

Our hypotheses concern the local geometry of the fibration,
the topology of the singular fibers and the behavior of
Floer theory near a regular fiber. We describe them in turn.

\paragraph{Local geometry of the fibration.}
We require that $B$ admit a cover by \emph{admissible
polytopes}. The precise definition is given in
Section~\ref{sec:geometry}. We describe here its main features.

A polytope $P\subset B$ has the face structure of a simple
convex $n$-polytope, although it need not admit a global
affine realization. Its vertices and edges lie in
$B_{\reg}$, while its higher-dimensional faces may meet
the discriminant.

Near a face of codimension $r$, the integral affine
functions defining the incident facets give rise to
$r$ Hamiltonian circle actions. We require that these
extend across the singular fibers and together generate
a free $T^r$-action. We also require that
$K_P=\pi^{-1}(P)$ have contact-type boundary, with a
single Liouville vector field pointing outward along
every facet (Definition~\ref{def:candidate}).

The remaining geometric requirements concern the
possibility of subdividing $P$. The elementary operation
is a \emph{parallel cut}, in which we move a facet inward
and retain both the smaller polytope and the strip swept
out by the moving facet. The conditions of
Section~\ref{subsec:supports} ensure that, by successive
arbitrarily shallow parallel cuts, we can subdivide $P$
into admissible polytopes of arbitrarily small diameter
(Theorem~\ref{thm:subdivision}).

In particular, the covering assumption gives a neighborhood
basis of admissible polytopes. The same holds when we impose
the cohomological conditions described below
(Lemma~\ref{lem:cut-cohomology} and the discussion following it).

\paragraph{Ordinary cohomology and invariant cycles.}
Let $\mathcal H^q$ be the local system on $B_{\reg}$ with
fiber $H^q(L_b;\Q)$, where $L_b=\pi^{-1}(b)$.
For each closed face $F$ of $P$, including $P$ itself,
write $K_F=\pi^{-1}(F)$ and denote by $\Gamma_F$ the
union of its vertices and edges.

Restriction to the regular fibers over $\Gamma_F$ gives
a map
\[
    r_F^q:H^q(K_F;\Q)\longrightarrow
                      H^0(\Gamma_F,\mathcal H^q).
\]
Since $\Gamma_F$ is connected, the target is naturally
identified with the subspace of the cohomology of any
one vertex fiber fixed by monodromy along $\Gamma_F$.

We say that $P$ satisfies the \emph{invariant-cycle
condition} $(T^+)_q$ if $r_F^q$ is an isomorphism for
every closed face $F$. We will also use the weaker
condition of \emph{ordinary detection} $(T)_q$, which
requires only injectivity
(Definition~\ref{def:topology}).

Both conditions hold automatically in degree zero.
We call an admissible polytope satisfying $(T)_1$
a \emph{chart}.

\paragraph{Collapse of the locality spectral sequence.}
The locality spectral sequence of \cite{Deformation}
compares the intrinsic symplectic cohomology of a
Liouville domain in its completion with its relative
symplectic cohomology in $M$. We require that it collapse
at $E_1$ for a smooth convex Weinstein neighborhood
centered at one regular fiber. As we will see in
Section~\ref{sec:regular}, collapse then holds near
every regular fiber.

\paragraph{The reconstruction.}
We construct a rigid analytic space $Y$ over $\Lambda$
together with a projection of its Berkovich realization
$Y^{\rm Berk}$ onto $B$. Over the regular locus the
local model for this projection is the valuation map
on the analytic torus with character lattice
$H_1(L_b;\Z)$. The marking of this torus is determined
by the winding classes of the Floer orbits, as explained
in Section~\ref{sec:regular}.

Once $A_P$ is identified with an algebra of analytic
functions, the Floer bracket associates to each
$x\in\F^1(P)$ the vector field
\[
                    f\longmapsto\{x,f\}.
\]
More generally, taking successive brackets with functions
associates to a class in $\F^q(P)$ a $q$-vector field.
We call the resulting map the \emph{Floer symbol}
$\Sigma_P$ (see \eqref{eq:sym-formula}).
On a normal analytic space we write
\[
                \PV_Y^{[q]}=(\bigwedge^q T_Y)^{**}
\]
for the sheaf of reflexive $q$-vector fields.

Finally, to identify the BV operator with divergence
we will require compatible BV-closed classes
$s_P\in\F^n(P)$ whose leading term on small regular
charts is the oriented top cohomology class of the
fiber in winding zero. We call such top classes
\emph{normalized} (Section~\ref{sec:geometry}).

\begin{theorem}[Marked tropical BV reconstruction]
\label{thm:reconstruction}
Let $\pi:M_B\to B$ satisfy the standing assumptions above.
Suppose that
\begin{enumerate}[label=\textup{(\alph*)}]
\item $B$ admits a cover by admissible polytopes satisfying
the invariant-cycle condition $(T^+)_q$ in every degree,
\item the locality spectral sequence collapses at $E_1$
near one regular fiber.
\end{enumerate}
Then the following hold.

\begin{enumerate}[label=\textup{(\roman*)}]

\item \emph{The mirror.}
For every chart $P$, the algebra $A_P$ is a normal
strict affinoid algebra of dimension $n$. The affinoids
\[
                       X_P=\Sp A_P
\]
glue to a normal Gorenstein rigid analytic space $Y$.
For every inclusion of charts $Q\subset P$, the domain
$X_Q$ is an affinoid subdomain of $X_P$, and restriction
of analytic functions agrees with Floer restriction
$A_P\to A_Q$.

\item \emph{The non-Archimedean SYZ fibration.}
There is a unique proper continuous surjection
\[
                    p:Y^{\rm Berk}\longrightarrow B
\]
such that
\[
                    p^{-1}(P)=X_P^{\rm Berk}
                    \qquad\text{for every chart }P.
\]
Over $B_{\reg}$ the projection is locally identified
with the valuation map on a marked analytic torus.
The induced integral affine structure agrees with
that of the original Lagrangian torus fibration.

More generally, finite unions of finite intersections
of charts have analytic domains as inverse images,
and finite covers by such sets pull back to admissible
covers. We denote the resulting site on the base by
$B_{\mathrm{cut}}$
(Definition~\ref{def:cut-site}).

\item \emph{Polyvector fields.}
For every chart $P$ satisfying $(T^+)_q$ in every
degree, the Floer symbol induces an isomorphism of
graded Gerstenhaber algebras
\[
    \Sigma_P:\F^*(P)\xrightarrow{\sim}
                       \Gamma(X_P,\PV_Y^{[*]}).
\]
These isomorphisms intertwine Floer restriction with
analytic restriction. In particular, for every inclusion
$Q\subset P$ of such charts, restriction induces
isomorphisms
\[
    \F^q(P)\widehat\otimes_{A_P}A_Q
                       \xrightarrow{\sim}\F^q(Q).
\]
Moreover, $\F^q(P)=0$ for $q\notin[0,n]$.

\item \emph{The BV operator.}
Suppose in addition that there is a compatible family
of normalized BV-closed top classes $s_P$ on the charts
of \textup{(iii)}. Then the volume forms dual to
$\Sigma_P(s_P)$ on the smooth locus glue to a
trivialization $\Omega$ of the canonical sheaf of $Y$.
With respect to $\operatorname{div}_\Omega$, the
isomorphisms $\Sigma_P$ are isomorphisms of BV algebras.

\end{enumerate}

The mirror and its projection are independent, up to
canonical isomorphism over $B$, of the local polytopes
and auxiliary choices used in the construction.
For a fixed compatible family of normalized top classes,
the same holds for the volume form and the BV comparison.
\end{theorem}

The construction of the mirror and its projection requires
considerably less information about the topology of the
singular fibers. It suffices that, for each face $F$,
a class in $H^1(K_F;\Q)$ be determined by its restriction
to a single vertex fiber.

\begin{theorem}[Degree-zero reconstruction]
\label{cor:degreezero}
Let $\pi:M_B\to B$ satisfy the standing assumptions above.
Suppose that $B$ admits a cover by charts and that the
locality spectral sequence collapses at $E_1$ near one
regular fiber.

Then conclusions \textup{(i)} and \textup{(ii)} of
Theorem~\ref{thm:reconstruction} hold.

Moreover, for every chart $P$, the algebra $A_P$ is
finite free over a Tate algebra in $n$ variables, of
rank equal to the number of vertices of $P$. Its
canonical module is free of rank one.
\end{theorem}

The comparison with polyvector fields also admits a
degree-wise formulation. Under the hypotheses of
Theorem~\ref{cor:degreezero}, the Floer symbol on a
chart $P$ is injective in degree $q\geq0$ whenever
$P$ satisfies $(T)_q$. It is an isomorphism in that
degree if $P$ satisfies $(T^+)_q$ and $(T)_{q+1}$
(Theorem~\ref{thm:invariant-symbol}).

The Gorenstein property is local. To obtain a global
volume form we use the top classes of
Theorem~\ref{thm:reconstruction}\textup{(iv)}.
For closed $M$ these exist whenever a regular fiber
is nonzero in $H_n(M;\Q)$. Indeed, choose
$\eta\in H^n(M;\Q)$ integrating to one on that fiber
and restrict its Piunikhin--Salamon--Schwarz (PSS)
image (Section~\ref{subsec:exact-ambient}).

If a polytope admits a finite subdivision into charts,
its inverse image under $p$ is an analytic domain
covered by the corresponding affinoids. We do not
assert that this domain is itself affinoid or that
its algebra of functions is computed by relative
symplectic cohomology. On general objects of
$B_{\mathrm{cut}}$, including singular walls, the
polyvector sheaves are restricted analytically.

Every fiber of $p$ is nonempty and compact.
Section~\ref{sec:gluing} gives a sufficient condition
for a fiber over a singular value to contain a rigid point.

\subsection{Relation to the Gross--Siebert program}
\label{subsec:gs-comparison}

One can view our construction as a symplectic geometer's
version of the Gross--Siebert reconstruction
\cite{gs-reconstruction}. The two approaches have in common
an affine manifold with singularities. In the Gross--Siebert
program one starts with a polarized toric degeneration and
passes to its intersection complex $B$. Here $B$ is the base
of a Lagrangian torus fibration and the action coordinates
supply its integral affine structure.

The overlap between the two settings concerns the local
affine geometry. Gross and Siebert use lattice polyhedra
and require the translational part of an affine change of
coordinates to be integral \cite[\S1.1]{gs-reconstruction}.
Our action coordinates admit changes $x\mapsto Ax+c$ with
$A\in\mathrm{GL}(n,\Z)$ and arbitrary $c\in\R^n$. In
particular, we allow real support numbers. In verifying
our hypotheses in Section~\ref{sec:vertex-models} we have
restricted attention to unimodular hypersurface models for
simplicity. With suitable refinements we expect to be able
to accommodate the full range of Gross--Siebert singularities,
given appropriate Lagrangian realizations.

To apply our construction to a toric degeneration one must
first produce the fibration.

\begin{question}
Let $B$ be the intersection complex of a polarized toric
degeneration with smooth general fiber. Does a nearby smooth
fiber admit a symplectic form representing the polarization
class and a Lagrangian torus fibration over $B$ inducing the
prescribed integral affine structure?
\end{question}

Section~\ref{sec:vertex-models} verifies the local hypotheses
of our reconstruction theorem in models for such fibrations.
In dimension three we use the Gross--Auroux fibration
\cite{models-gross,models-auroux} at a positive vertex and
the cone on the Evans--Mauri link fibration
\cite{models-evans-mauri} at a negative vertex. In the generic
model along a leg we allow the position of the transverse node
to oscillate. In arbitrary dimension we assume a Lagrangian
realization with the prescribed affine structure and the
marked topology described in
Section~\ref{subsec:unimodular-gs} following Ruddat and Zharkov
\cite{gs-torus,gs-pants}.

\begin{proposition}[Local models for reconstruction]
\label{prop:intro-models}
Let $b$ be a singular value of $\pi$. Suppose that one of
the following holds.
\begin{enumerate}[label=\textup{(\roman*)}]
\item The germ at $b$ is one of the three-dimensional models
of Sections~\ref{subsec:model-cuts}--\ref{sec:negative-example}.
\item The germ at $b$ is a Gross--Siebert hypersurface model
associated with a pair of unimodular simplices and its
Lagrangian realization satisfies the hypotheses of
Proposition~\ref{prop:unimodular-gs}\textup{(i)} at $b$.
\end{enumerate}
Then $b$ is the center of arbitrarily small admissible
polytopes satisfying the invariant-cycle condition in every
degree. In the exact completions of the models in \textup{(i)}
described in Section~\ref{subsec:model-invariant-cycles}, all
the conclusions of Theorem~\ref{thm:reconstruction} hold,
including the BV comparison.
\end{proposition}

See Propositions~\ref{prop:vertex-models}
and~\ref{prop:unimodular-gs}.

Gross and Siebert construct a formal degeneration of the
mirror. We obtain an analytic space over the Novikov field.
When the two constructions apply to corresponding data, one
would like to identify our mirror with the analytic generic
fiber of their degeneration after extension to a common
coefficient field. For integral $[\omega]$ a first step
would be to use a prequantization to carry out reconstruction
over $\Q((q))$ and obtain flat models of individual charts
over $\Q[[q]]$. We discuss this in
Section~\ref{subsec:beyond-reconstruction}. One would then
like to assemble these models into a degeneration and compare
its special fiber with the one prescribed by Gross and Siebert.

We construct $p:Y^{\rm Berk}\to B$ together with the mirror.
For a degeneration, constructing such a fibration over its
dual intersection complex is a separate problem
(cf.~Nicaise, Xu and Yu \cite{NXY}). For certain Calabi--Yau
complete intersections of Batyrev--Borisov type, Yamamoto
\cite{yamamoto} composes tropicalization with a tropical
contraction. It is natural to ask whether the comparison of
mirrors can respect these projections to $B$.

Like Kontsevich and Soibelman \cite{KS} in their construction
of a non-Archimedean K3 surface, we work directly on $B$.
For Gross and Siebert, $B$ is the dual intersection complex
of the proposed mirror degeneration. They use discrete
Legendre duality to replace gradient trajectories on $B$
by straight lines on the dual affine manifold
\cite[Introduction]{gs-reconstruction}.

Our method differs from both constructions. The corrections
to the gluing maps are encoded in Floer restriction, and their
consistency follows from functoriality. No scattering diagram
enters the construction. It would be interesting to recover
the scattering diagram from the symplectic geometry of the
fibration and compare the resulting corrections. We return
to this question in Section~\ref{subsec:collapse-walls}.

\subsection{Floer theory and instanton corrections}
\label{subsec:collapse-walls}

\paragraph{Family Floer theory and local Floer theory.}
The idea of reconstructing the mirror by Floer theory goes
back to Fukaya's proposal of family Floer theory
\cite{FukayaFamilies}. In this approach one studies the
Lagrangian Floer theory of the regular fibers of $\pi$
as they vary over the base. In the unobstructed case,
classical points of a regular chart correspond to torus
fibers equipped with rank-one local systems of valuation-zero
holonomy. Continuation maps between the Fukaya algebras
give the changes of coordinates.

This approach has been developed by Abouzaid
\cite{AbouzaidFamily,AbouzaidFF}, Tu \cite{Tu} and
Yuan \cite{YuanFF}. See also the explicit constructions
of Cheung and Lin \cite{CheungLin}, Yuan
\cite{models-yuan,YuanAn,YuanConifold} and
Yu and Yuan \cite{YuYuan}.

For an early Floer-theoretic interpretation of analytic
functions see Seidel \cite[\S3]{SeidelSpeculations}.
The closed-string approach developed with Varolgunes for
symplectic cluster manifolds \cite{Cluster} and pursued in
\cite{surface} uses relative symplectic cohomology, defined
by Varolgunes \cite{Varolgunes} for arbitrary compact subsets
of closed symplectic manifolds. We can therefore work over a whole
neighborhood of a singular value without defining a Fukaya
algebra for the singular fiber. For an open-string analogue
see joint work with Abouzaid and Varolgunes \cite{Supports}.

\paragraph{Unobstructedness and collapse.}
In family Floer theory unobstructedness of the regular fibers
allows one to construct the local charts of the mirror.
Holomorphic disks with boundary on the fibers can still
contribute instanton corrections to the changes of coordinates.

We view collapse as a closed-string analogue of
unobstructedness. Let $D$ be a convex Weinstein neighborhood
centered at a regular torus fiber $L$. Floer curves that leave
$D$ give rise to a deformation of its intrinsic theory
\cite{Deformation}. Collapse says that the differential
transferred to intrinsic cohomology vanishes. We show that
one can then choose coordinates identifying the mirror locally
with the semi-flat mirror (Theorem~\ref{thm:regular}).
Instanton corrections can still enter through the transition
maps between these coordinates.

\paragraph{Criteria for collapse.}
The simplest sufficient condition for collapse is the
vanishing of the relative symplectic class
$[\omega,\theta]\in H^2(M,D;\R)$, where $\theta$ is
the centered primitive on $D$
(Proposition~\ref{prop:exact-ambient}). This is analogous
to the classical setting of Floer's Lagrangian
intersection theory \cite{Floer}, in which holomorphic
disk bubbling is excluded by an area condition.

We expect two further criteria for collapse. The second was
proposed in \cite[\S\S1.3, 1.5]{Deformation}. Recall that
the \emph{star shape} of $D$ in $M$ is the set of classes
in $H^1(D;\R)$ realized as the
flux of a symplectic isotopy of the inclusion
$D\hookrightarrow M$ whose flux varies linearly in time.

\begin{conjecture}
The locality spectral sequence for a sufficiently small
convex Weinstein neighborhood $D$ centered at a regular
torus fiber $L$ collapses at $E_1$ if either of the
following holds.
\begin{enumerate}[label=\textup{(\roman*)}]
\item There is an anti-symplectic involution of $M$
preserving $L$ and acting on it by inversion for some
choice of origin.
\item The star shape of $D$ in $M$ contains rays whose
nonnegative span is all of $H^1(D;\R)$.
\end{enumerate}
\end{conjecture}

Both expectations have open-string counterparts. Under
\textup{(i)}, Solomon \cite[Corollary~1.7]{Solomon} proves
that $L$ is unobstructed and its Fukaya algebra is formal
over the Novikov field with complex coefficients.
Shelukhin, Tonkonog and Vianna \cite{STV} proposed using
flux to establish unobstructedness of SYZ fibers. They prove
a concavity theorem along isotopies of linear flux for a
numerical invariant measuring the first obstruction.

By the corresponding closed-string concavity result, under
\textup{(ii)} the first nonzero higher differential, if any,
preserves winding in $H_1(L;\Z)$ for a sufficiently fine
discretization of the filtration. When $M$ is exact this
already implies collapse \cite[Proposition~7.13]{Deformation}.

\paragraph{Neck stretching and instanton corrections.}
Stretching the neck along $\partial D$ separates the part of
a Floer curve in the cotangent model from punctured holomorphic
curves in the exterior. The exterior planes play a role
analogous to that of disks in family Floer theory. When
$\dim B=2$ the relevant planes have Fredholm index $-1$ and
can be excluded for generic exterior data
\cite[Lemma~3.6]{surface}. This gives collapse over the
rationals \cite[Theorem~3.1]{surface} and control of Floer
operations \cite[Propositions~4.3--4.4]{surface}.

In higher dimensions the index argument no longer applies.
We briefly recall the picture discussed in
\cite[\S1.5]{Deformation}, arising from ongoing joint work
with Kyler Siegel. One expects the exterior curves to determine
a Cieliebak--Latschev Maurer--Cartan element
\cite{CieliebakLatschev} in the positive $S^1$-equivariant
symplectic cochains of $D$. To relate it to ordinary symplectic
cochains one would use a filtered $L_\infty$ enhancement of
the Gysin map from equivariant to ordinary cohomology.
Its construction should involve a second neck stretching,
in which the neck length varies over the domain of the Floer
curve. This would describe how the exterior curves attach to
the operations in the cotangent model.

We expect the ambient $L_\infty$ algebra to be obtained by
twisting the intrinsic one by the image of this Maurer--Cartan
element. If this filtered comparison induces an isomorphism on
$E_1$, a gauge trivialization of positive relative filtration
would imply collapse. Local trivializations inducing bounded
algebra isomorphisms compatible with restriction could then
account for wall crossing.
For a related construction in the positively monotone setting
see Borman, El Alami and Sheridan \cite{BES}.

\paragraph{Rigidity and formality.}
For reconstruction we can work directly with the deformed
operations on cohomology. Assuming collapse, we use quantitative
estimates and rigidity to trivialize the deformation of the
Gerstenhaber algebra compatibly with restriction on a small
regular chart. It is natural to ask when this rigidity lifts
to a formality statement at the chain level and, in the
picture above, to a gauge trivialization. This would give a
closer analogue of Solomon's formality result.

Finally, the Maurer--Cartan description suggests a
way of approaching the comparison with scattering
diagrams raised in Section~\ref{subsec:gs-comparison}.
On the complex side, Chan, Leung and Ma \cite{CLM}
extract scattering diagrams from a Maurer--Cartan
equation governing the smoothing of a degeneration.
It would be interesting to compare their construction
with the wall-crossing automorphisms arising from
changes of trivialization on the Floer side.

\subsection{From reconstruction to mirror symmetry}
\label{subsec:beyond-reconstruction}

One of our motivations for reconstructing the mirror by
Floer-theoretic means is to study the relation between the
quantum connection of $M$ and the Gauss--Manin connection
of its mirror. We outline here an approach to this question
which we pursue in separate work. For a categorical approach
see Ganatra, Perutz and Sheridan \cite[\S\S1.2--1.3]{GPS}.

Throughout this subsection suppose that $M$ is closed
and connected, that $M_B=M$, and that the hypotheses of
Theorem~\ref{cor:degreezero} hold. We also assume that
$\pi^{-1}(B_{\reg})$ is dense in $M$.

\paragraph{The closed-string comparison.}
Two further ingredients are needed to pass from the
reconstruction theorem to a comparison of connections.

The first is to carry out reconstruction in families.
Suppose that $[\omega]$ is integral. In separate work we
develop a version of local Floer theory over $\Q[[q]]$,
where $q$ records symplectic area on closed curves.
We assume in what follows that reconstruction in this
setting gives a mirror $Y_\chi$ over $F=\Q((q))$, depending
on a choice of prequantization $\chi$, whose extension of
scalars under $q\mapsto T$ recovers $Y$.

The second is to lift the comparison with polyvector
fields to the chain level. Indeed, on a smooth mirror,
under the hypotheses of
Theorem~\ref{thm:reconstruction}\textup{(iii)--(iv)},
contraction with the volume form identifies the local
Floer cohomology groups with differential forms, with
the BV operator corresponding to exterior differentiation
up to sign. To recover the quantum cohomology of $M$
by gluing the local Floer complexes, we need a comparison
at the level of complexes, compatible with restriction
and with the circle actions.

The starting point is a lift of analytic functions to
Floer cochains. Using the framed $E_2$ structure of
\cite{Framed} and the annulus action of \cite{BR}, we
seek an action of the analytic Hochschild chains of
functions on the local Floer complexes. Evaluating this
action on the restrictions of a global equivariant
Floer class of degree $n$ gives a comparison map from
analytic Hochschild chains, shifted by $n$, to Floer
cochains. This construction makes sense even when the
mirror is singular.

Suppose now that $Y_\chi$ is smooth, that ordinary
detection $(T)_j$ holds in every degree on the charts
used for comparison, and that there is a class
$\eta\in H^n(M;\Q)$ satisfying
\[
                   \int_{L_b}\eta=1
                   \qquad (b\in B_{\reg}).
\]
We take as our global class the equivariant PSS image
of $\eta$. In view of the Hochschild--Kostant--Rosenberg
comparison with differential forms (cf.~\cite{KKM}),
we expect the resulting map to be an equivalence.
After descent and passage to periodic equivariant
cohomology, its inverse should give a graded isomorphism
\[
 \Psi_\eta:QH^*(M;F)((u))
       \xrightarrow{\ \sim\ }
       H^*_{\mathrm{dR}}(Y_\chi/F)((u))[n],
\]
where $u$ has degree two.

\paragraph{The quantum connection.}
A further question is whether this isomorphism
intertwines the two connections. Put $H=[\omega]$,
$\theta=q\,\partial/\partial q$ and let $\star_q$
denote the small quantum product. The desired identity
is
\begin{equation}\label{eq:intro-quantum-connection}
 \nabla^{\mathrm{GM}}_\theta\Psi_\eta
   =
 \Psi_\eta\left(\theta+u^{-1}H\star_q(-)\right).
\end{equation}
For the Floer-theoretic construction of the quantum
connection see Seidel \cite{SeidelConnection}. For the
Gauss--Manin connection see \cite{KatzOda,NicaiseGM}
and for its analogue in cyclic homology see
\cite{Getzler,PVV,Sheridan}.

The case we study in forthcoming work is that of a
Calabi--Yau threefold with $b_1(M)=0$ and $b_2(M)=1$.
In this case we expect $\Psi_\eta$ to take the quantum
unit to the class of the volume form $\Omega$ dual to
the top polyvector field determined by $\eta$.

\paragraph{Recovering enumerative invariants.}
In this setting the comparison of connections would
already suffice to recover the genus-zero Gromov--Witten
invariants from the differential equation satisfied by
the distinguished volume form. We spell out the argument,
which recovers the relation between the Yukawa coupling
and the Picard--Fuchs equation found by Candelas,
de la Ossa, Green and Parkes \cite{CDGP}
(see also \cite[\S2]{Morrison}).

Put
\[
 \kappa=\int_M H^3,\qquad
 N_d=\sum_{\langle H,\beta\rangle=d}
                 \langle\,\rangle^M_{0,0,\beta}.
\]
Thus $N_d$ is the genus-zero Gromov--Witten invariant
without insertions, summed over classes of area $d>0$.

\begin{proposition}\label{prop:intro-enumerative}
Suppose that $n=3$, $b_1(M)=0$, $b_2(M)=1$ and that
there exists a graded isomorphism $\Psi_\eta$ as above
taking the quantum unit to $[\Omega]$ and satisfying
\eqref{eq:intro-quantum-connection}.
Write $\nabla=\nabla^{\mathrm{GM}}_\theta$ and regard
$\Omega$ as a de Rham class. Then
\[
         \Omega,\quad \nabla\Omega,\quad
         \nabla^2\Omega,\quad \nabla^3\Omega
\]
form a basis of $H^3_{\mathrm{dR}}(Y_\chi/F)$.
Writing
\[
             \nabla^4\Omega
                =\sum_{i=0}^3 A_i(q)\nabla^i\Omega,
\]
the series
\[
              K(q)=\kappa+\sum_{d>0}d^3N_dq^d
\]
is uniquely determined by
\[
              \theta K=\tfrac12 A_3K,
              \qquad K(0)=\kappa.
\]
\end{proposition}

\begin{proof}
Let $p\in H^6(M;\Q)$ have integral one. By the divisor
axiom and the fundamental class axiom,
\[
 H\star_q1=H,\qquad
 H\star_q H=\frac{K}{\kappa}H^2,\qquad
 H\star_q H^2=\kappa p,\qquad
 H\star_q p=0,
\]
where $H^2$ denotes the ordinary cup square.
For $\Gamma=u\theta+H\star_q(-)$ it follows that
$1,\Gamma1,\Gamma^2 1,\Gamma^3 1$ form a basis of
the even quantum cohomology over $F((u))$ and
\[
                \Gamma^2(K^{-1}\Gamma^2 1)=0.
\]
Since $\Psi_\eta$ takes the unit to $\Omega$ and
intertwines $\Gamma$ with $u\nabla$, the four
corresponding derivatives of $\Omega$ are independent
and span the odd de Rham cohomology after extension
of scalars. They all lie in degree three. Moreover,
\[
                 \nabla^2(K^{-1}\nabla^2\Omega)=0.
\]
Expanding by the Leibniz rule gives
$A_3=2\theta K/K$, as claimed.
\end{proof}

With the parameter $q$ and $\kappa$ specified, the equation
of the distinguished volume form would determine the $N_d$.
For the quintic one would still have to identify this variation,
including the parameter and the normalization of the form,
with that of the classical mirror pencil.

\paragraph{Homological mirror symmetry.}
We conclude with the corresponding expectation for
open strings. Here we return to coefficients in
$\Lambda$ and dispense with the integrality assumption
on $\omega$.

The Fukaya categories with supports constructed in
joint work with Abouzaid and Varolgunes \cite{Supports}
provide a starting point for a mirror functor.
Their objects are global branes, while their morphism
complexes depend on the support. The restriction
functors allow one to study a brane locally over the
same polytopes that enter the reconstruction of $Y$.

Over a regular chart one would like to take morphisms from
a local object playing the role of a cotangent fiber. This
should give a module over the algebra of functions on the
chart. The local objects may fail to glue, suggesting a
gerbe as in Abouzaid's family Floer construction
\cite[\S2.4]{AbouzaidFamily}. This motivates the following
conjecture.

Let $\mathcal C_M$ be a split-closed pretriangulated
$A_\infty$-model of the Fukaya category of graded unobstructed
branes in $M$ over $\Lambda$. We use enhanced categories and
exact $\Lambda$-linear functors.
For an $\OO_Y^\times$-gerbe $\alpha$ on the rigid analytic
site of $Y$, write $\operatorname{Perf}(Y,\alpha)$ and
$D^b_{\mathrm{coh}}(Y,\alpha)$ for the categories of weight-one
perfect and bounded coherent complexes on the gerbe.

\begin{conjecture}
Assume the hypotheses of
Theorem~\ref{thm:reconstruction}, that $M_B=M$,
that $M$ is closed and connected, and that the
regular fiber represents a nonzero class in
$H_n(M;\Q)$. Suppose also that $Y$ is proper and
$\mathcal C_M$ is smooth and proper.

There is a class
\[
                    \alpha\in H^2(Y,\OO_Y^\times)
\]
and a mirror functor
\[
          \mathcal M:\mathcal C_M
                  \longrightarrow D^b_{\mathrm{coh}}(Y,\alpha)
\]
giving a weakly crepant categorical resolution of
$(Y,\alpha)$ in the following sense, adapted from Kuznetsov
\cite[Definitions~3.2 and~3.4]{Kuznetsov}
\cite[Definition~3.5]{KuznetsovSurvey}. There is a fully
faithful functor
\[
          J:\operatorname{Perf}(Y,\alpha)
                     \longrightarrow\mathcal C_M
\]
such that $\mathcal M J$ is the natural inclusion
and, for $E\in\operatorname{Perf}(Y,\alpha)$ and
$L\in\mathcal C_M$, there are natural isomorphisms
\begin{align*}
 \operatorname{Hom}_{\mathcal C_M}(JE,L)
     &\simeq\operatorname{Hom}_{Y,\alpha}(E,\mathcal M L),
 \\
 \operatorname{Hom}_{\mathcal C_M}(L,JE)
     &\simeq\operatorname{Hom}_{Y,\alpha}(\mathcal M L,E).
\end{align*}
We further conjecture that if $Y$ is smooth, $\mathcal M$
is an equivalence.
\end{conjecture}

For smooth proper $Y$, see \cite[Theorem~3.1]{Montagnani}
on smoothness of the untwisted category $\operatorname{Perf}(Y)$.
The local generation problem is discussed in
\cite[\S1.6]{Deformation}.

\subsection{Outline of the proof of the main theorem}

An important feature of Floer theory with supports is that we can
work with the inverse image of an entire neighborhood of a
singular value. We can study its Floer cohomology by
restricting to smaller neighborhoods of regular values,
where the answer is known. We can also subdivide the
neighborhood and study the resulting restriction maps.
The first observation underlies our construction of the
analytic charts across the discriminant. The second
underlies the construction of the non-Archimedean SYZ
fibration.

The proof brings together two comparisons in Floer theory
with supports based on two different filtrations. The
relative-area filtration
of \cite{Deformation} measures the effect of changing the ambient
manifold. We use it to pass from the cotangent model to $M$
over the regular locus. The ordinary Novikov
filtration \cite{Indicator} is used to isolate the contributions of
individual families of periodic orbits. We use these to
compute restriction near singular fibers. Both comparisons
are recalled in Section~\ref{sec:inputs}.

\paragraph{Deformation theory and reconstruction over
the regular locus.}
In a neighborhood of a regular fiber $L$, the fibration
is modeled on the cotangent bundle of a torus. In the
cotangent bundle the Floer cohomology of the inverse
image of a rational convex polytope is known. In degree
zero it consists of Laurent series converging over the
polytope, and in higher degrees it gives analytic
polyvector fields.

The difficulty is that Floer trajectories in $M$ may
leave the cotangent neighborhood. The deformation theory
of \cite{Deformation} allows us to account for their
contribution. Under the collapse hypothesis, which
propagates from one regular fiber to all the others, we
obtain the same underlying Banach spaces as in the
cotangent model, with small perturbations of the
operations and restriction maps.

What is crucial here is the quantitative nature of this
statement. Fixing a Weinstein neighborhood $D$ of $L$,
the perturbations have operator norm bounded by
$e^{-\hbar}$ for some $\hbar>0$ independent of how small
we take the polytopes inside $D$.

To see the significance of this estimate, consider an
annulus of width $w$. Its normalized Laurent generators
satisfy
\[
                         uv=T^w.
\]
Multiplication by $u$ has inverse of norm $e^w$.
Thus, for $w<\hbar$, multiplication by $u$ remains
invertible under the perturbation, and we can correct
$v$ so that the same relation holds for the perturbed
product. We can achieve this by shrinking the annulus
while keeping $D$ fixed.

In Section~\ref{sec:regular} we develop this observation
into a rigidity argument. We show that on a sufficiently
small box we can trivialize the deformation of the
Gerstenhaber algebra simultaneously on all rational convex
subpolytopes, compatibly with restriction. This gives
reconstruction over the regular locus.

\paragraph{Restriction maps in local Floer cohomology.}
Consider now a polytope $P$ containing singular values.
To compute $\F^*(P)$ we use Hamiltonians which vanish
on $K_P$ and rise steeply just outside it.
The boundary geometry of Section~\ref{sec:geometry}
is designed so that the resulting families of periodic
orbits admit a simple description even when the
discriminant meets the boundary of $P$.

Along a face $F$ of codimension $r$ we require that
the $r$ normal circle actions extend across
the singular fibers and remain jointly free. The
nonconstant periodic orbits associated with $F$ wind
around these circles with positive integral winding
numbers $m=(m_1,\ldots,m_r)$.

The theory of \cite{Indicator} allows us to isolate
the contribution of such a family in a sufficiently
short Novikov window and compute it by unweighted local
Floer cohomology. An isotopy of isolated families induces
an isomorphism of their local Floer cohomologies.

Here we encounter a different situation. When we cut
$P$ down to a smaller polytope $Q$, a portion
$F'=F\cap Q$ of the face may remain on the same
supporting planes. The winding $m$ still makes sense,
but the topology of the corresponding family may
have changed.

For example, consider in dimension three a facet
crossed by a leg of the discriminant. Cut the polytope
down to a small cap at a vertex of this facet.
A cycle in the regular torus which bounds a vanishing
thimble over the original facet no longer bounds over
the cap.

One of the main technical results of this paper is
a restriction theorem in local Floer cohomology
which applies in precisely this situation.
For the cuts under consideration, with
$\dim F'=\dim F$, Theorem~\ref{thm:polyhedral-cobordism}
identifies the local Floer groups and the continuation
map between them with
\[
 \begin{array}{ccc}
 L_m^*(P)&\longrightarrow&L_m^*(Q)\\
 \big\downarrow\scriptstyle{\simeq}&&
                   \big\downarrow\scriptstyle{\simeq}\\
 H^*(K_F;\Q)&\longrightarrow&H^*(K_{F'};\Q).
 \end{array}
\]
The bottom arrow is ordinary restriction. This result
is independent of the collapse and cohomological
detection hypotheses.

The proof combines a confinement estimate for
continuation trajectories with a change of frame.
Passing to a frame rotating with the normal torus
action turns the periodic orbits, however large their
winding, into constant orbits along a domain of minima.
We can then reduce the computation of the continuation
map to Morse theory.

\paragraph{Extension across the discriminant.}
We now bring the two comparison theories together.
Restricting to a small cap at a vertex $v$ of $F$,
the preceding calculation identifies the contribution
of a class $c\in H^q(K_F;\Q)$ at winding $m$ with
the Laurent coefficient
\[
                         c|_{L_v}\in H^q(L_v;\Q)
\]
at the corresponding character of the regular torus.

These are precisely the ordinary restriction maps
appearing in our cohomological hypotheses. Using the
quantitative comparison on the regular locus to pass
from short windows to completed Floer cohomology,
we show that $(T)_q$ allows us to detect the norm
of a degree-$q$ class at the vertices, while
$(T)_{q+1}$ allows us to lift classes from short
windows to completed cohomology.

In particular, for each facet $D_i$ we obtain a
function $z_i\in A_P$ by lifting the unit in
$H^0(K_{D_i};\Q)$ at primitive winding. Its leading
term at each vertex of $D_i$ is the corresponding
normalized Laurent character.

The key observation is that these functions suffice
to recover the entire algebra. Let $\Gamma$ be the
edge graph of $P$. By convexity along the edges, the
norm of an analytic function over $\Gamma$ is attained
at a vertex. The Laurent terms attaining this norm
there are constrained by the incident edge directions
and hence by the normal cone at the vertex.
It follows that the monomials in the $z_i$ supported
on collections of facets with nonempty intersection
form an orthonormal basis both of $A_P$ and of the
algebra of analytic functions over $\Gamma$. Thus
Floer restriction gives an isometric isomorphism
\[
             A_P\xrightarrow{\sim}\Gamma(U_\Gamma,\OO).
\]
This is the main step in the construction of the
affinoid charts (Theorem~\ref{thm:affinoid}).

\paragraph{Recovering the SYZ fibration.}
On a regular chart the absolute values of Laurent
coordinates determine the projection to the base.
A polytope containing singular values may admit no
global affine coordinates. We recover the projection
instead from the behavior of the affinoid charts
under subdivision.

For a suitable choice of the facet functions, a
shallow parallel cut moving the $i$th facet inward
by depth $d$ has a particularly simple description.
Floer restriction identifies the affinoids of the
inward piece and the strip with
\[
       \{\,|z_i|\le e^{-d}\,\}\qquad\text{and}\qquad
       \{\,|z_i|\ge e^{-d}\,\}
       \quad\text{in }X_P,
\]
respectively (Proposition~\ref{prop:scalar-localization}).
Thus a subdivision of the base gives an analytic
cover of $X_P$ even before we have constructed its
projection.

It is here that the remaining geometric conditions
in the definition of admissibility enter. Moving
the facets inward reduces the size of the retained
polytope, but the strips removed in the process
may still have large diameter. Admissibility allows
us to subdivide these in turn, with one fewer
transverse direction. By induction we obtain finite
subdivisions of arbitrarily small mesh, respecting
the bounds on the depth of the cuts imposed by the
analytic estimates (Theorem~\ref{thm:subdivision}).

We can therefore locate a point of $X_P^{\rm Berk}$
over arbitrarily small pieces of $P$. By varying
the cutting levels slightly we show that this
determines a unique point of $P$, independently of
the subdivisions. The resulting projections are
continuous and compatible with restriction, allowing
us to glue the charts together with their projections
(Section~\ref{sec:gluing}).

\paragraph{Polyvector fields.}
In higher degrees the Laurent coefficients are
themselves cohomology classes of the regular fibers.
For a winding associated with a face $F$, compatibility
along the edges means that the leading coefficients
form a parallel section of $\mathcal H^q$ over
$\Gamma_F$. The invariant-cycle condition $(T^+)_q$
ensures precisely that such a section comes from a
class in $H^q(K_F;\Q)$.

We can thus repeat the preceding argument with
cohomology coefficients. On the analytic side,
extension of reflexive polyvector fields from the
edge graph reduces to extension of functions.
Together these observations give the symbol
isomorphism of Theorem~\ref{thm:invariant-symbol}.

Finally, a compatible family of normalized BV-closed
top classes determines a volume form. The identification
of the BV operator with divergence can then be checked
over the regular locus.
\subsection{Organization of the paper}

Sections~\ref{sec:inputs} and~\ref{sec:geometry} give the
Floer-theoretic background and the hypotheses on the fibration.
Section~\ref{sec:regular} treats the regular locus.
The restriction theorem of Section~\ref{sec:directed} is
used in Sections~\ref{sec:affinoid}--\ref{sec:gluing} to
construct the affinoids, localize and glue them.
Section~\ref{sec:symbol} completes the proof of
Theorem~\ref{thm:reconstruction}, and
Section~\ref{sec:vertex-models} treats the local models.

\paragraph{Relation to the first version of \cite{Deformation}.}
The rigidity argument underlying
Section~\ref{sec:regular} appeared in Section~8 of the
\href{https://arxiv.org/abs/2510.17607v1}{first version}
of \cite{Deformation}. 
Theorem~1.4 erroneously asserted a general identification
of the BV operator with divergence for the standard logarithmic
volume form. In general there is only an identification of
Gerstenhaber algebras.
To obtain the BV comparison we use the additional
hypothesis of a compatible family of normalized BV-closed
top classes, as explained in
Theorem~\ref{thm:regular}. We also correct the proof that
the rigidity isomorphisms can be chosen compatibly with
restriction. This assertion is unchanged. The revised
version of \cite{Deformation} leaves the reconstruction
problem to the present paper.

\subsection{Acknowledgments}

The author was supported by the Israel Science Foundation
(grant nos.~2445/20 and~3605/24).

The questions addressed in this paper grew out of a
long-standing collaboration with Umut Varolgunes on
relative symplectic cohomology and its applications to
mirror symmetry. Our discussions of the reconstruction
problem go back to 2018. In particular, the idea of
constructing a non-Archimedean mirror together with its
projection to the base directly from the symplectic
cohomology of inverse images of compact subsets of the
base goes back to our correspondence in September of
that year.

I am deeply indebted to Mohammed Abouzaid and Umut
Varolgunes for the many discussions we have had over
the years, both in the course of our joint work and
in pursuing related questions independently. Much of
my thinking about the relation between closed-string
reconstruction and homological mirror symmetry has
been shaped by these discussions. In particular, the
problem of lifting the comparison with polyvector
fields to the chain level, and the idea of approaching
it through Hochschild theory, were the subject of
extensive discussions between the three of us in
2023. These discussions underlie much of
the closed-string comparison outlined in
Section~\ref{subsec:beyond-reconstruction}.

I am grateful to Kyler Siegel for many discussions of
neck stretching and the role of Maurer--Cartan elements
in the deformation of symplectic cohomology, in the
course of our ongoing joint work.

The basic idea of the reconstruction near a singular
fiber, in the case of a smooth mirror, appeared in
Section~7 of the \href{https://arxiv.org/abs/2307.11659v1}{first version}
of \cite{Indicator}.

\subsection{Use of artificial intelligence}

I made extensive use of OpenAI's ChatGPT in developing
the mathematics and writing this paper. In particular,
I used it in working out the geometric conditions on
polyhedral neighborhoods of singular fibers, the
arguments concerning subdivision and gluing, and the
verification of the hypotheses in the examples of
Section~\ref{sec:vertex-models}. I also used it in
developing and refining the arguments concerning
restriction maps in local Floer cohomology and in
correcting the rigidity argument mentioned above.

Substantial portions of the proofs and of the exposition
were drafted by ChatGPT in response to my prompts and
developed through successive rounds of mathematical
discussion and revision. I also used it extensively
to examine proposed arguments for gaps, explore
alternative proofs and check the consistency of the
various parts of the manuscript.

I take full responsibility for the mathematical content
of the paper.

%% file: inputs.tex
\section{Two comparisons in relative symplectic cohomology}\label{sec:inputs}

We will need two comparisons. The first concerns the contribution
of a family of periodic orbits to a restriction map. If leaving
a neighborhood of the family costs a definite amount of energy,
we can isolate its contribution in a short Novikov window.
Once we have confined the continuation trajectories, we can
count them without weights and recover the weights from the
actions at the two ends. We use this in Section~\ref{sec:directed}
to compute restriction for each winding.

The second comparison concerns a regular fiber. We know how
to compute symplectic cohomology in its cotangent model.
What changes when we count trajectories in $M$? The locality
spectral sequence compares the two groups. Even when it
collapses, we need estimates on the change in the product,
the BV operator and the restriction maps. We use these
estimates in Section~\ref{sec:regular}.

Both comparisons concern the completed Floer telescope
$C(K)=SC^*_M(K;\Lambda)$ of a compact set $K\subset M$.
It is formed from a monotone sequence of smooth Hamiltonians
increasing to the indicator of $K$, which is zero on $K$ and
$+\infty$ elsewhere. For $K'\subset K$ the indicators are ordered
by $H_K\le H_{K'}$, giving restriction $C(K)\to C(K')$ up to
chain homotopy.

We use the grading of Section~\ref{sec:intro} and the classical
Floer setting of \cite[\S2]{Indicator} and
\cite[\S2.2.1]{Deformation}. For noncompact $M$, geometric
finite type means that $M$ admits a geometrically bounded
compatible almost complex structure $J_0$ and a proper
bounded-below exhaustion $f_0$ whose critical points lie
in a compact set and whose Hamiltonian vector field is
uniformly $C^1$-bounded with respect to $J_0$. We fix such
a pair and use dissipative Floer data, keeping the exterior
data fixed throughout the acceleration and comparison diagrams
\cite[\S5.1]{Indicator} \cite[\S3.3]{Deformation}.

Throughout, $SH_M^*(K;\Lambda)$ is the cohomology of $C(K)$.
We divide by the image of the differential, without taking its
closure.

\subsection{Ordinary windows and unweighted local Floer cohomology}
\label{subsec:ordinary-windows}

In the ordinary Floer norm each orbit generator has norm one
and $|T^q|=e^{-q}$. For $I=[a,b)$ put
\[
 C_t(K)=\{z\in C(K):\|z\|<e^t\},\qquad
 C_I(K)=C_b(K)/C_a(K),\qquad
 \SH^*_{M,I}(K)=H^*(C_I(K)).
\]
We use the same convention for the coefficients. Thus $\Lambda_I$
has $\Q$-basis $T^q$ with $-b<q\le -a$. The strict inequality
in the definition of $C_t$ will matter in
Section~\ref{sec:detection}.

\paragraph{Truncation and direct limits.}
In a finite window we can compute cohomology before completing
the telescope. Indeed, the entries of an element of the completed
telescope tend to zero in norm, so its tail lies in $C_a(K)$.
Thus $C_I(K)$ is the algebraic telescope of the truncated
Floer complexes. Its cohomology is the direct limit of their
cohomologies. To pass from closed lattices
$F^vC=\{x:\|x\|\leq e^{-v}\}$ to our open lattices, use
\[
 C_b/C_a=\varinjlim_{\eta\downarrow0}
                  F^{-b+\eta}C/F^{-a+\eta}C
\]
and exactness of filtered direct limits.

In particular, if $K_\nu$ are decreasing compact sets with
intersection $K$, restriction induces an isomorphism
\[
 \varinjlim_\nu \SH^*_{M,I}(K_\nu)
             \xrightarrow{\sim}\SH^*_{M,I}(K).
\]
Indeed, a Hamiltonian strictly negative on $K$ is strictly
negative on $K_\nu$ for all sufficiently large $\nu$, by
compactness. The Hamiltonians used for the $K_\nu$ are
therefore cofinal among those used for $K$. This argument
applies to the entire window. To follow individual families
of orbits through the limit we will also need energy estimates.

\paragraph{Energy and the window width.}
For a monotone increasing continuation $H_s$ the coefficient of
a cylinder $u$ carries the weight $T^{E_{\rm top}(u)}$, where
\[
 E_{\rm top}(u)=E_{\rm geo}(u)+
 \int_{\R\times S^1}(\partial_s H_s)(t,u(s,t))\,ds\,dt .
\]
Multiplication by $T^q$ vanishes on $\Lambda_I$ for $q\ge b-a$.
Consequently a lower bound on the energy needed to cross a collar
gives a range of windows in which no such crossing contributes.

\paragraph{The local complex.}
Let $H$ be smooth and let $\gamma$ be a compact path-connected
family of parametrized one-periodic orbits. Suppose their images
lie in a precompact open set $W$ meeting no other one-periodic
orbit of $H$, and that $\omega=d\theta$ on $W$. With
$\iota_{X_H}\omega=dH$ put
\[
 \mathcal A^\theta_H(x)=-\int_{S^1}x^*\theta
                        -\int_0^1H_t(x(t))\,dt .
\]
The action is constant on $\gamma$ \cite[Lemma~3.15]{Indicator}.
We call the common value its \emph{action center}. For a cylinder
in $W$ with input $x$ and output $y$, Stokes' theorem gives
\[
 E_{\rm top}(u)=\mathcal A^\theta_{H_-}(x)
                     -\mathcal A^\theta_{H_+}(y).
\]

Choose a smaller isolating neighborhood $V\Subset W$ and a small
regular perturbation $(H',J')$. For each orbit $x$ of $H'$ let
$o_x$ be its rational orientation line. The \emph{unweighted local Floer
complex} over $\Q$ is
\[
 CF^*_{\rm uw}(V;H',J')=
 \bigoplus_{x\in\operatorname{Per}(H'),\,x(S^1)\subset V}o_x .
\]
Its differential counts rigid cylinders contained in $V$, using
their orientation maps and omitting the Novikov weights.

We recall the meaning of the orientation line $o_x$ because we
will change frames in Section~\ref{subsec:inner-continuation}.
Choose a unitary frame along $x$ whose determinant has winding
zero in the ambient trivialization. A capping operator is a real
Cauchy--Riemann operator on the plane with cylindrical end modeled
on the asymptotic operator of $x$ in this frame. The two orientations
of its determinant line generate $o_x$ subject to the relation
that they are negatives of one another. Gluing the caps to a
linearized cylinder gives its orientation map
\cite[Appendix~A.1]{ZhouOrientations}.

As the perturbation tends to zero, the actions of the local
generators converge to the action center. The energy of a local
Floer cylinder thus tends uniformly to zero, whereas reaching
the boundary of $V$ from a smaller neighborhood costs a fixed
positive amount. This separates the local counts from the
boundary, also under breaking. They define a complex whose
cohomology $HF^*_{\rm uw}(\gamma;H)$ is canonically independent
of the choices \cite[Lemma~3.8, Propositions~3.12 and~3.18]{Indicator}.
For finitely many disjoint isolated families we take the direct sum.

\paragraph{Continuation.}
For two Hamiltonians we must also isolate the trajectories
between the chosen families. For each continuation
parameter $s$ choose an open set $V_s$ of loops, fixed near
each end. The closure of the union of the images of these loops
must lie in a common exact open set. We count trajectories
$u$ with $u(s,\cdot)\in V_s$ for all $s$ and require that no
limit of such trajectories, including a broken limit, reach
the boundary of the prescribed sets.
Counting these trajectories without weights gives the local continuation
map $\Phi_{\rm uw}$. The same confinement for the relevant
homotopies and concatenations gives homotopy invariance and
composition \cite[Definition~3.22 and Proposition~3.25]{Indicator}.

Suppose the Hamiltonians vary smoothly over an interval
and the chosen components form a compact family isolated
by a common open neighborhood in the product of loop space
with the interval. Subdividing the interval and composing
short continuations gives an isomorphism between the
unweighted groups at the ends
\cite[Definition~3.26 and Proposition~3.27]{Indicator}. We use this
when scaling a Hamiltonian in Section~\ref{subsec:inner-continuation}.
Cutting a face can change the topology of the component.
In that case we prove confinement and compute the map directly.

\begin{proposition}[Restoring the Novikov weights
{\cite[Corollary~3.31]{Indicator}}]\label{prop:truncated-unweighted}
For $\gamma$ as above and $I$ sufficiently short, the corresponding
summand of truncated Floer cohomology is canonically
\[
 HF^*_{\rm uw}(\gamma;H)\otimes_\Q\Lambda_I .
\]
Consider a sufficiently short monotone continuation. Suppose the
local summands are preserved in the window and all contributing
trajectories between them are confined as above. Let $A_0,A_1$
be the action centers at the source and target in a common
primitive. If $A_0\ge A_1$, the map is
\[
 T^{A_0-A_1}(\Phi_{\rm uw}\otimes\mathrm{id}_{\Lambda_I}),
\]
with multiplication taken in the window. If $A_0<A_1$, it is zero.
The groups and maps are taken in the limit of regular approximations.
\end{proposition}

\paragraph{Passage to a sequence of smoothings.}
Proposition~\ref{prop:truncated-unweighted} describes a single
continuation between two fixed Hamiltonians. In
Section~\ref{subsec:inner-continuation} we approximate a
continuous Hamiltonian by a sequence of smooth ones. The orbit
families can vary with the smoothing, and each perturbed
generator has its own action. We explain how to restore the
weights when these actions approach a common limit.

Suppose the local generators at stage $k$ give an unweighted
complex $C_k^{\rm uw}$ and split off a summand $C_{k,I}$ in a
common window $I=[a,b)$. Assume this splitting is preserved by
the monotone continuations from stage to stage, and that the confined counts
give the differentials and maps on these summands after weighting.
Suppose their actions $\mathcal A_k(x)$ in a fixed primitive
converge uniformly to $A$ from above. Then
\begin{equation}\label{eq:local-window-limit}
 \varinjlim_k H^*(C_{k,I})
 \simeq
 \left(\varinjlim_k H^*(C_k^{\rm uw})\right)\otimes_\Q\Lambda_I .
\end{equation}

Indeed, send a weighted generator $x$ to
$T^{\mathcal A_k(x)-A}\bar x$, where $\bar x$ is its unweighted
counterpart. The endpoint formula shows that these maps commute
with the differentials and the continuations. To see why they
become invertible in the limit, consider a term $T^q\bar x$.
On passing to a later unweighted stage the exponent $q$ stays
fixed. Since $q>-b$, we can undo the shifts at a sufficiently
late stage. Conversely, a term $T^q x$ killed by the shift has
$q+\mathcal A_k(x)-A>-a$. In every sufficiently late weighted
image the exponent $q+\mathcal A_k(x)-\mathcal A_l(y)$ still
exceeds $-a$. The argument applies to finite sums and proves
the assertion by exactness of filtered colimits
\cite[Lemmas~3.29--3.30]{Indicator}.

For a confined comparison between two such systems with
the same limiting center $A$, every cylinder from $x$ to $y$
satisfies
\[
 E_{\rm top}(u)+\mathcal A_{\rm out}(y)-A
       =\mathcal A_{\rm in}(x)-A .
\]
The normalizations therefore intertwine the comparison maps
and their confined homotopies. Thus a shared supporting plane in
Section~\ref{subsec:inner-continuation} contributes no residual
Novikov factor. In Section~\ref{subsec:corner-windows} we map
the finite-slope summands to the indicator window. In
Section~\ref{subsec:inner-continuation} we prove injectivity
under $(T)_q$ by restricting to the vertex fibers.

Over the regular locus there is a useful uniformity statement.
On a compact subset of $B_{\reg}$ one window width works for
all windings on sufficiently small convex supports. Restriction
preserves the winding and acts on its coefficient by ordinary
restriction with the Novikov factor given by the action difference
\cite[Theorem~5]{Indicator}. This is the short-window
description used to fix the marking in Section~\ref{sec:regular}.

\subsection{The locality spectral sequence near a regular torus}

Fix a regular fiber $L$ and a Weinstein neighborhood of $L$.
In action--angle coordinates let $D$ be the inverse image of
a smooth compact convex neighborhood of the origin, with
primitive $\theta$ centered at $L$. Write $\widehat D$ for
its Liouville completion. For a compact $K\subset D$ we want
to compare $C(K)$ with the \emph{intrinsic complex}
\[
 C_{\rm int}(K)=SC^*_{\widehat D,\theta}(K;\Q).
\]
Here we count trajectories in $\widehat D$ without weights
and complete the telescope in the action norm
$\|x\|=e^{\mathcal A^\theta_H(x)}$ on orbit generators.

\paragraph{Relative area.}
To see which trajectories can change the answer, use the
S-shaped Hamiltonians of \cite[\S3.3]{Deformation}. On a collar of
$\partial D$ they have a small fixed radial slope. Their
exterior one-periodic orbits are constant. For an orbit $x$
in the domain of $\theta$ write $\mathcal A_H(x)=\mathcal A_H^\theta(x)$. At an exterior constant
orbit use $\mathcal A_H(x)=-\int_0^1 H_t(x)\,dt$.

In the ambient complex the ordinary valuation of $T^q x$ is
$q$. Its \emph{relative valuation} is $q+\mathcal A_H(x)$.
For a sum, collect the coefficients of each generator first.
In either convention the valuation is the infimum of the
valuations of the remaining nonzero terms, with value $+\infty$
for the zero element.

In the basis $\widehat x=T^{-\mathcal A_H(x)}x$ the relative
valuation is simply the valuation of the coefficients, since
$T^qx=T^{q+\mathcal A_H(x)}\widehat x$. In this basis the exponent
of a differential or continuation cylinder $u$ from $x$ to $y$ is
\[
 E_{\rm top}(u)+\mathcal A_{H_+}(y)-\mathcal A_{H_-}(x)
       =\langle[\omega,\theta],[u]\rangle .
\]
Here $[u]$ is the relative class obtained by filling the
exterior constant ends and identifying the collar with the
boundary. For the chosen data these exponents are nonnegative.
In particular, a cylinder contained in $D$ has relative
exponent zero, whatever its ordinary energy
\cite[\S3.1, Lemma~3.14 and Corollary~3.16]{Deformation}.

Write $\Lambda_{\ge0}$ for the valuation ring. The elements
of nonnegative relative valuation form the closed subcomplex
$\mathcal L(K)$ generated over $\Lambda_{\ge0}$ by the
$\widehat x$. For a step size $\hbar>0$ as in the theorem
below, the filtration $T^{p\hbar}\mathcal L(K)$, $p\ge0$,
defines the \emph{locality spectral sequence}. Part~\textup{(A)}
identifies its first page. Collapse at $E_1$ means that every
higher differential vanishes.

The two truncations use different bases and endpoints.
The quotient $\mathcal L(K)/T^\hbar\mathcal L(K)$ retains
$T^q\widehat x$ with $0\leq q<\hbar$. The ordinary window
$I=[a,b)$ retains $T^q x$ with $-b<q\leq-a$.

\paragraph{The ordinary norm.}
To construct coordinates in Section~\ref{sec:regular} we need
estimates in the original basis. The comparison giving these
estimates uses the boundary depth of the intrinsic complex.
We only need the case of \emph{boundary depth zero}. This means that
for every boundary $y$ and every $\epsilon>0$ there is a solution
of $dx=y$ with $\|x\|\le e^\epsilon\|y\|$.
Write
\[
 \mathcal H_{\rm int}(K)=H^*(C_{\rm int}(K))
                         \widehat\otimes_\Q\Lambda
\]
using the quotient norm. We recall the following specialization of
\cite[Theorems~A--C, Corollaries~4.14 and~5.7, Proposition~7.1]{Deformation}.

\begin{theorem}[Comparison on a cotangent neighborhood]
\label{thm:deformation-package}
There is a constant $\hbar=\hbar(M,D,\theta)>0$ independent
of $K\subset D$ with the following properties.
\begin{enumerate}
\item[\textup{(A)}] For every compact $K\subset D$ there is a
quasi-isomorphism compatible with restriction up to homotopy,
\[
 \mathcal L(K)/T^\hbar\mathcal L(K)
 \simeq C_{\rm int}(K)\widehat\otimes_\Q
       (\Lambda_{\ge0}/T^\hbar\Lambda_{\ge0}).
\]
The completion uses the norm
$\|\sum_q c_q\otimes T^q\|=\max_q e^{-q}\|c_q\|$
on finite sums with $0\leq q<\hbar$, where $c_q$ carries the action norm.
The column of index $p$ on the first page is the cohomology
of this complex shifted in valuation by $p\hbar$.

\item[\textup{(B)}] Suppose $K$ is the inverse image of a
compact convex set in the action coordinates, possibly a face
or a point. Its intrinsic boundary depth is zero. The complex
$C(K)$ retracts onto $(\mathcal H_{\rm int}(K),d_{\rm def})$
by a deformation retraction inducing an isometry on cohomology.
The differential $d_{\rm def}$ vanishes if and only if the
spectral sequence collapses at $E_1$.

For two such supports $K'\subset K$, collapse passes from $K$
to $K'$ if intrinsic restriction has dense image. When both
sequences collapse, transport the ambient product, BV operator
and restriction map by the resulting linear isometries
$\SH_M^*(K;\Lambda)\simeq\mathcal H_{\rm int}(K)$.
Each differs from its intrinsic counterpart by an operator
of ordinary norm strictly less than $e^{-\hbar}$.

\item[\textup{(C)}] For $K=D$ let $\tau(D,\theta)$ be the
least gain in relative valuation under the first nonzero
higher differential, understood as an infimum. Put
$\tau=+\infty$ in the collapsed case. It is invariant
under Liouville rescaling. For an exact inclusion
$D_1\subset D_2$ with compatible primitives and injective
intrinsic Viterbo restriction, $\tau(D_1)\le\tau(D_2)$.
On a fixed $D$, as $[\alpha]$ varies in a convex open set
of classes of closed one-forms for which $\theta+\alpha$ is
Liouville, $\tau(D,\theta+\alpha)$ is either everywhere
infinite or everywhere finite and concave.
\end{enumerate}
\end{theorem}

In \textup{(A)}, truncating each coefficient in the basis
$\widehat x$ gives a representative of minimal ordinary norm.
Since $\|\widehat x\|=e^{\mathcal A_H(x)}$, this gives the
stated norm. Infinitely many distinct exponents can survive
when the action norms tend to zero. By the relative energy gap,
the differential and restriction maps reduce to their terms
of relative order zero. The bounded contraction of the exterior
subcomplex descends to the quotient, giving the completed
tensor product in \textup{(A)}
\cite[Lemma~4.4 and Propositions~4.5--4.6]{Deformation}.

For \textup{(B)}, the bounded retraction onto intrinsic cohomology
extends coefficientwise \cite[Lemma~6.3]{Deformation}. Hence each
column of $E_1$ is Hausdorff and a dense intrinsic restriction
remains dense. If the source collapses, the first nonzero
differential $d_r$ on the target would vanish on this dense image
by naturality. In the filtered retract, vanishing of the earlier
differentials implies inductively that $d_{\rm def}$ raises the
filtration by at least $r$ steps. Its reduction from column $p$
to column $p+r$ therefore gives a continuous $d_r$
\cite[Lemma~6.7 and Theorem~B]{Deformation}, a contradiction.

We use \textup{(C)} to move the center from one regular fiber
to another. With the center fixed, \textup{(B)} lets us pass
to smaller supports with the same bound on the errors.
The transported restrictions compose exactly because they
are obtained by conjugating maps on cohomology.

\subsection{Collapse and normalization at one fiber}\label{subsec:exact-ambient}

In addition to collapse, the identification of BV with
divergence uses classes $s_K\in\SH^n_M(K;\Lambda)$ compatible
with restriction and satisfying $\Delta s_K=0$. It suffices
to normalize them at one oriented regular fiber $L$ in each
connected component of the regular locus
(Corollary~\ref{cor:propagate-volume}). Under the comparison
of part~\textup{(B)}, $s_L$ should agree with the orientation
class in the constant-loop component up to an error of norm
strictly less than one.

For a Liouville domain $W$, the \emph{fixed-point map}
$H^*(W;\Q)\to\SH^*_{\rm Vit}(W;\Q)$ is induced by the constant
orbits of a small Morse Hamiltonian followed by continuation.

For closed $M$, suppose collapse holds at $D$ and take
$\eta\in H^n(M;\Q)$ with $\int_L\eta=1$. Apply PSS to $\eta$
and restrict to each $K$. These classes are BV-closed.
On $D$ their leading term is the intrinsic fixed-point image
of $\eta|_D$, with error of ordinary norm strictly less than
one \cite[Lemma~6.9 and Corollary~6.10]{Deformation}.
Restriction to $L$ gives the required normalization.

In the exact examples we can check both requirements at
the same fiber. We continue to use the centered primitive
$\theta$ on $D$.

\begin{proposition}\label{prop:exact-ambient}
Suppose $[\omega,\theta]=0$ in $H^2(M,D;\R)$. Then the
locality spectral sequence for $D$ collapses at $E_1$.
If in addition $M$ is a Liouville completion and
$\eta\in H^n(M;\Q)$ satisfies $\int_L\eta=1$, there are
restriction-compatible BV-closed classes $s_K$ on all compact
supports in $M$, normalized at $L$.
\end{proposition}

\begin{proof}
By the relative-area formula each cylinder contributing to the
telescope differential has relative exponent zero. Hence
its positive-order part vanishes on finite sums and, by
continuity, on the completion. Every term of the perturbation
formula for $d_{\rm def}$ contains this positive-order part
\cite[\S6.3]{Deformation}. Thus $d_{\rm def}=0$ and
Theorem~\ref{thm:deformation-package}\textup{(B)} gives collapse.

To construct the classes we first choose a global primitive
$\lambda'$ agreeing with $\theta$ near $D$. Start with a
Liouville primitive $\lambda$ on $M$. The vanishing of
$[\omega,\theta]$ says that $[\lambda|_D-\theta]$ extends to
a class on $M$. Represent it by a closed one-form $\beta$
pulled back from the boundary on the cylindrical end.
Subtract $\beta$ from $\lambda$ and remove the remaining
exact difference near $D$ by a compactly supported exact change.

On the end $\lambda'=e^r\alpha-\beta_\partial$, where $\alpha$
is the original contact form. The radial component of the new
Liouville field is $1+O(e^{-r})$. Thus on a sufficiently large
level it points outward and its positive flow fills the end.
The corresponding truncation $W$ has completion $M$ and
contains $D$ as an exact Liouville subdomain.

Take the fixed-point image of $\eta|_W$ in Viterbo symplectic
cohomology. Its BV vanishes \cite[\S6]{SeidelSolomon}. Define
$s_K$ to be its image under
\[
 \SH^*_{\rm Vit}(W;\Q)
 \longrightarrow \SH^*_{M,\lambda'}(K;\Q)
 \longrightarrow \SH^*_M(K;\Lambda).
\]
The middle group uses unweighted counts completed in the
action norm for $\lambda'$. The first map is the canonical
map to supported cohomology
for any compact $K\subset\widehat W$
\cite[\S2.5.2, Remark~2.16]{Deformation}. It commutes with
restriction and intertwines BV by the BV--continuation relation
on the acceleration system. The second map extends coefficients
on cochains by $z\mapsto z\widehat\otimes1$ and applies the
action-normalized chain isometry \cite[Lemma~2.13]{Deformation}.
With the global primitive the exponent of every BV cylinder is
the input action minus the output action. The same basis change
therefore intertwines BV as well as continuation. These bounded
maps extend to the completions, giving compatibility and
BV-closedness on cohomology.

For $K=D$ the first map is Viterbo transfer in the unweighted
exact theory \cite[Theorem~A(3) and its proof]{Deformation}.
On fixed-point classes this is ordinary restriction followed
by the intrinsic fixed-point map, by naturality of the
action-zero Morse complexes
\cite[Proposition~7.19(i), (iii)]{CieliebakOancea}.
Since $\lambda'=\theta$ near $D$, the second map uses the
same normalization as the intrinsic comparison. Restricting
to $L$ gives the top class in the constant-loop component
with coefficient $\int_L\eta=1$.
\end{proof}

%% file: geometry.tex
\section{Hypotheses on the fibration}\label{sec:geometry}

We retain the standing assumptions on $M$ and $\pi:M_B\to B$ in Theorem~\ref{thm:reconstruction}. Write $\Delta=B\setminus B_{\reg}$ for the discriminant and fix a compatible metric on $B$. All supported groups are taken in $M$, also when $M_B$ is only the inverse image of a small base neighborhood in a Liouville completion. We now specify the conditions on the polyhedral neighborhoods and their face cores.

\subsection{Boundary geometry}
\label{subsec:boundary-geometry}

By a \emph{polytope} in $B$ we mean a compact subset $P\subset B$
equal to the closure of its nonempty interior, together with a
collection of closed subsets $D_1,\ldots,D_N$ covering its
boundary, called its facets. The nonempty intersections of facets,
together with $P$ itself, are called the closed faces of $P$.
We require these to be connected and their poset, ordered by
inclusion, to be isomorphic to the poset of nonempty faces of a
simple convex $n$-polytope. The vertices are points, the closed
edges are embedded intervals, and the vertices and edges are
required to lie in $B_{\reg}$.

We do not require $P$ to admit a global integral affine
realization.

For each closed face $F$ of $P$, including $F=P$, write
\[
    K_F=\pi^{-1}(F).
\]
We call $K_F$ the \emph{face core} associated with $F$. For a vertex
$v$ we also write $L_v=\pi^{-1}(v)$. By a \emph{buffer} of a closed
subset we mean an open neighborhood of it on which the data under
consideration are defined. When a larger polytope is needed for a
comparison, we refer to a polytope $P^+$ with
$P\subset\operatorname{int}P^+$ as an \emph{outer comparison chart}.
Such charts will be obtained by sufficiently small outward
variations of the supports.

For a face $F$ write
\[
    I(F)=\{i\mid F\subset D_i\}.
\]

\begin{definition}[Boundary geometry, $(G_\partial)$]
\label{def:candidate}
We say that $P$ satisfies $(G_\partial)$ if the following hold.
\begin{enumerate}
\item \emph{Local defining functions.}
Each facet $D_i$ has a continuous defining function $x_i$ on a
buffer of $D_i$, integral affine on the regular locus, with smooth
pullback to $M_B$. At $b\in\partial P$ put
$J=\{i\mid b\in D_i\}$. Near $b$ we have
\[
 P=\bigcap_{i\in J}\{x_i\geq0\},\qquad
 D_i=P\cap\{x_i=0\}\quad(i\in J).
\]
We use the same notation for the functions and their pullbacks.
The differentials of the pullbacks for $i\in J$ are linearly
independent along $\pi^{-1}(b)$.

\item \emph{Normal torus actions.}
For every face $F$ of codimension $r>0$, the Hamiltonian flows of
the $x_i$, $i\in I(F)$, generate a free $T^r$-action on a
neighborhood of $K_F$. Write $z_i=-x_i$. On the regular locus the
outward primitive conormals $\xi_i=dz_i$, $i\in I(F)$, span a
saturated sublattice of the integral cotangent lattice. At a vertex
they form an integral basis.

\item \emph{Contact-type boundary.}
There is a primitive $\theta$ of $\omega$ on a fixed open collar
of the entire boundary $\partial K_P$, extending to a slightly
larger collar. Near each proper face core it is invariant under
the corresponding normal torus action. Its Liouville field $Z$ satisfies
\[
 dz_i(Z)>0\qquad\text{on }K_{D_i}
\]
for each $i$, including at intersections of facets.
\end{enumerate}
\end{definition}

Let $P$ satisfy $(G_\partial)$. In rounding the boundary of
$K_P$ we will encounter small displacements of its face cores.
These arise both from moving the moment levels defining a face
and from varying the inequalities which bound it.

More precisely, for a sufficiently small tuple
$a=(a_1,\ldots,a_N)\in\mathbb R^N$, denote by $K_F(a)$ the
displacement of $K_F$ obtained by replacing its defining
equations and inequalities by
\[
    z_i=a_i \quad (i\in I(F)), \qquad
    z_j\leq a_j \quad (j\notin I(F)).
\]
As in Definition~\ref{def:candidate}, this description is local.
Near a point of $K_F$ we impose only the equations and
inequalities corresponding to the facets incident at its image.
We refer to $K_F(a)$ as a \emph{clipped core}. In particular,
$K_F(0)=K_F$.

For the local Floer comparisons in Section~\ref{sec:directed}
we consider inclusions $Q\subset P$ of polytopes satisfying
$(G_\partial)$ with the following additional property. Each
facet $D_i$ of $P$ meeting $Q$ cuts out a facet $D_i\cap Q$
of $Q$, with the same defining function on a neighborhood of
$D_i\cap Q$. We call these the \emph{inherited facets} of $Q$.
Displacements $a$ of $P$ and $b$ of $Q$ are \emph{compatible}
if they agree on every inherited facet.

An important example is the inclusion of a \emph{vertex cap}
$Q_v\subset P$, obtained by intersecting $P$ with a sufficiently
small convex rational polytope containing $v$ in its interior
in a regular affine chart. We choose the cap to satisfy
$(G_\partial)$. For instance, in the affine coordinates given
by the incident defining functions, we may take
\[
    Q_v=\{0\leq x_i\leq\epsilon_i\mid i\in I(\{v\})\}
\]
for sufficiently small $\epsilon_i>0$. For every face $F$
containing $v$, the intersection $F\cap Q_v$ is a face of
$Q_v$ containing a relative neighborhood of $v$ in $F$.

We use the inherited-facet condition to compare face cores
under small compatible displacements. Section~\ref{sec:gluing}
treats arbitrary inclusions of charts by gluing the local
mirrors.

\begin{lemma}[Displacement of face cores]
\label{lem:face-core-isotopy}
Every face core $K_F$, including $K_P$, is a compact embedded
manifold with corners of codimension $|I(F)|$ in $M_B$. It has
finite CW type and admits arbitrarily small open neighborhoods
which deformation retract onto it.

For every sufficiently small displacement $a$, there is an
ambient isotopy starting at the identity and carrying $K_F$
to $K_F(ta)$ for all faces $F$ simultaneously and all
$t\in[0,1]$.

For an inclusion $Q\subset P$ as above and compatible
displacements $a,b$, every inclusion of face cores
$K_{F'}\subset K_F$, where $F'=F\cap Q$ is a face of the
same dimension as $F$, persists under displacement:
\[
    K_{F'}(tb)\subset K_F(ta),\qquad t\in[0,1].
\]
The allowable size of the displacements can be chosen
uniformly over any fixed finite
diagram of such inclusions.
\end{lemma}

\begin{proof}
Let $p\in K_F$, and let $J$ be the set of facets containing
$\pi(p)$. By $(G_\partial)$, the functions $z_j$, $j\in J$,
form part of a smooth coordinate system near $p$. In these
coordinates $K_F$ is given by
\[
    z_i=0 \quad (i\in I(F)),\qquad
    z_j\leq 0 \quad (j\in J\setminus I(F)).
\]
Thus $K_F$ is an embedded manifold with corners of the stated
codimension. It is compact by properness of $\pi$, and hence
has finite CW type.

We construct the isotopy simultaneously for all faces.
For convenience, extend each $z_i$ to a smooth function $g_i$
on a neighborhood of $K_P$, agreeing with $z_i$ near
$K_{D_i}$ and strictly negative on $K_P\setminus K_{D_i}$.
Such an extension is obtained by interpolating with the
constant $-1$ away from $K_{D_i}$. After shrinking the
neighborhood, the clipped cores are given by
\[
    K_F(a)=
    \{g_i=a_i \ (i\in I(F)),\;
      g_j\leq a_j \ (j\notin I(F))\}
\]
for all sufficiently small $a$.

There are smooth compactly supported vector fields $Y_j$ on
$M_B$ satisfying
\[
    dg_i(Y_j)=\delta_{ij}
    \qquad\text{near }K_{D_i}.
\]
Indeed, in the coordinates above take the coordinate vector
fields dual to the incident defining functions and take zero
for the remaining indices. Choose the coordinate neighborhoods
disjoint from all nonincident face cores and patch the local
fields by a partition of unity.

Let $\Phi_a^t$ be the flow of $\sum_j a_jY_j$. Near $K_{D_i}$
we have
\[
    \frac{d}{dt}
    \bigl(g_i(\Phi_a^t(p))-ta_i\bigr)=0.
\]
By compactness, for sufficiently small $a$ this identity holds
whenever the expression in parentheses is close to zero and
the trajectory lies near $K_P$. Consequently its sign is
preserved, including equality. Applying the same argument to
the inverse flow gives
\[
    \Phi_a^t(K_F)=K_F(ta)
\]
for every face $F$ and every $t\in[0,1]$.

The same vector fields give deformation retractions of
arbitrarily small open neighborhoods of $K_F$ onto $K_F$.
Indeed, relax the defining equations and inequalities by
$\epsilon>0$ and use the flows of the $Y_i$ to move each
equality coordinate to zero and each inequality coordinate
to its nonpositive part, fixing $K_F$ pointwise.
The assertion for displaced cores follows by isotopy.

It remains to check compatibility with inclusions.
Let $Q\subset P$ and $F'=F\cap Q$ be as in the statement.
Every facet of $P$ containing $F$ induces a facet of $Q$
containing $F'$. Since $F$ and $F'$ have the same codimension,
these are precisely the facets of $Q$ containing $F'$.
Thus the equations defining $K_F(ta)$ hold on $K_{F'}(tb)$,
since the defining functions and displacements agree on
inherited facets.

As for the inequalities defining $K_F(ta)$, those coming
from facets of $P$ meeting $F'$ occur among the inequalities
defining $K_{F'}(tb)$, again with the same displacement.
The remaining inequalities are strict on $K_{F'}$ and remain
so for sufficiently small displacements by compactness.
This proves
\[
    K_{F'}(tb)\subset K_F(ta)
    \qquad (0\leq t\leq1).
\]
Writing $i_t$ for this inclusion and $\Phi_a^t,\Phi_b^t$ for
the two isotopies, the maps
$(\Phi_a^t)^{-1}\circ i_t\circ\Phi_b^t\colon K_{F'}\to K_F$
give a homotopy from the original inclusion to the displaced
inclusion under these identifications.
\end{proof}

\subsection{The boundary and its ordinary cohomology}
\label{subsec:boundary-ordinary}

In the examples it will be convenient to verify the contact-type
condition in Definition~\ref{def:candidate} by computing the
periods of a primitive along the normal circles. The following
lemma shows that we need not arrange invariance of the primitive
in advance.

Write $X_i=X_{z_i}$ and denote by $S_i^1(p)$ the orbit through
$p$ of the time-one periodic flow of $X_i$, oriented by $X_i$.

\begin{lemma}[Period criterion]\label{lem:period-criterion}
Suppose that $P$ satisfies the first two conditions of
Definition~\ref{def:candidate}. Then $P$ satisfies $(G_\partial)$
if and only if there is a primitive $\lambda$ of $\omega$ on a
neighborhood of $\partial K_P$ such that
\[
    -\int_{S_i^1(p)}\lambda>0
    \qquad\text{for every facet }D_i
    \text{ and every }p\in K_{D_i}.
\]
Moreover, the invariant primitive $\theta$ may be chosen to
differ from $\lambda$ by an exact form on a possibly smaller
neighborhood of $\partial K_P$.
\end{lemma}

\begin{proof}
For any primitive $\theta$ with Liouville field $Z$ we have
\[
    dz_i(Z)=-\theta(X_i).
\]
Necessity follows immediately.

Conversely, suppose that $\lambda$ satisfies the period
inequalities. We will make $\lambda$ invariant under each
normal circle action in turn, without changing its periods.

Let $\Phi_i^t$ denote the flow of $X_i$. Averaging over this
flow gives an invariant primitive
\[
    \bar\lambda_i=\int_0^1(\Phi_i^t)^*\lambda\,dt
\]
near $K_{D_i}$. Since
\[
    \mathcal L_{X_i}\lambda
    =d\bigl(\lambda(X_i)+z_i\bigr),
\]
Cartan's formula gives $\bar\lambda_i=\lambda+df_i$, where
\[
    f_i=\int_0^1\int_0^t
    (\Phi_i^u)^*\bigl(\lambda(X_i)+z_i\bigr)\,du\,dt.
\]
We may therefore replace $\lambda$ on the entire boundary
collar by
\[
    \lambda+d(\chi_i f_i),
\]
where $\chi_i$ is supported in the domain of the circle action
and equals one on a smaller neighborhood of $K_{D_i}$.

We choose the cutoffs so that averaging near one facet
preserves the invariance already obtained near the others.
Indeed, on a sufficiently thin boundary collar we may take
$\chi_i$ to be a function of $z_i$ on its defining neighborhood
and extend it by zero outside. To see this, choose two nested
neighborhoods of $K_{D_i}$. On the portion of $\partial K_P$
between them, $z_i$ is bounded away from zero, and this remains
true after slightly thickening the boundary. We may thus take
a cutoff in $z_i$ supported sufficiently close to zero.

On overlaps the normal circle actions commute and preserve
each other's moment functions. Hence $\chi_i$ is invariant
under the other active circles. Moreover, wherever $\lambda$
is already invariant under one of these circles, so is $f_i$.
The modification therefore preserves the previously obtained
invariances, after shrinking the neighborhoods if necessary.

Repeating this construction over all facets gives a primitive
$\theta$ with the required invariance. Since each modification
is exact, all orbit periods are unchanged. Invariance now gives
\[
    dz_i(Z)=-\theta_p(X_i)
    =-\int_{S_i^1(p)}\theta
    =-\int_{S_i^1(p)}\lambda>0
    \qquad (p\in K_{D_i}).
\]
By compactness the inequality holds with a uniform positive
margin on a smaller neighborhood of each facet core.
\end{proof}

In fact, it suffices to check the period inequality at one
point of each connected component of $K_{D_i}$. Indeed, for
the locally averaged primitive $\bar\lambda_i$, invariance
gives
\[
    d\bigl(\bar\lambda_i(X_i)+z_i\bigr)=0.
\]
Since $z_i$ vanishes on $K_{D_i}$, the period is constant
on each of its connected components.

We will use two properties of the restriction of ordinary
cohomology classes to vertex fibers. The first says that the
restrictions determine the class. The second also tells us
which collections of fiber classes arise in this way.

Let $F$ be a closed face of $P$, possibly $P$ itself. Consider
\begin{equation}\label{eq:face-detection}
    H^q(K_F;\Q)\longrightarrow
    \bigoplus_{v\in F\text{ a vertex}} H^q(L_v;\Q).
\end{equation}
Write $\Gamma_F$ for the union of the vertices and edges of $F$
and $\mathcal H^q$ for the local system on $B_{\reg}$ with
fiber $H^q(L_b;\Q)$ at $b$. Along each edge, parallel transport
identifies the restrictions of a class on $K_F$ to the fibers
over the two endpoints. Thus \eqref{eq:face-detection} factors
as restriction to a parallel section
\begin{equation}\label{eq:invariant-cycle-test}
    r_F^q\colon H^q(K_F;\Q)\longrightarrow H^0(\Gamma_F,\mathcal H^q)
\end{equation}
followed by evaluation at the vertices. Since $\Gamma_F$ is
connected, evaluation at any one vertex $v$ identifies the
target of $r_F^q$ with the subspace of $H^q(L_v;\Q)$ fixed
by monodromy along loops in $\Gamma_F$.

\begin{definition}[Ordinary detection and invariant cycles]
\label{def:topology}\label{def:invariant-cycles}
We say that $P$ satisfies
\begin{enumerate}
\item \emph{ordinary detection} $(T)_q$ if $r_F^q$ is injective
for every closed face $F$ of $P$, including $P$ itself,
\item the \emph{invariant-cycle condition} $(T^+)_q$ if $r_F^q$
is an isomorphism for every such $F$.
\end{enumerate}
\end{definition}

To check $(T)_q$ it therefore suffices to test injectivity
of restriction to one vertex fiber of each face. In
Section~\ref{sec:directed} the test for $F=P$ detects the
contribution of the constant orbits, and those for proper
faces detect the nonconstant orbits over these faces.
In Section~\ref{subsec:invariant-coefficients} we use the
surjectivity in $(T^+)_q$ to extend a parallel family of
Laurent coefficients to a class on $K_F$.

In degree zero, the restriction map~\eqref{eq:face-detection}
is injective precisely when every component of $K_F$ contains
a vertex fiber. In our setting $K_F$ is connected. Indeed, if
$K_F$ were the disjoint union of two nonempty closed subsets,
their images in $F$ would be closed by properness of $\pi$ and
disjoint by connectedness of the fibers. This would contradict
the connectedness of $F$. Since $K_F$ is a manifold with corners
by Lemma~\ref{lem:face-core-isotopy}, it is also path connected.
Both sides of \eqref{eq:invariant-cycle-test} in degree zero
therefore consist of constants, so $(T)_0$ and $(T^+)_0$
hold automatically.

In degree one, $(T)_1$ says that for each face $F$ a class
in $H^1(K_F;\Q)$ that restricts to zero on a single vertex
fiber must vanish on $K_F$.

\paragraph{Remark on reduction.}
For a proper face $F$ of codimension $r$ let
$q_F\colon K_F\to Z_F=K_F/T^r$ be the quotient by the free
normal action. We say that $P$ satisfies $(E)$ if the $r$
Euler classes of $q_F$ vanish in $H^2(Z_F;\Q)$ for every such
face. In this case classes in $H^1(K_F;\Q)$ restrict to a
basis on the orbit torus by transgression. Applying Leray--Hirsch
with the same classes on $K_F$ and on the vertex tori $L_v$
shows that detection in degrees zero and one on $Z_F$ by the
tori $L_v/T^r$ suffices for detection in these degrees on $K_F$.
One still tests $K_P$ directly. Condition $(E)$ is optional.

\subsection{Parallel cuts and admissible polytopes}
\label{subsec:supports}

In Section~\ref{sec:gluing} we will cover a polytope $P$ by
pieces of arbitrarily small diameter. The cuts available to us
move one facet a short distance inward. Each cut leaves two
pieces, the smaller polytope and the strip swept out by the
moving facet. We first ask when both pieces satisfy
$(G_\partial)$. We then ask how to continue cutting until
all the pieces are small.

\paragraph{Moving a facet.}
Let $P$ satisfy $(G_\partial)$, with facets $D_1,\ldots,D_N$.
Write the inequality at $D_i$ as
\[
    \ell_i\leq h_i,\qquad z_i=\ell_i-h_i.
\]
Once we fix the additive normalization of the moment $\ell_i$,
we can specify the position of the facet by its \emph{support
number} $h_i$. The moment need only be defined on a buffer of
$D_i$. Its expressions in different affine charts agree under
the transition maps. In particular, a facet drawn in two pieces
across a branch cut has a single support number.

Write $h=(h_1,\ldots,h_N)$ and $P=P(h)$. For $a\in\R^N$
sufficiently small, we obtain $P(h+a)$ by replacing $z_i\leq0$
by $z_i\leq a_i$ near each facet, leaving $P$ unchanged away
from the facet buffers. Moving just $D_i$ inward by $\delta>0$
gives a \emph{parallel cut of depth $\delta$}. Its two pieces
are the \emph{inward polytope} $P(h-\delta e_i)$ and the
closed \emph{strip} $S_i(\delta)$ cut out in $P$ near $D_i$
by $-\delta\leq z_i\leq0$. They meet along the new wall
$z_i=-\delta$.

\begin{lemma}[Small changes of the support numbers]
\label{lem:support-displacements}
For all sufficiently small $a$, the polytope $P(h+a)$
satisfies $(G_\partial)$ and has the same labeled face
incidences as $P$. Its closed faces vary continuously in the
Hausdorff topology. The polytopes are nested in the coordinatewise
order, and moving all facets strictly outward gives a neighborhood
basis of $P$.

For sufficiently small $\delta>0$, the strip $S_i(\delta)$
has the face poset of $D_i$ times an interval and satisfies
the first two conditions of Definition~\ref{def:candidate}.
Both pieces inherit the defining functions of the facets of
$P$ that they meet. The bound on $\delta$ can be chosen
uniformly for nearby support numbers.
\end{lemma}

\begin{proof}
Cover $\partial P$ by finitely many patches whose closures
miss all facets except those through their centers. On
overlaps the omitted inequalities remain strict near $P$
for small $a$, so the local descriptions agree. Their
pullbacks give precisely the displaced cores of
Lemma~\ref{lem:face-core-isotopy}.

The simultaneous isotopy preserves the incidences of the
cores. Their images under $\pi$ are connected and vary
continuously in the Hausdorff topology, since the flows
depend continuously on $a$ and the cores lie in a common
compact set. Projecting inward paths in the local moment
coordinates shows that every boundary point is a limit of
interior points. The vertices and closed edges remain regular.
The normal actions are defined on neighborhoods of the original
cores, and the original Liouville field remains strictly
outward by compactness. Nesting follows from the inequalities.
A strictly outward displacement of all facets puts $P$ in the
interior of the resulting polytope, proving the basis assertion.

The field $Y_i$ in the proof of
Lemma~\ref{lem:face-core-isotopy} satisfies $dz_i(Y_i)=1$
near $K_{D_i}$ and is tangent to the nearby levels of the
incident side moments. Its flow identifies the inverse image
of the strip with $K_{D_i}$ times an interval, respecting
the side faces. This gives the asserted face incidences.
The edges joining the two ends are short segments of old
edges, and the other edges lie in the ends. Reversing the
normal circle at the new end preserves freeness and saturation.
The remaining defining functions are inherited from $P$.
The same neighborhoods and fields work for all sufficiently
small changes of the support numbers.
\end{proof}

\paragraph{Contact type of the strip.}
The original Liouville field points in the direction of increasing
$z_i$ throughout a thin strip. For the strip we need a field
pointing in the direction of decreasing $z_i$ at the new end
and increasing $z_i$ at the old end. We can arrange this if
we first find a Liouville field tangent to the old end and
pointing outward along its boundary.

\begin{definition}[Pre-admissible polytopes]
\label{def:pre-admissible}
We say that a polytope $P$ is \emph{pre-admissible}, or that
it satisfies $(G_{\mathrm{cut}})$, if it satisfies $(G_\partial)$
and for each facet $D_i$ there is a primitive $\theta_i$ of
$\omega$ on a neighborhood of $K_{D_i}$, invariant under the
normal torus action near each face core $K_F$ with
$F\subseteq D_i$, whose Liouville
field $Z_i$ satisfies
\[
\begin{aligned}
    dz_i(Z_i)&=0 &&\text{on }K_{D_i},\\
    dz_j(Z_i)&>0 &&\text{on }K_{D_i\cap D_j}
    \quad(j\ne i,\ D_i\cap D_j\ne\varnothing).
\end{aligned}
\]
The primitive $\theta_i$ may depend on $i$.
\end{definition}

\begin{lemma}[Contact type under parallel cuts]\label{lem:parallel-cuts}
Let $P=P(h)$ satisfy $(G_\partial)$. Then $P$ satisfies
$(G_{\mathrm{cut}})$ if and only if there are a neighborhood
$U$ of $h$ and a number $\rho>0$ such that every parallel cut
of depth $0<\delta<\rho$ on every $P(h')$, $h'\in U$, gives
two pieces satisfying $(G_\partial)$.
\end{lemma}

\begin{proof}
By Lemma~\ref{lem:support-displacements} it remains in the
forward direction to construct a primitive for the strip.
Write $\theta$ for the boundary primitive of $P$ and $Z$ for
its Liouville field. For any primitive $\lambda$ invariant
under $X_{z_i}$, Cartan's formula gives
\[
    d\bigl(\lambda(X_{z_i})+z_i\bigr)=0.
\]
Since $K_{D_i}$ is connected, on a neighborhood of it we have
\[
    dz_i(Z)=z_i+A_i,\qquad dz_i(Z_i)=z_i
\]
for some $A_i>0$. The primitive
\[
    \theta_{i,t}=\theta_i-\frac{t}{A_i}(\theta-\theta_i)
\]
therefore has Liouville field $Z_{i,t}$ satisfying
$dz_i(Z_{i,t})=z_i-t$. For a strip between two nearby levels
$a<b$, choose $a<t<b$. The field then points strictly outward
at both ends. At the side facets strict outwardness persists
for all sufficiently small $t$ and all sufficiently small
displacements of the sides. Compactness and finiteness of
the facets give the asserted uniform choice of $U$ and $\rho$.

Conversely, move $D_i$ slightly outward and cut back to its
original level. On the strip $0\leq z_i\leq\epsilon$ the
Liouville field of a boundary primitive has strictly negative
$z_i$-derivative at $z_i=0$, whereas $dz_i(Z)>0$ there.
Both derivatives are constant on $K_{D_i}$ by the same
identity, and both fields point outward at the incident
side facets. A constant convex combination of the two primitives
near $K_{D_i}$ gives the required $\theta_i$.
\end{proof}

In particular, pre-admissibility persists under small changes of
the support numbers. On the strip the lemma gives $(G_\partial)$.
If we want to cut the strip in turn, we must check its
pre-admissibility as well.

\paragraph{Subdividing a polytope.}
A thin strip can still have large diameter. For example, cutting
a thin strip off a rectangle leaves us with a strip as long as
the side we moved. We therefore keep both pieces of each cut
and allow further cuts on either one.

\begin{definition}[Subdivision by parallel cuts]
\label{def:parallel-subdivision}
A \emph{subdivision by parallel cuts} of a pre-admissible
polytope $P$ is a subdivision obtained by a finite sequence
of parallel cuts. At each step we cut one of the existing
pieces, retaining both the inward polytope and the strip.
We require every piece arising in this process to be
pre-admissible.

The \emph{mesh} of the subdivision is the maximum of the
diameters of its final pieces.
\end{definition}

A strip has two parallel ends. Cutting along a side of the
strip gives a new strip with a second pair of ends. We keep
track of the moments defining these pairs.

\paragraph{An example to keep in mind.}
Consider a slab about a leg of the discriminant, as in
Section~\ref{subsec:model-cuts}. A moment $s$ measures position
along the leg. At each level $s=\sigma$ we take a transverse
polygon with four affine sides enclosing the node $p_\sigma$.
Fix the four defining moments $\ell_i$, including their
additive constants. The support numbers $h=(h_1,\ldots,h_4)$
place the sides at $\ell_i=h_i$. Write $P_\sigma(h)$ for the
polygon and $\Omega$ for the open set of allowed pairs
$(\sigma,h)$. Using the same $h$ at every level of an interval
$J$ gives the slab $P(J,h)$.

\begin{center}
\begin{minipage}{\linewidth}\centering
\begin{tikzpicture}[font=\small,line join=round,>=stealth,
    frame/.style={draw=blue!40!black,thick},
    slice/.style={draw=teal!75!black,thick},
    track/.style={red!70!black,very thick},
    wall/.style={orange!65!black,thick}]
  \begin{scope}
    \fill[blue!4] (0,0)--(5.7,0)--(6.8,.74)--(6.8,2.68)
       --(1.1,2.68)--(0,1.94)--cycle;
    \draw[frame,dashed,thin] (0,0)--(1.1,.74)--(6.8,.74)
       (1.1,.74)--(1.1,2.68);
    \draw[slice,fill=teal!15,fill opacity=.85]
       (2.7,0)--(3.8,.74)--(3.8,2.68)--(2.7,1.94)--cycle;
    \draw[frame] (0,0) rectangle (5.7,1.94)
       (0,1.94)--(1.1,2.68)--(6.8,2.68)--(5.7,1.94)
       (6.8,2.68)--(6.8,.74)--(5.7,0);
    \draw[track] (.55,1.22)
       .. controls (1.44,2.02) and (2.45,.70) .. (3.25,1.28)
       .. controls (4.5,2.14) and (5.1,.70) .. (6.25,1.44);
    \fill[red!70!black] (3.25,1.28) circle(2pt);
    \node[below right,inner sep=2pt] at (3.25,1.28) {$p_\sigma$};
    \node[above,teal!65!black] at (3.8,2.68) {$s=\sigma$};
    \draw[<->] (0,-.35)--node[fill=white,inner sep=2pt] {$J$} (5.7,-.35);
    \node[right] at (5.75,-.35) {$s$};
  \end{scope}
  \begin{scope}[xshift=8.45cm]
    \fill[teal!9] (0,0)--(4.2,0)--(4.2,2.68)--(2.1,2.68)--(0,1.94)--cycle;
    \fill[orange!29] (3.22,0) rectangle (4.2,2.68);
    \draw[slice] (0,0)--(4.2,0)--(4.2,2.68)--(2.1,2.68)--(0,1.94)--cycle;
    \draw[wall] (4.2,0)--(4.2,2.68);
    \draw[wall,dashed] (3.22,0)--(3.22,2.68);
    \draw[<->] (3.22,1.28)--node[above] {$d$} (4.2,1.28);
    \fill[red!70!black] (2.1,1.28) circle(2pt);
    \node[below left,inner sep=2pt] at (2.1,1.28) {$p_\sigma$};
    \node[above left,inner sep=3pt] at (3.22,2.68) {$\ell_i=h_i-d$};
    \node[above,inner sep=3pt] at (4.2,2.68) {$\ell_i=h_i$};
    \node at (2.1,-.35) {$P_\sigma(h)$};
  \end{scope}
\end{tikzpicture}

\small The red curve traces the nodes along the leg. In the transverse
polygon the bent upper edge represents a single affine side.
The shaded band is the section of the strip of depth $d$.
\end{minipage}
\end{center}

At a fixed level we can shrink the polygon towards its node.
Since the node can move with $\sigma$, we may have to shorten
$J$ to carry out the same change of supports at nearby levels.
Cutting off a strip of depth $d$ along side $i$ gives two
coordinates with prescribed ranges, namely $s\in J$ and
$\ell_i\in[h_i-d,h_i]$. Fixing both leaves a segment.

\begin{definition}[Longitudinal coordinates and support variations]
\label{def:longitudinal-coordinates}
Let $P$ be a pre-admissible polytope and $0\leq k\leq n$.
We say that continuous functions $s=(s_1,\ldots,s_k)$ on a
neighborhood of $P$ are
\emph{longitudinal coordinates} if the following hold.
\begin{enumerate}
\item On the regular locus the $s_j$ are integral affine with
independent differentials.
\item The image $s(P)$ is a closed box
$I=\prod_{j=1}^k[a_j,b_j]$ of positive side lengths.
The bounds $a_j\leq s_j\leq b_j$ define $2k$ distinct facets
of $P$, called its \emph{end facets}. The other facets are
called \emph{lateral}.
\item The labeled face poset of $P$ is that of $I\times F$
for a simple convex $(n-k)$-polytope $F$, with the end facets
corresponding to the facets of $I$.
\end{enumerate}

For $k=0$ the box is a point and all facets are lateral.
We may reverse the sign of any longitudinal coordinate.

Write $\ell_i\leq h_i^0$, $1\leq i\leq N$, for the lateral
inequalities of $P$. A choice of \emph{allowed support
variations} consists of an open set
$\Omega\subset\R^k\times\R^N$ containing $I\times\{h^0\}$
and a polytope $P(J,h)$ for each closed box
$J$ of positive side lengths and each tuple $h$ with
$J\times\{h\}\subset\Omega$. We require $P(I,h^0)=P$.
All these polytopes have the same labeled incidences and the
same longitudinal coordinates $s$, defined on a common open
set. We require the following.
\begin{enumerate}
\item Each $P(J,h)$ is pre-admissible for the end bounds
$s\in J$ and the lateral inequalities $\ell_i\leq h_i$.
Small changes of the endpoints and of
$h$ are the support variations of
Lemma~\ref{lem:support-displacements}. The lateral moments,
including their normalizations, are fixed on common buffers
for nearby parameters and agree on overlaps.
\item Restriction to any subbox $J'\subset J$ of positive
side lengths gives
\[
       P(J',h)=P(J,h)\cap s^{-1}(J')
\]
with the inherited lateral facets.
\end{enumerate}
\end{definition}

For $(\sigma,h)\in\Omega$ we call
\[
             P_\sigma(h)=P(J,h)\cap s^{-1}(\sigma)
\]
the \emph{transverse section} at $\sigma$. Here $J$ is any
allowed box containing $\sigma$. The section is independent
of $J$, since we can slightly enlarge the boxes and restrict
to a common subbox about $\sigma$. For $k=0$ the section is
the whole polytope.

By choosing $J$ with vertex $\sigma$ we realize $P_\sigma(h)$
as a face cut out by $k$ end facets. It has the face poset
of $F$. Moving that vertex and the lateral supports gives
Hausdorff continuity in $(\sigma,h)$ by
Lemma~\ref{lem:support-displacements}. The relative interior
in $s^{-1}(\sigma)$ consists of the points off the lateral
facets. These points are interior to the polytope over a
larger box. At a lateral facet, independence of the active
moments at the end face lets us cross the facet or move
inward with $s$ fixed.

\begin{definition}[Admissibility with given longitudinal coordinates]
\label{def:contraction-strips}
We define admissibility with respect to $s$ by induction on
$n-k$. If $k=n$, we say that $P$ is \emph{admissible with
respect to $s$} if it admits the support variations of
Definition~\ref{def:longitudinal-coordinates}. Each section
is then a point, which we take as its own center. Thus
$s:P(J,h)\to J$ is a continuous bijection and hence a
homeomorphism.

Suppose $k<n$. We say that $P$ is \emph{admissible with
respect to $s$} if it admits support variations as in
Definition~\ref{def:longitudinal-coordinates} satisfying the
following conditions for every $(\sigma,h)\in\Omega$.
\begin{enumerate}
    \item \emph{Contraction.}
    There is a tuple $c$ with $c_i<h_i$ for every $i$
    such that the path
    \[
        t\longmapsto (\sigma,h(t)),\qquad
        h(t)=c+t(h-c),\quad 0<t\leq 1,
    \]
    lies entirely in $\Omega$. As $t$ decreases to zero,
    the transverse sections $P_\sigma(h(t))$ shrink to a
    point $p$ in the Hausdorff topology. We require that $p$
    lie in the relative interior of each of these sections.
    We call $p$ a \emph{center} of $P_\sigma(h)$.

\item \emph{Strips.} For each lateral facet $i$ there is
an allowed box $J$ with $\sigma\in\operatorname{int}J$ and
a parallel cut of $P(J,h)$ along that facet whose strip is
admissible with respect to $(s,\ell_i)$. If the depth is
$d>0$, the strip has longitudinal box $J\times[h_i-d,h_i]$
and inherits its lateral moments from $P(J,h)$.
\end{enumerate}
\end{definition}

Along a contraction the buffers of the lateral facets may
move with the facets. The tuple $c$ records the limiting support
numbers. The conditions on $(\sigma,h(t))$ and on the defining
moments apply at positive scales $t$. The strip condition asks
for one strip per lateral facet over a box about the given level.

\begin{definition}[Admissible polytopes]\label{def:local-geometry}
We say that $P$ is \emph{admissible} if it is admissible with
respect to some choice of longitudinal coordinates, possibly
none. We say that $P$ is \emph{centered at $b$} if $b$ lies
in its interior and the coordinates and allowed variations
can be chosen so that $b$ is a center of $P_{s(b)}(h^0)$.
\end{definition}

We call an admissible polytope satisfying $(T)_0$ and $(T)_1$
a \emph{chart}.

\paragraph{Regular polytopes.}
Every Delzant polytope $P$ in an action-angle chart is
admissible and can be centered at any interior point.

Indeed, start with no longitudinal coordinates and allow
all support variations preserving the labeled face incidences
and remaining inside the chart. Pre-admissibility follows
immediately from the action-angle coordinates, by centering
the standard primitive at an interior point of the polytope
or at a relative interior point of the appropriate facet.

The contraction condition is satisfied by homothety about
any interior point. A sufficiently thin strip along a facet
is again Delzant, with the defining moment of that facet
as a longitudinal coordinate. Its transverse sections are
convex polytopes of dimension one less, with the same labeled
face incidences as the facet. The same argument therefore
applies inductively, allowing at each stage all variations
preserving these incidences. The induction terminates when
the transverse sections are points.

The torus bundle is trivial over each face, so $(T^+)_q$ holds
in every degree. In particular, small regular action boxes are
charts.

\paragraph{Bounds on the cut depths.}
The estimates of Section~\ref{sec:localization} limit the depth
of each cut in terms of the piece being cut.

A \emph{depth bound} is a function $\rho$ assigning a positive
real number to each admissible polytope, subject to the following
local uniformity condition. For every admissible polytope
$Q=Q(h)$ there exist $\epsilon>0$ and $c>0$ such that
\[
    \rho(Q(h'))\geq c
    \qquad\text{whenever}\qquad
    \|h'-h\|_\infty<\epsilon.
\]
As we show in Theorem~\ref{thm:subdivision}\textup{(ii)},
all sufficiently small variations of the support numbers
of an admissible polytope are themselves admissible.

A subdivision \emph{respects} $\rho$ if every cut of a piece $Q$
has depth strictly less than $\rho(Q)$. No common lower bound
is required as the width of a strip tends to zero.

\begin{theorem}[Fine subdivisions by parallel cuts]\label{thm:subdivision}
Let $P$ be an admissible polytope.
\begin{enumerate}[label=\textup{(\roman*)}]
\item If $P$ is centered at $b$, every neighborhood of $b$
contains an admissible polytope $Q$ centered at $b$ with
$Q\subset\operatorname{int}_B P$.
\item All sufficiently small independent variations of the
supports of $P$ are admissible. In particular $P$ has arbitrarily
close admissible outer comparisons.
\item For every $a>0$ and every depth bound $\rho$, there is
a finite subdivision of $P$ by parallel cuts respecting $\rho$
with mesh less than $a$. Both pieces of every cut are admissible.
\end{enumerate}
\end{theorem}

\begin{proof}
    Choose longitudinal coordinates $s$ and support variations
    witnessing admissibility, and write $P=P(I,h)$. Observe that
    every allowed $P(J,h')$ is admissible with respect to $s$,
    since the same open set $\Omega$ and the same support
    variations work for it.
    
    \medskip
    \noindent\textit{Proof of (i).}
    Choose the longitudinal coordinates and support variations
    realizing the center $b$. Let $U$ be an open neighborhood
    of $b$ contained in $\operatorname{int}_B P$, and put
    $\sigma_0=s(b)$.
    
    Contract the transverse section at $\sigma_0$ towards $b$
    along the segment
    \[
        h(t)=c+t(h-c),\qquad 0<t\leq1.
    \]
    Choose $r>0$ sufficiently small that
    $P_{\sigma_0}(h(r))\subset U$. By openness of $\Omega$
    along the compact segment $r\leq t\leq1$ and continuity
    of the transverse sections, there is a closed box
    $J\subset\operatorname{int}I$ containing $\sigma_0$ in
    its interior such that $P(J,h(t))$ is defined throughout
    the segment and
    \[
        P(J,h(r))\subset U.
    \]
    Continuing the contraction shows that $P(J,h(r))$ is
    centered at $b$. If $k=n$, it suffices to shrink the
    longitudinal box about $\sigma_0$.
    
    \medskip
    \noindent\textit{Proof of (ii).}
    Since $\Omega$ is open and contains the compact set
    $I\times\{h\}$, we can vary all endpoints of $I$ and all
    lateral supports independently by sufficiently small amounts.
    By Definition~\ref{def:longitudinal-coordinates}, these are
    precisely the support variations of
    Lemma~\ref{lem:support-displacements}. The resulting
    polytopes are admissible by the initial observation.
    
    \medskip
    \noindent\textit{Proof of (iii).}
    We argue by induction on the transverse dimension $n-k$.
    The idea is to subdivide the longitudinal box into sufficiently
    small boxes and then contract each resulting polytope
    transversely by moving its lateral facets one at a time.
    Each strip removed in the process has one additional
    longitudinal coordinate, so we can apply the induction
    hypothesis to it.
    
    The following lemma explains how to realize the simultaneous
    motion of the lateral facets in a contraction by successive
    parallel cuts.
    
    \medskip
    \noindent\textbf{Lemma (Realizing a contraction by parallel cuts).}
    \emph{Suppose $k<n$. For every $\sigma_0\in I$ and every
    $a>0$ there is a relative neighborhood $V$ of $\sigma_0$
    in $I$ such that, for every closed box $J\subset V$ of
    positive side lengths, one can reduce $P(J,h)$ to a polytope
    of diameter less than $a$ by finitely many successive
    lateral cuts respecting $\rho$. At each step the inward
    piece is admissible with respect to $s$, and the strip
    removed along the $i$th facet is admissible with respect
    to $(s,\ell_i)$.}
    
    \begin{proof}[Proof of the lemma]
    Choose a contraction of the transverse section at $\sigma_0$
    and stop it at a positive scale $r$ such that
    \[
        \operatorname{diam}P_{\sigma_0}(h(r))<a/2,
        \qquad h(t)=c+t(h-c).
    \]
    As in the proof of \textup{(i)}, there is a relative
    neighborhood $V$ of $\sigma_0$ in $I$ such that, for every
    closed box $J\subset V$, the polytopes $P(J,h(t))$ are
    defined for $r\leq t\leq1$ and
    \[
        \operatorname{diam}P(J,h(r))<a.
    \]
    Our aim is to pass from $P(J,h)$ to $P(J,h(r))$ by
    successive parallel cuts, always continuing with the
    inward piece.
    
    We first check that sufficiently shallow lateral cuts
    along the contraction remove admissible strips.
    Fix a tuple $u=h(t)$ on the segment and a lateral
    facet $i$. By the strip condition in
    Definition~\ref{def:contraction-strips}, there is a box
    $J_0$ containing $\sigma_0$ in its interior and a depth
    $d>0$ for which the strip cut from $P(J_0,u)$ is
    admissible with respect to $(s,\ell_i)$. Its longitudinal
    box is
    \[
        J_0\times[u_i-d,u_i].
    \]
    
    For $u'$ sufficiently close to $u$, the strip of the same
    depth cut from $P(J_0,u')$ is a small support variation
    of this strip. Indeed, both end levels of $\ell_i$
    translate by $u'_i-u_i$, the lateral moments are inherited,
    and nonincident facets remain disjoint. By \textup{(ii)}
    the new strip is still admissible with respect to
    $(s,\ell_i)$. Restricting its longitudinal box to
    \[
        J\times[u'_i-d',u'_i],
        \qquad J\subset J_0,\quad 0<d'\leq d,
    \]
    shows that the same holds for every smaller box and
    every smaller positive depth.
    
    Since there are finitely many lateral facets, we may take
    the box about $\sigma_0$, the neighborhood of $u$ and
    the depth bound common to all of them. By compactness of
    the segment of supports, after shrinking $V$ we obtain
    a single $d>0$ and an open neighborhood $W$ of the
    segment such that, for every $J\subset V$ and $u'\in W$,
    lateral cuts of $P(J,u')$ of depth less than $d$ remove
    admissible strips as required.
    
    \emph{Now fix a box $J\subset V$.} The depth $d$ above
    works for every such box. The other two bounds, the geometric
    cut depth of Lemma~\ref{lem:support-displacements} and the
    prescribed bound $\rho(P(J,u'))$, may depend on $J$.
    For this fixed $J$ both are locally bounded away from zero
    as $u'$ varies along the stopped segment of supports.

    Cover the segment by finitely many open boxes in $W$ on each
    of which all three bounds have a common positive lower bound.
    Partition the segment so finely that each subsegment lies
    in one such box and each coordinate change along it is
    smaller than the corresponding bound.

    For each subsegment, perform its coordinate changes one
    at a time, omitting zero changes. All changes are inward,
    and all intermediate tuples remain in the same box.
    Thus every step is a parallel cut respecting $\rho$,
    the inward piece is admissible with respect to $s$,
    and the strip is admissible with respect to $(s,\ell_i)$.
    
    The final inward piece is precisely $P(J,h(r))$, which
    has diameter less than $a$.
    \end{proof}
    
    We return to the induction. First observe that we can
    subdivide the longitudinal box $I$ into arbitrarily small
    boxes by end cuts respecting $\rho$. Both pieces of
    each such cut are restrictions to subboxes and hence
    remain admissible with respect to $s$.
    
    Indeed, to obtain side lengths less than $\delta$, shorten
    an interval of length at least $\delta$ from one end until
    the remainder has length $\delta/2$. The remainders down
    to that length form a compact family of positive widths.
    The geometric cut depths of
    Lemma~\ref{lem:support-displacements} and the prescribed
    bound $\rho$ therefore have a common positive lower bound
    on this family. Divide the displacement into finitely many
    equal steps smaller than both this bound and $\delta$.
    Repeat in each longitudinal direction.
    
    If $k=n$, this proves the assertion by uniform continuity
    of the inverse of the homeomorphism $s:P\to I$.
    
    Suppose $k<n$. Apply the preceding lemma at every
    $\sigma_0\in I$. The resulting neighborhoods $V$ cover
    $I$. Subdivide $I$ by end cuts into boxes of diameter
    less than a Lebesgue number of this cover. For $k=0$
    no end cuts are needed.
    
    For each resulting box $J$, apply the lemma to $P(J,h)$.
    The remaining inward piece has diameter less than $a$.
    Every strip removed in the process has one additional
    longitudinal coordinate and hence transverse dimension
    $n-k-1$. By the induction hypothesis each of these
    finitely many strips admits a subdivision of mesh less
    than $a$ respecting $\rho$. Together with the remaining
    inward pieces these subdivisions give the required
    subdivision of $P$.
    \end{proof}

\begin{remark}\label{rem:general-subdivisions}
Part~\textup{(i)} gives arbitrarily small centered neighborhoods
in the examples of Section~\ref{sec:vertex-models}.
The reconstruction argument uses the contraction and strip
conditions only through Theorem~\ref{thm:subdivision}\textup{(ii)--(iii)}.
One may use any other criterion for pre-admissible polytopes
that includes small regular action boxes, is stable under small
support changes and gives \textup{(iii)} with both pieces of
each cut satisfying the same criterion. The polytopes satisfying
the criterion and the required cohomological conditions must
cover $B$.

For example, the proof works equally well if the transverse sections
shrink to their centers along continuous paths on which the
lateral supports decrease coordinatewise, with the same
relaxation at each step of the induction.
\end{remark}

When choosing a subdivision we may always decrease $\rho$ to
a lower semicontinuous depth bound. Indeed, put
\[
  \rho_*(Q)=\sup_{U\ni Q}\ \inf_{R\in U}\rho(R),
\]
where $U$ ranges over open neighborhoods obtained by varying
the supports of $Q$. Then $0<\rho_*(Q)\leq\rho(Q)$,
and any strict lower bound for $\rho_*(Q)$ remains a strict
lower bound nearby.

\begin{lemma}[Perturbing a subdivision]\label{lem:perturb-subdivision}
Let $\rho$ be a lower semicontinuous depth bound. A subdivision
by parallel cuts with admissible pieces, mesh less than $a$
and depths respecting $\rho$ retains these properties under
small changes of the initial supports and the cut depths.

For any depth bound, the subdivision in
Theorem~\ref{thm:subdivision}\textup{(iii)} can be chosen so
that a prescribed point $b\in P$ lies on no new wall.
\end{lemma}
\begin{proof}
Varying the supports of a piece and the depth of its cut varies
only the supports of the two children. For the strip, the two
end levels are the old and new levels of the moving facet,
and the remaining inequalities are inherited. Thus by
Theorem~\ref{thm:subdivision}\textup{(ii)} both children remain
admissible. Repeating this argument through the finite subdivision,
all widths stay positive and the terminal pieces vary continuously in the
Hausdorff topology by Lemma~\ref{lem:support-displacements}.
The mesh inequality persists, as do the strict depth inequalities
by lower semicontinuity.

For the last assertion first apply
Theorem~\ref{thm:subdivision}\textup{(iii)} with $\rho_*$.
Keep $P$ fixed and perturb the depths in the order in which the
cuts are made. With the preceding cuts fixed, at most one depth
puts $b$ on the new wall. All perturbations can be made within
the neighborhood just obtained.
\end{proof}

\subsection{The cut site and the top class}

The two pieces of a parallel cut meet along their common wall.
To compare restrictions there we include intersections of charts
among the domains in the base.

\begin{definition}[The cut site]\label{def:cut-site}
The objects of $B_{\mathrm{cut}}$ are the empty set and finite
unions of intersections $P_1\cap\cdots\cap P_m$ of charts
with $m\geq1$. The morphisms are inclusions. A finite family
of inclusions $U_i\subset U$ is a covering if
$U=\bigcup_i U_i$. These coverings compose and are stable
under pullback, since pullback is intersection.
\end{definition}

In particular, a parallel cut of a chart into two charts
gives a cover.
We call an intersection of closed sides of such cuts a
\emph{cut record}, and an \emph{equality record} if we impose
both sides of a cut. Compact polyhedra defined by integral
affine inequalities in a regular chart also belong to the site.
Inside a small action box about any point of such a polyhedron,
each incident half-space is cut out by a further action box,
since its primitive conormal extends to a lattice basis.
Compactness gives a finite union of such intersections.

To use Theorem~\ref{thm:subdivision} to obtain covers by
charts, we need the cohomological conditions of
Definition~\ref{def:topology} to pass to both pieces of a cut.

\begin{lemma}[Cohomology under parallel cuts]\label{lem:cut-cohomology}
Let $P$ be pre-admissible. The conditions $(T)_q$ and $(T^+)_q$
are each invariant under small changes of the supports of $P$.
Each condition satisfied by $P$ passes to both pieces of every
sufficiently small parallel cut. The bound on the depth can be
chosen uniformly for nearby support tuples.
\end{lemma}

\begin{proof}
Lemma~\ref{lem:face-core-isotopy} identifies the cohomology of
corresponding face cores. Its isotopy carries each vertex torus
along the path of its vertex, so the vertex restrictions agree
under parallel transport. Each displaced edge lies in a
contractible regular neighborhood of the original edge. Thus
transport along the edges also agrees, identifying the two maps
in \eqref{eq:invariant-cycle-test}. This proves the assertion
for support variations, in particular for the inward piece.

Consider the strip along $D_i$. The faces contained in either
end are faces of $D_i$ or their displacements. Every other
face $H$ of the
strip, including the strip itself, meets the old end in a face
$G$ of $D_i$. The product description in the proof of
Lemma~\ref{lem:support-displacements} gives
a deformation retraction of $K_H$ onto $K_G$. Thus a class on
$K_H$ vanishing on its vertex fibers vanishes on $K_G$ by
$(T)_q$ for $G$, hence on $K_H$.
For $(T^+)_q$, restrict a parallel section on $\Gamma_H$ to
$\Gamma_G$, lift it there to a class on $K_G$, and pull this
class back by the retraction. Its restriction agrees with the
given section on $\Gamma_G$, hence on the connected graph
$\Gamma_H$. The same product description works uniformly for
nearby support tuples.
\end{proof}

Consequently Theorem~\ref{thm:subdivision} and
Lemma~\ref{lem:perturb-subdivision} apply also when we require
the admissible polytopes to satisfy specified conditions
$(T)_q$ or $(T^+)_q$. Indeed, in part~\textup{(i)} we first
shorten the longitudinal intervals and then follow a compact
segment of supports, so the conditions persist by local constancy. In
part~\textup{(iii)} we can include the bound of
Lemma~\ref{lem:cut-cohomology} among the locally uniform bounds
on each step. A depth bound given only on polytopes satisfying
the tests extends to the others by setting it equal to one
there. Finally, a small perturbation preserves the tests on
each of the finitely many pieces. Only the degrees
$0\leq q\leq 2n$ need to be tested, by the dimension of the
face cores.

\paragraph{A basis of chart neighborhoods.}
Every point $b$ belonging to a chart $P$ has arbitrarily
small chart neighborhoods. Indeed, by
Theorem~\ref{thm:subdivision}\textup{(ii)} and
Lemma~\ref{lem:cut-cohomology}, moving all facets slightly
outward gives a chart with $b$ in its interior. Subdivide it
into charts of arbitrarily small diameter, keeping $b$ off
the new walls by Lemma~\ref{lem:perturb-subdivision}. The
piece containing $b$ then contains a neighborhood of $b$.
If $P$ satisfies $(T^+)_q$ in every degree, so does this
piece. Thus in either case a cover of $B$ suffices to obtain
a neighborhood basis.

\paragraph{A top class.}
For the BV comparison we require classes $s_P\in\F^n(P)$
compatible under restriction and satisfying $\Delta s_P=0$.
We call them \emph{normalized} if, on sufficiently small regular
charts, they differ from the oriented top generator in the
constant winding component by a class of norm strictly less
than one. By Corollary~\ref{cor:propagate-volume} it suffices
to check this at one regular fiber. For constructions see
Section~\ref{subsec:exact-ambient}.

%% file: rigidity.tex
\section{Reconstruction over the regular locus}\label{sec:regular}

In this section we carry out reconstruction over the regular locus.
We first introduce the local models for the mirror. To each polytope
in an action--angle chart we associate an algebra of analytic
functions using only the integral affine structure. We will identify
this algebra with the degree-zero relative symplectic cohomology of
the preimage of the polytope, compatibly with restriction to smaller
polytopes.

Once we have identified the functions, taking Floer brackets with
them recovers the higher groups as analytic polyvector fields.
We then glue the local models by Floer restriction.

\paragraph{The algebra of a polytope.}
Fix an action--angle chart with fiber $L$. Put $M_{\Z}=H_1(L;\Z)$
and $N_{\Z}=M_{\Z}^\vee$. In action coordinates the base of the
chart is an open subset of $N_{\R}=N_{\Z}\otimes\R$.
For $m\in M_{\Z}$ let $z^m$ be the corresponding character of
the dual analytic torus $T_L^\vee$. Its valuation map
$\operatorname{Log}$ is determined by
$\langle m,\operatorname{Log}(y)\rangle=-\log|z^m(y)|$.

Let $Q$ be a compact convex polytope in this chart. We require
the defining inequalities to have rational directions, but allow
real support numbers. We include polytopes of any dimension, even
points.
The local semi-flat mirror over $Q$ is the affinoid domain
$\operatorname{Log}^{-1}(Q)\subset T_L^\vee$. The two algebras
we wish to compare are
\[
    A(Q)=\OO(\operatorname{Log}^{-1}(Q)),
    \qquad A_Q=\F^0(Q)=\SH_M^0(\pi^{-1}(Q);\Lambda).
\]
For $Q\subset P$ the respective restriction maps are
$r_{PQ}:A(P)\to A(Q)$ and $\operatorname{res}_{PQ}:A_P\to A_Q$.

To describe $A(Q)$ explicitly, put $s_Q(m)=\min_{b\in Q}\langle m,b\rangle$.
The algebra $A(Q)$ consists of the Laurent series $\sum_m a_mz^m$
such that $|a_m|e^{-s_Q(m)}$ tends to zero off finite sets.
The norm and the normalized monomials are given by
\[
    \left\|\sum_m a_mz^m\right\|_Q=\max_m |a_m|e^{-s_Q(m)},
    \qquad e_{Q,m}=T^{-s_Q(m)}z^m.
\]
The $e_{Q,m}$ form an orthonormal basis. Analytic restriction
keeps the Laurent series unchanged, so
\[
    r_{PQ}(e_{P,m})=T^{s_Q(m)-s_P(m)}e_{Q,m}.
\]

In all degrees the model for $\F^*(Q)$ is the algebra of analytic
polyvector fields
\[
    \mathcal A^*(Q)=
    \bigwedge_{A(Q)}^*\Der_{\Lambda,\mathrm{cont}} A(Q),
\]
with the maximum norm on coefficients in the logarithmic frame
$E_i=z_i\partial_{z_i}$. We retain the notation $r_{PQ}$ and
$\operatorname{res}_{PQ}$ for restriction in all degrees.
In the cotangent bundle of $L$, the intrinsic supported Floer
theory is precisely the presheaf $Q\mapsto\mathcal A^*(Q)$,
with BV operator $\Delta_0$ given by divergence for
$\Omega_0=\bigwedge_i d\log z_i$
\cite[Theorems~5.1 and~5.6]{Cluster}.

\paragraph{The tropical marking.}
We specify how winding classes and their cohomology coefficients
are to be read off from leading Laurent terms. Write
$\vartheta_{Q,m}$ for the image of $e_{Q,m}$ in the closed unit
ball modulo the open unit ball. By the restriction formula above,
$\vartheta_{P,m}$ survives on $Q$ precisely when $Q$ meets the face
of $P$ on which $m$ attains its minimum. Similarly, two such symbols have nonzero
product precisely when their minimum faces meet, since this is
the equality case of $s_P(m+m')\ge s_P(m)+s_P(m')$.

Use the period-one Hamiltonian circles of the action coordinates
$b_i$ as a basis of fiber cycles. For
$\omega=\sum_i db_i\wedge d\theta_i$ and $\iota_{X_H}\omega=dH$
these circles run in the negative $\theta_i$ directions.
Identify the dual basis of $H^1(L;\Q)$ with the fields $E_i$.
The \emph{regular marking} sends the coefficient $c\otimes T^0$ of winding
$\nu$ in a short window about norm one to the leading term
$\vartheta_{Q,-\nu}\otimes c$, where $c\in H^*(L;\Q)$.
The sign $m=-\nu$ gives the Floer BV convention
$\Delta_0(z^{-\nu}E_i)=-E_i(z^{-\nu})=\nu_i z^{-\nu}$
\cite[Proposition~5.2]{Cluster}. We use this marking in every
action chart. The exponent $s_Q(m)-s_P(m)$ in the restriction
formula is the action displacement in \cite[Theorem~5]{Indicator}.

\begin{theorem}[Regular reconstruction]\label{thm:regular}\label{thm:global-reconstruction}
Assume that the locality spectral sequence collapses at $E_1$ for
a smooth convex Weinstein neighborhood centered at one regular
fiber in the connected regular locus.
\begin{enumerate}[label=\textup{(\roman*)}]
\item \textup{Local comparison.}
Each $b\in B_{\reg}$ has a closed box neighborhood $P_0$ in
action coordinates such that for every rational convex polytope
$Q\subset P_0$ there is an isometric isomorphism of marked
Gerstenhaber algebras
\[
    \alpha_Q:\F^*(Q)\xrightarrow{\ \sim\ }\mathcal A^*(Q).
\]
In degree zero this gives $\SH_M^0(\pi^{-1}(Q);\Lambda)\simeq A(Q)$.
The $\alpha_Q$ can be chosen simultaneously so that
\[
    \alpha_Q\circ\operatorname{res}_{PQ}=r_{PQ}\circ\alpha_P
    \qquad (Q\subset P\subset P_0).
\]
They then give an isomorphism of presheaves on the rational
convex subpolytopes of $P_0$.

\item \textup{Gluing.}
On a basis of sufficiently small regular rational convex polytopes
$Q$, the affinoids $Y_Q=\Sp\F^0(Q)$ glue by Floer restriction
to a smooth rigid analytic space $Y_{\reg}$. Its Berkovich
realization carries a continuous map
\[
    p_{\reg}:Y_{\reg}^{\rm Berk}\longrightarrow B_{\reg},
    \qquad p_{\reg}^{-1}(Q)=Y_Q^{\rm Berk},
\]
given locally by the torus valuation. There is a natural isometric
identification of marked Gerstenhaber algebras
\[
    \F^*(Q)\simeq\Gamma(Y_Q,\bigwedge{}^*T_{Y_{\reg}}).
\]
A compatible family of BV-closed top classes with normalized
leading term determines a volume form on $Y_{\reg}$ for which
the BV operator is divergence.
\end{enumerate}
\end{theorem}

The proof of \textup{(i)} proceeds in three steps. First, collapse
gives a linear isometry $I_Q:\F^*(Q)\to\mathcal A^*(Q)$ for each $Q$.
Transporting the Floer product by $I_Q$ gives a new multiplication on
$A(Q)$. We correct it on the outer box $P_0$ and use restriction to
obtain corrections $S_Q$ on every $Q\subset P_0$. The composite
$S_Q^{-1}I_Q:A_Q\to A(Q)$ is then an algebra isomorphism. Finally
we extend $S_Q^{-1}$ by taking brackets with functions. The resulting
maps $\Phi_Q I_Q$ give the required Gerstenhaber isomorphisms.

For \textup{(ii)} we use Floer restriction to pass between boxes.
The resulting transition maps may differ from the semi-flat ones.

\subsection{Collapse and the quantitative estimate on one chart}

To prove \textup{(i)} we need to apply
Theorem~\ref{thm:deformation-package} near an arbitrary regular fiber.

\begingroup
\theoremstyle{plain}
\newtheorem*{propagationlemma}{Lemma}
\begin{propagationlemma}[Propagation of collapse]
If the locality spectral sequence collapses at $E_1$ for a smooth
convex Weinstein neighborhood centered at one regular fiber, then
it collapses for every sufficiently small such neighborhood
centered at any regular fiber in the same connected component of
$B_{\reg}$.
\end{propagationlemma}
\begin{proof}
We use Theorem~\ref{thm:deformation-package}\textup{(C)}.
Recall that $\tau$ is the relative valuation of the first nonzero
higher differential, with $\tau=+\infty$ in the case of collapse.

First fix the center. Given two convex neighborhoods centered at
the same fiber, we can fit either inside the other by Liouville
rescaling. Intrinsic restriction is injective, since it preserves
Laurent expansions. Monotonicity in both directions and invariance
under rescaling give the same $\tau$ for both neighborhoods.

Now fix a domain over a smooth strictly convex set $U$ in action
coordinates $x_i$. As $b$ varies in the interior of $U$, the
centered primitives $\theta_b=\sum_i(x_i-b_i)d\theta_i$ range
over a convex open set of primitive classes. By the concavity
alternative in part~\textup{(C)}, if $\tau$ is infinite at one
center, it is infinite at every center in this set.
Along a path of regular values we can therefore move the center
within each chart and change neighborhoods at a common center
in each overlap \cite[Theorem~C and \S1.3]{Deformation}.
\end{proof}
\endgroup

\paragraph{The linear comparison.}
Fix $b\in B_{\reg}$ and choose a smooth convex Weinstein
neighborhood $(D,\theta)$ centered at $L_b=\pi^{-1}(b)$ for which collapse
holds. Take $b$ as the origin in action coordinates. With $D$ fixed, the gap
$\hbar=\hbar(M,D,\theta)$ is independent of the support inside
$D$. We can therefore choose a box $P_0=[-a,a]^n$ with
$\pi^{-1}(P_0)\subset D$ and side length $W=2a$ so small that
$2W<\hbar$.

For every rational convex polytope $Q\subset P_0$, including a point,
the intrinsic boundary depth is zero. Intrinsic restriction from
$D$ to $\pi^{-1}(Q)$ has dense image, since it contains every
Laurent polynomial times every logarithmic exterior basis vector.
By Theorem~\ref{thm:deformation-package}\textup{(B)}, collapse
passes to $\pi^{-1}(Q)$ and the differential transferred to
$\mathcal A^*(Q)$ vanishes. Choosing one retraction for each $Q$
therefore gives a linear isometry
\[
    I_Q:\F^*(Q)\xrightarrow{\ \sim\ }\mathcal A^*(Q).
\]
In particular $I_Q$ identifies the underlying Banach spaces of
$A_Q$ and $A(Q)$. Use $I_Q$ in all degrees to transport the Floer
product and BV operator to $\mathcal A^*(Q)$, and denote the
resulting operations by $*_Q$ and $\Delta_Q$.
For $Q\subset P$ put
$\rho_{PQ}=I_Q\circ\operatorname{res}_{PQ}\circ I_P^{-1}$.
Since we are working on cohomology, the maps $\rho_{PQ}$ compose
and preserve the transported operations.

\begin{lemma}[Uniform comparison on a box]\label{lem:transferred-structure}
For all rational convex polytopes $Q\subset P\subset P_0$,
\[
    \|*_Q-\wedge\|\le e^{-\hbar},\qquad
    \|\Delta_Q-\Delta_0\|\le e^{-\hbar},\qquad
    \|\rho_{PQ}-r_{PQ}\|\le e^{-\hbar}
\]
in the ordinary operator norms.
\end{lemma}
\begin{proof}
Theorem~\ref{thm:deformation-package}\textup{(B)} gives the
estimates for BV and restriction with the fixed domain $(D,\theta)$.
Since the transferred differentials vanish, it also gives the
product estimate.
\end{proof}

\paragraph{Normalization of the angular classes.}
We check that the angular Morse classes of
\cite[proof of Theorem~5, Step~2]{Indicator} give the multiplicative
Laurent basis. Work first in unweighted Viterbo cohomology of
$T^*L$, with coordinates $(p,\theta)$. For the radial Hamiltonians
below, identify the orbit torus of winding $\nu$ with $L$ by
evaluation at time zero. Write $u_\nu(c)$ for the resulting
class of $c\in H^*(L;\Q)$ in that winding.
We claim that
\[
             u_\mu(c)u_\nu(c')=u_{\mu+\nu}(c\smile c').
\]

We remove the three windings simultaneously on a pair of pants.
Assign weights $w=1,1,2$ and windings $a=\mu,\nu,\mu+\nu$
to the two inputs and the output, in that order.
By additivity of the periods we can choose a closed one-form
$\beta$ and a map $g$ to $\R^n/\Z^n$ with $\beta=w\,dt$ and
$g(t)=ta$ on each end. Use the Hamiltonian one-form
\[
              H(p)\beta+s\chi(|p|)\langle p,dg\rangle,
              \qquad 0\leq s\leq1 .
\]
Take $H$ radial with $H(0)=0$ and positive Hessian up to a linear
tail of slope $\ell>3\max_a|a|$, with $\ell,2\ell$ nonresonant.
Let $\chi$ decrease from one to zero on the tail with $|r\chi'(r)|\leq2$.

At $s=0$ this is the usual product datum. Attaching continuation
cylinders on the ends gives the standard homotopy of operations
\cite[\S3]{SeidelSolomon}, since the data at infinity are unchanged.
In winding $a$ there is just one orbit torus, given by $w\nabla H=(1-s)a$ where $\chi=1$.
The slope bound excludes any other solution on the tail.
For short steps the continuation energies tend to zero with
the step and perturbation sizes, by exactness. Thus continuation
is local and preserves the angular class, since the normal
Hessian in the rotating frame stays positive.

At $s=1$ all three tori lie at $p=0$ and have action zero.
Since the forms are closed and the Hamiltonians Poisson commute,
the curvature vanishes. The energy identity forces each unperturbed
solution to be horizontal. Thus $p$ is constant and hence zero.
The same holds in winding zero for $H\beta$.
For both problems small regular perturbations confine the
solutions near $p=0$. Indeed, the radial maximum principle bounds
$p$ and the energies tend to zero. An excursion would give,
after translation along an end if necessary, a horizontal limit
away from $p=0$.

Where $\chi=1$, the change $\theta\mapsto\theta+g$ takes the
equation at $s=1$ to that for $H\beta$ in winding zero. Choose
the perturbations to correspond there. This translation fixes
the time-zero coordinate on each end and its derivative in the
product frame is the identity. Thus the capped operators and
their orientations agree.
The winding-zero product is cup product under the fixed-point
map, proving the claim.

The Viterbo isomorphism used in \cite[Theorem~5.1]{Cluster}
identifies the fixed-point map with inclusion of constant loops
\cite[(6.4)--(6.5)]{SeidelSolomon}. Since $u_\nu(c)=u_\nu(1)u_0(c)$,
its Laurent presentation sends $u_\nu(c)$ to
$a_\nu z^{-\nu}c$ for some $a_\nu\in\Q^\times$ independent of $c$.
The product formula gives $a_{\mu+\nu}=a_\mu a_\nu$.
We therefore normalize the comparison on every support by
sending $u_\nu(c)$ to $z^{-\nu}c$. This rescaling is isometric,
commutes with restriction and preserves BV, which acts within
each winding by contraction with $\nu$.

\paragraph{Comparison of leading terms.}
At a vertex $v$, consider a normalized monomial with angular
coefficient $c$. We check that the Floer class obtained by applying
$I_{\{v\}}^{-1}$ has the prescribed winding and coefficient in a
short window about norm one. This is how we will read off the
leading terms of the lifts in Section~\ref{sec:detection}. The
locality spectral sequence uses relative area, so we must check
the comparison in the ordinary norm defining the window.

Write the telescope differential as $d=d_0+\delta$, where
$d_0$ is its part of relative order zero. Contracting the
exterior part identifies the inner quotient with the intrinsic
complex \cite[Lemma~4.4 and Proposition~4.5]{Deformation}.
For the map to supported cohomology at $v$ in
\cite[(23), Theorem~5.6]{Cluster}, use profiles $k f_v(p)-1/k$,
where $f_v=|p-v|^2/2$ near $v$ and has positive Hessian up to
a radial linear tail whose slope has no resonant positive
integer multiple. One obtains $f_v$ by cutting off the affine difference
from $|p|^2/2$ on a sufficiently large annulus before passing to
the linear tail. For fixed $\nu$ and large $k$, convex interpolation
from the centered profiles and between successive stages keeps
a single orbit torus in this winding. Short continuations again
preserve $c$. Between successive stages monotonicity bounds their
energy by the action drop.
At $p=v+\nu/k$ the action is
$\langle\nu,v\rangle+(1+|\nu|^2/2)/k$. Thus the action
normalization in \eqref{eq:local-window-limit} identifies
$c\otimes T^0$ with
$T^{\langle\nu,v\rangle}z^{-\nu}c=e_{\{v\},-\nu}c$.

We now compare representatives before and after perturbing
$d_0$ to $d$. Let $i$ and $i_1$ be the inclusions of intrinsic
cohomology into the unperturbed and perturbed complexes,
respectively. By
\cite[Theorem~B(1), equations~(66)--(67)]{Deformation},
\[
    \|\delta\|<e^{-3\hbar},\qquad \|i_1-i\|<e^{-\hbar}.
\]
Fix $0<\eta<\hbar/4$. Zero boundary depth and the contraction of
the exterior part allow us to take $\|i\|<e^\eta$ and to find
primitives with loss less than $\eta$. For a normalized intrinsic
class $\xi$ and $0<t<\eta$, choose a $d_0$-representative $w$
with $\|w\|<e^t$. Solve $i(\xi)-w=d_0u$ with $\|u\|<e^{2\eta}$.
Since the transferred differential vanishes, $i_1(\xi)$ is a
$d$-cocycle. It is cohomologous to
\[
    i_1(\xi)-du=w+(i_1-i)(\xi)-\delta u .
\]
Both error terms have norm less than $e^{-\hbar}$. Take
$\varepsilon>0$ with $t+\varepsilon<\hbar$ and the window
$[-\varepsilon,t)$ sufficiently short for the regular comparison.
The bound on $\delta$ gives $\delta(C_t)\subset C_{-\varepsilon}$,
so $d$ and $d_0$ induce the same differential in this window.
The displayed representative therefore has the window class of $w$.
This proves the comparison at the vertices for each normalized
mode and, by the same argument, for any finite collection of modes.

\subsection{Multiplication and actual restriction}

We begin the degree-zero comparison with the box $P_0=[-a,a]^n$
chosen in the preceding subsection.
Since $\operatorname{Log}^{-1}(P_0)$ is a product of annuli,
we can do this by correcting the generators of $A(P_0)$ so that
they satisfy their usual relations under $*_{P_0}$. We will then
use Floer restriction from $P_0$ to obtain compatible isomorphisms
on all its subpolytopes.

For a single annulus
\[
    A_{r_1,r_2}=\{|x|\le e^{r_1},\ |x^{-1}|\le e^{r_2}\},
\]
the normalized generators $u=T^{r_1}x$ and $v=T^{r_2}x^{-1}$
satisfy $uv=T^{r_1+r_2}$. For a perturbed product $*$ with
unit $e_*$ we keep $u$ fixed and seek $w$ close to $v$ with
$u*w=T^{r_1+r_2}e_*$. The next lemma carries this out on a
product of annuli.

Write $\mu$ for ordinary multiplication and $\mu_*$ for a second
continuous, unital, commutative and associative $\Lambda$-bilinear
multiplication on the same Banach space. We use operator norms
with respect to the given Banach norms. In particular,
\[
    |\mu_*-\mu|_\infty
      =\sup_{x,y\ne0}\frac{\|x*y-xy\|}{\|x\|\,\|y\|}.
\]

\begin{lemma}[Polyannulus rigidity]
\label{lem:polyannulus-rigidity}
Let
\[
   \mathcal A=\mathcal O\!\left(\prod_{j=1}^m A_{r_{j,1},r_{j,2}}\right),
   \qquad W:=\max_j(r_{j,1}+r_{j,2}).
\]
If \(\epsilon:=|\mu_* -\mu|_\infty<e^{-W}\), then there is an isometric
algebra isomorphism
\[
   S:(\mathcal A,\mu)\xrightarrow{\ \sim\ }(\mathcal A,\mu_*)
\]
satisfying
\[
   |S-\mathrm{id}|_\infty\le e^W\epsilon<1.
\]
\end{lemma}

\begin{proof}
For the \(j\)-th annulus choose coordinates \(x_{j,1},x_{j,2}\) with
\(x_{j,1}x_{j,2}=1\), and put
\[
 u_j=T^{r_{j,1}}x_{j,1},\qquad
 v_j=T^{r_{j,2}}x_{j,2},\qquad
 q_j=T^{r_{j,1}+r_{j,2}}.
\]
Then \(|u_j|=|v_j|=1\) and \(u_jv_j=q_j\).

Let \(e_*\) denote the unit for \(*\).  Since \(e_* *1=1\) and
\(\epsilon<1\),
\[
 |e_*|=1,\qquad |e_*-1|\le\epsilon.
\]
Let \(L_j\) and \(L_j^*\) denote ordinary and \(*\)-multiplication by
\(u_j\).  Ordinary multiplication by \(u_j\) is invertible and
\[
 |L_j^{-1}|_\infty=e^{r_{j,1}+r_{j,2}},\qquad
 |L_j^*-L_j|_\infty\le\epsilon.
\]
Thus \(L_j^*\) is invertible by the non-Archimedean Neumann series.  Define
\[
   w_j:=(L_j^*)^{-1}(q_je_*).
\]
Then \(u_j*w_j=q_je_*\) and
\[
 |w_j-v_j|\le e^{r_{j,1}+r_{j,2}}\epsilon
 \le e^W\epsilon=:c_0<1.
\]

For \(a=(a_1,\ldots,a_m)\in\mathbb Z^m\), set
\[
 M_a:=\prod_{a_j\ge0}u_j^{a_j}\prod_{a_j<0}v_j^{-a_j}.
\]
The elements \(M_a\) form an orthonormal Schauder basis of \(\mathcal A\).  Define
\(S(M_a)\) by the same reduced monomial, replacing ordinary multiplication by
\(*\) and every \(v_j\) by \(w_j\). Send the empty monomial to \(e_*\).
The relations \(u_j*w_j=q_je_*\) show that \(S\) is multiplicative on the
dense Laurent polynomial subalgebra.

The deformation estimate, the bound on \(w_j-v_j\), and induction on reduced
monomial length give
\[
 |S(M_a)-M_a|\le c_0.
\]
Orthogonality then gives \(|S(f)-f|\le c_0|f|\) for all \(f\in\mathcal A\).
Thus \(|S-\mathrm{id}|_\infty\le c_0<1\), so \(S\) is isometric and invertible by
the Neumann series.  It is therefore the required algebra isomorphism.
\end{proof}

\begin{lemma}[Vertex norm detection]
\label{lem:vertex-norm}
If \(V(Q)\) is the finite set of vertices of a rational convex polytope
\(Q\), then
\[
   |f|_Q=\max_{v\in V(Q)}|r_{Qv}f|_v
   \qquad(f\in A(Q)).
\]
For a point \(v\), write \(A(v)=A(\{v\})\). Its norm is multiplicative.
\end{lemma}

\begin{proof}
Write \(f=\sum_{m\in\mathbb Z^n}a_mz^m\).  By definition,
\[
 |f|_Q=\max_m |a_m|e^{-\min_{x\in Q}\langle m,x\rangle}.
\]
A linear function attains its minimum on \(Q\) at a vertex, so
\[
 \begin{aligned}
 |f|_Q
 &=\max_m\max_{v\in V(Q)}|a_m|e^{-\langle m,v\rangle}\\
 &=\max_{v\in V(Q)}\max_m|a_m|e^{-\langle m,v\rangle}
 =\max_{v\in V(Q)}|r_{Qv}f|_v.
 \end{aligned}
\]
The final assertion is the usual multiplicativity of the weighted Gauss norm.
\end{proof}

The correction on $P_0$ determines the correction on $Q$ by
restriction, since Laurent polynomials are dense in $A(Q)$.
The issue is continuity in the smaller norm. A monomial of norm
one on $P_0$ can be arbitrarily small at a vertex of $Q$. We will
therefore estimate the error at each vertex relative to the size
of that monomial there.

\begin{lemma}[Restriction from the outer box]
\label{lem:restriction-rigidity}
Let $P_0=[-a,a]^n$ and $W=2a$. Suppose that for every pair of
rational convex polytopes $Q\subset P\subset P_0$, including
points, the transported products and restrictions satisfy
\[
   |*_Q-\cdot|_\infty\le\epsilon,\qquad
   |\rho_{PQ}-r_{PQ}|_\infty\le\epsilon,\qquad
   c:=e^{2W}\epsilon<1 .
\]
Then the correction of Lemma~\ref{lem:polyannulus-rigidity} on $P_0$
extends uniquely to a family of isometric algebra isomorphisms
\[
   S_Q:(A(Q),\cdot)\xrightarrow{\ \sim\ }(A(Q),*_Q),
   \qquad |S_Q-\mathrm{id}|_\infty\le c ,
\]
satisfying $\rho_{PQ}S_P=S_Qr_{PQ}$ for all such inclusions.
\end{lemma}

\begin{proof}
Apply Lemma~\ref{lem:polyannulus-rigidity} to \(A(P_0)\).  The hypothesis
implies \(\epsilon<e^{-W}\), so there is an isometric algebra isomorphism
\[
 S_{P_0}:(A(P_0),\cdot)\xrightarrow{\sim}(A(P_0),*_{P_0})
\]
with
\[
 |S_{P_0}-\mathrm{id}|_\infty\le e^W\epsilon=:c_0<1.
\]

First let \(v\in P_0\) be a point and put
\[
   \Psi_v:=\rho_{P_0v}S_{P_0}:A(P_0)\longrightarrow(A(v),*_v).
\]
Choose the normalized positive and negative coordinate generators of
\(A(P_0)\).  Each has norm one on \(P_0\), and its restriction to any
\(v\in P_0\) has norm between \(e^{-W}\) and \(1\).  For every such generator
\(G\),
\[
 \begin{aligned}
 |\Psi_v(G)-r_{P_0v}(G)|_v
 &\le
 \max\bigl\{
 |(\rho_{P_0v}-r_{P_0v})S_{P_0}(G)|_v,
 |r_{P_0v}(S_{P_0}(G)-G)|_v
 \bigr\}\\
 &\le c_0
 \le e^Wc_0\,|r_{P_0v}(G)|_v.
 \end{aligned}
\]
Here $e^W c_0=c<1$.

We claim that, for every Laurent monomial \(M\),
\begin{equation}
 |\Psi_v(M)-r_{P_0v}(M)|_v
 \le c|r_{P_0v}(M)|_v.
 \label{eq:monomial-relative-bound}
\end{equation}
For the empty monomial the estimate follows from
$|e_{*,v}-1|_v\le\epsilon$ for the unit of $*_v$, as in
Lemma~\ref{lem:polyannulus-rigidity}. For the induction step let
$G$ be one more normalized generator and write
\[
 m=r_{P_0v}(M),\quad g=r_{P_0v}(G),\quad
 \delta_M=\Psi_v(M)-m,\quad
 \delta_G=\Psi_v(G)-g.
\]
Because \(\Psi_v\) is an algebra homomorphism,
\[
\begin{aligned}
\Psi_v(MG)-mg
={}&\bigl(\Psi_v(M)*_v\Psi_v(G)-\Psi_v(M)\Psi_v(G)\bigr)\\
&+\delta_M\Psi_v(G)+m\delta_G.
\end{aligned}
\]
The inductive bounds are strict, so ultrametricity gives
\(|\Psi_v(M)|_v=|m|_v\) and \(|\Psi_v(G)|_v=|g|_v\).  The product estimate and
multiplicativity of the point Gauss norm yield
\[
 |\Psi_v(MG)-mg|_v
 \le\max\{\epsilon,c\}|m|_v|g|_v
 =c|r_{P_0v}(MG)|_v.
\]
This proves \eqref{eq:monomial-relative-bound}, including scalar
multiples by linearity. Since distinct monomials remain orthogonal
at $v$, the ultrametric inequality gives, for every $f\in A(P_0)$,
\[
 |\Psi_v(f)-r_{P_0v}(f)|_v
 \le c|r_{P_0v}(f)|_v.
\]
Now fix $Q\subset P_0$ and put
\[
 x=r_{P_0Q}f,\qquad g=\rho_{P_0Q}S_{P_0}f .
\]
At each vertex $v$ of $Q$, functoriality identifies $\rho_{Qv}g$
with $\Psi_v(f)$. Consequently
\[
 |\rho_{Qv}g-r_{Qv}x|_v\le c\,|r_{Qv}x|_v .
\]
Replacing $\rho_{Qv}g$ by $r_{Qv}g$ costs at most $\epsilon|g|_Q$.
Taking the maximum over the vertices and applying
Lemma~\ref{lem:vertex-norm} gives
\[
 d:=|g-x|_Q\le\max\{\epsilon|g|_Q,c|x|_Q\}
            \le\max\{\epsilon d,c|x|_Q\}.
\]
Since $\epsilon<1$, we have $d\le c|x|_Q$. Thus $x\mapsto g$
is well defined and extends from the dense image of $A(P_0)$ to
an operator $S_Q$ within $c$ of the identity. It is an isometry
and the Neumann series gives its inverse. This argument includes
$Q=\{v\}$.

The extension is multiplicative by continuity. For $Q\subset P$
both $\rho_{PQ}S_P$ and $S_Qr_{PQ}$ send $r_{P_0P}f$ to
$\rho_{P_0Q}S_{P_0}f$. Density gives naturality and also uniqueness
for the chosen $S_{P_0}$.
\end{proof}

By Lemma~\ref{lem:transferred-structure} we can apply
Lemma~\ref{lem:restriction-rigidity} with $\epsilon=e^{-\hbar}$,
since $2W<\hbar$. Thus the maps
\[
    S_Q^{-1}\circ I_Q:\F^0(Q)\xrightarrow{\ \sim\ }A(Q)
\]
give the degree-zero isomorphism of presheaves in
Theorem~\ref{thm:regular}\textup{(i)}.

\subsection{Gerstenhaber reconstruction}

We now extend this comparison to all degrees by taking iterated
brackets with functions. We first give the algebraic construction
and then apply it to the transferred Floer operations.

The product has degree zero and the BV operator degree \(-1\).  We use the
bracket convention
\begin{equation}
 \{x,y\}
 :=(-1)^{|x|}\bigl(
 \Delta(x*y)-\Delta(x)*y-(-1)^{|x|}x*\Delta(y)
 \bigr).
 \label{eq:bracket}
\end{equation}
Write $I_q(\xi)=\iota_\xi\Omega$ and use
$\operatorname{div}_\Omega|_{\operatorname{PV}^q}=(-1)^q I_{q-1}^{-1}dI_q$ for $q>0$,
with zero on functions. With this convention, this is the ordinary Schouten
bracket on the intrinsic torus model.  In particular, if
\(E_i=z_i\partial_{z_i}\), then
\[
 \Delta_0(fE_i)=-E_i(f),\qquad \{E_i,f\}_{\mathrm{Sch}}=E_i(f).
\]

For a commutative algebra \(A\), let \(\operatorname{MDer}^k(A)\) be the \(A\)-module of
alternating \(k\)-linear maps \(A^k\to A\) that are derivations in every
argument.  It carries wedge product and the Schouten bracket. For a Banach algebra we use continuous multiderivations throughout.

\begin{lemma}[Symbol map for a Gerstenhaber algebra]
\label{lem:gerstenhaber-symbol}
Let \(\mathcal G^*=\bigoplus_{k\ge0}\mathcal G^k\) be a nonnegatively graded
Gerstenhaber algebra and put \(A=\mathcal G^0\).  For \(x\in\mathcal G^k\),
define
\[
 \sigma_{\mathcal G}(x)(f_1,\ldots,f_k)
 :=\varepsilon_k\{\cdots\{\{x,f_1\},f_2\}\cdots,f_k\},
 \qquad \varepsilon_k=(-1)^{k(k-1)/2},
\]
and let \(\sigma_{\mathcal G}|_A=\mathrm{id}_A\).  Then
\(\sigma_{\mathcal G}(x)\in\operatorname{MDer}^k(A)\), and
\[
 \sigma_{\mathcal G}:\mathcal G^*\longrightarrow\operatorname{MDer}^*(A)
\]
is a Gerstenhaber homomorphism.

If \(\varphi:\mathcal G^*\to\mathcal H^*\) is a Gerstenhaber homomorphism,
then
\[
 \varphi\bigl(\sigma_{\mathcal G}(x)(f_1,\ldots,f_k)\bigr)
 =\sigma_{\mathcal H}(\varphi x)
 (\varphi f_1,\ldots,\varphi f_k).
\]
\end{lemma}

\begin{proof}
For $f\in A$ set $\delta_f(x)=\{x,f\}$. Since the bracket of two
functions vanishes, Jacobi gives $\delta_f\delta_g=-\delta_g\delta_f$.
Thus the iterated bracket is alternating. In degree two the sign
in the definition is already visible. For $X,Y\in\mathcal G^1$,
write $X(f)=\{X,f\}$ and similarly for $Y$. Then
\begin{equation}\label{eq:degree-two-symbol}
 -\{\{XY,f\},g\}=X(f)Y(g)-X(g)Y(f).
\end{equation}

The Gerstenhaber Leibniz identity and graded skew-symmetry give, for homogeneous \(x,y\),
\begin{equation}
 \delta_f(xy)=x\delta_f(y)+(-1)^{|y|}\delta_f(x)y.
 \label{eq:symbol-product-rule}
\end{equation}
After applying \(k-1\) such operators to a degree-\(k\) element, the result
has degree one.  Bracketing it with a product \(fg\) and using Leibniz shows
that the symbol is a derivation in the final argument. Alternation gives
the assertion in every argument.

Iterating \eqref{eq:symbol-product-rule} gives the usual shuffle expansion.
The sign identity
\[
 \varepsilon_{p+q}=(-1)^{pq}\varepsilon_p\varepsilon_q
\]
converts it into wedge product, so
\(\sigma_{\mathcal G}(xy)=\sigma_{\mathcal G}(x)\wedge
\sigma_{\mathcal G}(y)\).  Similarly, Jacobi gives
\[
 \delta_f\{x,y\}=\{x,\delta_fy\}+(-1)^{|y|-1}\{\delta_fx,y\}.
\]
Iteration is exactly the insertion formula for the Schouten bracket, hence
\[
 \sigma_{\mathcal G}(\{x,y\})
 =\{\sigma_{\mathcal G}(x),\sigma_{\mathcal G}(y)\}_{\mathrm{Sch}}.
\]
This proves the homomorphism assertion.  The functoriality formula follows
immediately by applying \(\varphi\) to the defining iterated brackets.
\end{proof}

For an affinoid torus, the logarithmic vector fields
\(z_i\partial_{z_i}\) freely generate \(\operatorname{Der}_{\Lambda,\mathrm{cont}} A(Q)\).  Hence
\[
 \operatorname{MDer}^*(A(Q))\cong
 \bigwedge_{A(Q)}^*\operatorname{Der}_{\Lambda,\mathrm{cont}} A(Q)=\mathcal A^*(Q)
\]
with the logarithmic coefficient norm on both sides. With the signs above, the symbol map for ordinary analytic
polyvector fields is the identity. Denote it by $\Phi_{0,Q}$.

Write $\{\ ,\ \}_Q$ for the bracket defined by $*_Q$ and
$\Delta_Q$ in \eqref{eq:bracket}. To apply the symbol map we first
interpret an analytic function $f$ as the element $S_Qf$ of the
transported algebra. After taking the brackets we convert the answer
back by $S_Q^{-1}$. For $x\in\mathcal A^k(Q)$ put
\[
 \Phi_Q(x)(f_1,\ldots,f_k)
 =\varepsilon_k S_Q^{-1}\Bigl(
 \{\cdots\{\{x,S_Qf_1\}_Q,S_Qf_2\}_Q,\ldots,S_Qf_k\}_Q
 \Bigr),
 \qquad \Phi_Q|_{A(Q)}=S_Q^{-1}.
\]

\begin{lemma}[Reconstruction by brackets with functions]
\label{lem:polyderivation-reconstruction}
On the box $P_0$ of Lemma~\ref{lem:transferred-structure}, with
$2W<\hbar$, the maps
\[
 \Phi_Q:(\mathcal A^*(Q),*_Q,\{\ ,\ \}_Q)
 \xrightarrow{\ \sim\ }
 (\mathcal A^*(Q),\wedge,\{\ ,\ \}_{\rm Sch})
\]
are isometric Gerstenhaber isomorphisms. For $Q\subset P\subset P_0$
we have
\[
 r_{PQ}\Phi_P=\Phi_Q\rho_{PQ},\qquad
 |\Phi_Q-\Phi_{0,Q}|_\infty\le e^{2W-\hbar}<1
\]
in the logarithmic coefficient norm.
\end{lemma}

\begin{proof}
Lemma~\ref{lem:gerstenhaber-symbol} gives the homomorphism assertion.
To check naturality, evaluate both sides on functions $r_{PQ}f_i$
with $f_i\in A(P)$. The inputs to the brackets agree under restriction
because $\rho_{PQ}S_P=S_Qr_{PQ}$. The map $\rho_{PQ}$ preserves
the bracket, and $S_Q^{-1}\rho_{PQ}=r_{PQ}S_P^{-1}$ on the result.
This proves the equality on such tuples. Laurent polynomials lie
in the image of $r_{PQ}$, so continuity gives equality everywhere.

To estimate the error, set $\epsilon=e^{-\hbar}$
and $c=e^{2W}\epsilon<1$. All products and BV operators have norm
at most one. Expanding \eqref{eq:bracket} and applying
Lemma~\ref{lem:transferred-structure} gives
$|\{\ ,\ \}_Q-\{\ ,\ \}_{\rm Sch}|_\infty\le\epsilon$.
By Lemma~\ref{lem:restriction-rigidity} both $S_Q$ and its inverse
are within $c$ of the identity.

At $v$ take $u_i=T^{-v_i}z_i$. Both $u_i$ and $u_i^{-1}$ have norm
one. Evaluating a $k$-vector on $u_{i_1},\ldots,u_{i_k}$ and dividing
by their product recovers its corresponding logarithmic coefficient
without changing the norm. In the two iterated bracket formulas,
change one input or operation at a time. Each change costs at most
$c\|x\|_v$, since all remaining operations are contractive. The
ultrametric inequality gives
$\|\Phi_v(x)-x\|_v\le c\|x\|_v$.

For a general $Q$, naturality now gives at each vertex
\[
 \|r_{Qv}(\Phi_Q x-x)\|_v
 \le \max\{c\|\rho_{Qv}x\|_v,\epsilon\|x\|_Q\}
 \le c\|x\|_Q .
\]
Here $\rho_{Qv}$ is contractive since it is within $\epsilon$ of
$r_{Qv}$. Apply Lemma~\ref{lem:vertex-norm} to each logarithmic
coefficient. This gives the asserted bound on $Q$ and hence both
isometry and invertibility by the Neumann series.
\end{proof}

\begin{proof}[Completion of the proof of Theorem~\ref{thm:regular}\textup{(i)}]
Set $\alpha_Q=\Phi_Q\circ I_Q$. By
Lemma~\ref{lem:polyderivation-reconstruction} this is an isometric
Gerstenhaber isomorphism extending the degree-zero comparison.
For $Q\subset P\subset P_0$ we have
\[
    r_{PQ}\alpha_P=\Phi_Q\rho_{PQ}I_P
                 =\alpha_Q\operatorname{res}_{PQ}.
\]
At each vertex $v$, the comparison following
Lemma~\ref{lem:transferred-structure} shows that $I_{\{v\}}$
preserves the marking. Since $\|\Phi_v-\mathrm{id}\|<1$,
so does $\alpha_{\{v\}}$. By compatibility with restriction,
this suffices for $Q$. Indeed, each normalized monomial survives
at the vertices of its minimum face, where we can read off its
coefficient.
\end{proof}

\subsection{Gluing and the volume form}

\begin{proof}[Proof of Theorem~\ref{thm:regular}\textup{(ii)}]
For $Q\subset P\subset P_0$, part~\textup{(i)} identifies Floer
restriction in degree zero with Laurent restriction. A half-space
inequality $\langle m,b\rangle\ge c$ becomes $|T^{-c}z^m|\le 1$.
Thus $Y_Q$ maps isomorphically onto the corresponding affinoid
subdomain of $Y_P$.

Choose a locally finite cover by small convex regular charts with
interiors covering the regular base. Their pairwise intersections
are covered by common polyhedral refinements. To check the
intersections on a triple overlap, refine inside each original
chart. There the intersection of two polyhedral analytic domains
is the inverse image under torus valuation of their base intersection.
These refinements are admissible covers of the indicated domains.
The two comparisons from a smaller cell to a chart agree by
functoriality of Floer restriction. The gluing theorem for rigid
spaces now gives $Y_{\rm reg}$. The same argument on a common
refinement identifies the result for different covers. In each chart
the continuous valuation map is determined by inverse images of all
rational polytopes, which distinguish points of the base. These maps
therefore glue. Surjectivity follows already from the Gauss seminorm
at every $b$. Since the bracket symbol is functorial under Floer
restriction, the local identifications in part~\textup{(i)} agree
on overlaps when expressed as polyvector fields on $Y_{\reg}$.

Now suppose we are given compatible BV-closed top classes with
normalized leading term. Write the class on a chart as $u\Theta_0$, with
$\Theta_0=E_1\wedge\cdots\wedge E_n$ and $\|u-1\|<1$. The geometric
series makes $u$ a unit. Its dual volume is $u^{-1}\Omega_0$. The
transported BV operator and divergence with respect to this volume
generate the same bracket. Their difference is a degree $-1$
derivation of the exterior algebra, vanishes on functions and
hence is contraction by a one-form (evaluate it on the $E_i$).
Both operators annihilate $u\Theta_0$, so this one-form vanishes.
The actual restrictions of the top classes agree on overlaps,
and their dual volumes consequently glue.
\end{proof}

\begin{corollary}\label{cor:propagate-volume}
For compatible BV-closed supported classes on a connected oriented
regular locus, normalization of the top symbol at one fiber implies
normalization throughout. In particular Proposition~\ref{prop:exact-ambient}
supplies the volume class on the regular part of its Liouville model.
\end{corollary}
\begin{proof}
On a small box $Q$, transport the Floer BV operator by the
isomorphism $\alpha_Q$ of Theorem~\ref{thm:regular}\textup{(i)}.
The resulting operator is $\Delta'=\Phi_Q\Delta_Q\Phi_Q^{-1}$.
Both $\Phi_Q$ and its inverse are isometries whose distance from the
identity is at most $e^{2W-\hbar}$. Hence
$\|\Delta'-\Delta_0\|\le c_Q=e^{2W-\hbar}<1$ in logarithmic
coefficient norm. Since the two operators generate the same
Schouten bracket, their difference is contraction with an analytic
one-form, as in the proof of Theorem~\ref{thm:regular}\textup{(ii)}.
Its coefficients have norms at most $c_Q$ by evaluation on $E_i$.

Write the top section as $u\Theta_0$. From
$\Delta'(u\Theta_0)=0$ we obtain
$\|E_i u\|_Q\le c_Q\|u\|_Q$ for each $i$.
If $u=\sum_m a_mz^m$, every nonzero $m$ has a nonzero integer
coordinate $m_i$. Since $|m_i|=1$ over the rational Novikov field,
the corresponding Laurent coefficient of $E_i u$ has the same norm
as that of $u$. It follows that
\[
         \|u-a_0\|_Q\le c_Q\|u\|_Q .
\]
Thus on any box where $u\ne0$, its constant coefficient dominates
uniformly and gives the same normalized residue on all its fibers.
If one fiber has coefficient one in its marked reduction, then
$|a_0-1|<1$, hence $\|u-1\|_Q<1$. Oriented integral-affine
transitions preserve the leading logarithmic top generator.
Compatibility of the supported classes and a chain of overlapping
boxes along any regular path propagate this equality.
\end{proof}

%% file: directed.tex
\section{Local Floer cohomology and its restriction maps}\label{sec:directed}\label{sec:cobordism}

Let $F$ be a face of a polytope $P$ and $Q$ a cap at a vertex
of $F$. In this section we analyze the leading behavior of the corresponding restriction maps.

Write $v$ for the vertex of the cap and fix a winding in the
relative interior of the normal cone of $F$. For each
$c\in H^q(K_F;\Q)$ we construct a Floer class on $K_P$ in a
sufficiently short Novikov window. Its restriction to $K_Q$
has coefficient $c|_{L_v}$ at the given winding
(Theorem~\ref{thm:polyhedral-cobordism}).

In Section~\ref{sec:detection} we pass to completed cohomology.
Under collapse on the regular locus, $(T)_q$ lets us read off
the norm of a degree-$q$ class at the vertices, and $(T)_{q+1}$
lets us lift the window classes in degree $q$.

\subsection{The integral tropicalization of a polytope}\label{subsec:integral-trop}

Let $P$ be a polytope as in Section~\ref{sec:geometry} satisfying
$(G_\partial)$. The polytope need not lie in a single integral
affine chart. To index the periodic orbits along its boundary,
we assemble the normal cones of $P$ using the facet labels.

Write $D_i$ for the facets of $P$ and $I(F)=\{i:F\subset D_i\}$.
Recall that near $D_i$ the inequality defining $P$ is $x_i\geq 0$.
Put $z_i=-x_i$ and write $\xi_i=dz_i$ for the outward primitive
conormal on the regular locus. We use the same notation for a function
on the base and its pullback by $\pi$. On a neighborhood of $K_F$
the functions $z_i$, $i\in I(F)$, are the components of a moment map
for a free torus action. This is the \emph{normal moment chart} at $F$.
It identifies the circles labelled by the $\xi_i$ also over singular
fibers. The functions $z_i$ need only be defined near their respective
facets.

Since each $x_i$ is integral affine on the regular part of a
neighborhood of $D_i$, its differential is parallel there.
Consequently, parallel transport along any path in
$F\cap B_{\reg}$ preserves each of the primitive conormals
$\xi_i$ for $i\in I(F)$. In particular, the monodromy along
such a path, when closed, fixes their span pointwise.

Associate to $F$ the monoid
\[
               C_F=\sum_{i\in I(F)}\mathbb N\xi_i,\qquad C_P=\{0\}.
\]
For $G\subset F$ the inclusion $I(F)\subset I(G)$ identifies $C_F$
with a coordinate face of $C_G$. By saturation and joint freeness these
are the integral points in the corresponding cones. Denoting by $V(P)$
the set of vertices of $P$, put
\[
 P_{\mathrm{trop}}(\mathbb Z)=
 \left(\coprod_{v\in V(P)} C_v\right)\big/\sim ,
\]
where we identify the copies of $C_F$ at all vertices of $F$.
We call the elements of this set \emph{labels}. Only the indicated
face identifications are made, even if two directions agree in a
development of the regular base. Addition is defined in each vertex
cone.

Every nonzero label has a unique expression
\[
              m=\sum_{i\in I(F)}m_i\xi_i,\qquad m_i\in\Z_{>0} ,
\]
for a unique face $F=F(m)$, called its \emph{support}. Put $F(0)=P$.
In the normal torus the label is the winding of the parametrized
orbit. Its Laurent exponent in the conventions of
Section~\ref{sec:regular} is $-m$. A multiple of a primitive label
gives a multiple cover. Since the orbits are parametrized, evaluation
at zero still distinguishes their initial points.

We consider inclusions of vertex caps and of the two pieces
of a parallel cut, assuming $(G_\partial)$ on each piece.

For an inclusion $Q\subset P$ we say that the support $F$ is
\emph{shared} if $F'=F\cap Q$ is a face of $Q$ of the same dimension
on the same supporting hyperplanes and contains a relatively open
part of $F$. The label on $F'$ has the same coefficients $m_i$. If
$F$ is disjoint from $Q$ we say that it is \emph{separated} from $Q$.
In a \emph{transverse cut} the supports under consideration are
either shared or separated. This excludes a tangency at which an
additional independent normal appears. We also allow a specified
parallel displacement of the supporting planes followed by a transverse
cut. These conventions apply to each labelled piece separately if
several pieces are specified. The zero label is always retained.

A \emph{prescribed diagram} is a finite diagram of such polytopes
and inclusions, including composites and the outer comparison
charts. Each inclusion satisfies the inherited-facet condition
stated before Lemma~\ref{lem:face-core-isotopy}. One example consists of $P$ and
all its vertex caps $Q_v\subset P$. We take each cap small enough
to miss every face not containing $v$.

\subsection{The local groups and their restriction maps}
\label{subsec:local-statement}

Fix a prescribed diagram. We select finitely many windings by
bounding the periods of the corresponding boundary orbits. We
can then choose one Novikov window short enough for all the
comparisons in the diagram.

For each $P$ fix its boundary primitive $\theta$. By invariance,
$\theta(X_{z_i})+z_i$ is constant near $K_{D_i}$. Denote this
constant by $\kappa_i$. Outward transversality gives $\kappa_i<0$.
For $m\ne0$ let $\gamma_m$ be the loop of winding $m$ through
any point of $K_{F(m)}$. Its negative $\theta$-integral is
\[
            T_0(m)=-\int_{\gamma_m}\theta
                  =-\sum_{i\in I(F(m))}m_i\kappa_i .
\]
This will be the limiting period as we round the boundary. Set
$T_0(0)=0$. For $a\geq0$ the set
$S_a(P)=\{m\in P_{\rm trop}(\Z):T_0(m)\leq a\}$ is finite.
Choose each target cutoff large enough to include all labels
retained from the source.

We use the ordinary window $I=[r,s)$ and the coefficient
space $\Lambda_I$ of Section~\ref{subsec:ordinary-windows}, with $|I|=s-r$
and $\kk=\Q$. To study a nonzero winding $m$ we smooth a
Hamiltonian which vanishes on $K_P$ and rises steeply just
outside it. Write $L_m^q(P)$ for the direct limit of the
unweighted local Floer groups of the orbits of winding $m$
near $\partial K_P$. We construct the smoothings and the
local continuation maps in Section~\ref{subsec:inner-continuation}.
For the constant orbits put $L_0^q(P)=H^q(K_P;\kk)$.

For $Q\subset P$ and a shared support $F=F(m)$, let $R_m$ be
ordinary restriction from $K_F$ to $K_{F\cap Q}$. This includes
$R_0:H^q(K_P)\to H^q(K_Q)$. On the direct sums over labels we
use $R_m$ on each shared support and zero on each separated
support. Write $R_{PQ}$ for this map and $\operatorname{res}_{PQ}$
for Floer restriction in the window $I$.

\begin{theorem}[Local classes and their restriction maps]
\label{thm:polyhedral-cobordism}
Fix the diagram and period cutoffs as above.
\begin{enumerate}[label=\textup{(\roman*)}]
\item For each label on the chosen lists,
\[
             L_m^q(P)\simeq H^q(K_{F(m)};\kk).
\]
On a shared support the unweighted local continuation is $R_m$.

\item There is a $\delta>0$ such that for $|I|<\delta$ we have
a map
\begin{equation}\label{eq:directed-blocks}
 \Psi_P:\bigoplus_{m\in S_a(P)}
    H^q(K_{F(m)};\kk)\otimes_{\kk}\Lambda_I
          \longrightarrow \SH^q_{M,I}(K_P).
\end{equation}
If $P$ satisfies $(T)_q$, this map is injective.

\item For each prescribed inclusion $Q\subset P$,
\[
       \operatorname{res}_{PQ}\Psi_P
           =\Psi_Q(R_{PQ}\otimes\mathrm{id}_{\Lambda_I}).
\]
The maps commute with further prescribed cuts and with maps
of windows wherever both apply.
\end{enumerate}
\end{theorem}

For example, take $Q=Q_v$ and let $c\in H^q(K_{F(m)};\kk)$.
If $v\in F(m)$, restriction to the cap gives the class of the
same winding with coefficient $c|_{L_v}$, since the cap face
retracts to $v$ in an action chart. Otherwise the restriction
vanishes. We will check this description in the regular marking
before proving injectivity in \eqref{eq:directed-blocks}.

\paragraph{Moving a supporting plane.}
Suppose a parallel displacement precedes a transverse cut. Write
$d_i\ge0$ for the inward displacement of plane $i$, zero for
a stationary plane, and put
$\Delta_m=\sum_{i\in I(F(m))}m_i d_i$. If $\Delta_m=0$, the
planes supporting $m$ stay fixed. For a retained face, transport
of the core followed by restriction gives $R_m$ by
Lemma~\ref{lem:face-core-isotopy}. If $\Delta_m>0$, the original
support misses the target. We can take $\delta$ smaller than all
positive displacements $\Delta_m$ on our finite lists. Then
$T^{\Delta_m}$ kills the whole window, so the vanishing in
\textup{(iii)} gives no information about the coefficient after
division by this weight. We obtain the required estimate for
facet functions in Section~\ref{sec:localization}.

Different windings can have the same period. We first separate
them at finite slope, then map their classes to the indicator
cohomology of $K_P$. To compute the maps we pass to a rotating
frame and identify the unweighted continuation with ordinary
restriction.

\subsection{The characteristic families of a rounded chart}
\label{subsec:indicator-realization}

We round the polytopes simultaneously so that the actions at a
shared support agree at each small positive rounding parameter.

Write $P_\rho$ for an outward rounding of $P$ and
$D_\rho=\pi^{-1}(P_\rho)$, with $P_0=P$ and $D_0=K_P$. For $m\ne0$
put $F=F(m)$. On a fixed neighborhood of $F$ where
the moments $z_i$, $i\in I(F)$, are defined, put
\[
            h=\sum_{i\in I(F)}m_i z_i .
\]
Thus $h\leq0$ on $P$ in this neighborhood, with equality along $F$.
On $P_\rho$ denote the maximum of $h$ in the face neighborhood by
$s_\rho(m)$. The locus of this maximum is the \emph{exposed set} of
$m$, and its inverse image under $\pi$ is the \emph{exposed core}.
Equivalently, in the normal moments one takes the supporting plane
with normal $m$ and retains the part cut out by the remaining
inequalities. We take the neighborhood with a buffer about the closed
face, so that for small $\rho$ the maximizers lie in its interior.
At $\rho=0$ the exposed set and core are $F$ and $K_F$ respectively.

Recall from Definition~\ref{def:candidate} that the primitive on the
boundary collar is invariant under the normal circles and that its
Liouville field is strictly outward. We measure periods on each
domain in its own primitive. To compare actions we shall always use
one primitive on a neighborhood of the orbits being compared.

\begin{lemma}[Compatible roundings and their periods]
\label{lem:rounded-support}
For each polytope $P$ in the prescribed diagram we can choose
outward roundings $P_\rho$ decreasing to $P$ as $\rho\downarrow0$
such that the following hold.

\begin{enumerate}[label=\textup{(\roman*)}]
\item For every nonzero label $m$, evaluation at time zero
identifies the family of parametrized characteristics of
winding $m$ on $\partial D_\rho$ with the exposed core of $m$.
As $\rho$ varies from zero, this core varies by isotopy
from the face core $K_{F(m)}$.

\item Let $Q\subset P$ be an inclusion in the diagram and
suppose that $F=F(m)$ is a shared support. The supporting
value $s_\rho(m)$ is the same for $P_\rho$ and $Q_\rho$.
Moreover, the inclusion
\[
                 K_{F\cap Q}\subset K_F
\]
is preserved throughout the isotopies in \textup{(i)}.

\item Every bounded period interval contains only finitely
many labels, possibly with equal periods. For any cutoff
lying in a gap of the limiting period spectrum, the set
of labels with period below the cutoff stabilizes as
$\rho\downarrow0$.
\end{enumerate}
\end{lemma}

\begin{proof}
Use the same scale and the same defining functions on inherited
facets. In a boundary chart take the entries corresponding to the
facets present there and set
\[
 M_\rho(z)=\int \max_i(z_i+\rho t_i)\prod_i\big(\eta(t_i)\,dt_i\big),
 \qquad P_\rho=\{M_\rho(z)\le 2\rho\}.
\]
Here $\eta$ is a smooth even probability density supported on $[-1,1]$
and positive in its interior. An entry more than $2\rho$ below the
largest one may be omitted. Thus the local descriptions agree where
the list of facets changes. We include the interior away from the
collar. Adding an inequality increases the maximum. Away from boundary
contacts the required inclusions follow by compactness.

The function $M_\rho$ is smooth and convex. Its partial derivatives are
nonnegative and sum to one, and
$|M_\rho-M_{\rho'}|\leq|\rho-\rho'|$. It follows that the domains
decrease strictly to the given domains. The outward transversality in
Definition~\ref{def:candidate} persists since $dM_\rho$ is a convex
combination of the active differentials $dz_i$.

We determine the exposed set. First use only the entries in $I(F)$ and put
$w_i=m_i/\sum_{j\in I(F)}m_j$. Since $M_\rho$ commutes with diagonal
translations, maximizing $h$ on the level $M_\rho=2\rho$ amounts to
minimizing
\[
                     M_\rho(u)-\langle w,u\rangle
\]
modulo these translations. This function is coercive on the quotient,
since $\max u_i-\langle w,u\rangle$ bounds a positive multiple of the
range of the $u_i$. At a minimum $\partial_i M_\rho(u)=w_i>0$. This
derivative is the probability that $u_i+\rho t_i$ realizes the
maximum. In particular $\max u_i-\min u_i<2\rho$.

To see uniqueness, the open intervals $(u_i-\rho,u_i+\rho)$ have a
common interior point. For each pair $i,j$ the locus where those two
entries agree and exceed all the others has positive measure in
their hyperplane of equality, with positive density. Its contribution
to the second directional derivative of the convolved maximum in
direction $v$ is a positive multiple of $(v_i-v_j)^2$, obtained by
integrating the density along that hyperplane. Thus the Hessian is
positive definite on the quotient at a minimum. Convexity gives
uniqueness. For one entry the quotient is a point.

Normalize the minimizer by $M_\rho(u)=2\rho$. Scaling gives
$u=\rho u(w)$. Since $\rho\leq\max u_i\leq3\rho$ and the range is
at most $2\rho$, the displacement is $O(\rho)$ uniformly even when
a coefficient of $w$ approaches zero. An additional entry leaves
the maximum unchanged precisely for
\[
                       z_j\leq\max_{i\in I(F)}u_i-2\rho .
\]
Above this threshold it realizes the maximum with positive probability.
Thus the exposed core is the moment level $z_i=u_i$, $i\in I(F)$, clipped
by the indicated inequalities. Put
$\tau=\max_{i\in I(F)}u_i-2\rho$. The exposed core is therefore $K_F(a)$
with $a_i=u_i$ for $i\in I(F)$ and $a_j=\tau$ for $j\notin I(F)$.
Since $\|a\|_\infty=O(\rho)$ uniformly in $m$, we may apply
Lemma~\ref{lem:face-core-isotopy} to the fixed finite diagram
before choosing a period cutoff. On a shared support the active
levels and the threshold $\tau$ agree at the two ends, so the
offsets agree also on every inherited side facet. The resulting
inclusion of exposed cores identifies up to homotopy with
$K_{F'}\hookrightarrow K_F$. In particular the exposed core on
the retained side is nonempty and the supporting value at both
ends is
\[
 s_\rho(m)=\sum_{i\in I(F)}m_i u_i.
\]

The characteristic direction is the normal torus direction given by
$dM_\rho$. Since the Hamiltonian depends only on the moments, the orbit
remains on a single normal torus. By joint freeness it closes precisely
in a rational direction, and its winding, including the covering
multiplicity, is an integral vector $m$. The equation for this direction
is just the maximizing equation above. This accounts for all the
characteristics, also over critical values of $\pi$.

Since $\theta(X_{z_i})=-z_i+\kappa_i$, the period is
$T_\rho(m)=s_\rho(m)+T_0(m)$. Positivity of $-\kappa_i$
and the uniform bound on $u$ give $T_\rho(m)\geq c\sum_i m_i$
for some $c>0$ independent of small $\rho$.

This proves local finiteness, isolation of the labelled families and
stabilization at a gap.
\end{proof}

\subsection{Separation of the windings in a short window}
\label{subsec:front-isolation}
We work first with a Hamiltonian of finite slope. The goal is to
isolate the orbits near its inner bend, separately for each nonzero
winding. We need this separation for the differential and for the
continuations comparing two domains.

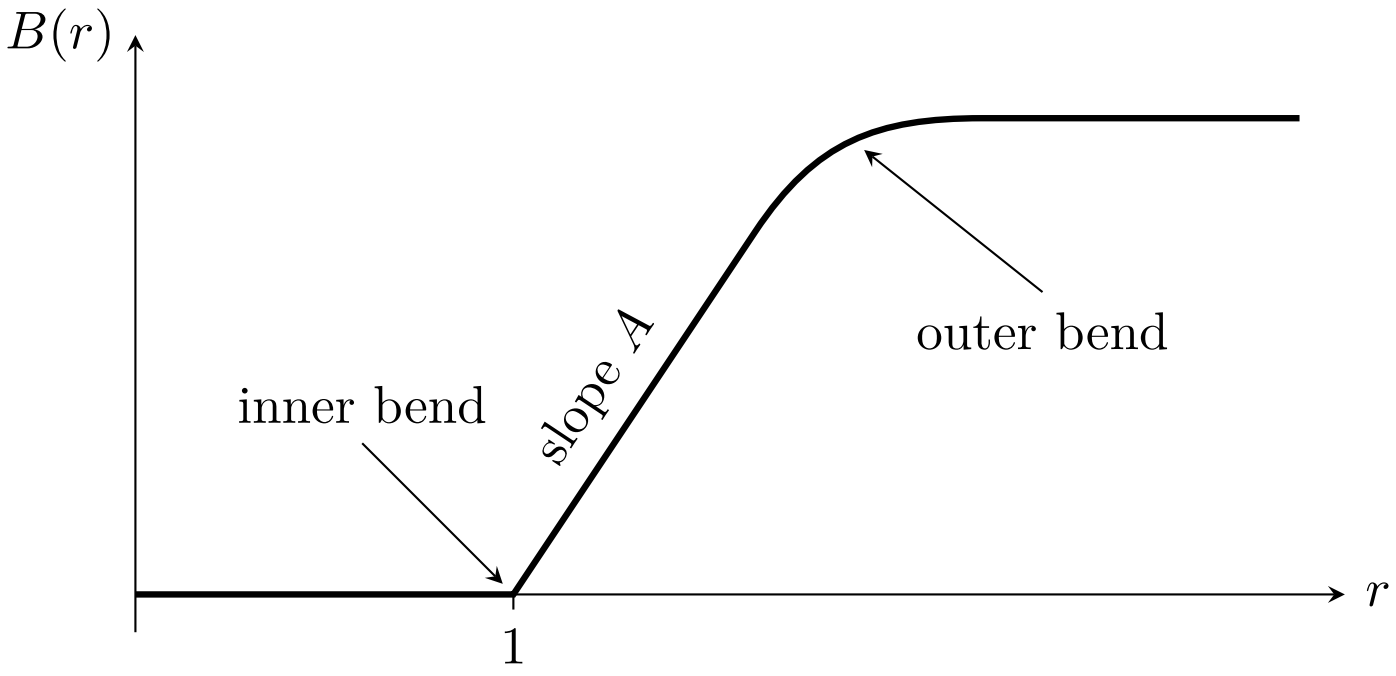
\begin{figure}[htbp]
       \centering
       \begin{tikzpicture}[>=stealth,font=\small]
         \draw[->] (0,-.25) -- (0,3.7) node[left] {$B(r)$};
         \draw[->] (0,0) -- (8,0) node[right] {$r$};
         \draw (2.5,0) -- +(0,-.1) node[below] {$1$};

         \draw[very thick] (0,0) -- (2.5,0)
           -- node[midway,above,sloped] {slope $A$} (4.1,2.4)
           .. controls (4.5,3) and (4.9,3.15) .. (5.6,3.15)
           -- (7.7,3.15);

         \draw[->] (1.5,1) node[above] {inner bend}
           -- (2.43,.07);
         \draw[->] (6,2) node[below] {outer bend}
           -- (4.82,2.94);
       \end{tikzpicture}
       \caption{The radial profile of the finite-slope
       indicator Hamiltonian $B$.}
       \label{fig:finite-slope}
       \end{figure}

In the Liouville collar write $r=e^t$, where $t$ is flow time
from $\partial D_\rho$. We call $r=1$ the \emph{inner front}.
The continuous finite-slope indicator Hamiltonian $B$ of \cite[Definition~5.1]{Indicator} (see Figure \ref{fig:finite-slope}) has
profile
\[
                    B=A[r-1]_+,\qquad [u]_+=\max\{u,0\},
\]
near this front. Farther out the linear branch bends to a positive
constant. The exterior datum of Section~\ref{sec:inputs} may be
chosen in common outside all the comparison neighborhoods.

The change of slope at $r=1$ is the \emph{inner bend}. We use
smooth approximations from below. Write $B^P_\rho$ for the profile
of $P_\rho$ and $B^P=B^P_0$ for the limiting profile at the corner.
Choose the slope for each $P$ off the limiting spectrum, with
$A>2a$ for its cutoff $a$. For each inclusion $Q\subset P$ we
order the profiles so that $B^P_\rho\leq B^Q_\rho$. For all
sufficiently small $\rho$ we still have $A>2T_\rho(m)$ for every
$m\in S_a(P)$. Lemma~\ref{lem:radial-face} justifies these choices.

For $m\ne0$ we call the span of the generators near the inner
bend of winding $m$ the \emph{inner sector} of $m$. When this
sector splits off in the window $I$, write $L_{m,I}^q(B)$ for
its cohomology in the limit of smooth approximations. We call
continuation for a cut \emph{horizontal} and the maps comparing
successive smoothings or roundings of one domain \emph{structural}.

\begin{proposition}[Separation at finite slope]
\label{lem:front-isolation}
For the fixed diagram, lists and slopes, the following statements
hold in sufficiently short windows.
\begin{enumerate}[label=\textup{(\roman*)}]
\item The differential has no terms between an inner sector
on the list and its complement in either direction. Each such
sector splits off as a subcomplex.
\item At a shared support, horizontal continuation maps the source
sector into the corresponding target sector and its complement
into the target complement. A sector whose support is separated
from the target has zero image. Structural maps preserve the
labels, possibly with a change of weight.
\end{enumerate}
One width works for all sufficiently fine smoothings and all
sufficiently small simultaneous roundings, including the corner.

Alternatively, fix a sufficiently small compatible rounding first.
For any finite list from its actual period spectrum, the same
conclusions hold for the comparisons with its rounded vertex caps,
with slopes and window width chosen for that rounding and list.
\end{proposition}

The two choices of parameters serve different purposes. For
\eqref{eq:directed-blocks} we start with a finite list at the
corner. In Corollary~\ref{thm:detection} we must exhaust the
spectrum of a single smooth domain, keeping the rounding fixed
as the list grows.

A trajectory contributes in $I$ only if its topological energy
is less than $|I|$. For the differential we show that any
sufficiently low-energy trajectory asymptotic at either end to
an inner orbit of winding $m$ remains in the comparison
neighborhood and has an inner orbit of that winding at its other
end. For a shared support we prove the same assertion across
the continuation. For a separated support we rule out any
such trajectory starting in the source sector.

We give a confinement criterion and then verify it in the
normal moment charts.

\paragraph{The interval on which the Hamiltonian changes.}
\label{subsec:finite-interval}
In the conventions of Section~\ref{sec:inputs} a continuation
solution $u\colon\R\times S^1\to M$ satisfies
\[
    \partial_su+J_s(u)\bigl(\partial_tu-X_{H_s}(t,u)\bigr)=0,
\]
where $H_s=H_0$ for $s\ll0$ and $H_s=H_1$ for $s\gg0$, and where
$u(s,\cdot)$ converges to periodic orbits of the two end Hamiltonians
as $s\to\pm\infty$. With $E_{\rm geo}(u)=
\int_{\R\times S^1}|\partial_su|^2\,ds\,dt$, monotonicity gives
\begin{equation}\label{eq:cob-energy}
 E_{\rm top}(u)=E_{\rm geo}(u)+
 \int_{\R\times S^1}(\partial_sH_s)(t,u(s,t))\,ds\,dt
 \geq E_{\rm geo}(u).
\end{equation}
In an exact neighborhood $E_{\rm top}(u)$ is the action at the
negative end minus the action at the positive end. The estimates
may depend on the slope bound. They require no isolation of
the periodic orbits of the intermediate Hamiltonians.

Fix $a<b$ and let $(H,J)$ be monotone Floer data on
$[a-1,b+1]\times S^1$. Let $V^-\Subset V^+\Subset M$ be open.
On a neighborhood of $\overline{V^+}$ assume uniform $C^0$ bounds on
$X_H$ and $\partial_sH$ and the bounded geometry and metric comparison
bounds for $J$ in \cite[Lemma~3.5]{Indicator}. We allow compact
auxiliary parameter spaces with the same bounds. Let $u$ be a
continuation solution for these data, and write $u_s=u(s,\cdot)$
for the loop at $s$. By the entrance we mean $a$ or $b$, according
to the direction in which we traverse the interval.

\begin{lemma}[Finite-interval compactness]\label{lem:bridge}
Let $E_{\rm top}(u_j)\to0$. If $u_j([a,b]\times S^1)\subset V^+$,
a subsequence converges uniformly on $[a,b]\times S^1$ to a loop
$x(t)$ independent of $s$. If the entrance loops lie in $V^-$,
the containment holds for all sufficiently large $j$.
\end{lemma}

\begin{proof}
Put $e_j(s)=\|\partial_su_j(s,\cdot)\|_{L^2}^2$. By
\eqref{eq:cob-energy}, $\int e_j\to0$. Call a slice good if
$e_j(s)\leq1$. The Floer equation gives
\[
 \|\partial_tu_j(s,\cdot)\|_{L^2}\leq B+C\sqrt{e_j(s)} .
\]
Thus the good slices are uniformly H\"older continuous in $t$. For any
two slices, Cauchy--Schwarz in the $s$ direction gives
\[
 \int_0^1d\bigl(u_j(s,t),u_j(s',t)\bigr)^2\,dt
 \leq |s-s'|E_{\rm geo}(u_j).
\]
It follows that the $C^0$ distances between any two good slices tend
uniformly to zero. On any fixed subinterval of positive length,
averaging gives a slice with $e_j(s)\to0$. After passing to a
subsequence one such slice converges uniformly, and hence so do all
the good slices, with the same limit.

Write $E_j=E_{\rm geo}(u_j)$. If $E_j=0$ the cylinder is independent
of $s$. Otherwise every slice is within $\delta_j=2\sqrt{E_j}$ of a
good slice for $j$ sufficiently large, since the total length of the
bad set is at most $E_j$. Fix $t_0$ and denote by $d$ the distance
between the two values at $t_0$. Fix a scale $\tau>0$ and choose
$K$ so the background metric
has $|\mathrm{Sec}|\le K$ and injectivity radius at least
$K^{-1/2}$ on the buffered region. The bounds on
$\|X_H\|_\infty/\tau$, $\|\partial_sH\|_\infty/\tau^2$ and
the metric comparisons are uniform. The local graph estimate
of \cite[Lemmas~3.5--3.6]{Indicator} therefore gives
\[
 d\rho_0\leq C\bigl(E_j+\tau\rho_0\delta_j\bigr),\qquad
 \rho_0=\min\{d,\tau,K^{-1/2}\}.
\]
Here we decrease the packing radius, if necessary, by the fixed
distance to the ends of the larger cylinder in the domain metric.
The estimate implies $d\to0$ uniformly in $t_0$, proving the first
assertion.

For the second assertion argue up to the first exit from $V^+$.
The squared $L^2$ distance of a good slice to $\overline{V^-}$ is at
most $(b-a+2)E_j$ by comparison with the entrance. The H\"older
estimate makes the corresponding supremum tend to zero. Compare the
exit slice with a preceding good slice at distance at most $\delta_j$,
or with the entrance itself if it is closer. At the time coordinate
of exit the path between these slices crosses two fixed intermediate
boundaries between $\overline{V^-}$ and $\partial V^+$. On this
segment we have a fixed spatial buffer and its length in the domain
tends to zero. The local graph estimate
\cite[Lemma~3.6 and Remark~3.7]{Indicator} contradicts the positive
distance between the two boundaries. All the estimates are uniform
in the auxiliary parameters.
\end{proof}

\paragraph{Confinement from the two ends.}
\label{subsec:two-ends}
Suppose that at each end of a continuation we have specified a
family of periodic orbits. Start with a trajectory asymptotic
to the specified family at the negative end. As the energy tends
to zero, we want to follow the trajectory up to the transition,
through it, and out to the positive asymptote.

On the first autonomous end the asymptote fixes the action.
Compactness of approximate orbits at that action will keep the
trajectory near the family. Lemma~\ref{lem:bridge} then gives
the same limiting loop at both ends of the transition. We must
check that it belongs to the limiting family for the second
Hamiltonian. Once we know this, we can apply the autonomous
argument again, this time starting at a finite slice. We need
the same reasoning in reverse.

Fix a precompact exact neighborhood $W$ with primitive $\theta$.
For $i=0,1$ let $G_{i,\nu}$ converge locally uniformly to $G_i$
on $W$ and let $\gamma_{i,\nu}$ be the chosen collection of
one-periodic orbits of $G_{i,\nu}$ there. The index $\nu$ will
allow the smoothings to vary. We use the same action center $A$
at both ends. For an absolutely continuous loop $x$ its
\emph{centered action} and \emph{defect} at end $i$ are
\[
 \mathcal A^\theta_{G_{i,\nu}}(x)-A,\qquad
 \|\dot x-X_{G_{i,\nu}}(t,x)\|_{L^2}.
\]

Work in the space $LW$ of parametrized loops with the $C^0$ metric.
For each end fix an open set $\mathcal U_i$ containing
$\gamma_{i,\nu}$ for all large $\nu$, with evaluations in a compact
subset of $W$. When a winding is specified we take the neighborhood
small enough to preserve it. Assume that in a fixed action interval
about $A$ the only periodic orbits in $\mathcal U_i$ of the class
under consideration belong to $\gamma_{i,\nu}$. At each end require
the following along every sequence $\nu\to\infty$.
\begin{enumerate}[label=\textup{(\roman*)}]
\item The centered actions of orbits in $\gamma_{i,\nu}$ tend
uniformly to zero.
\item Every sequence $x_\nu\in\mathcal U_i$ with defect and
centered action tending to zero has a uniformly convergent
subsequence. All its limits belong to a fixed compact family
$\mathcal Z_i\subset\mathcal U_i$.
\end{enumerate}

Choose a comparison neighborhood $V\Subset W$ containing the
evaluations of the $\mathcal U_i$ with a positive buffer. Impose
the bounds of Lemma~\ref{lem:bridge} on a neighborhood of
$\overline V$, uniformly on the transition and on translated
unit intervals along the autonomous ends, including the extra
unit on either side. An interval is \emph{autonomous} here if
the Floer datum is independent of the continuation variable $s$.

\smallskip
\noindent\emph{Confinement on an autonomous interval.}
Let $E_{\rm top}(u_\nu)\to0$. Suppose that at one end of an
interval $\mathcal I_\nu$ with Hamiltonian $G_{i,\nu}$ and
$s$-independent Floer data the loops approach $\mathcal Z_i$
and their centered actions tend to zero. The starting end may
be a finite slice or an asymptote. Then
\[
 \sup_{s\in\mathcal I_\nu}d_{C^0}(u_\nu(s,\cdot),\mathcal Z_i)
          \longrightarrow0 ,
\]
independently of the length of $\mathcal I_\nu$ and in either direction.

If this fails, pass to a subsequence and take the first exit
from a fixed small tube
of radius $r>0$ about $\mathcal Z_i$ whose closure lies in
$\mathcal U_i$. Up to the exit the absolute change of action
is bounded by $E_{\rm geo}(u_\nu)$ by exactness. If at least
one unit of time has elapsed, translate the last unit interval
before the exit to a fixed interval. By Lemma~\ref{lem:bridge}
a subsequence converges uniformly there to a single loop $x$.
Averaging gives a slice before the exit with
$\|\partial_su_\nu\|_{L^2}\to0$. Its defect tends to zero by
Floer's equation and its centered action tends to zero by the
action bound. Thus $x\in\mathcal Z_i$ by \textup{(ii)}, whereas
the exit loops have distance $r$ from $\mathcal Z_i$.

If the exit occurs less than one unit from the starting slice,
apply both assertions of Lemma~\ref{lem:bridge} to the unit
interval starting there, extending across a transition if
necessary. The entrance and exit loops then have the same limit
along a subsequence, again a contradiction. This proves the
assertion. In particular we can start at any asymptote in
$\gamma_{i,\nu}$, by \textup{(i)} and \textup{(ii)} applied
to the orbits themselves.

\smallskip
\noindent\emph{Crossing the transition.}
For $G_{0,\nu}\leq G_{1,\nu}$ take a nondecreasing $\beta$ equal
to zero and one on the respective ends, with compactly supported
derivative, and put
\[
 H_{s,\nu}=(1-\beta(s))G_{0,\nu}+\beta(s)G_{1,\nu}.
\]
Let $\mathcal P_i$ consist of the uniform limits in $LW$ of
sequences of loops with defect tending to zero for $G_{i,\nu}$,
with no restriction on their action or location in $LW$.
Let $\mathcal E$ consist of loops along which $G_0$ and $G_1$
agree at every time.

A limiting loop arriving from the negative end belongs to
$\mathcal Z_0$. Vanishing of the transition integral places it
in $\mathcal E$, and averaging on the positive end places it in
$\mathcal P_1$. At this point we have yet to locate it in
$\mathcal U_1$. To start the autonomous argument there we require
the first of the following inclusions, and for the reverse
argument the second.
\begin{equation}\label{eq:zero-capture}
 \mathcal Z_0\cap\mathcal E\cap\mathcal P_1\subset\mathcal Z_1,
 \qquad
 \mathcal Z_1\cap\mathcal E\cap\mathcal P_0\subset\mathcal Z_0 .
\end{equation}

We also allow compact families of monotone homotopies on a
fixed transition interval, with the same uniform bounds and
endpoint hypotheses. Along every convergent sequence of parameters
we require that uniform convergence on the transition to a loop $x$
and vanishing of the transition integral imply $x\in\mathcal E$
for the limiting data.

We say the continuation has an \emph{$\epsilon$-barrier} if every
trajectory with $E_{\rm top}(u)<\epsilon$ and asymptotes $x_-,x_+$
satisfies
\[
  x_-\in\gamma_{0,\nu}\quad\Longleftrightarrow\quad
  x_+\in\gamma_{1,\nu},
\]
and whenever these conditions hold the whole trajectory lies in $V$.

\begin{lemma}[Directed confinement]\label{thm:directed-confinement}
Under the preceding bounds and isolation hypotheses,
\textup{(i)}, \textup{(ii)} and \eqref{eq:zero-capture} give a
common $\epsilon$-barrier for some $\epsilon>0$ and all large $\nu$.
\end{lemma}

\begin{proof}
Suppose otherwise and take a sequence of counterexamples with
$E_{\rm top}(u_\nu)\to0$. Pass to a subsequence on which the
parameters converge. Suppose first that $x_-\in\gamma_{0,\nu}$.
Autonomous confinement keeps the negative end arbitrarily close
to $\mathcal Z_0$. Apply Lemma~\ref{lem:bridge} across the
transition, including a unit of each autonomous end. Its
first-exit assertion keeps us in $V$, and a subsequence converges
uniformly on this interval to a single loop $x\in\mathcal Z_0$.

For the linear interpolation,
\[
 0\leq\int\beta'(s)(G_{1,\nu}-G_{0,\nu})(t,u_\nu(s,t))\,ds\,dt
       \leq E_{\rm top}(u_\nu).
\]
Passing to the limit gives $\int_0^1(G_1-G_0)(t,x(t))\,dt=0$.
The integrand is nonnegative, so $x\in\mathcal E$. For the other
homotopies this follows from the transition hypothesis.

Averaging on the positive unit interval gives slices of vanishing
defect, so $x\in\mathcal P_1$. Equation~\eqref{eq:zero-capture}
gives $x\in\mathcal Z_1$. The partial action identity from the
negative asymptote to these slices, with the same $\theta$ and $A$,
shows that their centered actions tend to zero. Autonomous
confinement starting at those slices keeps the remaining positive
end in a smaller tube about $\mathcal Z_1$. Its asymptote lies
in $\mathcal U_1$ with action close to $A$, hence belongs to
$\gamma_{1,\nu}$ by isolation. This contradicts our choice of
trajectory. Starting at $x_+\in\gamma_{1,\nu}$ uses the second
inclusion of \eqref{eq:zero-capture} in reverse order.
\end{proof}

\paragraph{Composition.}
To compare a direct continuation with a composition we must
allow the time spent at the intermediate Hamiltonian to be
arbitrarily long.

For $i=0,1,2$, let $G_{i,\nu}$ be equipped with collections
$\gamma_{i,\nu}$ and endpoint data as in
Lemma~\ref{thm:directed-confinement}.
Suppose that
\[
    G_{0,\nu}\leq G_{1,\nu}\leq G_{2,\nu}
\]
and that the hypotheses of that lemma hold for all three
pairs, with a common primitive, action center and comparison
neighborhood.
\begin{lemma}[Composition on the local summands]
\label{lem:selected-summands}

The concatenation of the two linear continuations has an
$\epsilon$-barrier independent of the length of the intervening
autonomous cylinder. In sufficiently short windows the composite
on the corresponding local summands is chain homotopic to the
direct continuation.
\end{lemma}

\begin{proof}
For bounded lengths we apply Lemma~\ref{thm:directed-confinement}
to the outer pair. To check the transition hypothesis, suppose
$u_\nu$ converges uniformly to $x(t)$ on the transition interval.
On each step the spatial Lipschitz bound and $\int\beta'=1$
allow us to replace $u_\nu$ by $x$ in the transition integral
with an error tending to zero. At the fixed loop the two differences
telescope, giving in the limit
\[
    \int_0^1 (G_2-G_0)(t,x(t))\,dt .
\]
The same calculation applies to the convex homotopy between the
direct and concatenated continuations. If the integral vanishes,
the two outer Hamiltonians agree along $x$ by monotonicity.

It remains to exclude counterexamples with cylinder lengths
$R_\nu\to\infty$ and topological energies tending to zero.
Suppose $x_-\in\gamma_{0,\nu}$. The proof of
Lemma~\ref{thm:directed-confinement} through the first transition
shows that, after passage to a subsequence, the first unit of the
middle cylinder converges uniformly to a loop in $\mathcal Z_1$.

At the entrance to the middle cylinder the centered action
tends to zero by the partial action identity. Autonomous confinement now
applies to the entire middle cylinder, whatever its length.
In particular the loops arriving at the second transition
approach $\mathcal Z_1$. Their limit along a subsequence may
differ from the loop at the first transition. We can repeat
the transition argument with this new limit to conclude that
the positive asymptote belongs to $\gamma_{2,\nu}$ and the
trajectory stays confined. Starting at a positive asymptote
in $\gamma_{2,\nu}$ reverses the argument.

Choose the window shorter than the common barrier for these
continuations, the homotopy and the autonomous data at the three
ends. By additivity and nonnegativity of the energy, every level
of a contributing broken trajectory has energy below the barrier.
Starting from an orbit in the local family at one end, each
successive breaking orbit belongs to the corresponding local
family. The usual boundary identity for the family
stretching the middle cylinder now restricts to these summands.
Together with the bounded homotopy above this gives the asserted
chain homotopy, as in \cite[Proposition~3.25]{Indicator}.
\end{proof}

\paragraph{The Hamiltonians near the exposed cores.}
We now verify the confinement criterion for the profiles
of Proposition~\ref{lem:front-isolation}. Fix a nonzero
winding $m$ supported on the face $F$. Recall from
Section~\ref{subsec:indicator-realization} that
\[
    h=\sum_{i\in I(F)}m_i z_i
\]
generates the normal torus rotation of winding $m$,
and that $s_\rho(m)$ is its maximum on $P_\rho$ in
the face neighborhood. Consider the Hamiltonian
\[
    G=B-h+s_\rho(m).
\]
Subtracting $h$ amounts to passing to the frame rotating
with winding $m$. The constant $s_\rho(m)$ normalizes
the minimum to zero, as we now check.

\begin{lemma}[Radial profiles in a face chart]\label{lem:radial-face}
Near the inner front $B$ is convex in the active moments. Near the
exposed core of $m$ we have $G\geq0$, with equality precisely on that
core. The profiles can be ordered by increasing the target slopes in
the finite diagram. For these fixed slopes the profiles and their
first spatial derivatives on smooth pieces are bounded independently
of $\rho$, as are their monotone smoothings on the inner bands.
\end{lemma}

\begin{proof}
Let $p$ denote the active moment coordinates, extending $m$ by zero
in any additional directions. The Liouville field $Z$ satisfies
$dz_i(Z)=z_i-\kappa_i$. Thus $p=\kappa+r(y-\kappa)$, where $y$ is the
moment projection of the point on the front. Only this projection
of the flow is used. The flow on the reduced directions can be
nontrivial. The equation
\[
                   M_\rho\big(\kappa+(p-\kappa)/r\big)=2\rho
\]
determines $r$ on the band. Along the outgoing ray the radial
derivative of $M_\rho$ at the front is bounded below by a positive
constant since its active partial derivatives are nonnegative and sum
to one. Implicit differentiation gives
\[
            dr=\frac{dM_\rho(y)}{dM_\rho(y)(y-\kappa)} .
\]
This bounds $dr$ independently of $\rho$. To see that $r$ is locally
convex in $p$, observe that its epigraph on the band is given by the
convex perspective inequality
\[
           R\big(M_\rho(\kappa+(p-\kappa)/R)-2\rho\big)\leq0,
                  \qquad R>0 .
\]
For $\rho=0$ the radial coordinate is the maximum of the active
affine functions $1+z_i/(-\kappa_i)$.

On the inside $G=s_\rho(m)-h$. On the exterior linear branch the
formula for $p$ gives
\[
 G=(A-T_\rho(m))(r-1)+r\big(s_\rho(m)-h(y)\big).
\]
Both terms are nonnegative and the first is positive for $r>1$.
This proves the assertion about the zero set. For the smoothing we
can use a smooth convex approximation to the positive part whose
derivative lies between zero and one. These bounds involve no second
derivatives of the rounding.

Finally the positive part of $r-1$ is comparable on the exterior band
to distance from the domain. The upper bound follows from the
Lipschitz estimate and the lower bound by following the bounded
Liouville field back to the front. The comparison persists on the
plateau if distance is truncated at a fixed collar width. For nested
domains the distance to the larger is at most the distance to the
smaller. Increasing the target slope thus orders the profiles globally,
with the common exterior datum. Choose the slopes successively so as
to avoid the stabilized period spectra and retain a strict margin in
the lower bounds on the slopes.

For two roundings of one domain we can use the same slope. Following
a Liouville trajectory backwards one reaches the smaller domain later,
so its radial coordinate is larger. We may take the same plateau and
cutoff to the exterior datum. The positive radial derivative and
$|M_\rho-M_0|\leq\rho$ now imply uniform convergence of the radial
coordinates on the collar and hence of the bounded-slope profiles.
\end{proof}

Suppose the support of $m$ is shared. Write $s$ for the common
supporting value in Lemma~\ref{lem:rounded-support}. The flow
$\Phi_h^t$ of $h=\sum m_i z_i$ is defined on a neighborhood of the
whole source core, including the part removed by the cut. We explain
why both profiles may be taken invariant under this flow there.
Near the retained core the inherited moments and any additional
active target moments Poisson commute in the common normal moment
charts. Both radial coordinates are functions of these moments.
Choose invariant open sets $V^-\Subset V^+$ about the retained core
in their union.

Every point of the source exposed core in the target domain maximizes
$h$ there and hence belongs to the retained core. It follows that the
part of the compact source core outside $V^-$ has positive distance
from the target domain. Choose the exterior radial band of the target
narrower than this distance, leaving a small buffer. Near this part
of the source core the target profile is constant. These choices
work for all sufficiently small simultaneous roundings by compactness.
We may raise the plateau by increasing the target slope as in
Lemma~\ref{lem:radial-face} and take the exterior data beyond the
comparison neighborhood. This gives the required invariance for both
profiles and their radial smoothings.

For the local comparison abbreviate
$B_0=B^P_\rho$ and $B_1=B^Q_\rho$, so that the indices $0,1$
refer to the two ends. On this neighborhood put
\[
 G_i=B_i-h+s,\qquad Z_i=G_i^{-1}(0).
\]
By Lemma~\ref{lem:radial-face}, $G_1\geq G_0\geq0$ and $Z_1\subset Z_0$
are the two exposed cores. In the source primitive $\theta$ we have
$\theta(X_h)=-h+\langle m,\kappa\rangle$. For
$x(t)=\Phi_h^t(y(t))$, invariance of $\theta$ gives
\[
 \mathcal A^\theta_{B_i}(x)
  =\mathcal A^\theta_{G_i}(y)+s-\langle m,\kappa\rangle .
\]
Thus the same action center serves at both ends, even if the two
domains have different collar primitives. We first use this equality
to isolate the two contributions. We will identify the Floer
equations in the rotating frame in
Section~\ref{subsec:inner-continuation}.

\paragraph{Approximate periodic orbits in a normal moment chart.}
\label{subsec:marked-convex}
We must check the two endpoint conditions of the confinement
criterion as the profiles are smoothed. The slopes just estimated
stay bounded, but the second derivatives can diverge. We use
convexity to identify the limits of loops of small defect and
to keep such loops away from the boundary of the isolating
neighborhood.

Let $\Phi$ be a free Hamiltonian action of $T^r=\R^r/\Z^r$ on the
neighborhood $W$ of Lemma~\ref{thm:directed-confinement}, with moment map
$\mu$. Work in a precompact invariant open set with
a slightly larger exact invariant neighborhood. Averaging a primitive
of $\omega$ gives an invariant primitive $\theta$. By Cartan's formula
\[
                   \theta(X_{\mu_i})=-\mu_i+\kappa_i
\]
for constants $\kappa_i$. If the projection of a loop to $W/T^r$ lies
in a small contractible coordinate neighborhood, contract the projection
there and take the winding of the resulting loop in the fiber.
The result is independent of the
trivialization. We call the choice of this winding $m\in\Z^r$ a
\emph{marking}. A loop in the marked class can be contractible in $M$.

Let $H_\nu=\phi_\nu\circ\mu$, where the $\phi_\nu$ are smooth convex
functions with uniformly bounded gradients converging locally uniformly
to a finite convex function $\phi$. Fix $m$ and $c$ such that
\[
       g(p):=\phi(p)-\langle m,p\rangle+c\geq0,
\]
and let
\[
A_m=c-\langle\kappa,m\rangle .
\]
Thus $g$ is the Hamiltonian in the frame rotating with velocity $m$,
up to a constant. Indeed, the change of coordinates that follows
the torus motion $t\mapsto\Phi^{tm}$ subtracts
$\langle m,\mu\rangle$ from the Hamiltonian. We give the
corresponding change of Floer equations in
Lemma~\ref{lem:rotating-frame}. We shall need to allow a limiting orbit to run with
variable velocity. By a \emph{generalized minimum loop} of winding $m$
we mean a loop
\[
 x(t)=\Phi^{\int_0^t v(\tau)\,d\tau}(y),\qquad
 \mu(y)=p,\quad g(p)=0,\quad
 v(t)\in\partial\phi(p)\ \text{a.e.},\quad \int_0^1 v(t)\,dt=m .
\]
Here $\partial\phi(p)$ is the convex subdifferential at $p$.
We keep the loops in a compact part of the chosen chart.

\begin{lemma}[Marked convex endpoint criterion]\label{lem:marked-convex}
For loops $x_\nu$ of winding $m$ in the above chart with defect
tending to zero there is a subsequence for which
\[
        \mu(x_\nu)\longrightarrow p\ \text{uniformly},\qquad
        \mathcal A^\theta_{H_\nu}(x_\nu)\longrightarrow A_m-g(p).
\]
If the limiting action is $A_m$, a further subsequence converges
uniformly to a generalized minimum loop.
\end{lemma}

\begin{proof}
Set $e_\nu=\dot x_\nu-X_{H_\nu}(x_\nu)$ and
$v_\nu(t)=\nabla\phi_\nu(\mu(x_\nu(t)))$. Poisson commutativity gives
$\frac{d}{dt}\mu(x_\nu)=d\mu(e_\nu)$. By compactness, after passage
to a subsequence $\mu(x_\nu)$ converges uniformly to a constant $p$.
The derivative of
\[
         t\longmapsto\Phi^{-\int_0^t v_\nu(\tau)\,d\tau}(x_\nu(t))
\]
has norm bounded by $C|e_\nu|$, since the first derivatives of the
action are uniformly bounded on the compact set in question. The
length of this path tends to zero. In a trivialization over the
quotient chart, lifting the torus coordinate gives
$\int_0^1v_\nu(t)\,dt\to m$. Consequently
\[
 \mathcal A^\theta_{H_\nu}(x_\nu)
 =\int_0^1\bigl[\langle\mu(x_\nu)-\kappa,v_\nu\rangle
                   -\phi_\nu(\mu(x_\nu))\bigr]\,dt+o(1)
 \longrightarrow A_m-g(p).
\]

After passage to a subsequence the initial points converge and the
bounded velocities converge weakly in $L^2$ to $v$. Their integrals
over $[0,t]$ converge uniformly in $t$. The supporting inequalities
for $\phi_\nu$, integrated against nonnegative functions of $t$, give
$v(t)\in\partial\phi(p)$ almost everywhere. In particular
$m\in\partial\phi(p)$. If the limiting action is $A_m$, then $g(p)=0$
and the limiting loop is as asserted.
\end{proof}

The conclusions remain valid under perturbations for which
both the Hamiltonian and its vector field change by $o(1)$
in the $C^0$ norm, since such perturbations change the
action and the defect by $o(1)$.

\begin{proof}[Proof of Proposition~\ref{lem:front-isolation}]
We verify the hypotheses of Lemma~\ref{thm:directed-confinement}
for the profiles $B_i$ themselves. We use $G_i$ to locate the
minima. Thus $Z_i$ lies in $M$ and $\mathcal Z_i$ in loop space.

First we specify the marking. Near a single orbit we compute its
winding in a contractible chart of the quotient by the normal torus,
as in Lemma~\ref{lem:marked-convex}. In a chart with additional
normals the old vector $m$ acquires zero entries in the new directions.
Indeed, the velocities for the inner radial profiles are nonnegative
in each active direction. A limiting velocity whose integral in a new
direction is zero therefore vanishes in that direction almost
everywhere. Joint freeness and saturation identify the winding in
the larger chart. This argument uses only the local quotient, even
if a normal circle contracts elsewhere in the face core.

For each smoothing and regular perturbation, take
$\gamma_{i,\nu}$ to consist of the inner periodic orbits
of winding $m$ at the $i$th end.

For $\mathcal Z_i$ take the marked loops on single normal torus orbits
over the exposed set with velocities in the limiting inner
subdifferential and mean $m$. These are the generalized minimum loops
of Lemma~\ref{lem:marked-convex}. Their velocities have the common
bound of Lemma~\ref{lem:radial-face}. They form a compact set, and the
sets for different labels are disjoint. At each end take
disjoint $C^0$ tubes $\mathcal U_i$ around these families,
with closures in the comparison region. A bound on velocity and joint freeness exclude
unbounded windings from these tubes.

To check \textup{(i)} and \textup{(ii)}, cover the exposed core
by finitely many normal moment charts. Use convex patches of
moment values centered at points of the exposed core, so the
limiting residual $g$ of Lemma~\ref{lem:marked-convex} has
minimum zero on each patch. A loop of small defect based in a
smaller chart stays in the enlarged chart. Indeed, up to first
exit, undoing the torus translation gives a path of length at
most $C$ times the defect. This also works at the boundary
of the face, using the larger torus there.

For the actual inner orbits the subgradient argument in
Lemma~\ref{lem:marked-convex} gives $m\in\partial\phi(p)$ at
the limiting moment value $p$. Thus $p$ minimizes $g$ on the
patch and $g(p)=0$. The action formula now gives convergence
to $A_m$, proving \textup{(i)}. For approximate orbits with
centered actions tending to zero, the same lemma puts every
limit in $\mathcal Z_i$, proving \textup{(ii)}. The argument
applies along every subsequence, including when the smoothing
and rounding errors tend to zero together. The outer bend
stays a fixed radial distance away. For each smoothing choose
regular perturbations preserving the isolation of the inner
families, with Hamiltonian and vector-field errors tending to zero.

For the transition take the linear interpolation of the globally
ordered smooth profiles $B_{i,k}$ with cutoff $\beta$. The bounds
needed in Lemma~\ref{lem:bridge} are
\[
 \|X_{H_s}\|_\infty\leq\max_i\|X_{B_{i,k}}\|_\infty,\qquad
 \|\partial_s H_s\|_\infty
 \leq\|\beta'\|_\infty\,\|B_{1,k}-B_{0,k}\|_\infty
\]
up to the vanishing errors of the regular perturbations.
Lemma~\ref{lem:radial-face} bounds the right sides independently of
the rounding. We choose almost complex structures in a fixed small
neighborhood of a background structure.

It remains to verify \eqref{eq:zero-capture}. Suppose that the
limiting loop belongs to $\mathcal Z_0$ and that $B_0=B_1$ along it.
Both values are zero. Thus the loop lies in the target domain.
If it were in the strict interior, the limiting target vector field
would vanish there, which is impossible for a loop in $\mathcal P_1$
of winding $m\ne0$. At a common boundary point the target approximate
orbits have the same winding in the joint normal chart. Their limiting
mean velocity is $m$. The supporting inequality at that end puts the
loop on the target exposed core, with velocity in the target
subdifferential. Thus it belongs to $\mathcal Z_1$. Starting with
$\mathcal Z_1$ and using the approximate source orbits gives the
other inclusion. An outer orbit is excluded since its limiting
profile value is positive. For a separated source core the equality
$B_0=B_1$ is already impossible on that core. Indeed, the source
profile vanishes there and the target profile is strictly positive.
The negative-end and transition arguments alone then rule out a
low-energy trajectory from this sector. For the differential use
the constant continuation, so the two-sided conclusion of
Lemma~\ref{thm:directed-confinement} applies at the same end data.

For a structural comparison with $\rho,\rho'\downarrow0$ the two
limiting supports coincide at the corner. Failure of a uniform
positive bound for all sufficiently small roundings would give a
sequence with both parameters and the energy tending to zero,
contradicting the same argument. For a triangle of ordered profiles
the same verification applies to all three pairs.
Lemma~\ref{lem:selected-summands} therefore gives uniform confinement
for the homotopies comparing the composite with the direct
continuation.

Finally fix a positive $\rho$ in the geometric range of
Lemma~\ref{lem:rounded-support} for $P$ and its caps. The offsets
there are $O(\rho)$ uniformly in the normalized winding. Thus we
can fix $\rho$ once for all face isotopies and for separation from
the nonincident caps. Choose any finite list from the actual
spectrum, choose the target lists to include its surviving
windings, and choose the slopes afresh. Now keep $M_\rho$ fixed
and let only the smoothing and perturbation errors go to zero.
At the front the limiting velocities are nonnegative multiples of
$dM_\rho$ at the limiting moment value. Their nonzero mean $m$
places the orbit on the exposed core of $m$. At a shared support
the common action center is $s_\rho(m)-\langle m,\kappa\rangle$
in the source primitive. The preceding verification of
\eqref{eq:zero-capture} therefore applies, and at a separated
support positivity of the target again excludes the trajectory.
The width can depend on $\rho$ and the list.
\end{proof}

\subsection{From finite slope to the indicator}\label{subsec:corner-windows}

The chosen nonzero windings now give summands at finite slope. To obtain
classes on $K_P$ we map these summands directly to the indicator.
For winding zero we use the ordinary cohomology of one smooth
enlargement. We will decide when the resulting classes are
independent by restricting them to the vertices in
Section~\ref{subsec:inner-continuation}.

\begin{lemma}[Classes in the indicator window]\label{lem:corner-cutoff}
For the prescribed diagram and sufficiently short windows there
are maps
\[
 \beta_P:
 \bigl(H^q(K_P;\kk)\otimes_{\kk}\Lambda_I\bigr)
 \oplus\!\!\bigoplus_{m\in S_a(P)\setminus\{0\}} L_{m,I}^q(B^P)
 \longrightarrow \SH^q_{M,I}(K_P).
\]
They intertwine restriction with ordinary restriction on the
constant term and finite-slope continuation on the nonzero
sectors. They commute with maps of windows.
\end{lemma}

\begin{proof}
For $m\ne0$ use the composite
\[
 L_{m,I}^q(B^P)\lhook\joinrel\longrightarrow HF_I^q(B^P)
        \longrightarrow \SH^q_{M,I}(K_P).
\]
The first map is the inclusion of the summand in
Proposition~\ref{lem:front-isolation}. The second is induced by
$B^P\le H_{K_P}$, where $H_{K_P}$ is the indicator. We use
functoriality for ordered Hamiltonians and the description of finite windows in
Section~\ref{subsec:ordinary-windows}
\cite[\S2.1, Lemma~2.3]{Indicator}. For $Q\subset P$
both routes around
\[
 \begin{array}{ccc}
 HF_I^q(B^P)&\longrightarrow&HF_I^q(B^Q)\\
 \downarrow&&\downarrow\\
 \SH^q_{M,I}(K_P)&\longrightarrow&\SH^q_{M,I}(K_Q)
 \end{array}
\]
are induced by $B^P\le H_{K_Q}$. The assertion follows from
the description of the top arrow in
Proposition~\ref{lem:front-isolation}.

For the constant term choose a small smooth outward rounding
$D_P$ of $K_P$ as in Lemma~\ref{lem:rounded-support}. It
retracts onto $K_P$ by the negative Liouville flow, stopped
at first entry. The entry time is locally the maximum of zero
and the signed hitting times of the incident facets, hence
continuous by transversality. The flow stays in $D_P$ by
outward transversality at its boundary.

Use inverse restriction in ordinary cohomology, the critical
summand for the smooth domain \cite[Theorem~2]{Indicator},
and then Floer restriction to form the composite
\[
 H^q(K_P)\otimes\Lambda_I
 \xrightarrow{\ \sim\ }H^q(D_P)\otimes\Lambda_I
 \longrightarrow\SH^q_{M,I}(D_P)
 \longrightarrow\SH^q_{M,I}(K_P).
\]
Here and below the critical summand is the contribution of the
constant orbits. For the finitely many inclusions we may choose
the enlargements successively from larger domains to smaller ones,
so that $D_Q\subset\operatorname{int}D_P$ for $Q\subsetneq P$.
Restriction between their critical summands is ordinary restriction
tensored with the identity \cite[Lemma~5.10]{Indicator}.
Functoriality gives the asserted compatibility on $K_Q$.
Comparing two choices with a common smaller rounding gives the
same map in a common short window.

All comparisons respect the coefficient windows. Take the
minimum of the finitely many width bounds.
\end{proof}

\subsection{Computation of the summands and their restriction maps}
\label{subsec:inner-continuation}\label{subsec:directed-morse}

It remains to compute the nonzero sectors in the source of
$\beta_P$ and the finite-slope maps between them. By Proposition~\ref{prop:truncated-unweighted}
and \eqref{eq:local-window-limit} we can first work with unweighted
local Floer cohomology and then restore the Novikov weights.

The idea is easiest to see with one moment $p$ and the profile
$B(p)=A\max\{p,0\}$. On a smooth convex approximation the orbits
of winding $0<m<A$ occur where the derivative is $m$. In the
frame rotating with velocity $m$ these orbits are constant and
minimize the smoothed profile minus $mp$. Indeed, after subtraction
the limiting function has slope $-m$ on the inside and $A-m$ on
the outside. Once we have removed the winding,
we can scale down this function without moving its minima. Scaling
down $B$ itself would eventually remove the orbits we want to study.

\paragraph{Removing the winding.}
Return to the common neighborhood of Section~\ref{subsec:front-isolation}.
Write $\varphi_t=\Phi_h^t$ for the flow of $h=\sum_i m_i z_i$.
Since $m$ is integral, $\varphi_1=\mathrm{id}$. We work throughout
with smooth Floer data on this neighborhood. In the following
lemma $\sigma$ is the continuation variable and $s$ is the common
supporting value.

\begin{lemma}[Change of rotating frame]\label{lem:rotating-frame}
The substitution $u(\sigma,t)=\varphi_t(v(\sigma,t))$ identifies
the confined Floer equations for $(H_{\sigma,t},J_{\sigma,t})$
with those for
\[
  K_{\sigma,t}=H_{\sigma,t}\circ\varphi_t-h+s,\qquad
  J'_{\sigma,t}=\varphi_t^*J_{\sigma,t}.
\]
The winding $m$ becomes zero. The change of frame has Maslov
index zero and introduces no sign local system. It identifies
the unweighted local complexes and continuation maps.
If $H_{\sigma,t}$ is invariant under the action, then
$K_{\sigma,t}=H_{\sigma,t}-h+s$.
\end{lemma}

\begin{proof}
Periodicity makes the substitution invertible on loops. On the
normal torus it subtracts the winding of $t\mapsto\varphi_t$ in
passing from $u$ to $v$. Since $\varphi_t$ is symplectic and
preserves $h$,
\[
 \partial_\sigma u=d\varphi_t\,\partial_\sigma v,\qquad
 \partial_tu-X_{H_{\sigma,t}}(u)
     =d\varphi_t\bigl(\partial_tv-X_{K_{\sigma,t}}(v)\bigr).
\]
This proves the assertion for the equations. Moreover,
$\partial_\sigma K_{\sigma,t}=(\partial_\sigma H_{\sigma,t})
\circ\varphi_t$, so the substitution preserves monotonicity
and both energies. The action calculation in
Section~\ref{subsec:front-isolation} also applies to the perturbed
data, since $K$ uses the pullback of $H$. Thus
\[
 \mathcal A^\theta_{H_{\sigma,\cdot}}(\varphi_\cdot y)
 =\mathcal A^\theta_{K_{\sigma,\cdot}}(y)+s-\langle m,\kappa\rangle .
\]
We transport the isolating neighborhoods in loop space by the
same substitution. In particular we transport the regular
perturbations by the displayed formula even when the perturbations
break the symmetry.

Since $K_{F(m)}$ is connected (Section~\ref{subsec:boundary-ordinary}),
we may work on a connected invariant neighborhood of it. The
Maslov index is independent of the compatible almost complex
structure. To compute it, choose one invariant under the torus
and standard in action--angle coordinates near one vertex fiber,
by averaging a metric and using polar decomposition. Let $\Omega$
be a unit complex volume form representing the ambient grading.
The ratio
$\varphi_t^*\Omega/\Omega$ has a continuous argument starting at
zero. Since $\varphi_1=\mathrm{id}$, its final value is a
constant multiple of $2\pi$. On the vertex fiber the action is
translation in action--angle coordinates, so this multiple is
zero by the Maslov-zero assumption on regular fibers. Thus the
argument ends at zero everywhere. Evaluating it at $y(t)$ shows
that $d\varphi_t$ preserves the grading along any loop $y$,
including a perturbed orbit.

As in Section~\ref{subsec:ordinary-windows}, the orientation
line is that of a capping operator in a grading-compatible frame.
Choose such a unitary frame along a nondegenerate orbit $y$ of
$K$ and transport it by
$d\varphi_t$ to $x(t)=\varphi_t(y(t))$. The transported frame is
unitary since $J'=\varphi_t^*J$. By $\Phi_H^t=\varphi_t\circ\Phi_K^t$,
the linearized flows have identical matrices in these frames.
The asymptotic operators therefore agree, and using the same
capping operator for $x$ and $y$ identifies their orientation
lines. Changing the first frame changes both by the same
unitary loop of determinant winding zero. This loop extends over the cap,
uniquely up to homotopy since $\pi_2(U(n))=0$. Using the same
extension on both sides gives identical transition maps on the
two lines. Thus the identifications agree on overlaps in families.

The linearized cylinder operators are conjugate by $d\varphi_t$.
This complex bundle isomorphism extends by the identity in the
cap coordinates. It preserves the canonical orientation of the
capped operator, obtained by deformation to a complex-linear
operator. Gluing therefore identifies the signed counts for the
differential, continuation maps and parametrized homotopies.
At a shared cut the same action is used on both sides, so the
identification restricts to the retained face. On a regular cap
it is the translation identification of Section~\ref{sec:regular}
and \cite[proof of Theorem~5, Step~2]{Indicator}.
\end{proof}

\paragraph{The contribution of the minima.}
The rotating Hamiltonians $G_i=B_i-h+s$ have nested minimum
sets $Z_1\subset Z_0$. The $G_i$ need not be smooth and the
$Z_i$ need not have interior. We will approximate the $G_i$ by
smooth Hamiltonians attaining their minima on small neighborhoods
of the $Z_i$. We first compute the map for such a pair. We
identify a point with the constant loop based there.

\begin{lemma}[Restriction between minimum domains]\label{prop:minimum}
Let $0\leq F_0\leq F_1$ be smooth autonomous Hamiltonians on an
exact open set $W$. Suppose that for $i=0,1$ the zero set
$N_i=F_i^{-1}(0)$ is a compact domain with smooth boundary in $W$
and has a neighborhood containing no other critical points of
$F_i$. Then the constant orbits in $N_i$ are isolated as a family
and there are natural identifications
\[
                  HF^*_{\rm uw}(N_i;F_i)\simeq H^*(N_i;\Q).
\]
Under these identifications the unweighted local map of the
monotone linear continuation from $F_0$ to $F_1$ is restriction
by $N_1\hookrightarrow N_0$.
\end{lemma}

\begin{proof}
For $0<\lambda<1$ consider the monotone continuations
\[
 \begin{array}{ccc}
 F_0 &\longrightarrow& F_1\\
 \uparrow && \uparrow\\
 \lambda F_0 &\longrightarrow& \lambda F_1 .
 \end{array}
\]
We will show that this square induces a commutative square on
unweighted local cohomology with vertical isomorphisms. For
small $\lambda$ we can compute the bottom map by Morse theory.
We give the Floer--Morse comparison for this map within the proof.

\emph{Isolation under scaling.}
Both $X_{F_i}$ and its first derivative vanish on $N_i$,
including the boundary, since $F_i$ vanishes on its interior.
Thus for $0<\tau\leq1$ the only one-periodic orbits of $\tau F_i$
meeting a sufficiently small neighborhood of $N_i$ are the
constants in $N_i$. Indeed, in small coordinate balls about
points of $N_i$ the vector fields have Lipschitz constant less
than one. Orbits starting sufficiently close to the centers
stay in the balls for one unit of time, uniformly in $\tau$.
For a periodic solution in such a ball, subtract the mean of
its velocity, which is zero, to obtain
\[
 \|\dot x\|_\infty
 \leq \operatorname{Lip}(\tau X_{F_i})\operatorname{diam}(x)
 \leq \operatorname{Lip}(\tau X_{F_i})\|\dot x\|_\infty .
\]
Compactness and the hypothesis on the critical points give the
assertion. On each closed interval $[\lambda,1]$ we therefore
have the isolated transport isomorphisms of
Section~\ref{sec:inputs}, component by component.

\emph{Confinement for the square.}
The horizontal maps may change the topology of the minimum set.
To prove commutativity, consider the two ordered triples
\[
 \lambda F_0\leq F_0\leq F_1,\qquad
 \lambda F_0\leq\lambda F_1\leq F_1 .
\]
We will compare each composite with the same diagonal map
$\lambda F_0\to F_1$. Fix $\lambda>0$ and choose open sets
$N_0\subset V\Subset U\Subset W$. Extend the data from $U$
using a common cutoff with values in $[0,1]$ to interpolate to
the same exterior datum. This preserves the order. Add small
ordered constants on $U$ to leave room for regular perturbations.
Use the same perturbed data at each shared vertex and the same
diagonal continuation in both triangles. Perturb the interpolations
and homotopies where the shifts are strictly increasing, preserving
monotonicity. Let the shifts and perturbations tend smoothly to zero
and keep the almost complex structures in a compact smooth family.

We check the hypotheses of Lemma~\ref{thm:directed-confinement}.
At an end $\tau F_i$ take $\mathcal Z$ to be the constant loops
in $N_i$, with action center zero. For each regular perturbation
we take as our local family all periodic orbits in a fixed isolating
neighborhood of these constant loops. In a closed isolating
neighborhood, loops of vanishing defect have a subsequence
converging uniformly to an orbit of the limiting Hamiltonian.
Indeed the velocities are bounded in $L^2$, and one can pass to
the limit in the integral form of the orbit equation. This also
works for varying $\tau\in[\lambda,1]$ after taking a subsequence.
The limit lies in $\mathcal Z$ by isolation. In particular
the perturbed orbits have actions tending to zero,
so both endpoint conditions of Lemma~\ref{thm:directed-confinement}
hold. Take the isolating tubes with evaluations in $V$. Smooth
convergence on $\overline U$ gives the bounds on translated
intervals required for autonomous confinement, with $\lambda$
fixed.

Finally, for every ordered pair $H_-\leq H_+$ in either
triple, nonnegativity gives
\[
       H_-^{-1}(0)\cap\{H_-=H_+\}=H_+^{-1}(0)
                      \subset H_-^{-1}(0).
\]
Since the limiting loops in the local family are constant, this
proves both inclusions in \eqref{eq:zero-capture}, including for the
diagonal. The small smooth perturbations of the interpolations
do not affect this test, since their contribution to the
transition integral tends to zero on each fixed transition
interval. We need no isolation along the horizontal interpolation.

Lemma~\ref{thm:directed-confinement} and
Lemma~\ref{lem:selected-summands} now give a common barrier
for the two triangles with comparison neighborhood $V$, including
their composition homotopies. We explain why the resulting
identities hold for the unweighted counts. Every solution in
$\overline U$ with both ends in the local family has topological
energy equal to the difference of its endpoint actions. For small perturbations
this is below the barrier, even for the parametrized equations.
Thus every such solution stays in $V$. The same is true under
breaking, since the barrier places the next asymptote in the local
family at each level. The compactified boundary identities therefore restrict
to the unweighted counts in $U$. Both composites agree with
the diagonal map. Applying this argument also to subdivisions
of the vertical edges identifies the vertical maps with the
composites of short transports. This proves the claimed
commutativity. We need no uniform barrier as $\lambda\to0$.

\emph{The small pair.}
Choose $c>0$ so small that the local sublevels
$D_i=\{F_i\leq c\}$ are compactly contained in the respective
isolating neighborhoods. Take them in a common relatively compact
neighborhood of $N_0$, so $D_1\subset D_0$. The inclusions
$N_i\hookrightarrow D_i$ are homotopy equivalences. Indeed,
positive levels up to $c$ are regular, so any smaller positive
sublevel is a deformation retract of $D_i$ by gradient flow.
Take one so small that it lies in a collar thickening of $N_i$
inside $D_i$. Flowing into this thickening and retracting the
collar gives the required retraction.

Choose $\lambda$ sufficiently small. Take ordered Morse
perturbations $f_0\leq f_1$ of $\lambda F_0,\lambda F_1$ and
a monotone interpolation $f_\sigma$ constant at either end.
Make the perturbations small enough that the sublevels
$D'_i=\{f_i\leq\lambda c\}$ still contain $N_i$ and differ
from $D_i$ only by a displacement of the regular boundary.
The local generators are precisely the critical points in
these sublevels. Indeed the vector fields are small, and off
the interiors of the sublevels the original gradients are
bounded away from zero in the respective isolating regions.

\smallskip
\noindent\emph{Floer--Morse comparison for the bottom arrow.}
We claim that for sufficiently small data the local complexes
are the Morse cochain complexes of $D'_i$ and the bottom arrow
counts positive gradient continuation lines.

Use a fixed compatible almost complex
structure $J_0$ and the metric $\omega(\cdot,J_0\cdot)$.
Take $f_\sigma$ independent of $t$, tending smoothly to zero
with $\lambda$, and regular for Morse continuation. We can first
separate the two functions by arbitrarily small constant shifts
and perturb the interpolation in a region of strict increase.
The equation is
\[
        \partial_\sigma u+J_0(u)\partial_tu=\nabla f_\sigma(u).
\]
Every confined solution with the chosen ends is independent of
$t$ for sufficiently small data. Indeed, the energies tend to
zero by the endpoint formula, so $\|du\|_\infty\to0$ by interior
Floer compactness. Otherwise, translating to a point of large
derivative would give a nonconstant limit or a bubble of
positive energy in a fixed compact subset of $W$.

For clarity, put $\xi=\partial_tu$ and use the Levi-Civita
connection. Differentiating in $t$ gives
\[
 \|\nabla_\sigma\xi+J_0\nabla_t\xi\|_2
 \leq C\bigl(\|du\|_\infty+\|\nabla^2 f_\sigma\|_\infty\bigr)
                                                     \|\xi\|_2 .
\]
On each small loop the coordinate derivative has mean zero.
The circle Poincar\'e inequality, absorbing the connection term
of order $\|du\|_\infty|\xi|$, gives
$\|\xi\|_2\leq C\|\nabla_t\xi\|_2$. Expanding the square on the
left and integrating the cross term by parts in both variables
gives
\[
 \left|\|\nabla_\sigma\xi+J_0\nabla_t\xi\|_2^2
                 -\|\nabla\xi\|_2^2\right|
 \leq C\left(\|du\|_\infty\|\xi\|_2\|\nabla\xi\|_2
                   +\|du\|_\infty^2\|\xi\|_2^2\right).
\]
The two errors come from differentiating $J_0$ and commuting the
covariant derivatives. There is no end term since the asymptotes
are nondegenerate constants. These inequalities force $\xi=0$.

At a gradient line the linearization on the constant Fourier
mode is the Morse operator. In a unitary frame parallel along
the line for a Hermitian connection, the other modes give a
small zeroth-order perturbation of
$\partial_\sigma+J_{\rm std}\partial_t$. This operator is invertible
on the nonconstant modes by the gap $2\pi$. Thus Morse regularity
suffices and the orientation lines identify with the Morse lines
by deforming this invertible part to the unperturbed operator.
This applies also to the differential.

\smallskip
\noindent\emph{Identification of the map.}
Along $\dot x=\nabla f_\sigma(x)$ we have
\[
 \frac{d}{d\sigma}f_\sigma(x(\sigma))
       =\partial_\sigma f_\sigma(x(\sigma))
                      +|\nabla f_\sigma(x(\sigma))|^2\geq0 .
\]
Consequently backward flow across the interpolation takes
$D'_1$ into $D'_0$. Stopping at intermediate times gives a
homotopy in $D'_0$ to the inclusion, since $f_0\leq f_\sigma$.
In particular the gradient lines counted by the sublevel
complexes stay in the local region. With the cochain convention
of \cite[Lemma~5.10]{Indicator}, the Morse map computes pullback
by this backward flow.
Indeed, intersecting the transported descending cells of the
target with the ascending cells of the source counts precisely
the continuation lines. It therefore induces restriction. The
inclusions of the $N_i$ into $D'_i$ intertwine the two
restrictions. Applying the same calculation to two small
scales of a single $F_i$ gives the identity on $H^*(N_i)$,
so the identifications are independent of the small scale.
Commutativity of the square now identifies the top arrow
with restriction as well.
\end{proof}

\paragraph{Application to a shared face.}
Fix a shared support of $m\ne0$. At a common rounding parameter
$\rho\ge0$ write $B_0=B^P_\rho$, $B_1=B^Q_\rho$, and let
$\iota:Z_1\hookrightarrow Z_0$ be the inclusion of the exposed
cores. Write $s$ for their common supporting value.

\begin{lemma}[Restriction on a shared exposed face]\label{lem:front-pullback}
For a smooth rounding and for the limiting corner we have
\[
 L_{m,I}^*(B_i)\simeq
       H^*(Z_i;\kk)\otimes_{\kk}\Lambda_I .
\]
In the common action reference the finite-slope continuation is
$\iota^*\otimes\mathrm{id}_{\Lambda_I}$.
\end{lemma}

\begin{proof}
We will flatten the two Hamiltonians in the rotating frame so
that their minima occur on nested neighborhoods of $Z_0$ and
$Z_1$ at the same value. We can then compute the map at each
stage by Lemma~\ref{prop:minimum} and pass to the limit.

Two energy bounds enter this argument. The barrier of
Proposition~\ref{lem:front-isolation} confines every contribution
in a fixed short window to the region where we can rotate,
uniformly in the smoothing stage. Within this region, at a
\emph{fixed} stage, we normalize the two minimum values to zero.
The endpoint actions tend to zero with the regular perturbations.
Exactness then puts every trajectory there between these orbits
below the barrier of Lemma~\ref{prop:minimum}. The same argument
applies to adjacent stages once we adjust their constants.
This second barrier may depend on the stages. Each stage enters
only finitely many adjacent comparisons, so we can choose the
perturbations to satisfy all these bounds.

\emph{Flattening the minima.}
Choose $b_k\downarrow0$ with $b_{k+1}<b_k/16$. On the common
neighborhood take smooth inner radial approximations $B_{i,k}$ with
$\|B_{i,k}-B_i\|_\infty<b_k/16$. At a corner we first round the domains
compatibly and then smooth the scalar radial bend. Choose the errors
to be $o(b_k)$, including the changes of normalized moment levels and
supporting values under this auxiliary rounding. To order the
approximations globally, absorb initial uniform errors $e_k=o(b_k)$
by subtracting constants of order $e_k$ in the order of the finite
diagram. Preserve the order when smoothing the outer bends. On the
end the differences from the common exterior datum are constants.
Near the exposed core of each label under consideration use convex
inner smoothings in the active moments as in
Lemma~\ref{lem:radial-face}. Put $G_{i,k}=B_{i,k}-h+s$.

Choose $b\in[b_k,9b_k/8]$ regular for both residuals. Let $\psi_b$ be
smooth and convex, zero for $t\leq0$, with $0<\psi'_b(t)\leq1$ for
$t>0$ and $\psi'_b(t)=1$ for $t\geq b$. Thus
$(t-b)_+\leq\psi_b(t)\leq t_+$. At both ends put
\begin{equation}\label{eq:common-flat}
 \widehat G_{i,k}=-b+\psi_b(G_{i,k}-b),\qquad
 N_{i,k}=\{G_{i,k}\leq b\}.
\end{equation}
Take the sublevels in a fixed relatively compact neighborhood
of the source core on which the change of frame is defined.
Since $G_i$ is positive off $Z_i$, decreasing the initial
threshold puts them in its interior. The new pair
is ordered, $\widehat G_{i,k}$ has minimum $-b$ on $N_{i,k}$,
and $N_{1,k}\subset N_{0,k}$. Since $G_i\geq0$ and the error is less than
$b/16$, the inequalities for $\psi_b$ give
\[
           B_i-4b\leq h-s+\widehat G_{i,k}\leq B_i-b/2 .
\]
Use the same circle-invariant cutoff at both ends, equal to one
on the comparison region, to interpolate on a slightly larger
neighborhood with $B_{i,k}-2b$. This preserves both the order and
the displayed bounds. The derivative of the cutoff contributes
$O(b)$ to the vector field. Where the residual is bounded away
from zero the replacement in \eqref{eq:common-flat} differs from the
original approximation by a spatial constant for large $k$.

We carry out this construction for one label at a time. Thus even
when the spatial neighborhoods of two labels overlap, each comparison
is with the original radial diagram. By the spacing of the $b_k$ the
modified Hamiltonians increase strictly to $B_i$ from below. They give
a cofinal presentation of the finite-slope continuation, using
compactness on the core and the fixed normalized exterior data in
the finite-type case as in \cite[\S\S2.1, 5.1]{Indicator}.

\emph{Comparison with the radial approximations.}
We explain why this change of approximations preserves the local
map. Where the cutoff equals one the new vector field is a convex
combination of $X_h$ and $X_{B_{i,k}}$. At a point where $G_i>0$
we have $\psi'_b=1$ for large $k$. Where $G_i=0$ the supporting
inequality puts $m$ in the inner subdifferential, so both velocities
satisfy the required limiting relation. Thus the compactness
argument for the marked loops and
the verification of \eqref{eq:zero-capture} in
Proposition~\ref{lem:front-isolation} apply also to comparisons
between the two sequences. We leave strict scalar margins for
the regular perturbations.
Pass to cofinal subsequences and interleave the two sequences by
monotone continuations. Their composites are the structural maps,
and the confinement just proved applies to the corresponding
homotopies. Thus we have identified the labelled parts of the
ambient maps.

\emph{The unweighted map.}
On the neighborhood of the source core to which
Proposition~\ref{lem:front-isolation} confines the trajectories,
the cutoff is one. There the modified Hamiltonians are
\[
 \widehat B_{i,k}=h-s+\widehat G_{i,k}.
\]
Lemma~\ref{lem:rotating-frame} takes these to $\widehat G_{i,k}$.
Adding $b$ at both ends gives
\[
           F_{i,k}=\widehat G_{i,k}+b=\psi_b(G_{i,k}-b).
\]
Thus $0\leq F_{0,k}\leq F_{1,k}$. Their zero sets $N_{i,k}$
are compact domains with smooth boundary. Since $b$ is regular
and $\psi_b'$ is positive on $(0,\infty)$, they have collars
free of other critical points.

We check that the constant orbits in $N_{i,k}$ account
for all the inner orbits of winding $m$ under the
change of frame. Before regular perturbation the flow of a
function of the active moments
is translation with constant velocity on each torus orbit.
Winding zero in the rotating frame therefore forces the orbit
to be constant. Near $Z_i$ a critical point of $F_{i,k}$ outside
$N_{i,k}$ would be a critical point of $G_{i,k}$. In each normal
moment chart centered on $Z_i$ take a convex ball of moment
values on which the inner smoothing is convex, as in
Lemma~\ref{lem:radial-face}. The active moments are independent.
A critical point thus minimizes $G_{i,k}$ on the ball, but at
its center $G_{i,k}<b$ since $G_i=0$ there. This contradicts
$G_{i,k}>b$. Finitely many smaller charts suffice, also for
the auxiliary roundings at the corner. Conversely, the points
of $N_{i,k}$ give orbits of winding $m$ and approach $Z_i$
uniformly as $k$ increases. Hence for large $k$ the marked
family is exactly the image of these constant orbits under
the change of frame.

Use linear continuations for the modified pair and transport
the regular perturbations and almost complex structures as in
Lemma~\ref{lem:rotating-frame}. At fixed $k$ we can make the
perturbations as small as needed for Lemma~\ref{prop:minimum}.
Thus the unweighted horizontal map is
\[
                      H^*(N_{0,k})\longrightarrow H^*(N_{1,k})
\]
by restriction.

\emph{Compatibility with successive smoothings.}
If $b'$ is the next threshold, the approximation bounds and
the spacing of the stages give
\[
            G_{i,k}-b\leq G_{i,k+1}-2b'.
\]
Thus $F_{i,k}\leq F_{i,k+1}$ by the two bounds on $\psi$.
Adding the interpolated stage constants to the rotated
continuation gives the linear interpolation of this ordered
pair. Spatial constants leave the equation unchanged.
Lemma~\ref{prop:minimum} therefore gives restriction for the
structural maps as well. Its identifications are independent
of the small scale used to compute each map.

With the perturbations chosen as at the start of the proof,
the confined counts in both comparisons are precisely the
counts in the rotating frame.

The $N_{i,k}$ contain $Z_i$ in their interiors and eventually
lie in every neighborhood of $Z_i$ by compactness and uniform
convergence. By Lemma~\ref{lem:face-core-isotopy} there are
arbitrarily small open neighborhoods deforming onto $Z_i$.
They are cofinal with the interiors of the $N_{i,k}$, and the
inclusion of each interior into its domain is a homotopy
equivalence by the collar theorem. Write $\gamma_{i,k}$ for
the family obtained by rotating the constants in $N_{i,k}$.
The unweighted calculation gives
\[
 \varinjlim_k HF^q_{\rm uw}(\gamma_{i,k};\widehat B_{i,k})
 \simeq \varinjlim_k H^q(N_{i,k};\kk)
 \simeq H^q(Z_i;\kk).
\]
Both identifications respect restriction. At the corner the
first group is $L_m^q(P)$ for the corresponding polytope.
The last map is restriction to the core and is unchanged on
passing to a cofinal system of smaller neighborhoods.

In particular, two comparisons using different flattenings at
the same object give the same identification. For the given winding,
interleave cofinal subsequences in a common rotating frame, taking
each threshold less than one sixteenth of the preceding one.
The same bounds order the Hamiltonians before and after normalizing
the minima. Lemma~\ref{prop:minimum} identifies the intervening maps
with restriction, which induces the identity on the cohomology
of the limiting core.

\emph{Restoring the weights.}
In the original frame the unperturbed actions at stage $k$
are $A_m+b$ at both ends, where $A_m=s-\langle m,\kappa\rangle$.
Thus before regular perturbation the structural weight from
this stage to the next is $T^{b-b'}$. Choose the perturbation
errors in the actions to be $o(b)$, so the actions still
approach $A_m$ from above. The confined counts and their homotopies
satisfy the endpoint formula with the same primitive.
We can therefore apply \eqref{eq:local-window-limit} to both
systems. On a stage generator $x$ the normalization is
\[
     x\longmapsto T^{\mathcal A^\theta_{\widehat B_{i,k}^{\rm reg}}(x)
                            -A_m}\,\bar x ,
\]
where $\widehat B_{i,k}^{\rm reg}$ includes the regular
perturbation. Since the limiting centers agree, the horizontal
map has factor $T^0$. This gives the asserted formula.
\end{proof}

\begin{proof}[Proof of Theorem~\ref{thm:polyhedral-cobordism}]
At the corner the exposed core of $m\ne0$ is $K_{F(m)}$.
Lemma~\ref{lem:front-pullback}, applied also to the identity
inclusion, gives \textup{(i)}. Restoring the weights in that
lemma identifies the nonzero sectors in the source of $\beta_P$
with $H^q(K_{F(m)})\otimes\Lambda_I$. Under these identifications
and the identity on the constant term, $\beta_P$ is the map
$\Psi_P$ in \eqref{eq:directed-blocks}.

For \textup{(iii)}, Lemma~\ref{lem:corner-cutoff} reduces
restriction on each nonzero sector to finite-slope continuation.
At a shared support Lemma~\ref{lem:front-pullback} gives
$R_m\otimes\mathrm{id}$ with zero action displacement.
At a separated support Proposition~\ref{lem:front-isolation}
gives zero. The constant term restricts by ordinary pullback.
These calculations commute with maps of windows and with
composition, by the continuation diagram in
Lemma~\ref{lem:corner-cutoff} and Lemma~\ref{lem:selected-summands}.
To compare two choices of slopes at the same support, continue
both to a common larger slope. The same calculation for the
identity inclusion gives the identity on the ordinary coefficients
in a common short window.

It remains to prove injectivity under $(T)_q$. Include the
vertex caps in the finite comparisons and decrease the common
width if necessary. We will read off the coefficients of
$\Psi_P$ by restricting to the vertex fibers.

\paragraph{The regular marking on a vertex cap.}
Fix a vertex $v$. In the regular window calculation of
\cite[Theorem~5]{Indicator}, write $[u]_\ell$ for the copy of
$u\in H^q(L_v;\kk)\otimes\Lambda_I$ indexed by the Laurent
exponent $\ell$. At an incident vertex put
$m_v=\sum_{i\in I(F(m))}m_i\xi_i(v)$, with the empty sum
for $m=0$. For $c\in H^q(K_{F(m)};\kk)$ and $T^\lambda\in\Lambda_I$
we claim that
\[
 \operatorname{res}_{L_v}\Psi_P(c\otimes T^\lambda)=
 \begin{cases}
 [\,c|_{L_v}\otimes T^\lambda\,]_{-m_v},&v\in F(m),\\
 0,&v\notin F(m).
 \end{cases}
\]

Factor restriction through the cap $Q_v$. For $m=0$, in
Lemma~\ref{lem:corner-cutoff} take a smooth strongly convex
enlargement of the cap in its action chart inside $D_P$.
Restriction to its critical summand is ordinary restriction,
and the regular calculation takes this summand to exponent zero
at $v$. For $m\ne0$ and $v\notin F(m)$, the source support
misses the cap, so Proposition~\ref{lem:front-isolation}
and Lemma~\ref{lem:corner-cutoff} give zero.

Suppose $m\ne0$ and $v\in F(m)$. By
Lemmas~\ref{lem:corner-cutoff} and~\ref{lem:front-pullback},
the class on the cap is the image of the finite-slope sector
with coefficient $c|_{K_{F(m)\cap Q_v}}$. It remains to identify
the map from this sector to the regular window. In the rest
of this comparison write $m$ for $m_v$.

Choose the standard primitive on $Q=Q_v$ centered at an
interior point in action coordinates.
Write $h=\sum_i m_i z_i$, so
$\max_Q h=0$. Changing the primitive shifts all actions of this
winding and their center by the same constant. Write $A_m$ for
the center in the chosen primitive. We use the finite slope of
Lemma~\ref{lem:front-pullback} and its notation $B,G_k,b,N_k$
for the cap, with flattening thresholds $b\in[b_k,9b_k/8]$. We can take the inner smoothings convex on a
convex neighborhood of the whole exposed face in the base.

\smallskip
\noindent\emph{Comparison with the regular model.}
The flattened Hamiltonian in the rotating frame attains its
minimum on a neighborhood of the cap face. In the construction of
\cite[proof of Theorem~5, Steps~2--4]{Indicator} the corresponding
minimum is a single torus. We compare the two maps into the same
indicator window.

Choose nested smooth strongly convex outer approximations
$Q_k$ of $Q$ with the same radial center. For each bounded period
interval only finitely many lattice directions occur, since
the domains contain a fixed ball about the center. The periods
converge with the supporting values. Thus the
fixed slope stays off the spectrum and exceeds twice the
period of our winding for all large $k$. Let $H_k$ be a smooth
approximation strictly below the corresponding finite-slope
profile $B^{(k)}$. Choose first the domain and then the
smoothing so that
\[
 \|B^{(k)}-B\|_\infty+\|H_k-B^{(k)}\|_\infty=o(b_k)
\]
on the compact part, with common exterior data. Indeed the
gauges converge uniformly on the collar and the same fixed
ball bounds their gradients. Take the scalar smoothing to
have positive second derivative where
its slope crosses the required period. The bounds following \eqref{eq:common-flat}
put the flattened stage strictly below $H_k$. Thus its map to
the window for $Q$ factors as
\[
 HF_I^q(\widehat B_k)\longrightarrow HF_I^q(H_k)
 \longrightarrow \SH^q_{M,I}(K_{Q_k})
 \longrightarrow \SH^q_{M,I}(K_Q).
\]
Here $\widehat B_k$ denotes the flattened stage. The regular
window of \cite[Theorem~5]{Indicator} is uniform in $Q_k$.
For each fixed $Q_k$ we can take $H_k$ as late as needed
in its smoothing sequence. In the inner band keep the almost
complex structures in a fixed bounded family for the first
arrow. The contact-type choices for the regular calculation
can be made on a separate annulus. A change of almost complex
structure fixed on the inner band preserves the confined counts.

As $k\to\infty$, both ends of the continuation from the
flattened stage to $H_k$ have the same limiting convex
profile $B$ near the face. By the subgradient argument
of Lemma~\ref{lem:marked-convex} in the full action coordinates,
the limiting velocities in the Hamiltonian circle basis
at a base point $p$ lie in
$\partial B(p)$ and have mean $m$. Thus $p$ minimizes
$B-h$ at either end, giving \eqref{eq:zero-capture}. As in
Proposition~\ref{lem:front-isolation}, a common
short window confines this comparison to the rotating chart.
There $H_k-h$ has a unique minimizing base point $p_k$ with
positive definite Hessian. Put $a_k=(H_k-h)(p_k)$.
Since $B-h$ has minimum zero and the approximation is
strictly from below, $a_k<0$ and $|a_k|=o(b_k)$. After rotation
and addition of spatial constants the linear continuation is
between the ordered functions
\[
 0\leq\psi_b(G_k-b)\leq H_k-h-a_k .
\]
Indeed $G_k-(H_k-h)=o(b_k)$ and $\psi_b(t)\leq t_+$.
In particular $L_{p_k}\subset N_k$.

The proof of Lemma~\ref{prop:minimum} applies with this torus
as the target minimum. For all scales in $(0,1]$ the velocity
on a nearby torus is constant and small, so periodicity forces
it to vanish. Small target sublevels retract onto $L_{p_k}$
by the positive normal Hessian. These are the two places in
that proof where the description of the minimum set matters.
The ordered functions give the same confinement for the
comparison square. As in Lemma~\ref{lem:front-pullback}, we
choose the regular perturbations sufficiently small at this
fixed stage after confining in the common window. The unweighted
map is therefore restriction from $N_k$ to $L_{p_k}$. It is
the identity on angular cohomology, since the base sublevel
is convex. In these product coordinates evaluation at time
zero gives the same angular class as restriction to $L_v$
along the cap face.
The positive normal Hessian contributes index zero,
and Lemma~\ref{lem:rotating-frame} gives the same translation
of orientation lines as the regular calculation.

\smallskip
\noindent\emph{Comparison of the weights.}
Put $\delta_k=\max_{Q_k} h$. Since $B^{(k)}-h$ has minimum
$-\delta_k$ near the inner bend, the center for $Q_k$ is
$A_m+\delta_k$. In its smoothing sequence the unperturbed
action at $H_k$ is $A_m-a_k>A_m+\delta_k$. Keep this strict
margin under regular perturbation. For a generator $y$ at this
stage the normalization \eqref{eq:local-window-limit} for
$Q_k$ adds $\mathcal A(y)-(A_m+\delta_k)$ to the exponent.
Regular restriction from $Q_k$ to $Q$ adds
$s_Q(-m)-s_{Q_k}(-m)=\delta_k$.
Thus a confined cylinder from a flattened generator $w$ to $y$
contributes the total shift
\[
 \bigl(\mathcal A(w)-\mathcal A(y)\bigr)
  +\bigl(\mathcal A(y)-A_m-\delta_k\bigr)+\delta_k
   =\mathcal A(w)-A_m .
\]
This is exactly the source normalization
$\sigma_k(w)=\mathcal A(w)-A_m$. To check truncation, write
$I=[r,s)$ and $-s<\lambda\le -r$. At a sufficiently late
stage a term of normalized exponent $\lambda$ is represented by
$T^{\lambda-\sigma_k(w)}w$, since $\sigma_k(w)\to0$ uniformly
from above. Each of the three shifts is nonnegative. Thus every
intermediate exponent lies between $\lambda-\sigma_k(w)>-s$
and $\lambda\le-r$, including when $\lambda=-r$. Passing to the
limit gives exactly the asserted coefficient on the cap.

In the convention of Section~\ref{sec:regular}, Hamiltonian
winding $m$ has Laurent exponent $-m$. Since
$s_{\{v\}}(-m)=s_Q(-m)$, restriction to $L_v$ adds no weight.
This proves the claim.

\smallskip
\noindent\emph{Injectivity under ordinary detection.}
At each vertex $v$ the incident conormals form a lattice
basis. Thus distinct labels surviving
at $v$, including zero, have distinct Laurent exponents.
If an element maps to zero under $\Psi_P$, the cap calculation
shows separately for every $m$ that its coefficient restricts
to zero on every vertex fiber of $F(m)$. Under $(T)_q$ the map
\eqref{eq:face-detection} is injective, and remains so after
tensoring with $\Lambda_I$. Hence every coefficient is zero.
\end{proof}

Increasing the finite list gives the unweighted local groups
\[
 \bigoplus_{m\in P_{\rm trop}(\Z)}
       H^*(K_{F(m)};\kk).
\]
The width used to realize a finite list in indicator cohomology
can decrease with the list. Moreover, a component vanishing in
one window may still have terms of positive valuation after
lifting to completed cohomology.

For example, suppose $K_F=S^1\times Z$, where $Z$ is a torus
fibration over a disk with one primitive vanishing cycle $a$. Cut
the face down to a regular cap. Write $t$ for the degree-one class
of the free circle and $a^*,b^*$ for a basis dual to $a,b$ on the
reduced regular torus. By Lemma~\ref{lem:models-nodal-detection}
the images in the exterior algebra of the cap are
\[
\begin{array}{c|c}
j & \mathrm{im}\,[H^j(K_F)\to H^j(T^3)]\\ \hline
0 & \langle 1\rangle\\
1 & \langle t,b^*\rangle\\
2 & \langle a^*\wedge b^*,\;t\wedge b^*\rangle\\
3 & \langle t\wedge a^*\wedge b^*\rangle .
\end{array}
\]
In degree two the reduced fiber orientation survives although only
one of its degree-one factors extends over the node. Thus taking
exterior powers of the degree-one map would miss a class already in
degree two. The same pullback occurs at every positive multiple of
the primitive facet label. By
Lemma~\ref{lem:front-pullback} this pullback computes the
finite-slope continuation. The calculation on the cap gives the
same coefficients in the indicator window.

\subsection{Detection at the vertices}\label{sec:detection}

We now assume collapse as in Section~\ref{sec:intro}. We want to
detect the norm of any class in $\F^j(P)=\SH_M^j(K_P;\Lambda)$
by restricting it to the vertex fibers. So far we have tested
the classes constructed in \eqref{eq:directed-blocks}. We need
to test every class in every finite window before passing to
the completion.

For this purpose we work first on a fixed smooth rounding.
Its period filtration exhausts the inner quotient, and for
each finite cutoff we can compute restriction in a sufficiently
short window. The key to enlarging the window is injectivity
on the ordinary open lattices of the regular targets.

Recall from Section~\ref{subsec:ordinary-windows} that for the completed indicator
telescope $C=C(K)$ the ordinary open lattice at $t$ is
$C_t=\{z\in C:\|z\|<e^t\}$. Let $K$ be a regular convex torus domain
for which the locality spectral sequence collapses at $E_1$. This
applies in particular to a sufficiently small regular vertex cap and
its smooth convex roundings. Indeed, Laurent restriction from a
surrounding action--angle domain has dense image, so collapse passes
to these supports by Theorem~\ref{thm:deformation-package}\textup{(B)}
and Section~\ref{sec:regular}. Their intrinsic boundary depth is zero
by \cite[Corollary~5.7]{Deformation}.

\begin{lemma}[Ordinary open lattices]\label{lem:ordinary-open-lattice}
For every $t\in\R$ the map $H^*(C_t)\to H^*(C)$ is injective.
In particular $H^*(C_t)$ is torsion-free over $\Lambda_{\geq0}$.
\end{lemma}

\begin{proof}
Since the intrinsic boundary depth is zero, for every sufficiently
small $\epsilon>0$ the perturbed special retract of
\cite[Lemmas~6.3 and 6.7]{Deformation} has a homotopy $h_1$ of
ordinary norm less than $e^\epsilon$. By collapse the transferred
differential vanishes. A cocycle $z\in C_t$ which is a boundary in
$C$ therefore projects to zero, so the retract identity gives
$z=dh_1z$. For $z\ne0$ choose $0<\epsilon<t-\log\|z\|$. Then
$\|h_1z\|<e^t$, as required. Here we use the strict inequality in
the definition of $C_t$. Torsion-freeness follows since $H^*(C)$ is
a $\Lambda$-vector space.
\end{proof}

Fix a polytope $P$ with the boundary geometry of
Definition~\ref{def:candidate}.
Write $L_v=\pi^{-1}(v)$ and choose sufficiently small regular
vertex caps $Q_v$. By Definition~\ref{def:topology}, $(T)_j$
is equivalent to injectivity of the vertex restriction
map~\eqref{eq:face-detection} in degree $j$ for every closed
face $F$, including $P$ itself. We give $\F^j(P)$ its
quotient seminorm and the direct sum of the cap groups the maximum
of their Gauss norms as in Section~\ref{sec:regular}.

\begin{corollary}[Vertex detection]\label{thm:detection}
Assume $(T)_j$. Then restriction
\begin{equation}\label{eq:directed-norm}
 \F^j(P)\longrightarrow\bigoplus_{v\in V(P)}\F^j(Q_v)
\end{equation}
is an isometry with closed image, and
$\|x\|_P=\max_{v\in V(P)}\|x|_{L_v}\|_v$.
In degree $j$ the boundaries in $C(K_P)$ are closed and the ordinary
open lattices have torsion-free cohomology.
\end{corollary}

\begin{proof}
Choose simultaneous outward roundings $P_\rho,Q_{v,\rho}$
as in Lemma~\ref{lem:rounded-support} and fix $\rho$ before
choosing any period cutoff. Write $C$ for the indicator
telescope of $K_{P_\rho}$ and $D$ for the direct sum of the
indicator telescopes of $K_{Q_{v,\rho}}$. The target boundaries
are closed by the regular comparison. By
Lemma~\ref{lem:ordinary-open-lattice}, $H^*(D_t)$ is torsion-free
and injects into $H^*(D)$ for every $t$. Multiplication by
Novikov monomials identifies the different lattices.

\smallskip
\noindent\emph{The period filtration at fixed rounding.}
Recall the smooth-domain calculation of
\cite[Theorem~2, Propositions~5.2 and~5.8]{Indicator}. As the
slope increases, orbits near the outer bend generate a subcomplex
in short windows. The \emph{inner quotient} by this subcomplex
retains the constant orbits and the orbits near the inner bend.

There is an $h_\rho>0$
independent of the finite cutoff such that for $|I|<h_\rho$ the
outer subcomplex $O_I$ is preserved and the inner quotient has its
exhaustive action filtration. For a cofinal sequence of cutoffs $a$
off the period spectrum let $C_I^{\leq a}$ be the \emph{inverse image}
in $C_I$ of the inner cutoff. In particular it contains all of $O_I$.
At each stage the cutoff selects generators and the ordinary window
selects their coefficients. Hence for $r<s<u$ and $u-r<h_\rho$ we
have a short exact sequence
\[
 0\longrightarrow C_{[r,s)}^{\leq a}
   \longrightarrow C_{[r,u)}^{\leq a}
   \longrightarrow C_{[s,u)}^{\leq a}\longrightarrow0 .
\]
Indeed the spectral gap puts the generators on the required side
of the cutoff at all sufficiently late stages. The window telescope
commutes with this construction and $O_I$ has zero cohomology in
the slope limit \cite[Proposition~5.8(3)]{Indicator}.

\smallskip
\noindent\emph{Testing one finite cutoff.}
Fix a cutoff $a$ off the period spectrum of the rounded source.
We claim that for some $\delta(\rho,a)>0$ the map
\[
 H^j(C_I^{\leq a})\longrightarrow H^j(D_I)
 \qquad (|I|<\delta(\rho,a))
\]
is injective.

Use the finite list $T_\rho(m)\leq a$ on this rounding. Choose
a cutoff on each rounded cap containing the surviving labels
according to its own periods. Order the profiles as in
Lemma~\ref{lem:radial-face}, taking slopes off the respective
spectra and greater than twice the corresponding cutoffs.
For the horizontal comparisons use a fixed bounded family of
almost complex structures. On each domain separately we can
pass to the contact-type data for the smooth-domain calculation
by a change of almost complex structure fixed near the inner
bend. The barrier there confines this change on each inner
sector, so it induces the identity on that sector.

Choose a common width for these comparisons, the splittings
of \cite[Theorem~2]{Indicator} and the fixed-rounding assertion
of Proposition~\ref{lem:front-isolation}. Since the outer
cohomology vanishes, projection identifies the cutoff cohomology
with that of the inner cutoff. Its nonzero windings are represented
by the finite-slope inner sectors. The continuation diagram in
Lemma~\ref{lem:corner-cutoff}, applied to these smooth domains,
therefore computes their restrictions.

By Lemma~\ref{lem:front-pullback} each surviving map is restriction
between exposed cores, with zero action displacement. By
Lemma~\ref{lem:rounded-support} and the retraction of the cap
face onto its vertex this is ordinary vertex restriction.
The same holds for the constant term by
\cite[Lemma~5.10]{Indicator}. The other source sectors vanish on
the cap. Distinct surviving labels at each vertex have distinct
windings. Thus $(T)_j$ gives the claim. The width $\delta(\rho,a)$
may shrink as $a$ increases.

\smallskip
\noindent\emph{Enlarging the window.}
Keep $a$ fixed. For $r<s<u$
the map
\[
                  H^*(D_{[r,s)})\longrightarrow H^*(D_{[r,u)})
\]
is injective by the window exact sequences and injectivity of
$H^*(D_r)\to H^*(D_s)$ in all degrees. Subdivide a window of width
less than $h_\rho$ into intervals of width less than $\delta(\rho,a)$.
Suppose a source class vanishes in the target on their union.
Its projection to the last subinterval vanishes by the claim, so it
lifts from the union of the preceding intervals by exactness. The
image of this lift already vanishes there by the target injectivity
just proved. Induction on the number of intervals kills the lift.

Now take the filtered colimit in $a$. By exactness we have
injectivity on all windows of width less than $h_\rho$, without a
cutoff. Subdivide once more to obtain injectivity for every finite
window. Only now do we take the simultaneous limit as $\rho\downarrow0$.
By Section~\ref{subsec:ordinary-windows} and finiteness of the
vertex set, this gives
\[
 H^j(C_I(K_P))\lhook\joinrel\longrightarrow
                  \bigoplus_v H^j(C_I(K_{Q_v}))
\]
for every finite $I$. Both subdivisions were made at fixed $\rho$,
and the first was made at fixed $a$ as well.

\smallskip
\noindent\emph{From finite windows to the completed norm.}
Write $C,D$ for the limiting complexes. To prove injectivity on the
open lattice, let $z\in C_0$ be a cocycle whose image is a boundary
in $D_0$. Fix $c>0$, put $t_k=-kc$ and set $z_0=z$. Inductively
choose $y_k\in C_{t_k}$ such that
\[
                     z_{k+1}=z_k-dy_k\in C_{t_{k+1}} .
\]
Indeed the image of $z_k$ is a boundary in $D_{t_k}$ by target
lattice injectivity. Applying window detection to $[t_{k+1},t_k)$
gives $y_k$. The series $\sum_k y_k$ converges in $C_0$ to a
primitive of $z$. Hence $H^j(C_0)$ injects into $H^j(D_0)$ and is
torsion-free. Scaling gives the same assertion on the other lattices
and injectivity on full cohomology.

If a class in $H^j(C_s)$ maps into the image of $H^j(D_r)$ for $r<s$,
its reduction in the window $[r,s)$ vanishes by detection. Thus it
lifts from $H^j(C_r)$. Taking infima over $r$ gives equality of the
quotient norms. If a sequence of source boundaries converges to a
cocycle, its image is a boundary by closedness in the target, so it
is itself a boundary by injectivity. The source quotient is therefore
complete and the isometric image closed. Finally the cap norms tend
to the vertex Gauss norms as the caps shrink, by uniform convergence
of the Laurent series. This proves the norm formula.
\end{proof}

\paragraph{Vanishing in negative degrees.}
In particular $\F^j(P)=0$ whenever $(T)_j$ holds and the
degree-$j$ cap groups vanish. For $j<0$ both conditions are
automatic. Indeed, $H^j(K_F;\Q)=0$ for every closed face $F$,
and the cap groups vanish by Theorem~\ref{thm:regular}.
Thus every chart satisfies
\[
                       \F^j(P)=0\qquad (j<0).
\]

\paragraph{Lifting window classes.}
We shall also use detection in degree $j+1$ to lift classes in
degree $j$. Write $C=C(K_P)$ and fix $\varepsilon>0$ and
$d>-\varepsilon$. Given $\bar x\in H^j(C_{[-\varepsilon,d)})$,
we may specify its restrictions on finitely many test domains, for
example the vertex caps. More precisely, for each test restriction
$R_\alpha:C\to D^\alpha$ use a filtration-preserving chain map,
so $R_\alpha(C_t)\subset D^\alpha_t$ for all $t$. Suppose that
$x_\alpha\in H^j(D^\alpha_d)$ represents $R_\alpha\bar x$ in
the indicated window.

\begin{lemma}[Buffered lifts]\label{lem:lifting}
Under $(T)_{j+1}$ every such $\bar x$ lifts to $x\in H^j(C_d)$.
For any lift and the prescribed tests,
$\|R_\alpha x-x_\alpha\|<e^{-\varepsilon}$.
Under $(T)_j$ the cap norms determine the norm of $x$.
\end{lemma}

\begin{proof}
The connecting map of the window sequence takes values in the kernel
of $H^{j+1}(C_{-\varepsilon})\to H^{j+1}(C_d)$, which vanishes by
Corollary~\ref{thm:detection} and rescaling. By naturality each
difference comes from $H^j(D^\alpha_{-\varepsilon})$. The lattice
is open, so the errors have norm strictly below $e^{-\varepsilon}$,
with a common strict bound by finiteness. The last assertion is
\eqref{eq:directed-norm}.
\end{proof}

\paragraph{Leading coefficients of the lifts.}
Let $c\in H^q(K_{F(m)};\Q)$, and take the class
$\Psi_P(c\otimes T^0)$ in a sufficiently short window
$[-\varepsilon,d)$ with $\varepsilon,d>0$. Under $(T)_{q+1}$
it has a lift $x$ by Lemma~\ref{lem:lifting}. For any such lift,
$x|_{L_v}$ has norm at most one and its reduction is
\[
 \begin{cases}
 \vartheta_{\{v\},-m_v}\otimes c|_{L_v},&v\in F(m),\\
 0,&v\notin F(m).
 \end{cases}
\]
Indeed, the cap calculation in
Section~\ref{subsec:inner-continuation} gives the vertex window
class. At an incident vertex the comparison following
Lemma~\ref{lem:transferred-structure} supplies a representative
with the indicated marking, preserved by the correction of
Lemma~\ref{lem:polyderivation-reconstruction}. At a nonincident
vertex take zero. By Lemma~\ref{lem:lifting} the difference from
the restriction of any lift has norm less than $e^{-\varepsilon}$.

%% file: algebra.tex
\section{The algebra of a polyhedral neighborhood}
\label{sec:affinoid}

Let $P$ be a polytope satisfying $(G_\partial)$. Our aim is
to show that under ordinary detection in degrees zero and one
the algebra $A_P=\SH_M^0(K_P;\Lambda)$ is a normal Gorenstein
affinoid algebra. Throughout Sections~\ref{sec:affinoid}--\ref{sec:symbol}
we retain the standing assumptions of Section~\ref{sec:intro}
and the collapse hypothesis of Theorem~\ref{thm:regular}.

The basis, localization and symbol calculations in
Sections~\ref{sec:affinoid}--\ref{sec:symbol} generalize those
for polygons in \cite[Theorems~6, 7.1 and~8.1]{surface}.
Here the discriminant may meet the boundary of $P$. We will
recover $A_P$ from analytic functions over the edge graph,
which lies entirely in the regular locus.

Let $\Gamma=\Gamma_P$ be the edge graph and $U_\Gamma$ the
analytic domain over $\Gamma$ in $Y_{\reg}$. At a vertex $v$
we write $L_v$ for the Lagrangian torus and $U_v$ for the
analytic domain over $v$.
Subdivide the edges into finitely many closed integral affine
segments, each in a box of Theorem~\ref{thm:regular}. Their
inverse images form a finite admissible cover of $U_\Gamma$.

For $q\geq0$ put
\[
    B_\Gamma^q=\Gamma(U_\Gamma,\bigwedge^q T_{U_\Gamma}).
\]
In the logarithmic frame on a regular box with fiber $L$, a
$q$-vector field has a Laurent expansion
\[
    b=\sum_{\mu\in H_1(L;\Z)}z^\mu c_\mu,
       \qquad c_\mu\in H^q(L;\Lambda).
\]
We give $B_\Gamma^q$ the maximum of the coefficient norms of
Section~\ref{sec:regular} over the segment cover. The marked
comparisons preserve the fiber norms, so subdivision leaves
this norm unchanged. The space is complete since agreement
on overlaps is a closed condition. Floer restriction to the
segments followed by regular reconstruction gives a map
\[
    r^q:\F^q(P)\longrightarrow B_\Gamma^q.
\]
We will use it first for functions and then, in
Section~\ref{sec:symbol}, for higher polyvector fields.

Write $D_1,\ldots,D_N$ for the facets of $P$. Their incidence
complex $K$ consists of the subsets $I\subseteq\{1,\ldots,N\}$
for which $F_I=\bigcap_{i\in I}D_i$ is nonempty, with
$F_\varnothing=P$. The tropical labels of
Section~\ref{subsec:integral-trop} are indexed by
\[
    \mathcal L=\{\alpha\in\N^N:\operatorname{supp}\alpha\in K\}.
\]
Here $\N$ includes zero. For $I=\operatorname{supp}\alpha$
the supporting face is $F_I$. At each vertex $v$ of this face
the regular marking takes the winding to the Laurent exponent
\[
    m_v=\sum_{i\in I}\alpha_i\,d(-x_i)|_v
    \quad\longmapsto\quad
    -m_v=\sum_{i\in I}\alpha_i\,dx_i|_v.
\]
Fix a marked Laurent presentation at each vertex and write
$\chi_{v,\alpha}=e_{\{v\},-m_v}$ for the character normalized
to have norm one on $U_v$. Its reduction is independent of
the presentation. Along an edge of $F_I$ this character has
constant norm one in local Laurent coordinates, since the
$x_i$ for $i\in I$ vanish there.

\begin{lemma}[Leading coefficients on the edge graph]
\label{lem:leading-coefficients-edge-graph}
\label{lem:invariant-leading-coefficients}
For $b\in B_\Gamma^q$, the norm is given by
\begin{equation}
\label{eq:vertex-norm-edge-graph}
 \|b\|=\max_{v\in V(P)}\|b|_{U_v}\|_v.
\end{equation}
{\makeatletter\protected@edef\@currentlabel{\p@equation\theequation}%
\label{eq:graph-polyvector-norm}\makeatother}

If $\|b\|\leq 1$, the reduced coefficients of
$\chi_{v,\alpha}$ at the vertices $v\in F_I$, where
$I=\operatorname{supp}\alpha$, form a parallel section of
the fiber cohomology local system $\mathcal H^q$ along the
edge graph of $F_I$.

If $\|b\|=1$, at least one such section is nonzero.
\end{lemma}

\begin{proof}
On a segment contained in a single Laurent chart, the
logarithmic norm of each Laurent term is affine in the
base point, and the logarithmic norm of the field is their
supremum. Since the marked transitions preserve the fiber
norms, the logarithmic norm is locally convex along each
edge, hence convex on the entire edge. Its maximum is
therefore attained at an endpoint, proving
\eqref{eq:vertex-norm-edge-graph}.
In a vertex Laurent presentation the norm is attained
by a coefficient, so the norm of a nonzero field belongs
to $|\Lambda^\times|$.

Fix a label $\alpha$ and consider an edge of $F_I$,
where $I=\operatorname{supp}\alpha$. Within a Laurent chart
the corresponding character has constant norm one along
the edge, and its normalized coefficient is constant in
the logarithmic frame. On chart overlaps, the marked
comparison modulo the open unit ball is integral-affine
transport of characters and ordinary parallel transport
of their exterior coefficients. Thus the reduced
coefficients agree under transport along the graph,
including around loops.

Finally, suppose that $\|b\|=1$. Choose a vertex attaining
the maximum and a Laurent term of norm one there.
Its exponent $\mu$ pairs nonnegatively with every
inward edge direction there, since a negative pairing would
make the norm of the term exceed one along that edge.
The incident $dx_i$ form an integral basis by $(G_\partial)$,
so we can write $\mu$ uniquely as a nonnegative integral combination of
the incident primitive inward conormals, giving a label
$\alpha\in\mathcal L$. Its normalized coefficient has
nonzero reduction, so the associated parallel section
is nonzero.
\end{proof}

We now give a criterion for a collection of fields to be an
orthonormal basis of $B_\Gamma^q$. By the lemma, the reduced
coefficients for a label of support $I$ belong to
\[
    V_I^q=H^0(\Gamma_{F_I},\mathcal H^q).
\]
Choose a rational basis $\mathcal B_I^q$ of each $V_I^q$.
For $c\in\mathcal B_I^q$ and $v$ a vertex of $F_I$, we view
the value $c_v\in H^q(L_v;\Q)$ as a constant polyvector
in the chosen logarithmic frame on $U_v$.

\begingroup
\theoremstyle{plain}
\newtheorem*{basislemma}{Lemma}
\begin{basislemma}[Basis criterion on the edge graph]
For each label $\alpha$ of support $I$ and each
$c\in\mathcal B_I^q$, let $b_{\alpha,c}\in B_\Gamma^q$.
Suppose there is a common $0\leq\delta<1$ such that
\[
    \|b_{\alpha,c}|_{U_v}-\chi_{v,\alpha}c_v\|_v\leq\delta
          \quad(v\in F_I),\qquad
    \|b_{\alpha,c}|_{U_v}\|_v\leq\delta
          \quad(v\notin F_I).
\]
Then the $b_{\alpha,c}$ form an orthonormal Schauder basis of
$B_\Gamma^q$ over $\Lambda$.
\end{basislemma}

\begin{proof}
Let $E_q$ be the space of families $(a_{\alpha,c})$ in $\Lambda$
tending to zero off finite sets, with the supremum norm. We
first construct an isometry $R:B_\Gamma^q\to E_q$ by reading one
Laurent coefficient for each label.

Choose a vertex $v_I$ of each face $F_I$. Since $\Gamma_{F_I}$
is connected, evaluation at $v_I$ is injective on $V_I^q$.
Choose a rational left inverse
\[
    p_I:H^q(L_{v_I};\Q)\longrightarrow V_I^q.
\]
For $\alpha$ of support $I$, take the coefficient of
$\chi_{v_I,\alpha}$ in $b|_{U_{v_I}}$, apply $p_I$ extended
over $\Lambda$, and use its coordinates in $\mathcal B_I^q$
as $(Rb)_{\alpha,c}$. Distinct labels at a vertex have
distinct exponents. The Laurent coefficients tend to zero
and we use only finitely many vertices and matrices $p_I$.
Thus $Rb\in E_q$. Since $\Q$ is trivially valued, each
rational matrix has norm at most one, so $\|Rb\|\leq\|b\|$.

Rescale a nonzero $b$ to norm one. By
Lemma~\ref{lem:leading-coefficients-edge-graph}, some label of
support $I$ has a nonzero reduced coefficient $c\in V_I^q$.
Since $p_I$ commutes with reduction and $p_I(c_{v_I})=c$,
some coordinate of $Rb$ has norm one. Only the reduced
coefficients need to be parallel for this argument.

By \eqref{eq:vertex-norm-edge-graph} the fields have norm at
most one. Hence $S(a)=\sum_{\alpha,c}a_{\alpha,c}b_{\alpha,c}$
defines a contraction $E_q\to B_\Gamma^q$. Reading the prescribed
vertex terms gives back the corresponding coordinate vector,
since distinct incident labels have distinct exponents and
$p_I(c_{v_I})=c$. By the uniform error bound and density of
finite sums,
\[
    \|RS-\mathrm{id}_{E_q}\|\leq\delta<1.
\]
The Neumann series makes $RS$ an isometric automorphism.
As $R$ is isometric, so is $S$. For every $b\in B_\Gamma^q$
we have $b=S(RS)^{-1}Rb$ by injectivity of $R$.
\end{proof}
\endgroup

In degree zero each $V_I^0$ has basis the constant section $1$.
It suffices to lift the characters of the individual facets
to $A_P$, since their products will give the required terms
for all labels. In Sections~\ref{sec:affinoid}--\ref{sec:symbol}
we write the exterior moment as $-x_i$ and reserve $z_i$ for
a lift of the facet $D_i$ to $A_P$.

Write $\mathbf 1_I$ for the indicator vector of $I$ and
$\mathbf 1_i=\mathbf 1_{\{i\}}$. For $f\in A_P$ write $f|_{U_v}$
for the restriction of $r^0(f)$ to $U_v$. We say that
$z_i\in A_P$ is a \emph{normalized lift} of $D_i$ if
$\|z_i|_{U_v}\|_v\leq1$ at every vertex and
\[
    \widetilde{z_i|_{U_v}}=
    \begin{cases}
       \widetilde{\chi}_{v,\mathbf 1_i} & v\in D_i,\\
       0 & v\notin D_i.
    \end{cases}
\]
The tilde denotes reduction modulo the open unit ball.
We write $k=\kk=\Q$ for the residue field of $\Lambda$.

\begin{theorem}
\label{thm:polyhedral-algebra}
\label{thm:affinoid}
Suppose $P$ satisfies $(G_\partial)$, $(T)_0$ and $(T)_1$.
Choose sufficiently small regular vertex caps $Q_v$ such that
the inclusions $Q_v\subset P$ form a prescribed diagram as in
Section~\ref{subsec:integral-trop}. Then Floer restriction gives
an isometric isomorphism
\[
    r^0:A_P\xrightarrow{\ \sim\ }\Gamma(U_\Gamma,\mathcal O).
\]
Each facet has a normalized lift. For \emph{any} choice of
normalized lifts $z_1,\ldots,z_N$ the monomials
\[
    z^\alpha=\prod_{i=1}^N z_i^{\alpha_i},
      \qquad \alpha\in\mathcal L,
\]
form an orthonormal Schauder basis of $A_P$.

Moreover, $A_P$ is a normal integral strict affinoid
algebra of dimension $n$, with canonical reduction
isomorphic to the Stanley--Reisner ring $k[K]$.
\end{theorem}

\begin{proof}
Choose a period cutoff containing the primitive facet labels
$\mathbf 1_i$. For $P$ and its vertex caps take a common window
$[-\varepsilon,d)$ with $\varepsilon,d>0$ sufficiently small
for Theorem~\ref{thm:polyhedral-cobordism}. For each $D_i$ apply
$\Psi_P$ in \eqref{eq:directed-blocks} to $1\otimes T^0$ in the
summand of $\mathbf 1_i$, where $1\in H^0(K_{D_i};\Q)$ is the
unit. By $(T)_1$ and Lemma~\ref{lem:lifting} this window class
lifts to $A_P$. The formula for the leading coefficients
following that lemma says exactly that this lift is normalized.

Now take any normalized lifts. By finiteness we can bound all
the errors at the vertices by a common $q_0<1$. At a vertex
of $F_{\operatorname{supp}\alpha}$ we have
\[
    \|z^\alpha|_{U_v}-\chi_{v,\alpha}\|_v\leq q_0.
\]
Indeed the normalized characters multiply, and the ultrametric
inequality bounds the error by $q_0$ independently of the number
of factors. At every other vertex one factor has norm at most
$q_0$ and the others have norm at most one. The basis criterion
therefore applies to the $r^0(z^\alpha)$.

By $(T)_0$, Corollary~\ref{thm:detection} and
\eqref{eq:vertex-norm-edge-graph}, $r^0$ is an isometric injection
with closed image. Its image contains this basis, so it is
surjective and the $z^\alpha$ form an orthonormal basis of $A_P$.

We now deduce affinoidness and identify the canonical
reduction. Every convergent basis expansion
$\sum_{\alpha\in\mathcal L}a_\alpha z^\alpha$
has a lift of the same norm to the Tate algebra
$\Lambda\langle Z_1,\ldots,Z_N\rangle$. Thus the
homomorphism
\[
 \Lambda\langle Z_1,\ldots,Z_N\rangle
 \longrightarrow A_P,\qquad Z_i\longmapsto z_i,
\]
is a strict surjection. Moreover, the norm is power
multiplicative by vertex detection, and hence equals
the spectral norm.

If $I\notin K$, the facets indexed by $I$ have no common
vertex. For every such \emph{nonface} $I$ we therefore have
\[
 \left\|\prod_{i\in I}z_i\right\|\leq q_0<1,
\]
so this product vanishes in the reduction.
The orthonormal basis shows that the reductions
of the remaining monomials form a basis of the
reduction. Consequently,
\[
 \widetilde A_P\cong k[K],
\]
where the Stanley--Reisner ring $k[K]$ is the
polynomial algebra on the facet variables modulo
the monomials corresponding to nonfaces.
The maximal simplices of $K$ correspond to the vertices
of $P$ and have $n$ elements. Thus
$\dim k[K]=n$, and the dimension theorem for
strict affinoid reduction \cite[Reminder~1.3]{lut}
gives $\dim A_P=n$.

Finally, normality follows from the identification
of $A_P$ with functions on $U_\Gamma$. The algebra
on each edge segment is a smooth integral affinoid,
and its restriction to an endpoint torus domain
is injective by uniqueness of Laurent expansion.
Connectivity of the graph therefore propagates
vanishing from any one segment to all of $\Gamma$.
In particular, $B_\Gamma^0$ is an integral domain.

Suppose that a fraction $f/g$ of global functions
is integral over $B_\Gamma^0$. The denominator
restricts nontrivially to every segment, and the
same monic equation shows that the restricted
fraction is integral over the algebra of that
segment. Since the latter is normal, the fraction
is analytic there.

These local extensions agree on overlaps, since
multiplication by $g$ is injective there as well.
They therefore glue to a global analytic function
on $U_\Gamma$. This proves that $B_\Gamma^0$,
and hence $A_P$, is integrally closed.
\end{proof}

\subsection{Finite freeness and the canonical module}

In dimension two, a normal affinoid algebra is
Cohen--Macaulay. This is no longer automatic in
higher dimension. We will establish the stronger
property that $A_P$ is finite free over a Tate
algebra in $n$ variables.

The idea is to obtain such a presentation first for
the Stanley--Reisner algebra and then show that it
survives the deformation of multiplication determined
by the facet lifts.

Recall that a homogeneous system of parameters for
a graded $k$-algebra $R$ of dimension $n$ consists of
$n$ homogeneous elements $\theta_1,\ldots,\theta_n$
such that
\[
 R/(\theta_1,\ldots,\theta_n)
\]
is finite-dimensional over $k$. Equivalently, $R$
is finite over the polynomial subalgebra generated
by the parameters. If $R$ is Cohen--Macaulay, it is
in fact finite free over this polynomial algebra.
A homogeneous basis can be obtained by lifting a
homogeneous $k$-basis of the quotient by the parameters.

When $k$ is infinite and $R$ is generated in degree
one, the parameters can be chosen to be linear
forms. These facts are recalled in \cite[Section~2.2]{panov}.

\begin{proposition}
\label{prop:cohen-macaulay}
Let $A=A_P$ have the monomial basis of
Theorem~\ref{thm:polyhedral-algebra}, over the universal
Novikov field of a trivially valued infinite coefficient
field $k$.

If $k[K]$ is Cohen--Macaulay of dimension $n$, then $A$
is finite free over a Tate algebra in $n$ variables
and is Cohen--Macaulay. In particular, this holds
for the facet incidence complex of a simple convex
$n$-polytope.
\end{proposition}

\begin{proof}
Let $A_0$ be the completion of the Stanley--Reisner
algebra $\Lambda[K]$ in its basis of monomials with
support in $K$. Identify its underlying Banach space
with $A$ by sending each such monomial to the
corresponding product of facet lifts.

Denote the two multiplications by $m_0$ and $m$.
If the union of the supports of two basis monomials
is a face, their products agree exactly. Otherwise,
their product in $A_0$ is zero, while their product
in $A$ contains a product indexed by a nonface and
therefore has norm at most $q_0$. By density
and bilinearity,
\begin{equation}
\label{eq:multiplication-deformation}
 \|m-m_0\|_{\mathrm{op}}\leq q_0<1.
\end{equation}

Choose a linear system of parameters
$\theta_1,\ldots,\theta_n$ in $k[K]$.
By the Cohen--Macaulay hypothesis, $k[K]$ is finite
free over $k[\theta_1,\ldots,\theta_n]$. Choose a
homogeneous module basis $h_1,\ldots,h_d$, obtained
by lifting a homogeneous basis modulo the parameters.

The change of $k$-vector-space basis from the
monomials with support in $K$ to the basis
$\{\theta^\beta h_j\}_{\beta,j}$ preserves total
degree. In each degree it and its inverse are
finite matrices over the trivially valued field
$k$, and therefore both have norm at most one.
They consequently extend to mutually inverse
isometries of the $c_0$ completions.

Writing $D=\Lambda\langle t_1,\ldots,t_n\rangle$,
we obtain an isometric linear isomorphism
\[
 S_0:D^d\overset{\sim}{\longrightarrow}A_0,
 \qquad t^\beta e_j\longmapsto\theta^\beta h_j.
\]

Represent the parameters and basis elements by
polynomials in the facet variables, using only
monomials with support in $K$. Evaluate these
polynomials on the facet lifts in $A$, obtaining
$\theta_{i,A}$ and $h_{j,A}$.
Their norms are at most one.

Consider the contractive linear map
\[
 S:D^d\longrightarrow A,
 \qquad t^\beta e_j
 \longmapsto\theta_A^\beta h_{j,A}.
\]
The bound \eqref{eq:multiplication-deformation}
and the non-Archimedean triangle inequality show
that a product of norm-at-most-one factors changes
by at most $q_0$ under the deformation, independently
of the number of factors. Thus, under the chosen
identification of the underlying Banach spaces,
\[
 \|S-S_0\|_{\mathrm{op}}\leq q_0<1.
\]
By the Neumann series, $SS_0^{-1}$ is invertible,
and hence $S$ is an isometric isomorphism.

Give $A$ its $D$-module structure by sending
$t_i$ to $\theta_{i,A}$. The map $S$ is $D$-linear,
so it exhibits $A$ as a finite free $D$-module.
The parameter homomorphism $D\longrightarrow A$
is injective, since an element in its kernel
would annihilate a nonzero free $D$-module.

It follows that $A$ is Cohen--Macaulay. Indeed,
at any prime of $A$, the localized parameter
map is a flat local homomorphism from a regular
local ring, with zero-dimensional Noetherian
local fiber. The flat local criterion for
Cohen--Macaulayness applies \cite[Tag 045J]{stacks}.

For the final assertion, recall that the facet
incidence complex of a simple convex polytope is
the boundary complex of the dual simplicial
polytope. In particular, it is a simplicial
sphere, and its face ring is Cohen--Macaulay by
Reisner's criterion \cite[Corollary~2.14]{panov}.
\end{proof}

The rank of this finite free module is the number of
vertices of $P$. Indeed, the irreducible components of
the Stanley--Reisner model correspond to the maximal
simplices of $K$, hence to the vertices of $P$.
The linear parameters restrict to a coordinate system
on each component, so the associated finite map is
an isomorphism on each component and its generic degree
is the number of components. The deformation preserves
this module rank.

The chosen parameters therefore determine a finite flat
map from $\operatorname{Sp}(A_P)$ to an $n$-dimensional
closed polydisc. This map depends on the choice of
parameters and is distinct from the projection to the
SYZ base, which will be constructed from the actual
restriction maps.

The same deformation argument also gives information
about the canonical module of $A_P$. Recall that
for a Cohen--Macaulay affinoid algebra $A$ finite
free over a Tate algebra $D$, finite duality
identifies its canonical module with
\[
 \operatorname{Hom}_D(A,D).
\]
In particular, to prove that the canonical module
is free of rank one, it suffices to find a
$D$-linear functional $\lambda:A\longrightarrow D$
for which the multiplication pairing
\[
 (a,b)\longmapsto\lambda(ab)
\]
is perfect. We will obtain this pairing by deforming
the corresponding pairing in the Stanley--Reisner
algebra.

\begin{corollary}
\label{cor:gorenstein}
For the facet incidence complex of a simple convex
polytope, $A_P$ is Gorenstein. Its canonical module
is free of rank one already under the degree-zero
hypotheses.
\end{corollary}

\begin{proof}
Write
\[
 R=k[K],\qquad
 D_0=k[\theta_1,\ldots,\theta_n],\qquad
 D=\Lambda\langle t_1,\ldots,t_n\rangle.
\]
Since $K$ is a simplicial $(n-1)$-sphere, the
Gorenstein theorem for sphere face rings
\cite[Chapter~II, Section~5]{stanley} implies that the
Artinian reduction
\[
 R/(\theta_1,\ldots,\theta_n)
\]
has one-dimensional top degree $n$, and that
multiplication followed by projection to this
top degree gives a perfect pairing.

Choose the homogeneous module basis
$h_1,\ldots,h_d$ of
Proposition~\ref{prop:cohen-macaulay}
so that one of its elements lifts a generator of
this top degree. Let $\lambda_0:R\longrightarrow
D_0$ extract the coefficient of that basis
element.

The entries of the pairing matrix
\[
 G_0=\bigl(\lambda_0(h_i h_j)\bigr)_{i,j}
\]
are homogeneous of degrees
$\deg h_i+\deg h_j-n$, with entries of negative
degree equal to zero. By the symmetry of the
graded dimensions of the Artinian reduction,
\[
 2\sum_{i=1}^d\deg h_i=nd.
\]
Thus $\det G_0$ is homogeneous of degree zero.
It is nonzero modulo the parameters by the
perfect pairing on the Artinian reduction,
and is therefore a nonzero constant in $k$.

Let $\lambda:A_P\to D$ extract the corresponding coordinate in
the free basis $h_{j,A}$ of Proposition~\ref{prop:cohen-macaulay}.
The basis isomorphism $D^d\to A_P$ is isometric and reduces
to the chosen basis isomorphism $D_0^d\to R$. Thus $\lambda$
reduces to $\lambda_0$, and the pairing matrix
\[
    G=\bigl(\lambda(h_{i,A}h_{j,A})\bigr)_{i,j}
\]
reduces to $G_0$. Its determinant differs from the nonzero
constant $\det G_0$ by an element of norm strictly less than
one. Hence $\det G$ is a unit in $D$.

Consequently, the $A_P$-linear homomorphism
\[
 A_P\longrightarrow\operatorname{Hom}_D(A_P,D),
 \qquad
 a\longmapsto[b\mapsto\lambda(ab)]
\]
is an isomorphism. Since $D$ is regular with
free canonical module and $A_P$ is finite free
over $D$, finite duality identifies the target
with the canonical module of $A_P$
\cite[Tag 0AX0]{stacks}, with the dimension shift $n$.

To see the identification with top analytic forms on the smooth
locus, put $S=D\langle X_1,\ldots,X_N\rangle$ with $X_i\mapsto z_i$.
The Koszul complex of $X_i-z_i$ on
$S\otimes_D A_P=A_P\langle X_1,\ldots,X_N\rangle$ is a finite
free $S$-resolution of $A_P$. Dualizing into the top forms of $S$
gives
$\operatorname{Ext}^N_S(A_P,\Omega_S^{n+N})
\simeq\operatorname{Hom}_D(A_P,\Omega_D^n)$
by evaluation at the transposed multiplication matrices of the
$z_i$. These commute and have norm at most one in the isometric
basis above.
On the smooth locus the conormal sequence identifies this Ext
module with top forms by adjunction. Thus the canonical module
is the reflexive extension of the top forms.
\end{proof}

This generator depends on the parameters and the coordinate
functional. In Section~\ref{sec:symbol} compatible normalized
Floer top classes will give trivializations that agree on
overlaps and determine the divergence corresponding to the
Floer BV operator.

\section{Actual restriction as analytic localization}
\label{sec:localization}

For an inclusion $Q\subset P$ of charts, Floer restriction
$A_P\to A_Q$ induces an analytic map
\[
 X_Q\longrightarrow X_P,\qquad
 X_P=\operatorname{Sp}(A_P),\quad A_P=\SH_M^0(K_P;\Lambda).
\]
We will show that when $Q$ is either piece of a sufficiently
shallow parallel cut, this map identifies $X_Q$ with an
affinoid domain in $X_P$.

Write $x_i$ for the inward defining function near the facet
$D_i$. Moving its supporting plane inward by $d$ gives
a retained polytope and a strip along $D_i$. The corresponding
affinoid domains are described by
\[
 \begin{array}{rcl}
 x_i\geq d       &\longleftrightarrow& |z_i|\leq e^{-d},\\
 0\leq x_i\leq d &\longleftrightarrow& |z_i|\geq e^{-d},
 \end{array}
\]
for suitable normalized lifts $z_i\in A_P$ of the facets.
We can use the same $z_i$ for all sufficiently small depths.
In Section~\ref{sec:gluing} we will vary $d$ with $z_i$ fixed
to locate an analytic point relative to the cut.

We will also need to make successive cuts, each time starting
from a new polytope. To apply Theorem~\ref{thm:subdivision}\textup{(iii)}
we need a positive bound on the cut depth that works for all
nearby choices of the source supports. We obtain it by choosing
functions on a single outer comparison chart.

\subsection{Facet functions on moving supports}

We can check normalization of the new facet lifts at the
vertices, all of which are close to old vertices for a small
cut. To construct the lift $T^d/z_i$ at the new end of the
strip, we must first invert $z_i$ on the strip. By
Theorem~\ref{thm:affinoid} it suffices to invert it on the
edge graph of the strip. This is why we need estimates along
entire edges.

Recall from Section~\ref{sec:regular} that for every
regular point $b\in P$ we have a restriction map
\[
    A_P\longrightarrow A_{\{b\}},
\]
and that the tropical marking identifies the canonical
reduction of the target with
\[
    \widetilde A_{\{b\}}
    \simeq k[H_1(L_b;\Z)].
\]
For $f\in A_P$ we write $\|f\|_b$ for the norm of its
restriction and, whenever $\|f\|_b\leq1$, write
$\widetilde f_b$ for its reduction. Near a facet $D_i$
denote by $\vartheta_{b,i}$ the monomial corresponding
to its primitive inward conormal.

We first claim that along every edge $E\subset D_i$,
\[
       \|z_i\|_b=1,\qquad
       \widetilde{z_i}_b=\vartheta_{b,i},
       \qquad b\in E.
\]
At the endpoints this holds by the choice of the facet
lifts. By \eqref{eq:graph-polyvector-norm} we have
$\|z_i\|_b\leq1$ throughout $E$.

To prove the claim, work on a segment of $E$ contained
in a single regular Laurent chart. The logarithmic norm
of each Laurent term of the restriction of $z_i$ is
affine and nonpositive along the segment. A term attaining
norm one at an interior point must therefore have norm
one throughout the segment. Moreover, the character
corresponding to the inward conormal of $D_i$ has
constant norm along $E$.

It follows that if the asserted reduction holds at
one endpoint of the segment, it holds throughout its
relative interior. Covering $E$ by finitely many
segments with overlapping relative interiors proves
the claim, since the tropical marking identifies the
reduced Laurent coefficients on overlaps.

To control both inward and outward displacements we need
functions defined on a neighborhood of these edges. For a
chart $P=P(h)$, Theorem~\ref{thm:subdivision}\textup{(ii)}
and Lemma~\ref{lem:cut-cohomology} give arbitrarily close
outer charts. We use the following approximation in degree
zero, with error less than one so that the reductions on the
original edge graph are preserved.

\begin{lemma}[Approximation from an outer chart]
\label{lem:outer-chart-approximation}
Suppose $P$ satisfies $(G_\partial)$ and let $P_\nu$ be
a decreasing sequence of small outward support variations
with intersection $P$ as in Lemma~\ref{lem:support-displacements}.
Assume $(T)_{j+1}$ on the $P_\nu$. Given finitely many classes
in $\mathcal F^j(P)$ and $\eta>0$, there are classes
on a single $P_\nu$ whose restrictions approximate the given
classes with error less than $\eta$.
\end{lemma}

\begin{proof}
We follow \cite[Lemma~9.2]{surface}. Write $C(P)=C(K_P)$
and $C(P)_t=C_t(K_P)$. Since $K_{P_\nu}\downarrow K_P$,
Section~\ref{subsec:ordinary-windows} gives, for every finite
ordinary window $[v,u)$,
\[
 \varinjlim_\nu H^j(C(P_\nu)_{[v,u)})
 \cong H^j(C(P)_{[v,u)}).
\]

Represent the classes in $H^j(C(P)_u)$ for a common $u$
and choose $v<u$ with $e^v<\eta$. Their window images
come from a common $P_\nu$. There the obstruction to lifting
to $H^j(C(P_\nu)_u)$ lies in the kernel of
\[
 H^{j+1}(C(P_\nu)_v)\longrightarrow H^{j+1}(C(P_\nu)_u),
\]
which vanishes by $(T)_{j+1}$ and Corollary~\ref{thm:detection},
as in Lemma~\ref{lem:lifting}.
On restriction to $P$ the differences come from
$H^j(C(P)_v)$, so their norms are less than $e^v$.
\end{proof}

We return to the facet lifts. On a neighborhood of the edge
graph of $D_i$ we want
\begin{equation}\label{eq:facet-leading-term}
    \|z_i\|_b=e^{-x_i(b)},\qquad
    \widetilde{(T^{-x_i(b)}z_i)}_b=\vartheta_{b,i}.
\end{equation}
At $x_i=d$ these identities give the required leading term for
$T^{-d}z_i$. The rescaling increases the norm by $e^d$.
Call a nonface \emph{minimal} if every proper subset belongs
to $K$. In the localization argument we need products indexed
by minimal nonfaces to retain norm strictly less than one
after rescaling.

The next lemma gives a radius $\epsilon$ for varying the source
supports, a common bound $r$ on the cut depths, and an error
bound $q_0$ small enough to allow the rescaling. It applies
in particular to every chart. For this step we only need
pre-admissibility and the two ordinary tests. For each polytope
to which we apply Theorem~\ref{thm:affinoid} we use the vertex
caps of Section~\ref{subsec:integral-trop}.

\begin{lemma}[Locally uniform bounds on cut depths]
\label{lem:support-gap}
Let $P=P(h)$ be pre-admissible and satisfy $(T)_0$ and $(T)_1$.
There are $\epsilon,r>0$ and $0<q_0<1$ with the following
property. For each $h'$ with $\|h'-h\|_\infty<\epsilon$ one
can choose normalized facet lifts on $P(h')$ once for all
inward displacements $0\leq d_i<r$. Write $D_i,x_i,z_i$ for
the facets, defining functions and lifts of this source.
The nearby sources, inward pieces and individual strips of
positive width satisfy $(G_\partial)$, $(T)_0$ and $(T)_1$,
and the following estimates hold.
\begin{enumerate}[label=\textup{(\roman*)}]
\item The identities \eqref{eq:facet-leading-term} hold on a
relative neighborhood of the edge graph of each $D_i$ containing
the edge graphs of the corresponding displaced facets and,
for $d_i>0$, of the strips along $D_i$. Near every vertex
outside $D_i$ we have $\|z_i\|_b\leq q_0$. These neighborhoods
of the vertices contain the corresponding new vertices.

\item For every minimal nonface $H$ we have
$\|\prod_{i\in H}z_i\|\leq q_0$, and
\begin{equation}\label{eq:shallow-cut-error}
       q_0\exp\left(\sum_i d_i\right)<1.
\end{equation}
\end{enumerate}
\end{lemma}

\begin{proof}
By Lemmas~\ref{lem:support-displacements},
\ref{lem:parallel-cuts} and~\ref{lem:cut-cohomology} we can
first choose $\epsilon,r$ so that the geometric and cohomological
conditions hold. We decrease both bounds as needed for the
analytic estimates.

By Lemma~\ref{lem:outer-chart-approximation} in degree
zero, approximate normalized lifts on $P$ within error
less than one by functions $z_i^+$ on a common outer
comparison chart $P^+$. Here we use $(T)_1$ on the
outward variations. By contractivity of restriction, their
reductions on the old edge graph are unchanged.

Fix a point $b_0$ on the edge graph of $D_i$. Choose
a small regular box $Q$ about $b_0$ inside $P^+$ and the
buffer of $D_i$. In action coordinates write
$x_i(b)=\langle\nu_i,b\rangle+a_i$ and let
$\chi_i=T^{a_i}w^{\nu_i}\in A(Q)$, where $w$ denotes the torus
coordinates. Thus $\|\chi_i\|_b=e^{-x_i(b)}$ and
$T^{-x_i(b)}\chi_i$ is the normalized character at $b$.
Using the marked comparison $\alpha_Q:A_Q\to A(Q)$ of
Theorem~\ref{thm:regular}, the reduction at $b_0$ gives
\[
       \|\alpha_Q(z_i^+|_Q)/\chi_i-1\|_{b_0}<1.
\]
By continuity of the Gauss norm this strict inequality
persists on a neighborhood of $b_0$. Hence on that
neighborhood
\[
       \|z_i^+\|_b=e^{-x_i(b)},\qquad
       \widetilde{(T^{-x_i(b)}z_i^+)}_b
          =\vartheta_{b,i}.
\]
The conclusion is independent of the Laurent
presentation by the tropical marking.

Likewise, near each vertex outside $D_i$ the strict
inequality $\|z_i^+\|_b<1$ persists by
continuity. By compactness and finiteness we may
choose a common upper bound strictly less than one
on smaller neighborhoods of these vertices.

For $h'$ sufficiently close to $h$ the outer chart
contains $P(h')$. On this polytope put
\[
       z_i'=T^{h'_i-h_i}z_i^+|_{P(h')}.
\]
Its defining function is
$x'_i=x_i+h'_i-h_i$. In particular,
\[
       T^{-x'_i(b)}z_i'
       =T^{-x_i(b)}z_i^+|_{P(h')}
\]
after restriction to the fiber over $b$. Thus the
normalized reductions are unchanged. Since the scalar
$T^{h'_i-h_i}$ has norm tending to one, the estimates
near vertices outside $D_i$ remain bounded by a common
$q_0<1$ after shrinking the support neighborhood.

By continuity of the vertices and edges, these
estimates apply to all nearby source polytopes.
Starting from the geometric depth bound recalled
above, we may decrease $r>0$ uniformly so that all
the new edge graphs in \textup{(i)} remain in the
indicated neighborhoods. Indeed, the tangential edges
of a strip are old edges and their displaced copies,
while the transverse edges are short initial segments
of old edges at the vertices. The same continuity puts
the new vertices in the chosen neighborhoods of the old ones.

Dropping the primes, let $H$ be a minimal nonface.
Every vertex misses at least one facet $D_i$ with
$i\in H$. At that vertex the corresponding factor
has norm at most $q_0$, while all other factors have
norm at most one. Vertex detection gives
\[
       \left\|\prod_{i\in H}z_i\right\|\leq q_0.
\]
Finally, decrease $r$ so that $q_0e^{Nr}<1$, where $N$ is
the number of facets. This gives \eqref{eq:shallow-cut-error}
for every allowed tuple of depths.
\end{proof}

Fix a radius $r$ and lifts as in Lemma~\ref{lem:support-gap}.
We call a cut \emph{shallow} if all its positive depths are
strictly less than $r$.

For each chart $P$, let $\rho(P)$ be half the supremum of the
radii $r\leq1$ that work in this sense on a support neighborhood
of $P$. A radius that works on one neighborhood gives the lower
bound $r/2$ for $\rho$ on that whole neighborhood. Thus $\rho$
is locally bounded away from zero. On each $P$ choose lifts
for a radius greater than $\rho(P)$.

\subsection{The elementary cuts}

Let $P$ be a chart. Moving the facets indexed by $J$ inward
by depths $d_j>0$ gives the inward polytope $P^-$, defined
near these facets by $x_j\geq d_j$. Write $S_i(d)$ for the
strip $0\leq x_i\leq d$ along a single facet $D_i$. The first formula below also applies when
the comparison uses only the inward piece.

\begin{proposition}[Shallow localization]
\label{prop:scalar-localization}
Choose the facet lifts of $P$ as in Lemma~\ref{lem:support-gap}.
For shallow cuts, Floer restriction induces isomorphisms
of affinoid algebras
\[
 \begin{aligned}
 B^-&:=A_P\langle X_j:j\in J\rangle/
       (z_j-T^{d_j}X_j)_{j\in J}
       \overset{\sim}{\longrightarrow} A_{P^-},\\
 B_i&:=A_P\langle X\rangle/(z_iX-T^d)
       \overset{\sim}{\longrightarrow} A_{S_i(d)}.
 \end{aligned}
\]
Both identifications commute with further restrictions and
hold for any pre-admissible source satisfying $(T)_0$ and $(T)_1$.
\end{proposition}

\begin{proof}
Each piece satisfies the hypotheses of Theorem~\ref{thm:affinoid}
by the choice of depth in Lemma~\ref{lem:support-gap}.
It inherits the defining functions of the facets it meets
by Lemma~\ref{lem:support-displacements}. Write $z_j$ also
for its restriction. On $P^-$ the functions $T^{-d_j}z_j$
for $j\in J$ and $z_j$ for $j\notin J$ are normalized lifts.
Indeed, \eqref{eq:facet-leading-term} gives the required
reductions at incident vertices and \eqref{eq:shallow-cut-error}
bounds the norms at nonincident vertices by $q_0e^{d_j}<1$,
with $d_j=0$ for stationary facets. In particular
$\|z_j\|_{P^-}\leq e^{-d_j}$ for $j\in J$.

On the edge graph of $S_i(d)$,
Lemma~\ref{lem:support-gap} gives \eqref{eq:facet-leading-term}.
On each closed edge segment in a Laurent chart, restrict $z_i$
to the segment and use the monomial $\chi_i$ from the proof of
that lemma.
In this presentation $z_i/\chi_i-1$ has norm less than one
at both endpoints, hence on the segment by convexity of the
logarithmic norm. Thus $z_i$ is invertible there. The inverses
agree on overlaps, so Theorem~\ref{thm:affinoid} for the strip
gives $z_i^{-1}\in A_{S_i(d)}$.
Moreover, since $0\leq x_i(b)\leq d$ on the strip,
\[
       \|T^d/z_i\|\leq1.
\]

The end facets $x_i=0$ and $x_i=d$ have lifts $z_i$
and $T^d/z_i$, respectively. At the new end the inward
conormal is $-dx_i$, and $T^d/z_i$ reduces there to
$\vartheta_{b,i}^{-1}$ by \eqref{eq:facet-leading-term}.
Each lift has norm $e^{-d}<1$ at the opposite end. This last inequality need only be strict
for the individual strip. The tangential facets inherit
their lifts from $P$ by Lemma~\ref{lem:support-gap}.

These bounds define the displayed maps by sending $X_j$
to $T^{-d_j}z_j$ and $X$ to $T^d/z_i$. By Theorem~\ref{thm:affinoid} the
monomials in these normalized lifts supported on faces of
the corresponding incidence complex form an orthonormal
Schauder basis of each target.

It remains to prove that the two maps are isomorphisms.
In either presentation write $W$ for the Tate algebra
over $A_P$ before imposing the relations, $\pi:W\to L$
for the quotient map, and $\psi:L\to N$ for the
homomorphism to the Floer algebra of the corresponding
piece.

The orthonormal basis of $A_P$ gives an orthonormal
basis of $W$ consisting of the monomials $z^\alpha X^\beta$
with $\operatorname{supp}\alpha\in K$, where $K$ is the
facet incidence complex of $P$.

We will choose a representative in $L$ of norm at most
one for each basis monomial of $N$. This gives a bounded
linear right inverse to $\psi$. To prove injectivity,
we will show that every basis monomial of $W$ is congruent,
modulo the defining relations, either to a scalar multiple
of one of these representatives or to an element of $W$
of norm bounded by a common constant strictly less than one.

\medskip
\noindent
\emph{The inward cut.}
Put $\widehat z_j=X_j$ for $j\in J$ and
$\widehat z_j=z_j$ otherwise. Incidence is unchanged,
so the representatives are $\widehat z^\gamma$ with
$\operatorname{supp}\gamma\in K$. Substituting
$z_j=T^{d_j}X_j$ for $j\in J$ gives a scalar of norm
at most one times a monomial $\widehat z^\gamma$.

If its support is a nonface, choose a minimal nonface
$H$ in it. Write $z_H=\prod_{j\in H}z_j$ and analogously
for $\widehat z_H$. In $L$ we have
\[
 \widehat z_H=T^{-d(H)}z_H,\qquad
 d(H)=\sum_{j\in H\cap J}d_j.
\]
Expand $z_H$ in the source basis and leave the remaining
factors in $W$. Since $\|z_H\|\leq q_0$, the resulting
remainder has norm at most
$q_0\exp(\sum_{j\in J}d_j)<1$ by
\eqref{eq:shallow-cut-error}. Only one copy of each
factor in $H$ was used, regardless of its exponent.

\medskip
\noindent
\emph{The complementary strip.}
The end facets are disjoint, and a collection of tangential
facets meets in the strip precisely when it meets $D_i$
in $P$. The representatives are therefore
\[
 z^\beta
 \begin{cases}
 z_i^k,& k\geq 0,\\
 X^{-k},& k<0,
 \end{cases}
 \qquad k\in\mathbb Z,\quad \beta_i=0,\quad
 \operatorname{supp}\beta\cup\{i\}\in K.
\]
Cancel paired factors using $z_iX=T^d$. If the tangential
support $I$ satisfies $I\cup\{i\}\in K$, this gives a
scalar of norm at most one times a chosen representative.

Otherwise the original source monomial could not contain
$z_i$, since its support belongs to $K$. Write it as
$z^\beta X^\ell$, with $\operatorname{supp}\beta=I$.
We now use the relation in the opposite direction to
introduce the missing factor $z_i$,
\[
 z^\beta X^\ell=T^{-d}(z_i z^\beta)X^{\ell+1}
 \quad\text{in }L.
\]
Since $I\in K$, every minimal nonface $H$ in
$I\cup\{i\}$ contains $i$. Expanding one such factor
$z_H$ in the source basis gives a remainder in $W$
of norm at most $q_0e^d<1$.

\medskip
In both cases the chosen representatives define a
bounded linear map $S:N\to L$ satisfying $\psi S=1$.
We show that $S\psi=1$ as well.

Put $E=1-S\psi$. Since $E$ vanishes on the chosen
representatives, the preceding calculations show that
for every basis monomial $w$ of $W$,
\[
       \|E\pi(w)\|\leq q\|E\pi\|
\]
for some $q<1$ independent of $w$. Indeed, either
$E\pi(w)=0$ or $\pi(w)=\pi(w')$ for some $w'\in W$
with $\|w'\|\leq q$.

Since the basis of $W$ is orthonormal, taking the
supremum over its elements gives
\[
       \|E\pi\|\leq q\|E\pi\|.
\]
Thus $E\pi=0$, and surjectivity of $\pi$ gives $E=0$.
This proves both isomorphisms. Compatibility follows
from functoriality of Floer restriction.

\end{proof}

Thus a shallow parallel cut $P=P^-\cup S_i(d)$ into two
charts induces an affinoid cover
\[
       X_P=X_{P^-}\cup X_{S_i(d)},
       \qquad
       X_{P^-}\cap X_{S_i(d)}
       =\{y\in X_P:|z_i(y)|=e^{-d}\}.
\]
More generally, simultaneous shallow cuts induce
the affinoid cover consisting of the inward domain
and the domains of the corresponding strips,
provided all these pieces are charts.

In Section~\ref{sec:gluing} we use these covers to
construct the projection to the base.

%% file: gluing.tex
\section{The non-Archimedean SYZ fibration}\label{sec:gluing}

\subsection{Recovering the base point in a single chart}

We assume the hypotheses of Theorem~\ref{cor:degreezero}.
Since the charts cover $B$, they form a neighborhood basis
by the argument following Lemma~\ref{lem:cut-cohomology}.
We write $P^\circ=\operatorname{int}_B P$.

For any inclusion of charts $D\subset P$, Floer restriction
gives a bounded map $A_P\to A_D$, hence an analytic map
$i_{DP}:X_D\to X_P$. Functoriality gives this map even when
$D$ is not obtained by successive cuts of $P$. For a shallow
cut, Proposition~\ref{prop:scalar-localization} identifies it
with an affinoid domain embedding. We use the same symbol for
the map on Berkovich points.

To cover $X_P$ by affinoids of arbitrarily small base diameter,
we apply Theorem~\ref{thm:subdivision}\textup{(iii)}. The local
uniformity in Lemma~\ref{lem:support-gap} lets us impose a depth
bound that makes every cut shallow enough for
Proposition~\ref{prop:scalar-localization}.

\begin{lemma}\label{lem:small-cut-covers}
For each $a>0$, $X_P$ has a finite affinoid cover by successive
shallow cuts whose terminal charts have base diameter less than
$a$. Given $b\in P$, the cuts can be chosen so that $b$ is on
no new wall. In this case the successive choices of side at $b$
give a terminal chart containing a relative neighborhood of $b$
in $P$.
\end{lemma}
\begin{proof}
Use the depth bound $\rho$ constructed after
Lemma~\ref{lem:support-gap}. By Lemma~\ref{lem:cut-cohomology}
and the discussion following it, Theorem~\ref{thm:subdivision}\textup{(iii)}
applies to charts. It gives a finite subdivision into charts
of mesh less than $a$ respecting $\rho$. Each piece $Q$ has
its own bound $\rho(Q)$. In particular, when we subdivide a
strip we use the bound for that strip, which can depend on its
width. By Lemma~\ref{lem:perturb-subdivision} we may keep a
prescribed point $b$ off every new wall.

Whenever a piece $Q$ is subdivided, the depth of
the cut is less than $\rho(Q)$. Hence
Proposition~\ref{prop:scalar-localization} identifies
the affinoids of its two children with affinoid
domains covering $X_Q$. Iterating through the finite
subdivision gives the required affinoid cover of $X_P$.

The successive choices of side at $b$ impose only
finitely many new inequalities, all strict at $b$.
The resulting terminal chart therefore contains a
relative neighborhood of $b$ in $P$, even when $b$
lies on an inherited face.
\end{proof}

We wish to associate to each analytic point
$y\in X_P^{\rm Berk}$ a point of the base polytope
$P$. The idea is to locate $y$ in the affinoid
covers of Lemma~\ref{lem:small-cut-covers} as the
mesh of the corresponding subdivisions tends to zero.

\begin{definition}[Projection candidate]
\label{def:projection-candidate}
Let $y\in X_P^{\rm Berk}$. We say that $b\in P$ is
a \emph{projection candidate} for $y$ if for every
relative neighborhood $U$ of $b$ in $P$ there is
a chart $D\subset U$ such that
\[
             y\in i_{DP}(X_D^{\rm Berk}).
\]
\end{definition}

We allow arbitrary charts $D\subset P$, since the map $i_{DP}$
is defined for every inclusion. The chart $D$ witnessing
candidacy need not contain $b$. In the next proof we choose
$D$ inside a slightly displaced side of a cut that contains
a relative neighborhood of $b$.

The key observation is that the position of a
projection candidate relative to any shallow cut
can be read off from the absolute value of the
corresponding facet function at $y$.

\begin{lemma}[Position relative to a cut]
\label{lem:one-source-wall}
Let $P_d$ and $S_d$ be the inward piece and the strip
of a shallow cut of $P$ at depth $d>0$, with source
facet lift $z$. Suppose both pieces are charts.

If $b$ is a projection candidate for
$y\in X_P^{\rm Berk}$, then
\[
\begin{array}{c|ccc}
 & b\in P_d\setminus S_d
 & b\in P_d\cap S_d
 & b\in S_d\setminus P_d\\ \hline
 |z(y)| & <e^{-d} & =e^{-d} & >e^{-d}.
\end{array}
\]
Moreover, if $b$ lies strictly on one side of the cut,
then it is a projection candidate for the unique
preimage of $y$ in the corresponding affinoid domain.
\end{lemma}

\begin{proof}
By Theorem~\ref{thm:subdivision}\textup{(ii)} and
Lemma~\ref{lem:cut-cohomology}, both pieces remain charts
when we vary the depth $d$ slightly. By Lemma~\ref{lem:support-gap}
we may use the same facet lift $z$ throughout.

Suppose first that $b\in P_d\setminus S_d$.
For sufficiently small $\epsilon>0$, the inward
piece $P_{d+\epsilon}$ contains a relative neighborhood
of $b$ in $P$. Since $b$ is a projection candidate,
there is a chart $D\subset P_{d+\epsilon}$ with
$y\in i_{DP}(X_D^{\rm Berk})$.
By functoriality, $i_{DP}$ factors through
$X_{P_{d+\epsilon}}$. Hence
Proposition~\ref{prop:scalar-localization} gives
\[
              |z(y)|\leq e^{-(d+\epsilon)}<e^{-d}.
\]
If $b\in S_d\setminus P_d$, the same argument
applied to $S_{d-\epsilon}$ gives
\[
              |z(y)|\geq e^{-(d-\epsilon)}>e^{-d}.
\]

Finally, suppose that $b\in P_d\cap S_d$. Both
$P_{d-\epsilon}$ and $S_{d+\epsilon}$ contain
relative neighborhoods of $b$ in $P$. Applying the
preceding argument to each yields
\[
       e^{-(d+\epsilon)}\leq |z(y)|
       \leq e^{-(d-\epsilon)}.
\]
Letting $\epsilon$ tend to zero proves the equality.

For the last assertion, let $Q$ be the piece containing
$b$ strictly on its side of the cut. Then $Q$ contains
a relative neighborhood of $b$ in $P$. In the definition
of a projection candidate we may therefore take all
the charts $D$ inside $Q$. Since
$i_{DP}=i_{QP}\circ i_{DQ}$ and $i_{QP}$ is an
embedding, these same charts show that $b$ is a
projection candidate for the unique preimage of $y$
in $X_Q^{\rm Berk}$.
\end{proof}

\begin{lemma}[Existence and uniqueness of the projection]
\label{lem:projection-unique}
Every $y\in X_P^{\rm Berk}$ has a unique projection
candidate in $P$.
\end{lemma}

\begin{proof}
For existence, apply Lemma~\ref{lem:small-cut-covers}
with mesh tending to zero. From each resulting affinoid
cover choose a member $X_{D_j}$ containing $y$.
Choose $b_j\in D_j$. By compactness of $P$, after
passing to a subsequence we have $b_j\to b\in P$.
Since $\operatorname{diam}(D_j)\to0$, every relative
neighborhood of $b$ eventually contains $D_j$.
Thus $b$ is a projection candidate for $y$.

For uniqueness, suppose that $b$ and $b'$ are two
projection candidates for $y$. Given $a>0$, choose
a subdivision as in Lemma~\ref{lem:small-cut-covers}
of mesh less than $a$, with $b$ on no new wall.

At the first cut, Lemma~\ref{lem:one-source-wall}
forces $b'$ to lie strictly on the same side as $b$,
since the absolute value of the facet function at
$y$ determines that side. Moreover, both points
remain projection candidates for the same analytic
point in the corresponding affinoid domain.

Repeating this argument at each successive cut puts
$b$ and $b'$ in a common terminal chart. Hence
$d(b,b')<a$. Since $a$ was arbitrary, $b=b'$.
\end{proof}

We can now define the projection
\[
             p_P:X_P^{\rm Berk}\longrightarrow P
\]
by assigning to $y$ its unique projection candidate.
The following compatibility with Floer restriction
will allow us to glue these projections.

\begin{lemma}[Naturality and continuity of the projection]
\label{lem:local-projection}
For every inclusion of charts $D\subset P$ we have
\begin{equation}\label{eq:local-projection-natural}
                   p_P\circ i_{DP}=p_D.
\end{equation}
The map $p_P$ is continuous. On sufficiently small
regular charts it agrees with the marked valuation map.
\end{lemma}

\begin{proof}
Let $y\in X_D^{\rm Berk}$ and put $b=p_D(y)$.
For every relative neighborhood $U$ of $b$ in $P$,
the intersection $U\cap D$ is a relative neighborhood
of $b$ in $D$. Hence there is a chart $E\subset U\cap D$
with $y\in i_{ED}(X_E^{\rm Berk})$. By functoriality,
\[
               i_{EP}=i_{DP}\circ i_{ED}.
\]
Thus $b$ is a projection candidate for $i_{DP}(y)$
in $P$. Uniqueness gives
\eqref{eq:local-projection-natural}.

For continuity, let $y\in X_P^{\rm Berk}$ and let
$U$ be a relative neighborhood of $b=p_P(y)$.
By Lemma~\ref{lem:small-cut-covers} we can reach a
terminal chart $D\subset U$ by successive shallow
cuts, with $b$ lying strictly on the chosen side of
each cut. By Lemma~\ref{lem:one-source-wall} the
corresponding analytic inequalities are strict at
$y$. Thus $X_D^{\rm Berk}$ contains an open
neighborhood of $y$ in $X_P^{\rm Berk}$. By
\eqref{eq:local-projection-natural} this neighborhood
maps into $D\subset U$, proving continuity.

Finally, suppose that $P$ lies in a sufficiently small
regular affine chart. Let $y\in X_P^{\rm Berk}$ and
put $b=p_P(y)$. For every sufficiently small closed
affine box $Q$ about $b$, the intersection $Q\cap P$
contains a relative neighborhood of $b$ in $P$.
Thus $y$ lies in the image of some $X_D^{\rm Berk}$
with $D\subset Q\cap P$. Near $b$ only the incident
inequalities occur, so $Q\cap P$ is a rational convex
polytope for $Q$ sufficiently small. Floer restriction
factors through $A_{Q\cap P}$. By Theorem~\ref{thm:regular}
the marked valuation of $y$ therefore lies in $Q\cap P$.
Shrinking $Q$ to $b$ proves the assertion.
\end{proof}

\subsection{Gluing the chart interiors}

We first glue the open parts lying over the interiors of the
charts. We then recover each closed chart inside a slightly
larger one. This last step will identify the map $i_{DP}$
for an arbitrary inclusion $D\subset P$ with an affinoid
domain embedding.

A \emph{branch} from $P$ is a finite sequence of shallow cuts
into charts with a choice of one side at each step. Call the
last chart $D$ a \emph{descendant} of $P$. The branch is
\emph{strict at $b\in P$} if $b$ lies strictly on the chosen
side of every new wall. Write $W$ for the set of such points.
It is relatively open in $P$ and contained in $D$. By successive applications of
Lemma~\ref{lem:one-source-wall}, $p_P^{-1}(W)$ is exactly the
region cut out by the corresponding strict analytic inequalities.
Thus $i_{DP}$ identifies $p_D^{-1}(W)$ with an open subset
of $X_P^{\rm Berk}$ containing the entire fiber over each $b\in W$.

By Lemma~\ref{lem:small-cut-covers}, for $b\in P^\circ$ we can
choose a branch strict at $b$ with descendant contained in any
prescribed neighborhood of $b$.

\begin{proposition}[The global mirror and its projection]
\label{prop:syz-projection}
There exist a normal rigid analytic space $Y$, a
continuous map
\[
        p^{\rm Berk}:Y^{\rm Berk}\longrightarrow B,
\]
and, for every chart $P$, an affinoid domain
embedding
\[
                   j_P:X_P\hookrightarrow Y
\]
with the following properties.
\begin{enumerate}[label=\textup{(\roman*)}]
\item For every chart $P$,
\begin{equation}\label{eq:inverse-image-chart}
   j_P(X_P^{\rm Berk})=(p^{\rm Berk})^{-1}(P),
   \qquad p^{\rm Berk}\circ j_P=p_P.
\end{equation}

\item For every inclusion $D\subset P$ of charts,
\[
                   j_P\circ i_{DP}=j_D.
\]
In particular, under these identifications, restriction
of analytic functions is the Floer restriction
$A_P\to A_D$.

\item The projection $p^{\rm Berk}$ is proper and
surjective. Over the regular locus it agrees with
the marked valuation map of Section~\ref{sec:regular}.
\end{enumerate}
The projection is uniquely determined by the inverse
image condition in~\textup{(i)}.
\end{proposition}
\begin{proof}
\noindent\emph{Step 1. Construct the transitions.}
Let $b\in P^\circ\cap Q^\circ$. Choose a branch from $P$
strict at $b$ with descendant $D\subset P^\circ\cap Q^\circ$.
In the diagram
\[
    X_P^{\rm Berk}\xleftarrow{\ i_{DP}\ }X_D^{\rm Berk}
                      \xrightarrow{\ i_{DQ}\ }X_Q^{\rm Berk}
\]
the left arrow is a domain embedding by successive applications
of Proposition~\ref{prop:scalar-localization}. For the right
arrow we only use the map defined by Floer restriction. Over the open region $W$ of
strict inequalities for this branch put
\[
    \tau_{PQ}=i_{DQ}\circ i_{DP}^{-1}
       :p_P^{-1}(W)\longrightarrow p_Q^{-1}(W).
\]
The image lies over $W$ by \eqref{eq:local-projection-natural}.

Given two such choices, at any point of their common strict
region take a further branch from $P$ strict there and contained
in that region. If $D'$ is its descendant, both maps composed
with $i_{D'P}$ agree with $i_{D'Q}$ there by functoriality.
This proves agreement on an open neighborhood of the whole
fiber. The maps therefore give a transition over
$P^\circ\cap Q^\circ$.

\smallskip
\noindent\emph{Step 2. Verify the cocycle and glue.}
Fix $b\in P^\circ\cap Q^\circ\cap R^\circ$. Choose a branch
from $Q$ strict at $b$ with descendant $E$ inside this overlap.
Choose a branch from $P$ strict at $b$ with descendant $D$
inside the strict region of the first branch. Over the strict
region of the second branch, functoriality gives
\[
    \tau_{QR}\tau_{PQ}\,i_{DP}
       =\tau_{QR}\,i_{DQ}
       =i_{ER}\,i_{DE}
       =i_{DR}
       =\tau_{PR}\,i_{DP}.
\]
This proves the cocycle identity. Since $\tau_{PP}$ is the
identity, taking $R=P$ also gives the inverse transitions.
Gluing the open subspaces $p_P^{-1}(P^\circ)$ by these maps
gives a strictly analytic space with a continuous projection
$p^{\rm Berk}$ to $B$. Since the transitions are defined over
the full overlaps, each open subspace is the entire inverse
image of $P^\circ$ in the glued space.

\smallskip
\noindent\emph{Step 3. Recover the closed charts.}
Choose an outward variation $P^+$ with $P\subset(P^+)^\circ$
by Theorem~\ref{thm:subdivision}\textup{(ii)} and
Lemma~\ref{lem:cut-cohomology}. Since $\rho$ is bounded
away from zero near $P$, we may take $P^+$ so close that the
depths $d_i>0$ of the simultaneous inward move back to $P$
are all less than $\rho(P^+)$. With the
lifts $z_i$ on $P^+$, Proposition~\ref{prop:scalar-localization}
identifies $X_P^{\rm Berk}$ with the affinoid domain
\[
    \{y\in X_{P^+}^{\rm Berk}: |z_i(y)|\leq e^{-d_i}
                                    \ \text{for all }i\}.
\]
By \eqref{eq:local-projection-natural} this domain lies over $P$.

Conversely, suppose that $p_{P^+}(y)=b\in P$. For
$0<\epsilon<\min_i d_i$ the inward piece at depths
$d_i-\epsilon$ is a chart containing a neighborhood of $P$.
Since $b$ is a projection candidate, a chart inside this piece has image
in $X_{P^+}^{\rm Berk}$ containing $y$. Functoriality puts $y$
in the analytic domain of the inward piece. Using the same
lifts on $P^+$ gives $|z_i(y)|\leq e^{-d_i+\epsilon}$ for all
$i$. Letting $\epsilon$ tend to zero proves
$X_P^{\rm Berk}=p_{P^+}^{-1}(P)$. Since $P\subset(P^+)^\circ$,
this gives an embedding $j_P$ into the glued space satisfying
\eqref{eq:inverse-image-chart}.

\smallskip
\noindent\emph{Step 4. Compare the embeddings.}
If $R\subset Q^\circ$, the transition from the interior of
$R$ to $Q$ agrees with $i_{RQ}$ there. Indeed, on each strict
branch from $R$ with descendant $E$ this is the identity
$i_{RQ}i_{ER}=i_{EQ}$.

Given two choices $P_1^+,P_2^+$, take a smaller outward
variation $R$ of $P$ inside both interiors. By the preceding
observation the two maps from $p_R^{-1}(R^\circ)$ to the
glued space agree. Precomposing with $i_{PR}$ and using
$i_{P P_j^+}=i_{R P_j^+}i_{PR}$ proves that $j_P$ is independent
of the enlargement.

For any inclusion $D\subset P$, choose $D^+$ so close to $D$
that $D^+\subset(P^+)^\circ$. Both routes from $X_D^{\rm Berk}$
to $X_{P^+}^{\rm Berk}$ agree, since
\[
    i_{D^+P^+}i_{DD^+}=i_{DP^+}=i_{PP^+}i_{DP}.
\]
It follows that $j_D=j_P i_{DP}$ on the whole of $X_D^{\rm Berk}$.
Since $j_P$ and $j_D$ are domain embeddings, $i_{DP}$
identifies $X_D$ with an affinoid domain in $X_P$.

\smallskip
\noindent\emph{Step 5. Properness and surjectivity.}
The glued space is Hausdorff. Distinct base values have disjoint
open neighborhoods, and two points over one value lie in a common
Hausdorff chart interior. The interiors of finitely many charts
cover any given compact subset of $B$. Its inverse image is
closed in the union of their compact affinoids, hence compact.

The base is second countable and locally compact, so its compact
exhaustion pulls back to a countable compact exhaustion of the
locally compact Hausdorff analytic space. The latter is therefore
paracompact and has an associated rigid space $Y$ by
\cite[Theorem~1.6.1]{Berkovich}. The strict affinoid domains
above give its charts. Normality and local Gorensteinness
follow from Theorem~\ref{thm:affinoid} and
Corollary~\ref{cor:gorenstein}.

For $b\in B$ choose a nested neighborhood basis of charts
$P_j$ at $b$. By \eqref{eq:inverse-image-chart},
\[
    (p^{\rm Berk})^{-1}(b)
       =\bigcap_j j_{P_j}(X_{P_j}^{\rm Berk}).
\]
This is a nested intersection of nonempty compact subsets of
$j_{P_1}(X_{P_1}^{\rm Berk})$. Thus every fiber is nonempty
and the inverse image condition determines the projection
uniquely. On small regular charts it agrees with the marked
valuation by Lemma~\ref{lem:local-projection}.
\end{proof}

In what follows we identify each $X_P$ with its image
in $Y$ and omit the embeddings $j_P$ from the notation.

\begin{corollary}[Independence of the local choices]
\label{cor:local-independence}
For a fixed fibration the space and projection constructed in
Proposition~\ref{prop:syz-projection} are independent, up to
canonical isomorphism over $B$, of the polytopes used near
each point. This holds also in the generality of
Remark~\ref{rem:general-subdivisions}. The identifications
are compatible with Floer restriction.
\end{corollary}

\begin{proof}
Consider two constructions and let $P$ and $Q$ be charts
used in the first and second, respectively. In testing for
projection candidates we may use charts from either construction.
Indeed, Lemma~\ref{lem:one-source-wall} only uses functoriality
of restriction from the chart witnessing candidacy. Subdividing
each parent as before therefore proves uniqueness for the
enlarged test. The original candidate is unchanged, and
\eqref{eq:local-projection-natural} holds also for inclusions
between charts from the two constructions.

Fix $b\in\operatorname{int}_B P\cap\operatorname{int}_B Q$.
Take a branch from $P$ strict at $b$ with descendant
$D\subset P^\circ\cap Q^\circ$. As in Steps~1 and~2 of
Proposition~\ref{prop:syz-projection}, the maps
$i_{DQ}i_{DP}^{-1}$ over the strict regions are independent
of the branch and satisfy the cocycle identity for any three
charts from the two constructions. They give the required
isomorphism, compatible with restriction by Step~4.
\end{proof}

\subsection{Closed overlaps and finite covers}

\begin{lemma}\label{lem:cut-site}
For every object $U$ of $B_{\mathrm{cut}}$
(Definition~\ref{def:cut-site}), the inverse image
$(p^{\rm Berk})^{-1}(U)$ is a compact analytic domain independent
of the presentation of $U$. Every finite cover in this site
pulls back to an admissible cover. In particular the restriction
of $p^{\rm Berk}$ to rigid points is G-continuous.
\end{lemma}
\begin{proof}
By \eqref{eq:inverse-image-chart} the inverse images of charts
are strictly affinoid domains in the Hausdorff space
$Y^{\rm Berk}$. Their finite intersections are compact
strictly analytic domains, even for charts with no common
parent \cite[\S1.3]{Berkovich}.

In a finite union of compact analytic domains, the members
containing a given point together form a neighborhood of it
in the union, since all other members are closed. Each member
itself admits a finite affinoid cover. Applying the same
observation to this refinement shows that the union is an
analytic domain and the original family is a covering for the
G-topology.

Apply this first to the intersections above and then to the
inverse images of any finite cover in $B_{\mathrm{cut}}$.
The analytic structure depends only on the subset by the
universal property of analytic domains. Over $\Lambda$ the
refinements above are by strictly affinoid domains, so the
rigid assertion follows from \cite[Lemma~1.6.2(ii)]{Berkovich}.
\end{proof}

For a shallow cut of a chart $P$ into two charts at $x_i=d$,
put $t=T^d$. By
Proposition~\ref{prop:scalar-localization} the two analytic
domains intersect in the affinoid domain with algebra
\begin{equation}\label{eq:equality-localization}
 A_P\langle u,v\rangle/(z_i-tu,\ z_iv-t).
\end{equation}
This realizes the common wall even when it meets the
discriminant, without computing supported Floer cohomology
on the wall.

\subsection{Fibers and the regular affine structure}

Proposition~\ref{prop:syz-projection} gives a nonempty
compact Berkovich fiber over every point of $B$.
Over the regular locus we can describe these fibers
explicitly and recover the integral-affine structure
of the original fibration.

\begin{corollary}[The regular torus fibration]
\label{cor:regular-torus-fibration}
Over $B_{\reg}$ the projection $p^{\rm Berk}$ is
locally isomorphic to the tropicalization map of
an analytic torus. The induced integral-affine
structure on $B_{\reg}$ agrees with that determined
by the Lagrangian torus fibration $\pi$.

In particular, for every $b\in B_{\reg}$ the fiber
over $b$ is the Berkovich realization of an affinoid
domain isomorphic to
\[
       \Sp\Lambda\langle
       w_1^{\pm1},\ldots,w_n^{\pm1}\rangle.
\]
\end{corollary}

\begin{proof}
Choose a sufficiently small regular polytope $Q$
containing $b$ in its interior and action coordinates
$b_1,\ldots,b_n$ on $Q$. By
Theorem~\ref{thm:regular} and
Proposition~\ref{prop:syz-projection}, the inverse
image of $Q$ is identified with the corresponding
polyhedral domain in the analytic torus, and the
projection in torus coordinates $\zeta_i$ is given by
\[
       y\longmapsto
       \bigl(-\log|\zeta_1(y)|,\ldots,-\log|\zeta_n(y)|\bigr).
\]
The fiber over $b$ is therefore defined by
\[
                    |\zeta_i|=e^{-b_i},
                    \qquad i=1,\ldots,n.
\]
The change of coordinates $w_i=T^{-b_i}\zeta_i$ gives
the asserted description of the fiber.

On overlaps, the marked transition maps identify the
normalized leading characters by parallel transport
in the integral cotangent lattice of $B_{\reg}$.
They also preserve their leading residue coefficients.
Consequently the integral-affine structure recovered
from the tropicalization maps is the original one.
\end{proof}

\begin{proof}[Proof of Theorem~\ref{cor:degreezero}]
Theorem~\ref{thm:affinoid}, Proposition~\ref{prop:cohen-macaulay}
and Corollary~\ref{cor:gorenstein} give the assertions about the
chart algebras. Proposition~\ref{prop:syz-projection} constructs
the mirror and its projection. Lemma~\ref{lem:cut-site} gives
the assertions about the cut site, and
Corollary~\ref{cor:regular-torus-fibration} identifies the
regular fibration and its integral affine structure.
\end{proof}

\begin{remark}[Rigid points over singular values]
For a singular value $b\in B$, the compactness
argument in Proposition~\ref{prop:syz-projection}
establishes the existence of a Berkovich point
over $b$. The existence of a rigid point requires
a separate argument.

Put
\[
              A_b=\SH_M^0(\pi^{-1}(b);\Lambda).
\]
Suppose the Floer restriction maps $A_P\to A_b$
are bounded for charts $P$ containing $b$, and
that $A_b$ admits a bounded character with values
in a finite extension $L/\Lambda$. The latter
condition holds, for example, if $A_b$ is a
nonzero strict affinoid algebra, by the affinoid
Nullstellensatz.

For a nested neighborhood basis $P_j$ at $b$, the
compatible homomorphisms
\[
             A_{P_j}\longrightarrow A_b
                         \longrightarrow L
\]
determine a single rigid point belonging to every
$X_{P_j}$. Since
\[
            (p^{\rm Berk})^{-1}(b)
                 =\bigcap_j X_{P_j}^{\rm Berk},
\]
this point lies over $b$.

More generally, it is natural to ask under what
conditions the fiber over a singular value $b$ is
an affinoid domain and whether its algebra of
analytic functions is canonically identified,
via Floer restriction, with
$\SH_M^0(\pi^{-1}(b);\Lambda)$.
\end{remark}

%% file: symbol.tex
\section{The symbol on a singular chart}\label{sec:symbol}

Assume the hypotheses of Theorem~\ref{cor:degreezero}.
Let $P$ be a chart with edge graph $\Gamma$, and put
$A=A_P$ and $X=X_P=\Sp A$. In Section~\ref{sec:affinoid}
we considered $U=U_\Gamma$ as a domain in the regular mirror.
We can now view it as a smooth analytic domain in $X$.

Indeed, take a slightly larger chart $P^+$ with
$P\subset(P^+)^\circ$. At each point of $\Gamma$ the incident
$x_i$ extend to integral affine coordinates by $(G_\partial)$.
For a sufficiently small closed box $Q$ in these coordinates
inside $(P^+)^\circ$, the intersection $Q\cap P$ is again a
regular box, cut out in $Q$ by the incident inequalities
$x_i\geq0$. By Proposition~\ref{prop:syz-projection}, $X_Q$
and $X_P$ are domains in $X_{P^+}$ meeting in $X_{Q\cap P}$.
On each edge segment in $Q$ the analytic restriction from
$X_P$ therefore agrees with Floer restriction, first to
$Q\cap P$ by Proposition~\ref{prop:syz-projection}\textup{(ii)}
and then to the segment by Theorem~\ref{thm:regular}.

Thus Theorem~\ref{thm:affinoid} says that every function on
$U$ extends uniquely to $X$,
\begin{equation}\label{eq:sym-hartogs}
 A\xrightarrow{\ \sim\ }\Gamma(U,\mathcal O_U).
\end{equation}
In higher degrees recall the maps of Section~\ref{sec:affinoid}
\[
 r^q:\F^q(P)\longrightarrow\Gamma(U,\bigwedge^q T_U)=B_\Gamma^q
\]
given by Floer restriction followed by regular reconstruction.
They preserve products and brackets. We take the target to be
zero outside $0\leq q\leq n$. In each degree satisfying $(T)_q$,
Corollary~\ref{thm:detection} and the vertex norm formula make
$r^q$ an isometric injection.

We first extend polyvector fields from $U$ and then determine
when every such field has a Floer lift. Let
$\Omega_A=\Omega^{1,\mathrm{an}}_{A/\Lambda}$ denote the finite module
of analytic differentials. Put
\[
 D^q_A=\operatorname{Hom}_A(\bigwedge^q\Omega_A,A),\qquad
 \mathrm{PV}^{[q]}_X=(\bigwedge^q T_X)^{**}
\]
for $q\geq0$, and put both equal to zero for $q<0$.

\begin{lemma}\label{lem:sym-extension}
For $q\geq0$, the maps induced by restriction identify
\[
 \Gamma(X,\mathrm{PV}^{[q]}_X)=D_A^q
     \xrightarrow{\ \sim\ }\Gamma(U,\bigwedge^qT_U).
\]
In particular $D_A^q=0$ for $q>n$.
\end{lemma}
\begin{proof}
Choose a finite presentation $A^a\to A^b\to\bigwedge^q\Omega_A\to0$.
Its dual gives $D_A^q$ as the kernel of a matrix $A^b\to A^a$.
Analytic differentials pull back to analytic differentials on affinoid
domains. Restrict the presentation to $U$ and dualize. Taking sections
preserves kernels, and \eqref{eq:sym-hartogs} gives the same matrix over
$A$. Smoothness identifies its kernel sheaf there with
$\bigwedge^qT_U$. For the first equality, the finite dual $D_A^q$ is
reflexive. On the smooth locus it is the usual exterior power of the
tangent sheaf. A normal affinoid in characteristic zero is smooth in
codimension one, and reflexive modules on a normal domain are
determined in codimension one. These facts give the asserted reflexive
sheaf. See \cite[\S3.1]{conrad} for coherent modules and analytic differentials, and \cite[Tags 0AV3 and 0AVB]{stacks} for the reflexive module statements. 
\end{proof}

Let $\Sigma_q$ be $r^q$ followed by the inverse of the isomorphism in
Lemma~\ref{lem:sym-extension}. This definition makes sense before any
injectivity assertion. Its expression in Floer operations is
\begin{equation}\label{eq:sym-formula}
 \Sigma_0=\mathrm{id}_A,\qquad
 \Sigma_q(x)(df_1,\ldots,df_q)=(-1)^{q(q-1)/2}
 \{\cdots\{\{x,f_1\},f_2\},\ldots,f_q\},\quad f_i\in A.
\end{equation}
Indeed the two expressions agree on $U$ by the regular Schouten
calculation, and their values are functions detected by
\eqref{eq:sym-hartogs}. Differentials of Tate generators generate
$\Omega_A$. In particular this formula uses continuous analytic
multiderivations. Products and brackets agree after restriction to $U$,
which proves the Gerstenhaber identity for $\Sigma$. Brackets and
products on reflexive polyvectors are defined on the smooth locus and
extended by reflexivity.

\input{invariant-coefficients}

\subsection{The top class and the BV operator}

A top Floer class whose symbol is a frame on the domain
$U$ over the edge graph determines a volume form on the whole
smooth locus of $X$. We show that if the class is BV-closed,
this volume form gives the required divergence operator.

\begin{theorem}\label{thm:sym-strong}
Suppose the chart $P$ satisfies $(T)_j$ in every degree.
Let $s_P\in\F^n(P)$ satisfy $\Delta s_P=0$, and suppose
$\sigma_U=r^n(s_P)$ is a frame of $\bigwedge^n T_U$.
Then $\sigma=\Sigma_n(s_P)$ is a frame on $X_{\rm sm}$
and its dual volume form $\Omega$ generates the canonical
sheaf of $X$. The symbol
\[
  \Sigma\colon\F^*(P)\hookrightarrow\Gamma(X,\PV_X^{[*]})
\]
is an injective homomorphism of BV algebras for
$\operatorname{div}_\Omega$, with $\F^n(P)=A s_P$.
\end{theorem}

\begin{proof}
By Lemma~\ref{lem:sym-extension} and vertex detection,
$\Sigma_q$ is injective for every $q$. In particular
$\F^q(P)=0$ outside $[0,n]$. Every top polyvector on $U$
is $f\sigma_U$ for a unique $f\in A$ by \eqref{eq:sym-hartogs}.
It lifts to $f s_P$. Thus $\F^n(P)=A s_P$ and $D_A^n=A\sigma$,
so $\sigma$ is a frame on the entire smooth locus. Its dual
$\Omega$ generates the canonical sheaf by reflexivity, since
$X$ is normal and Gorenstein by Theorem~\ref{thm:affinoid}
and Corollary~\ref{cor:gorenstein}.

It remains to compare the two operators on $U$. On each regular
chart the transported Floer BV operator and divergence with
respect to $\Omega$ generate the Schouten bracket. Their
difference is a derivation of degree $-1$. It vanishes on
functions and hence is contraction with a one-form. Naturality
and $\Delta s_P=0$ imply that the Floer operator annihilates
$\sigma_U$. Divergence also annihilates $\sigma_U$, since
$\iota_{\sigma_U}\Omega=1$. As $\sigma_U$ is a frame, the
one-form must vanish.

Explicitly, if $I_q(\xi)=\iota_\xi\Omega$, the common operator
in degree $q>0$ is $(-1)^q I_{q-1}^{-1}dI_q$, and it vanishes
on functions. By Lemma~\ref{lem:sym-extension}, its values on
$U$ extend uniquely to reflexive polyvectors on $X$. The BV
identities and compatibility with $\Sigma$ can thus be checked
on $U$.
\end{proof}

\paragraph{Remark on the intermediate degrees.}
Under the hypotheses of Theorem~\ref{thm:sym-strong}, the
cokernel $Q_P^q=D_A^q/\Sigma_q(\F^q(P))$ for $0<q<n$ is
finite over $A$ and supported on $\operatorname{Sing}X$.
Indeed, $D_A^q$ is finite over the noetherian ring $A$.
On the smooth locus, contractions of $\sigma$ by $n-q$
differentials of Tate generators span the $q$-vectors.
By \eqref{eq:sym-formula} they are symbols of iterated brackets
of $s_P$ with these functions, up to sign. Hence the support
has dimension at most $n-2$ and $\F^q(P)^{**}\simeq D_A^q$
by normality and reflexivity. In dimension two this gives
the finite-length defect of \cite{surface}. Under $(T^+)_q$
the cokernel vanishes by Theorem~\ref{thm:invariant-symbol}.

\subsection{Completion of the proof of Theorem~\ref{thm:reconstruction}}

Section~\ref{sec:gluing} established parts \textup{(i)} and
\textup{(ii)}. We now prove the comparison with polyvector
fields in part \textup{(iii)} and the BV identity in part \textup{(iv)}.

\begin{proof}[Proof of \textup{(iii)}]
The charts satisfying $(T^+)_q$ in every degree cover $B$ by
hypothesis. They therefore form a neighborhood basis by the
argument following Lemma~\ref{lem:cut-cohomology}. On each such
chart $P$, Theorem~\ref{thm:invariant-symbol}\textup{(i)} applies
in every degree $q\geq 0$, since $(T^+)_{q+1}$ implies $(T)_{q+1}$.
Thus $\Sigma_P$ identifies $\F^*(P)$ with $\Gamma(X_P,\PV_Y^{[*]})$.
The Floer groups vanish outside $[0,n]$ by vertex detection and
regular reconstruction. The symbol preserves products and brackets
by the discussion following \eqref{eq:sym-formula}.

For every inclusion $Q\subset P$ of such charts,
Corollary~\ref{cor:invariant-base-change} gives the asserted
completed base change and
\[
 \Sigma_Q(x|_Q)=\Sigma_P(x)|_{X_Q},\qquad x\in\F^*(P).
\]
The identifications agree on overlaps of chart interiors since
every point of such an overlap has a smaller chart neighborhood
inside it. On the inverse image of an arbitrary object of
$B_{\mathrm{cut}}$ we use analytic restriction of the coherent
sheaves $\PV_Y^{[q]}$.
\end{proof}

\begin{proof}[Proof of \textup{(iv)}]
Let $s_P$ be the compatible normalized BV-closed top classes.
On each sufficiently small regular box the coefficient $u$ of
the top symbol in the oriented logarithmic frame satisfies
$\|u-1\|<1$, so $u$ is a unit. To check the frame condition
along the edge graph of $P$, choose a chart $P^+$ with the same
invariant-cycle conditions and $P\subset\operatorname{int}_B P^+$
by Theorem~\ref{thm:subdivision}\textup{(ii)} and
Lemma~\ref{lem:cut-cohomology}. Cover the graph by small regular
boxes inside $P^+$. By compatibility and part~\textup{(iii)}, the top symbols on
these boxes and on $P$ are restrictions of $\Sigma_{P^+}(s_{P^+})$.
Hence $r^n(s_P)$ is a frame on $U_\Gamma$.

By Theorem~\ref{thm:sym-strong}, the volume form
$\Omega_P$ dual to $\Sigma_P(s_P)$ generates the canonical sheaf
on $X_P$ and $\Sigma_P$ intertwines $\Delta$ with
$\operatorname{div}_{\Omega_P}$. By part~\textup{(iii)} and
compatibility of the top classes, $\Omega_P|_{X_Q}=\Omega_Q$
for $Q\subset P$. Thus the forms glue to a global trivialization
$\Omega$, and the symbols are BV isomorphisms for
$\operatorname{div}_\Omega$. The operations restrict to the domains
of Lemma~\ref{lem:cut-site}, including equality records.

Finally, the canonical identifications of
Corollary~\ref{cor:local-independence} respect Floer restriction
and hence the symbols by \eqref{eq:sym-formula}. For a fixed family
of top classes they therefore preserve the volume form and the BV
comparison.
\end{proof}

%% file: invariant-coefficients.tex
\subsection{Invariant cycles and all Laurent coefficients}
\label{subsec:invariant-coefficients}

By Lemma~\ref{lem:sym-extension}, to realize every reflexive
$q$-vector on $X$ as a Floer symbol it suffices to lift the
analytic fields on $U_\Gamma$. We use the basis criterion
following Lemma~\ref{lem:leading-coefficients-edge-graph}.
In degree zero the facet lifts gave all the characters by
multiplication. In degree $q$ we must also realize the
cohomology coefficients of those characters.

Recall that all labels $\alpha$ of support $I$ have the
same face $F_I=\bigcap_{i\in I}D_i$ and the same space of
leading coefficients $V_I^q$. By Theorem~\ref{thm:polyhedral-cobordism}
the map from the unweighted local group to these coefficients
is ordinary restriction
\[
    r_{F_I}^q:H^q(K_{F_I};\Q)\longrightarrow
        V_I^q=H^0(\Gamma_{F_I},\mathcal H^q).
\]
Under $(T^+)_q$ each parallel section $c$ extends uniquely
to a class on $K_{F_I}$. We will lift this class at the
smallest label $\mathbf 1_I$ of support $I$. Multiplication
by normalized facet lifts $z_i$ will then give all other
labels of that support.

Use the bases $\mathcal B_I^q$ of $V_I^q$ chosen in
Section~\ref{sec:affinoid}. For $c\in\mathcal B_I^q$ we call
$y_{I,c}\in\F^q(P)$ a \emph{primitive lift} of $c$ if at
each vertex $v$ the field $r^q(y_{I,c})|_{U_v}$ differs
by a term of norm less than one from
\[
    \begin{cases}
       \chi_{v,\mathbf 1_I}\,c_v & v\in F_I,\\
       0 & v\notin F_I.
    \end{cases}
\]
For $I=\varnothing$ we have $F_I=P$, $\mathbf 1_I=0$ and
$\chi_{v,0}=1$. This case uses the constant orbits.

\begin{theorem}[Reconstruction from invariant cycles]
\label{thm:invariant-symbol}
Assume the hypotheses of Theorem~\ref{cor:degreezero}.
Let $P$ be a chart and let $q\geq 0$. Suppose that $P$ satisfies
$(T^+)_q$ and $(T)_{q+1}$.
\begin{enumerate}[label=\textup{(\roman*)}]
\item \textup{Reconstruction.}
Restriction to $U_\Gamma$ and the Floer symbol give
isometric isomorphisms
\[
    r^q:\F^q(P)\xrightarrow{\ \sim\ }B_\Gamma^q,
    \qquad
    \Sigma_q:\F^q(P)\xrightarrow{\ \sim\ }D_A^q.
\]
We give $D_A^q$ the norm induced by restriction to $U_\Gamma$
as in Lemma~\ref{lem:sym-extension}.

\item \textup{An orthonormal basis.}
There exist primitive lifts $y_{I,c}$ such that the elements
\begin{equation}\label{eq:invariant-face-basis}
    e_{\alpha,c}=z^{\alpha-\mathbf 1_I}y_{I,c},
    \qquad \alpha\in\mathcal L,\quad
    I=\operatorname{supp}\alpha,\quad c\in\mathcal B_I^q,
\end{equation}
form an orthonormal Schauder basis of $\F^q(P)$ over $\Lambda$.
The finitely many $y_{I,c}$ generate $\F^q(P)$ over $A$.
If there are $m$ such generators, the resulting surjection
$A^m\to\F^q(P)$ induces the Floer norm as the quotient of
the maximum norm on $A^m$.
\end{enumerate}
\end{theorem}

\begin{proof}
For each $c\in\mathcal B_I^q$ let $\widehat c\in H^q(K_{F_I};\Q)$
be its extension under $(T^+)_q$. Thus $\widehat c|_{L_v}=c_v$
at each vertex of $F_I$. Choose a period cutoff containing
all the labels $\mathbf 1_I$, including zero. For $P$ and its
vertex caps choose a common window $[-\varepsilon,d)$ about
norm one sufficiently short for Theorem~\ref{thm:polyhedral-cobordism}.

Apply $\Psi_P$ in \eqref{eq:directed-blocks} to
$\widehat c\otimes T^0$ in the summand labelled by $\mathbf 1_I$.
By $(T)_{q+1}$ and Lemma~\ref{lem:lifting} the resulting
window class lifts to $y_{I,c}\in\F^q(P)$. The formula for
the leading coefficients following that lemma shows that
$y_{I,c}$ is a primitive lift.

Since there are finitely many chosen lifts and vertices, the
errors of all $y_{I,c}$ and $z_i$ admit a common bound $\delta<1$.
Put $b_{\alpha,c}=r^q(e_{\alpha,c})$ for the products
in \eqref{eq:invariant-face-basis}. For $I=\operatorname{supp}\alpha$,
\begin{equation}\label{eq:invariant-neumann}
    \|b_{\alpha,c}|_{U_v}-\chi_{v,\alpha}c_v\|_v\leq\delta
          \quad(v\in F_I),\qquad
    \|b_{\alpha,c}|_{U_v}\|_v\leq\delta
          \quad(v\notin F_I).
\end{equation}
Indeed, on $F_I$ the leading terms multiply to
$\chi_{v,\alpha}c_v$. Every factor has norm at most one,
so the ultrametric inequality keeps the error bounded by
$\delta$ independently of the exponents. Outside $F_I$
the factor $y_{I,c}$ already has norm at most $\delta$.

By \eqref{eq:invariant-neumann} and the basis criterion,
the $b_{\alpha,c}$ form an orthonormal basis of $B_\Gamma^q$.
Since $(T^+)_q$ implies $(T)_q$, Corollary~\ref{thm:detection}
and \eqref{eq:graph-polyvector-norm} make $r^q$ an isometric
injection with closed image. Its image contains the basis,
so $r^q$ is surjective and the $e_{\alpha,c}$ form an
orthonormal basis of $\F^q(P)$. Lemma~\ref{lem:sym-extension}
gives the assertion about $\Sigma_q$.

\smallskip
\noindent\emph{Finite generation over $A$.}
Write $x=\sum_{\alpha,c}a_{\alpha,c}e_{\alpha,c}$ and group
the terms by the finitely many pairs $(I,c)$. This gives
\[
    x=\sum_{I,c} f_{I,c}y_{I,c},\qquad
    f_{I,c}=\sum_{\operatorname{supp}\alpha=I}
                   a_{\alpha,c}z^{\alpha-\mathbf 1_I}.
\]
For fixed $I$ the monomials in this sum are distinct members of
the basis of $A$ in Theorem~\ref{thm:affinoid}. Thus the series
converges in $A$ and $\|f_{I,c}\|\leq\sup_{\alpha,c}|a_{\alpha,c}|=\|x\|$.
Conversely, the vertex norm formula and the regular product give
$\|\sum_{I,c}g_{I,c}y_{I,c}\|\leq\max_{I,c}\|g_{I,c}\|$
for any $g_{I,c}\in A$. These two inequalities identify the
quotient norm with the Floer norm.
\end{proof}

We next compare restriction to a smaller chart with restriction
of reflexive polyvector fields. The quotient norm assertion in
Theorem~\ref{thm:invariant-symbol}\textup{(ii)} ensures that
the Floer topology is the usual topology of a finite $A$-module.

\begin{corollary}[Actual base change in a reconstructed degree]
\label{cor:invariant-base-change}
Let $Q\subset P$ be charts satisfying the hypotheses of
Theorem~\ref{thm:invariant-symbol} in degree $q$.
Then Floer restriction induces an isomorphism
\[
    \F^q(P)\widehat\otimes_{A_P}A_Q
       \xrightarrow{\ \sim\ }\F^q(Q),\qquad
    x\otimes f\longmapsto f\,(x|_Q).
\]
These isomorphisms commute with further restrictions.
\end{corollary}

\begin{proof}
Put $A=A_P$ and $B=A_Q$. By
Proposition~\ref{prop:syz-projection}\textup{(ii)}, restriction
$A\to B$ identifies $X_Q$ with an affinoid domain in $X_P$.
Thus $A\to B$ is flat and $\Omega_B=B\otimes_A\Omega_A$.
Since $\bigwedge^q\Omega_A$ is finitely presented, dualizing a
finite presentation and using flatness to preserve the kernel
gives an isomorphism
\[
    B\otimes_A D_A^q\xrightarrow{\ \sim\ }
    \Hom_B(\bigwedge^q\Omega_B,B)=D_B^q.
\]
By Theorem~\ref{thm:invariant-symbol} the symbols identify the
Floer modules with $D_A^q$ and $D_B^q$ with their usual finite
module topologies. For a finite $A$-module, extension of scalars
to $B$ already gives a complete module. Indeed, base changing a
finite presentation realizes it as the quotient of a finite free
$B$-module by a closed submodule. Thus completion does not change
the tensor product.

It remains to check that this isomorphism gives Floer restriction.
For $x\in\F^q(P)$ compare the restriction of its symbol to $X_Q$
with the symbol of $x|_Q$. In degree zero they agree by
Proposition~\ref{prop:syz-projection}\textup{(ii)}.
In positive degree their values on $df_1,\ldots,df_q$ for $f_i\in A$
agree by \eqref{eq:sym-formula}, since Floer restriction preserves
iterated brackets. The images of these differentials generate
$\Omega_B$ over $B$, so the two symbols agree. Compatibility with
further inclusions follows from functoriality of Floer restriction.
\end{proof}

%% file: examples.tex
\section{Local models for reconstruction}\label{sec:vertex-models}

Three local models of singularities occur in the literature on
torus fibrations over a three-dimensional base. At a generic point
of the discriminant the singular fiber is a circle times a pinched
torus. At a trivalent vertex there are two familiar models, called
positive and negative. We use the Gross--Auroux fibration for the
positive vertex and the cone on the Evans--Mauri fibration for the
negative vertex. We describe all three models below.

We begin with the generic singularity because it occurs on every
leg of either vertex. Around each vertex we choose a polytope
so that the three legs leave it through the interiors of three
different facets. A thin strip along any one of these facets is
then a neighborhood of a generic singularity. Thus the first
example will also give the strip condition of
Definition~\ref{def:contraction-strips} in the other two.

\begin{proposition}\label{prop:vertex-models}
In each of these three models every point is the center of
arbitrarily small admissible polytopes satisfying $(E)$ and
$(T^+)_j$ in every degree. In the exact completions described
in Section~\ref{subsec:model-invariant-cycles},
Theorem~\ref{thm:reconstruction} applies, including the BV
comparison. The same holds for products with a regular torus
fibration over a box.
\end{proposition}

We construct the polytopes first. Section~\ref{subsec:model-invariant-cycles}
computes restriction at the two vertices and proves the assertion
about the completions. In Section~\ref{subsec:unimodular-gs} we
give a local criterion for Lagrangian realizations of unimodular
Gross--Siebert models in arbitrary dimension.

\subsection{The generic singularity}\label{subsec:model-cuts}

\paragraph{A moving node.}
On $T^*S^1\times\mathbb C^2$ use cotangent coordinates $(s,\theta)$
and the product symplectic form. Put $w=z_1z_2$ and $a(s)=\pi f(s)$
for a smooth positive function $f$. Off $w=a(s)$ take
\[
 (s,y,H)=\left(s,\frac{|z_1|^2-|z_2|^2}{2},
                         \log|w/a(s)-1|\right).
\]
The functions Poisson commute. Reduce by the $\theta$-circle at
fixed $s$. For given $y,H$ the point $w$ runs around a circle.
Its modulus and $y$ determine both radii $|z_i|$. The phase
choices give a circle which collapses only at $z_1=z_2=0$.
Thus the reduced fiber at $y=H=0$ is a pinched torus. Upstairs
we take its product with the $\theta$-circle. The fibers are
connected and the map is proper, since both radii are bounded
over compact sets.

Here and at the positive vertex the angles have period $2\pi$.
We divide action integrals by $2\pi$ and recover the time-one
convention by multiplying actions and supports by $2\pi$.
Orient the cycles oppositely to the Hamiltonian orbits, so
these integrals have the sign of Lemma~\ref{lem:period-criterion}.

Reduce further by the circle with moment $y$. Let $A$ be the
area enclosed in the reduced $w$-plane, divided by $2\pi$.
In the $(y,A)$ drawing the node is at $(0,f(s))$. Indeed at
$y=0$ the reduced primitive is $\tfrac12|w|\,d\arg w$, and the
disk bounded by the circle through zero has polar equation
$0\le |w|\le 2a(s)\cos\vartheta$ for $|\vartheta|\le\pi/2$.
Its area is $2a(s)$.

To read the affine structure, cut upwards from the node along
$y=0$. Lifting the circle by fixing the argument of the larger
coordinate gives period $A$. Switching the fixed argument
changes the period by $y$ times the winding about zero, up to
sign. This winding is zero for $H<0$ and one for $H>0$.
Thus across $y=0$ the action below the node is $A$ and the
one above it is $A-\min(0,y)$. Away from $y=0$ either choice
extends across $H=0$.

\paragraph{A slab along the leg.}
Over a closed interval $I$ of $s$-values take the polygons
\begin{equation}\label{eq:leg-polygon}
 b_-\le y\le b_+,\qquad l\le A\le u+\min(0,y).
\end{equation}
Choose $b_-<0<b_+$, $l<u+b_-$ and $0<l<f(s)<u$ throughout
$I$. The bent upper edge is one affine side, since its equation
is $A-\min(0,y)=u$. The union over $I$ is a slab with four
lateral facets.

\begin{center}\begin{minipage}{\linewidth}\centering
\begin{tikzpicture}[font=\small, line join=round,
   frame/.style={draw=blue!40!black,thick,fill=blue!3},
   leg/.style={red!70!black,very thick},
   inner/.style={teal!80!black,thick,fill=teal!13}]
\begin{scope}[x=5.4cm,y=0.95cm]
 \path[frame] (0,.75) rectangle (1,3.25);
 \draw[dashed] (.125,.75)--(.125,3.25);
 \draw[leg,domain=0:1,samples=120] plot (\x,{2+cos(720*\x)});
 \fill[red!70!black] (.125,2) circle(1.8pt);
 \foreach \x/\lab in {0/0,.125/{\frac18},.5/{\frac12},1/1}
   \node[below] at (\x,.75) {$\lab$};
 \foreach \v in {1,2,3} \node[left] at (0,\v) {$\v$};
 \node[above] at (.5,3.35) {$y=0$};
 \node[left] at (0,3.45) {$A$};
 \node[right] at (1,.75) {$s$};
\end{scope}
\begin{scope}[shift={(9.9cm,0cm)},x=2.2cm,y=0.95cm]
 \path[frame] (-1,.75)--(1,.75)--(1,3.25)--(0,3.25)--(-1,2.25)--cycle;
 \path[inner] (-.5,1.375)--(.5,1.375)--(.5,2.625)--(0,2.625)--(-.5,2.125)--cycle;
 \draw[dashed] (0,2)--(0,3.25);
 \fill[red!70!black] (0,2) circle(1.8pt);
 \node[right] at (0,1.94) {$n$};
 \foreach \x in {-1,0,1} \node[below] at (\x,.75) {$\x$};
 \node[left] at (-1,.75) {$l$};
 \node[right] at (1,3.25) {$u$};
 \node[above] at (0,3.35) {$s=1/8$};
 \node[left] at (-1,3.45) {$A$};
 \node[right] at (1,.75) {$y$};
\end{scope}
\end{tikzpicture}

{\small Left, the node moves along the leg. Right, in the section
$s=1/8$ the smaller polygon is the contraction by one half about
the node. The dashed ray is the cut in the drawing.}
\end{minipage}\end{center}

For example take $f(s)=2+\cos(4\pi s)$ on $[0,1]$, $b_\pm=\pm1$,
$l=3/4$ and $u=13/4$. On $y=0$ a homothety of the whole slab
by one half would leave a rectangle of width $1/2$ and height
$5/4$. On every such interval the node traverses a height of $2$.
This homothety therefore loses the node at some levels. Taking
$s$ longitudinal allows each polygon to contract about its own node.

\paragraph{Restriction on an end.}
The following calculation applies both to an end of a slab and
to a facet crossed by a leg at either vertex.

\begin{lemma}\label{lem:models-nodal-detection}
Let $Z\to D^2$ be a two-torus fibration with one ordinary nodal
fiber in the interior and no other singular fibers. Let $L$ be
a regular fiber and $\gamma$ the primitive vanishing cycle.
Restriction identifies $H^*(Z;\Z)$ with the monodromy invariants
in $H^*(L;\Z)$. In degrees $0,1,2$ these are respectively
\[
 \Z,\qquad \operatorname{Ann}(\gamma),\qquad H^2(L;\Z).
\]
If a principal circle bundle over $Z$ restricts to a three-torus
over $L$ with the circle acting as a primitive subtorus, the
bundle is trivial. In a trivialization the restriction map on
the total space is the preceding map tensored with $H^*(S^1;\Z)$.
\end{lemma}
\begin{proof}
Up to homotopy $Z$ is obtained from $L$ by attaching a thimble
along $\gamma$ \cite[\S4.2]{models-symington}. In the cohomology
sequence of the pair the map $H^1(L;\Z)\to H^2(Z,L;\Z)=\Z$
is evaluation on $\gamma$, hence surjective. This gives the
three images above, which are the invariants of the nodal shear.
The Euler class restricts to zero on $L$ since a primitive
subtorus splits off. Injectivity in degree two gives the claim.
\end{proof}

\paragraph{Slabs in the vertex models.}
We use \eqref{eq:leg-polygon} also when the four bounds depend
affinely on $s$ with fixed integral slopes. Denote their four
independent constant terms, with outward signs, by $h$.
Let $\Omega$ be an open set of pairs $(s,h)$ for which the
polygon stays in the diagram, has four sides of positive length
and contains the node $(0,f(s))$ in its interior. Here the height
$f(s)$ may have either sign.

For each slab with $I\times\{h\}\subset\Omega$ assume that on
a buffer the moment $s$ generates a free circle preserving the
fibration, and at each level its reduction has one ordinary node
as in Lemma~\ref{lem:models-nodal-detection}. Assume also that
a primitive there gives the actions $s,y,A$ with the change of
branch $A-\min(0,y)$ described above.

\begin{lemma}\label{lem:leg-slab}
Suppose that at each fixed $s$ the family of polygons is closed
under contraction about the node by every ratio $0<t\le1$.
Then the slabs are admissible with
longitudinal coordinate $s$. They satisfy $(E)$ and $(T^+)_q$
in every degree.
\end{lemma}

\begin{proof}
End cuts restrict $I$. At fixed $s$ the homothety about the
node commutes with the shear. It moves all four supports linearly
to their values at the node, as required in
Definition~\ref{def:contraction-strips}.

On each end the normal circle splits off over a regular fiber.
Lemma~\ref{lem:models-nodal-detection} gives a trivial circle
bundle and identifies restriction with the invariants around
the boundary of the end. The core of the slab retracts to either end core. Indeed we can lift $\partial_s$ tangent to all lateral
strata since $ds$ is independent of the active lateral
differentials. Flow this lift to the end. The end boundary lies
in the edge graph, and classes from the slab are invariant on
the whole graph. Hence restriction has precisely the required
image and is injective. All other proper faces are regular disks
or their faces, with split normal tori. This proves $(E)$ and
$(T^+)_q$.

At each corner the two lateral conormals complete $ds$ to a
lattice basis. At a node on an end only the free circle acts.
To center the primitive, let $p_0$ be the action vector at the
node of an interior level, including its $s$ coordinate.
The shear fixes $p_0$. The degree-one calculation on a slightly
larger slab supplies a closed form with these periods.
After subtracting it, the signed period on a facet
$\xi(p)=h_i$ is $h_i-\xi(p_0)>0$. This holds on both branches
of the upper facet and extends over the end nodes by continuity.
Lemma~\ref{lem:period-criterion} gives $(G_\partial)$.

A sufficiently shallow lateral cut leaves an allowed slab and
cuts off a regular Delzant strip. Indeed a thin strip along a
regular facet is a simply connected, locally convex collar of a
disk. In the metric pulled back by the developing map a shortest
path develops to a segment. Thus the map is injective with convex
image and extends to an action chart on a slightly larger convex
neighborhood. We use this observation also at the vertices below.

Openness and compactness of $I$ give the same conclusions for
nearby supports with a common positive bound on the cut depth.
Lemma~\ref{lem:parallel-cuts} gives pre-admissibility. Over a
short interval about any chosen level the regular strip is
admissible with coordinates $(s,\ell_i)$, where $\ell_i$ is
the cutting moment, by the regular case of
Section~\ref{subsec:supports}.
\end{proof}

\subsection{The positive vertex}\label{subsec:positive-gross}

Put $w=z_1z_2z_3$. On $\mathbb C^3\setminus\{w=1\}$ with its
standard symplectic form take the Gross--Auroux fibration
\cite[Theorem~2.4]{models-gross}
\cite[Example~3.3.1]{models-auroux}
\[
  (\mu_1,\mu_2,h)=
  \left(\frac{|z_1|^2-|z_3|^2}{2},
        \frac{|z_2|^2-|z_3|^2}{2},\log|w-1|\right).
\]
The vertex is $(\mu_1,\mu_2,h)=(0,0,0)$. Over it all three
moduli are equal. As $w$ goes
around $|w-1|=1$, the two angular parameters collapse at
$w=0$. Thus the central fiber is
$(T^2\times S^1)/(T^2\times\{*\})$.

To choose a neighborhood of this fiber, first project the
discriminant to the $(\mu_1,\mu_2)$-plane. The three moduli
are determined by $\mu$ and $|w|$. Two or more coordinates can
vanish together precisely when $w=0$ and the minimum
\[
                  m(\mu)=\min(0,\mu_1,\mu_2)
\]
is attained at least twice. Thus the discriminant lies in the
wall $h=0$ and projects to the positive coordinate rays and
the negative diagonal. Choose a rectangle $Q=I\times J$ about
zero with $\min J<\min I$. The three rays leave $Q$ through
the right, top and left sides respectively.

\paragraph{The box.}
As in Section~\ref{subsec:model-cuts}, let $A=A(\mu,h)$ be the
normalized area in the $w$-plane after reduction by the moment
circles. It is continuous and strictly increasing in the logarithmic
coordinate $h$ \cite[\S\S2.3--2.4, Lemma~2.4]{models-yuan}.
Fixing the arguments of the two nonminimal coordinates gives
the same winding calculation as on a leg. Below $h=0$ the third
action is $A$, and above it the third action is $A-m(\mu)$.
At a unique minimum both charts extend across $h=0$.

We take the box
\[
             \mu\in Q,\qquad l\le A\le u+m(\mu).
\]
Its lower and upper caps are $A=l$ and $A-m(\mu)=u$.
To keep both caps regular throughout the contraction we need
them to stay on opposite sides of the wall $h=0$.

\begin{center}\begin{minipage}{\linewidth}\centering
\begin{tikzpicture}[font=\small,line join=round,
 edge/.style={blue!40!black,thick}, leg/.style={red!70!black,very thick}]
\begin{scope}[x=1.6cm,y=.62cm]
 \fill[teal!16] (.74,-2) rectangle (1,2);
 \draw[edge] (-1,-2) rectangle (1,2);
 \draw[teal!80!black] (.74,-2)--(.74,2);
 \draw[leg] (0,2)--(0,0)--(1,0) (0,0)--(-1,-1);
 \foreach \p in {(0,0),(0,2),(1,0),(-1,-1)} \fill[red!70!black] \p circle(1.65pt);
 \node[above] at (0,2) {$\mu_2$};
 \node[right] at (1,0) {$\mu_1$};
 \node[left] at (-1,0) {$Q$};
\end{scope}
\begin{scope}[shift={(4.7cm,0cm)},x=1.6cm,y=.62cm]
 \draw[edge] (-1,-2) rectangle (1,2);
 \draw[teal!80!black,thick,fill=teal!12] (-.5,-1) rectangle (.5,1);
 \draw[leg] (0,2)--(0,0)--(1,0) (0,0)--(-1,-1);
 \fill[red!70!black] (0,0) circle(1.65pt);
 \node[above] at (0,2) {$tQ$};
\end{scope}
\begin{scope}[shift={(9.65cm,0cm)},x=1cm,y=1cm]
 \draw[edge,fill=teal!10] (-1.6,-1.24)--(1.6,-1.24)--(1.6,1.24)--(0,1.24)--(-1.6,.825)--cycle;
 \draw[dashed] (0,-.49)--(0,1.24);
 \fill[red!70!black] (0,-.49) circle(1.65pt);
 \node[right] at (0,-.49) {$n(s)$};
 \node[above] at (0,1.24) {$\mu_1=s$};
\end{scope}
\end{tikzpicture}

{\small A strip along the right side of $Q$, the contraction
of $Q$ towards zero, and a transverse section of the strip.
The last drawing is the polygon of \eqref{eq:leg-polygon}.}
\end{minipage}\end{center}

\paragraph{The height of the wall.}
Put $A_0=A(0,0)$ and $R=\max_{\mu\in Q}\|\mu\|_\infty$.
We claim that it suffices to take
\[
                    0<l<A_0-R,\qquad u>A_0+2R .
\]
Set $\mu_3=0$. At $|w|=\rho$ the least of the $|z_i|^2/2$
is the nonnegative root $v_\mu(\rho)$ of
$8\prod_i(v+\mu_i-m(\mu))=\rho^2$. The reduced primitive is
$v_\mu\,d\arg w$. The disk bounded by $|w-1|=1$ gives
\[
 A(\mu,0)=\frac1{2\pi}\int_{-\pi/2}^{\pi/2}
                           v_\mu(2\cos\vartheta)\,d\vartheta .
\]
The three offsets in the product lie in $[0,2R]$, so
$|v_\mu-v_0|\le 2R$. The lower action on the wall differs
from $A_0$ by at most $R$, and the upper by at most $2R$.
This proves the claim.

\paragraph{Contraction and cuts.}
With no longitudinal coordinates, allow all six supports
satisfying these strict inequalities and the conditions on $Q$.
Shrink $Q$ about zero and $l,u$ about $A_0$ in the same ratio.
The gaps and $R$ scale together, so the boxes contract to the
vertex. For the standard primitive $\lambda$, the form
$\lambda-A_0\,d\arg(w-1)$ leaves the side periods unchanged
and centers the cap periods at $A_0$. All outward periods are
positive. Each side circle acts freely at its nonzero level.
On a vertical edge at least two of the $z_i$ are nonzero and
any two weights among $(1,0),(0,1),(-1,-1)$ form a lattice
basis. The caps have action coordinates. This proves
$(G_\partial)$ by Lemma~\ref{lem:period-criterion}.

Cutting at a cap or the bottom side of $Q$ gives a regular
strip. On the right, top and left use respectively
$s=\mu_1,\mu_2,\mu_1$, reversing its sign as a longitudinal
coordinate if needed. Write $v$ for the other moment and put
$y=v-\min(0,s)$. Since
\[
                 m(\mu)=\min(0,s)+\min(0,y),
\]
the section is \eqref{eq:leg-polygon} with upper bound
$u+\min(0,s)$. Its node is at $y=0$. Indeed, at $\mu_1=s\ne0$
the quotient has coordinates $z_2,z_1z_3$ with product $w$,
giving the ordinary nodal model. Interchange indices at the top.
The periods of $\lambda$ give these actions, since $\min(0,s)$
is linear on the strip.
At fixed $s$ allow all such quadrilaterals enclosing the node
with $l>0$ in this diagram. They contract about it, so
Lemma~\ref{lem:leg-slab} applies. The inward box still satisfies
the strict support conditions for all sufficiently shallow cuts,
also for nearby supports. Lemma~\ref{lem:parallel-cuts} now gives
pre-admissibility.

\paragraph{Moving the nodes.}
The same proof allows $h=\log|w/a(\mu)-1|$ for smooth positive
$a$ with $a(0)=1$, working off $w=a(\mu)$. For example
$a(\mu)=1+\mu_1\sin(N\mu_1)$ near zero allows oscillation along
a leg. The functions still commute and we replace $w-1$ by
$w-a(\mu)$ in the primitive. Scaling the disk in the product
equation gives wall height $a^{2/3}A(\mu/a^{2/3},0)$. Its
distance from $A_0$ is at most $R+A_0|a^{2/3}-1|$. Increasing
both required gaps by a fixed multiple of $R$ therefore suffices.
Each transverse section contracts about its own node.

\subsection{The negative vertex}\label{sec:negative-example}

In the Gross--Siebert and Evans--Mauri models the three legs
point in different directions. For our construction it suffices
that they leave a triangle through three different sides.

\paragraph{The affine charts.}
The base is a neighborhood of zero in
\[
       x_A+x_B+x_C=\min(0,y),\qquad (x_A,x_B,x_C,y)\in\R^4.
\]
On either side of $y=0$ use the indicated integral affine
hyperplane. In the wall $y=0$ draw three distinct rays
$R_A,R_B,R_C$ from the origin. Their union is the discriminant.
Let $\{i,j,k\}=\{A,B,C\}$. Of the two sectors bounded by $R_j$
and $R_k$, call the one missing $R_i$ \emph{sector $i$}.
Across its interior omit $x_i$ and use $(y,x_j,x_k)$ as coordinates.

We say that the rays satisfy the \emph{triangle condition}
if there are $h_i>0$ such that in the triangle
\[
                 y=0,\qquad x_i\ge-h_i\quad(i=A,B,C)
\]
each ray $R_i$ meets the relative interior of the side $x_i=-h_i$.
This side misses the closed sector $i$. Indeed its radial
projection is an arc containing the direction of $R_i$ and
neither of the other two directions. Thus $x_i$ is affine near
every regular point of the side.

\begin{center}\begin{minipage}{\linewidth}\centering
\begin{tikzpicture}[line join=round,font=\small]
\foreach \shiftx/\qq/\tagline in {0/0/{Gross--Siebert},7.55/.57/{Evans--Mauri}} {
\begin{scope}[shift={(\shiftx,0)},x=1.0cm,y=.96cm]
\coordinate (a) at (1.9,-.92);
\coordinate (b) at (-1.9,-.92);
\coordinate (c) at (0,1.84);
\draw[fill=blue!3,draw=blue!40!black,thick] (a)--(b)--(c)--cycle;
\draw[teal!80!black,densely dashed] (-1.267,0)--(1.267,0);
\node[teal!80!black,font=\scriptsize,anchor=west] at (1.27,0) {$x_C=0$};
\ifdim \shiftx pt=0pt
\coordinate (ra) at (-.95,.46);
\coordinate (rb) at (.95,.46);
\coordinate (rc) at (0,-.92);
\else
\coordinate (ra) at ({-1.9*(2+\qq)/3},{-.92*\qq});
\coordinate (rb) at ({1.9*(2+\qq)/3},{-.92*\qq});
\coordinate (rc) at ({1.9*(1-2*\qq)/3},-.92);
\fi
\foreach \n/\lab/\pos in {ra/A/left,rb/B/right,rc/C/below}{
\draw[red!70!black,very thick] (0,0)--(\n);
\fill[red!70!black] (\n) circle(1.6pt) node[\pos=1pt] {$R_\lab$};}
\fill[blue!40!black] (0,0) circle(1.55pt);
\node[blue!40!black] at (0,1.02) {$C$};
\node[blue!40!black] at (1.14,-.71) {$A$};
\node[blue!40!black] at (-1.14,-.71) {$B$};
\node[font=\footnotesize\sffamily,blue!40!black] at (0,-1.66) {\tagline};
\end{scope}}
\end{tikzpicture}

{\small The wall triangle $x_i\ge-1$. Letters denote omitted coordinates.
On the left the largest $x_i$ is tied along each leg. On the right
all three legs lie below $x_C=0$ away from the origin.}
\end{minipage}\end{center}

\paragraph{Hypotheses at a negative vertex.}
We say that a proper Lagrangian torus fibration with connected
fibers satisfies the \emph{negative vertex hypotheses} if it
induces the above charts, satisfies the triangle condition and
has the following two properties.
\begin{enumerate}[label=\textup{(\roman*)}]
\item Near each fiber over $R_i$ away from zero, $s=-x_i$
pulls back to a smooth moment for a free circle preserving the fibration.
At each nearby level the reduction over a transverse disk has
one ordinary node as in Lemma~\ref{lem:models-nodal-detection}.
\item The vertex fiber has rational \v Cech Betti numbers
$1,2,1,1$ in degrees $0,1,2,3$ and zero in higher degrees.
\end{enumerate}

\paragraph{The prism.}
Take $P$ given by $x_i\ge-h_i$ and $-d_-\le y\le d_+$. Write $r_{ij}$ for
the $x_j$ coordinate of a direction vector $r_i$ of $R_i$,
normalized by $r_{ii}=-1$. Allow all small positive supports such that
\[
         h_j+h_i r_{ij}>0\quad(j\ne i),\qquad d_-<\sum_i h_i .
\]
Then $h_i r_i$ lies in the open side and every section is a
triangle, since the $x_i+h_i$ sum to $\sum h_i+\min(0,y)>0$.
All edges are regular. At each vertex $y$ and the two active
$x$'s give a lattice basis. At a node only the free circle
acts. Scaling the five supports contracts the prism to zero.

The ends give regular strips. Near a side set $s=-x_i$ and
solve for $x_k$. The section
\[
        -d_-\le y\le d_+,\qquad -h_j\le x_j\le s+h_k+\min(0,y)
\]
is \eqref{eq:leg-polygon} with node $(0,sr_{ij})$. Below the
node use $x_j$ and above it $x_j-\min(0,y)=s-x_k$.
In a buffered slab vary the bounds while all four sides persist,
the node stays interior and the segment at $y=0$ misses the
closed sector $i$. These conditions are open and survive
contraction at fixed $s$, since that segment shrinks inside
itself. This gives the geometry of Lemma~\ref{lem:leg-slab}.
In Section~\ref{subsec:model-invariant-cycles} we use restriction
to construct the primitive required in that lemma.

\paragraph{The Evans--Mauri link.}
We check the negative vertex hypotheses for the cone on the
Evans--Mauri fibration. On the variety
\[
       X_-=\{XY=1+u+v\}\subset\mathbb C^2\times(\mathbb C^*)^2
\]
use the logarithmic potential $-\sum_{\nu=1}^4\log\|\sigma_\nu\|$
of \cite[\S\S2.3, 3.2]{models-evans-mauri}. The $\sigma_\nu$
cut out the compactifying components with multiplicity one and
the product metric has positive curvature. Complete a regular
sublevel $W_{\rm div}$ above the critical values and denote
its contact boundary by $(S_0,\alpha_0)$.

Evans and Mauri construct a fibration on a link $S$ in the
regularized divisor neighborhood by almost toric methods
\cite[Proposition~3.3]{models-evans-mauri}. Its
base is a sphere with three nodes. In the coordinates $(a,b,c)$
of \cite[pp.~550--551]{models-evans-mauri} the inward moments are
\[
 m_1=\min(a,b),\quad m_2=3-c,\quad m_3=1-a-b+c,\quad m_4=c-b .
\]
The branches of $m_1$ represent one moment under the shears below. Take
$S$ at $\prod_\nu g(m_\nu)=\epsilon$, where $g$ agrees with
the identity near zero and increases to one off the collar
\cite[(2.1)]{models-evans-mauri}. Take $\epsilon<1/4$ small
enough that $S$ is given by $m_\nu=\epsilon$ near each node.

\paragraph{Coning the link.}
Correct the logarithmic primitive by a smooth primitive of the
exact deformation in regularization. Its period on the meridian
$\mathcal R_\nu=-X_{m_\nu}$ tends to $-1$ by the unit residue
and has differential $dm_\nu$ by Stokes' theorem. Average as in
Lemma~\ref{lem:period-criterion} with cutoffs in the commuting
moments. For the resulting invariant primitive $\lambda$ and its
Liouville field $Z$ we have
$\lambda(\mathcal R_\nu)=dm_\nu(Z)=m_\nu-1<0$
on each active collar. Thus $Z$ is outward even at rounded corners.

Put $\alpha=\lambda|_S$. Averaging preserves $d\alpha$ and
isotropy of the fibers. The old and new forms are positive
on the same oriented characteristic line, so their linear
interpolation is contact. Gray stability and
\cite[\S2.4]{models-evans-mauri} give $f:S\to S_0$ with
$f^*\alpha_0=e^\ell\alpha$. On the complement of the skeleton,
$(\tau,z)\mapsto(\tau-\ell(z),f(z))$ pulls the symplectization
primitive back to $e^\tau\alpha$. In these coordinates take
$\tau$ and the link fibration, sending the skeleton to the cone
point \cite[Lemma~2.16]{models-evans-mauri}.

The negative Liouville flow carries $W_{\rm div}$ to a nested
neighborhood basis of the skeleton, and $\ell$ is bounded.
Hence the map is proper with connected fibers. By continuity
the vertex fiber has the \v Cech cohomology of $W_{\rm div}\simeq X_-$.
To compute the topology of $X_-$ we may use the auxiliary
exhaustion of \cite[\S3.2.2, Lemmas~3.9 and~3.11]{models-evans-mauri}.
Its handle description attaches a solid torus to a wedge of
two circles, with meridian attached along the commutator and
longitude nullhomotopic. The two-cell gives a torus, whose
$\pi_2$ vanishes. Thus $X_-\simeq T^2\vee S^3$, proving \textup{(ii)}.

\paragraph{The three exits.}
At the corner with $m_1=a$, $m_2=3-c$, $m_4=c-b$, the three
periods $m_\nu-1$ have common origin $O=(1,1,2)$, fixed by
both branch shears. Continuing the periods gives
$p=(U,V,W)=e^\tau((a,b,c)-O)$
\cite[Remark~2.12]{models-evans-mauri}. Every ray from $O$ meets the link diagram once. Indeed the
outer polytope is bounded and the $m_\nu$ are affine along the
ray, starting at one and decreasing whenever they enter a collar.
Put
\[
      y=U-V,\qquad (x_A,x_B,x_C)=(W-V,-W,\min(U,V)).
\]
Then $\sum x_i=\min(0,y)$. Across the upper and lower cuts
from $U>V$ the continuations $p+y(1,1,0)$ and $p+y(1,1,1)$
retain $(x_B,x_C)$ and $(x_A,x_C)$ respectively. The uncut
sector retains $(x_A,x_B)$. These are lattice charts since
$W=-x_B$, $V=-x_A-x_B$, $U=y+V$.

The nodal lines and shears are given in
\cite[pp.~550--551]{models-evans-mauri}. At $m_\nu=\epsilon$
the nodes are as follows. Subtracting $O$ and dividing by
$1-\epsilon$ gives the last column, with $q=1/(2(1-\epsilon))$.
\[
\begin{array}{ccllc}
\toprule
 i&\nu &(a,b,c)&x_i&r_i\ \text{in }(x_A,x_B,x_C)\\
\midrule
 A&4&(1/2,1/2,1/2+\epsilon)&W-V&(-1,1+q,-q)\\
 B&2&(1/2,1/2,3-\epsilon)&-W&(1+q,-1,-q)\\
 C&1&(\epsilon,\epsilon,3/2)&\min(U,V)&(1-q,q,-1)\\
\bottomrule
\end{array}
\]
Since $1/2<q<1$, the two off-diagonal entries in each row
exceed $-1$. Thus equal supports work. The upper cut is sector
$A$, between $R_B$ and $R_C$, and the lower cut is sector $B$,
between $R_A$ and $R_C$.

Near each node $x_i=e^\tau(m_\nu-1)$ for the paired indices
in the table. The free normal rotation fixes $\tau$ and
preserves $e^\tau\alpha$ by the averaging above. Consequently
\[
       \iota_{\mathcal R_\nu}d(e^\tau\alpha)
       =-d\big(e^\tau\alpha(\mathcal R_\nu)\big)=-dx_i .
\]
Thus $s=-x_i$ generates this rotation. Since $m_\nu=\epsilon$
there, fixing $s$ fixes $\tau$. The reduction is the one-node
reduction of the link model with its form scaled by $e^\tau$.
This verifies \textup{(i)}.

\subsection{Invariant cycles and the exact completions}
\label{subsec:model-invariant-cycles}

Every proper face of the box or prism is regular or is crossed
by one leg. In the second case reduction by the normal circle
gives a two-torus fibration over a disk with one node, since
the complement of a small nodal disk adds a regular collar.
Lemma~\ref{lem:models-nodal-detection} therefore gives $(E)$
and $(T^+)_q$ on the proper faces. We now compute restriction
from the whole core.

\begin{proposition}\label{prop:models-invariant-cycles}
For the positive box and for every prism constructed under the
negative vertex hypotheses of Section~\ref{sec:negative-example},
restriction induces an isomorphism in every degree
\[
            H^q(K_P;\Q)\longrightarrow H^0(\Gamma_P,\mathcal H^q).
\]
\end{proposition}

\begin{proof}
We compute the dimensions of the invariant spaces, then prove
that restriction is injective and has these ranks. All coefficients
are rational.

\emph{Monodromy.}
The boundaries of the three crossed facets give the meridians
in the edge graph. They generate the monodromy, since each
punctured facet retracts to its boundary and filling the regular
facets only imposes relations. Transport across the upper cap
or end gives a common frame.

The action on $H^1$ is affine monodromy on tangent vectors
\cite[\S2.1]{models-auroux}. In the box the changes of slope of
$m$ shear the two horizontal basis vectors independently in
the vertical direction. Across sector $i$ of the prism only $x_i$ changes slope. Comparing sectors $i,j$ gives, up to inversion,
$v\mapsto v+dy(v)(e_i-e_j)$, with $e_i$ the $x$ coordinate
vectors. The differences span $\ker dy$. Thus the fixed spaces
in degree one are the vertical line and the plane $\ker dy$,
respectively. The determinants are one, so in degree two the
fixed covectors annihilate the shear directions. We obtain
\[
\begin{array}{c|cccc}
 q&0&1&2&3\\ \hline
 \text{positive box}&1&1&2&1\\
 \text{negative prism}&1&2&1&1
\end{array}
\]

\emph{Passage to the vertex fiber.}
The contracting cores form a neighborhood basis of this fiber.
Over a compact interval of positive scales the isotopies of
Lemma~\ref{lem:face-core-isotopy}, composed along a partition,
carry the larger core to the smaller inside the larger.
Only independence of the active moments enters that argument.
Thus inclusion is a homotopy equivalence, and continuity of
\v Cech cohomology identifies $H^*(K_P)$ by restriction with
the \v Cech cohomology of the vertex fiber.

\emph{The box.}
Take $\mu=0$ and $h>0$ small enough that $A(0,h)<u$.
Decrease $h$ to zero using the arguments of $z_1,z_2,w-1$
as parameters. Since $|z_i|=|w|^{1/3}$ this gives a homotopy
in $K_P$ from a regular fiber inclusion to the quotient
\[
        T^2\times S^1\longrightarrow (T^2\times S^1)/(T^2\times\{*\})
\]
followed by inclusion of the vertex fiber. Thus restriction
is the pullback by this quotient under the preceding identification.
Surjectivity of $H^*(T^3)\to H^*(T^2\times\{*\})$ and the pair
sequence give injectivity with the first row of ranks.

\emph{The prism.}
Here the second row gives the Betti numbers of $N=K_P$ by
hypothesis. We use the proper faces to show that a regular
torus $L$ over the interior of the upper end represents a nonzero
class in $H_3(N)$. Put $S=\partial N$. By the normal moment charts, $N$ is a compact oriented six-manifold with corners. Since
$H_5(N)=H_4(N)=0$, duality gives $H^1(N)\simeq H^1(S)$.

The punctured triangle retracts to its boundary. Since the torus
bundle over the upper end is trivial, $S\setminus L$ retracts
onto the other four facet cores. Start with the bottom
and add the sides successively. Each intersection with the
preceding union lies over a bottom edge and the adjacent vertical
edges already present, hence is connected. Mayer--Vietoris with
face collars gives degree-one injectivity into the sum of the
four facet groups. These facets contain all edges, and vertex
restriction on each detects its classes. Thus
\[
 H^1(S)\lhook\joinrel\longrightarrow H^1(S\setminus L)
                 \lhook\joinrel\longrightarrow H^0(\Gamma_P,\mathcal H^1),
\]
where the first injection is from the Gysin sequence of
$i:L\hookrightarrow S$. The outer dimensions are two, so both
maps are isomorphisms. Evaluation at a vertex and transport
in the upper end give degree-one injectivity on $L$. The two independent
classes have nonzero product there, giving degree-two
injectivity since $b_2(N)=1$.

Since $H^1(S)\to H^1(S\setminus L)$ is onto, exactness at $H^0(L)$ shows that
$i_!\colon H^0(L)\to H^2(S)$ is injective. Put $u=i_!(1)$.
It vanishes on $L$ by triviality of the normal bundle. By
degree-two injectivity it cannot extend over $N$, so
$\delta u\ne0$ in $H^3(N,S)$. For $\iota:S\hookrightarrow N$,
\[
       (\delta u)\frown[N,S]=\pm\iota_*(u\frown[S])=\pm[L].
\]
Duality gives $[L]\ne0$, proving degree-three injectivity.
Transport to a vertex and the table finish the proof.
\end{proof}

\paragraph{The primitive on the prism.}
Work on a slightly larger prism. Degree-two detection gives a
primitive near the core since $\omega$ vanishes on regular fibers
and the retracting neighborhoods of Lemma~\ref{lem:face-core-isotopy}
use only independence of the moments. Measure actions from the
origin in the linear charts. By Stokes' theorem the difference
between the signed periods and these actions is parallel.
Degree-one surjectivity on the edge graph realizes the difference
by a closed form near the core. Subtracting it gives the prescribed
actions throughout the connected regular locus.

Thus the outward periods on the facets are $h_i,d_\pm$, also
at the nodes by continuity. Lemma~\ref{lem:period-criterion}
gives $(G_\partial)$ and Lemma~\ref{lem:leg-slab} applies to
the side strips. The inward prisms still satisfy the strict
inequalities for sufficiently shallow cuts, uniformly near
each support tuple. Lemma~\ref{lem:parallel-cuts} therefore
gives pre-admissibility. The contraction and strips in
Section~\ref{sec:negative-example} prove admissibility with
center zero and no longitudinal coordinates.

For both polytopes Lemma~\ref{lem:cut-cohomology} propagates
$(T^+)_q$ to nearby supports and both pieces of successive
shallow cuts. For incident faces, evaluation at a common vertex
identifies restriction with inclusion of invariant spaces.

\begin{proof}[Proof of Proposition~\ref{prop:vertex-models}]
At either vertex we have constructed the required neighborhoods.
For a point of a leg, scale the supports until a facet passes
through it. A short slab about that level has the point as
transverse center. Apply Theorem~\ref{thm:subdivision}\textup{(i)}.
At regular points use action boxes.

\emph{Completions and gradings.}
For the generic and positive models complete a slightly larger
rounded slab or box with the centered primitive, keeping the
fibration over the smaller neighborhood. For the negative
model use the logarithmic completion. These have geometric finite
type. On the end with radial coordinate $r$ a contact-type metric
is conical in $\sqrt r$, which gives an exhaustion there with
bounded Hamiltonian field and first derivative.

The generic and positive models have volume forms
\[
 (ds+i\,d\theta)\wedge\frac{dz_1\wedge dz_2}{w-a(s)},
 \qquad\frac{dz_1\wedge dz_2\wedge dz_3}{w-a(\mu)}
\]
with $a=1$ in the original positive model. Contraction along
the two circle directions gives a fixed multiple of $dw/(w-a)$,
hence constant phase on the oriented regular fibers.

At the negative vertex the residue form on $X_-$ trivializes the
canonical bundle and extends up to homotopy over the end. Off the
skeleton the vertical distribution extends over all submersion points
and the shears preserve orientation. The remaining critical set
consists of circles times the radial direction. These cylinders have
codimension four, so loops and homotopies can avoid them. The
difference of the two trivializations thus defines an integral
degree-one class on the link. By duality
$H^1(W_{\rm div};\Z)\to H^1(S_0;\Z)$ is an isomorphism since
$H_4(W_{\rm div};\Z)=H_5(W_{\rm div};\Z)=0$. Adjust the ambient
trivialization by this class.

\emph{Collapse and normalization.}
Choose a regular torus $L$ with invariant period vector inside
the polytope. Take $y=0$ off the node in the slab, $\mu=0$ and
small $h>0$ in the box, or $U=V$ off the rays in the prism.
The inclusion of the core in the completion is a homotopy equivalence.
For the slab and box use the collar and support isotopies.
In the prism every ray meets the boundary once, so we retract
the exterior radially. Degree-one restriction
gives a closed form on the completion with the periods of the
Liouville primitive on $L$. After subtraction the primitive
is exact on $L$ and differs from the centered cotangent primitive
$\theta$ by an exact form on a Weinstein neighborhood $D$.
Thus $[\omega,\theta]=0$ in $H^2(M,D;\R)$.

The orientation class is invariant, so top-degree restriction gives $\eta\in H^3(M;\Q)$ with
$\int_L\eta=1$. Proposition~\ref{prop:exact-ambient} and
Corollary~\ref{cor:propagate-volume} give collapse and compatible
normalized BV-closed classes.

For a product add the box coordinates to the longitudinal ones.
The sections are unchanged, the actions split and the primitives
add. Both sides of the test acquire the same torus factor in
cohomology. In the rounded product completion take $L$ times
the zero section and the exterior product of the top classes.
\end{proof}

\subsection{Unimodular Gross--Siebert singularities}
\label{subsec:unimodular-gs}

We turn to the local hypersurface model associated to a single
pair of unimodular simplices of dimensions $a,b\ge1$, with $c$
additional regular directions \cite[Construction~11]{gs-ruddat}.
We describe the affine base and the topology required of a
torus fibration over it. Proposition~\ref{prop:unimodular-gs}
specifies the symplectic input and gives the local conclusion
in dimension $a+b+c$.

\paragraph{The affine base.}
Take regular coordinates $s\in\R^c$ and coordinates
$x_0,\ldots,x_a,y_1,\ldots,y_b$ subject to
\begin{equation}\label{eq:gs-local-base}
       \sum_{i=0}^a x_i=m(y):=\min_{0\le j\le b}y_j,\qquad y_0=0 .
\end{equation}
Choose locally Lipschitz functions $\beta_i(s,y)$ vanishing
at zero. Write
\[
 I=\operatorname*{arg\,max}_i(x_i+\beta_i(s,y)),\qquad
 J=\operatorname*{arg\,min}_j y_j .
\]
Where $J=\{j\}$ use the integral hyperplane $\sum x_i=y_j$.
Where $I=\{i\}$ omit $x_i$ and retain all other coordinates.
The discriminant is the locus where both extrema are multiple.
The shifts $\beta_i$ allow the discriminant to move.

For example, on a triangulated reflexive boundary let $n_i$
be the vertices tied for largest barycentric weight and $m_j$
the incident facet normals, with $\langle m_j,n_i\rangle=1$
\cite[\S3]{gs-boundary}. In addition to reflexivity we require
each list to extend to a lattice basis in its respective lattice.
A smooth normal fan and a unimodular boundary triangulation
suffice. For displacement $z$ put $y_j=\langle m_0-m_j,z\rangle$.
Complete the $n_i$ in the common kernel of these differences
and lift the $y$ basis, putting all extra vectors in $\ker m_0$
by subtracting multiples of $n_0$. With $x_i$ the coefficients
along $n_i$, we have $\langle m_j,z\rangle=\sum x_i-y_j$.
The boundary equation is \eqref{eq:gs-local-base} and projection
along $n_i$ forgets $x_i$. The $i$th barycentric weight minus $x_i$
is constant along $n_k-n_l$, hence depends only on $s,y$.
Subtracting the common value at zero gives the shifts.

\paragraph{The threefold examples.}
For $(a,b)=(1,1)$ take $s$ along the leg and for $(1,2)$
take $y=\mu$ at the positive vertex. In both cases put
$x_1=A-A_0$, $x_0=m-x_1$, where $A_0$ is the central wall
height. If $d$ is the displacement of the wall height from
$A_0$, the two quantities $x_0-m+d$ and $x_1-d$ agree on the
wall. Omitting the larger retains $x_1$ below and $x_0$ above.
On the leg $d=f(s)-f(0)$. At the positive vertex the wall
integral is locally Lipschitz by comparing the three offsets
at any two values of $\mu$.

For $(a,b,c)=(2,1,0)$ all shifts vanish on $y=0$. The three
rays are the permutations of $(1,1,-2)$. In the Evans--Mauri
diagram all three lie in $x_C<0$ away from zero. The triangle
condition of Section~\ref{sec:negative-example} accommodates
both configurations.

\paragraph{The marked topology.}
In the positive example write $w=1+\exp(h+2\pi i\theta)$
and label $z_3$ by $0$. Where $j$ is a minimizing index keep
$\theta$ and the phases of the two $z_l$ with $l\ne j$.
When $h=0$ and $\theta=1/2$ the minimizing coordinates vanish
and their phases are forgotten. For the moving wall use
$w/a(\mu)$ in place of $w$.

Here is the corresponding prescription for general $a,b$,
following \cite[\S3]{gs-torus} and \cite[\S\S2--3]{gs-pants}.
Write $T=(S^1)^{a+1}/S^1$ for the phases $\theta_0,\ldots,\theta_a$
modulo common rotation. For nonempty $I$ let $T_I$ be the
subtorus where the phases in $I$ agree. We describe the subset
$A_I\subset T$ at which angles will be forgotten.

Subdivide the universal cover $\R^{a+1}/\R(1,\ldots,1)$ by
$\theta_i-\theta_j\in\Z$. For each face $\sigma$ take its
closed dual face $\sigma^\vee$ in the periodic Voronoi tiling
of \cite[\S2]{gs-pants}. Let $A_I$ be the image of the union
of $\sigma^\vee$ for which $\sigma$ is not contained in the
lift of $T_I$. Thus $A_I$ grows with $I$ and is empty for a
singleton. For $a=1$ and $I=\{0,1\}$ it is the point
$\theta_1-\theta_0=1/2$.

For each $j$ consider the closed region where $j\in J$. We
require its inverse image to be homeomorphic over the base to
the following quotient. Take
the product of the region with $T$, the regular $c$-torus and
the $b$ circles with angles $\phi_l$ for $0\le l\le b$, $l\ne j$.
At each base point, whenever $\theta\in A_I$, forget the angles
$\phi_l$ with $l\in J\setminus\{j\}$. On overlaps the presentations
describe the same inverse image. Where $j$ is the unique minimum
we require the tangent marking to be given by the following map
to degree-one classes, with angles measured in turns and the
regular factor suppressed.
\[
 (\dot x,\dot y)\longmapsto
     \sum_i\dot x_i\,d(\theta_i-\theta_0)
      +\sum_{l\ne j}(\dot y_l-\dot y_j)\,d\phi_l .
\]
In the positive model this marking comes from the periods $A$ and $y_l-y_j$.

\begin{proposition}\label{prop:unimodular-gs}
Let $\pi$ be a proper Lagrangian torus fibration with connected
fibers. Suppose that near the origin either of the following holds.
\begin{enumerate}[label=\textup{(\roman*)}]
\item The fibration realizes the affine charts and marked topology
above. The inverse image of $B_{\reg}$ is dense in the total
space over this neighborhood. The coordinates $s,y$ have smooth pullbacks, as does
$x_i$ wherever $i\notin I$.
\item We have $(a,b)=(2,1)$ and the fibration satisfies the
negative vertex hypotheses of Section~\ref{sec:negative-example},
with a regular action box as a product factor if $c>0$.
\end{enumerate}
Then the origin is the center of arbitrarily small admissible
polytopes satisfying $(E)$ and $(T^+)_q$ in every degree.
\end{proposition}

\begin{proof}
For \textup{(ii)} the prism construction of
Section~\ref{sec:negative-example} and
Proposition~\ref{prop:models-invariant-cycles} give the result,
including products as in the proof of Proposition~\ref{prop:vertex-models}. In case \textup{(i)}
we first choose facets that remain affine throughout the cuts.
We then compute integral restriction on every face. Integral
degree one will give freeness of the normal actions, including
at singular fibers. Degrees two and one will give the primitives.

\paragraph{Choosing the facets.}
Over a small box about zero in $s,y$ impose $x_i\ge L_i$.
At fixed $s,y$ this cuts out a simplex. Initially only $s$
is longitudinal. Each lateral strip adds the cutting coordinate
to the longitudinal list. For $x_i$ to remain an affine moment near its
lower facet we must keep $x_i+\beta_i$ strictly below the
maximum there, throughout the cuts.

At a fixed longitudinal level let $D,E$ index the remaining
free $x,y$ coordinates respectively. Once a single $x$ remains,
the sum determines it and we drop its redundant bound. Among
the fixed $y$'s, including $y_0$, require a unique minimum
$r=y_{j_0}$. Each free interval must contain $r$ in its
interior or lie strictly above it, with distinct lower endpoints
below $r$. Define $y^*$ by choosing $r$ in the former intervals
and the midpoint in the latter. Let $J_*$ be its minimizing set.

For each $y$ center the simplex by equalizing the free shifted
coordinates. Write $t(y)$ for the common value and set
\[
 q_i(y)=t(y)-\beta_i(s,y)\quad\text{for all }i,\qquad
 \sum_{i\in D} q_i(y)=m(y)-\sum_{f\notin D}x_f .
\]
Some free shifted coordinate is at least the mean $t(y)$.
It suffices to keep each lower bound $L_i$ below $q_i(y)$
and each fixed $x_f$ below $q_f(y)$.

Fixing an $x$ at a lower bound raises the average for the
remaining coordinates. Fixing a $y$ endpoint can move the center,
so we allow for this once per free $y$. Let $R$ be the largest
free $y$ width, zero if there are none, and $C>0$ a common
Lipschitz bound for all $q_i$ in $y$ in the maximum norm,
over all choices of $D$. Require
\[
 q_i(y^*)-L_i>(|E|+1)CR,\qquad q_f(y^*)-x_f>(|E|+1)CR
\]
for every remaining bound and fixed index. Initially choose
distinct lower $y$ endpoints and $-L_i$ sufficiently large
multiples of the box width. Taking the width small keeps the
whole construction in the coordinate neighborhood.

These strict conditions define the open set $\Omega$ of levels
and supports at each stage. Over each allowed closed longitudinal
box use fixed lateral supports. Restriction to a subbox changes
only its endpoints. The face poset is that of
a simplex times a box. On each edge either only one $x$ is
free or the minimum in $y$ is unique. Thus all edges are
regular. Omitting a maximizer completes the active conormals
to a lattice basis.

\paragraph{Contraction and strips.}
Move the free $y$ endpoints to $y^*$ and the remaining lower
bounds to $q_i(y^*)$ in the same ratio. The free gaps and $R$
scale together, while the fixed gaps stay unchanged. The sum
forces the simplex to shrink to its center. At the initial
level $s=0$ the center is the origin.

Fixing $x_i=L_i$ increases $t(y)$ by
$(q_i(y)-L_i)/(|D|-1)$. This improves all the bounds and
justifies dropping the last redundant one. Fixing a $y$
endpoint preserves the interval conditions and moves $y^*$
by at most $R$. Each gap loses at most $CR$, while $|E|$
drops by one. The same inequalities therefore hold at the
new level. Strictness gives a strip of positive width and
a box about the original longitudinal level on which they
still hold. This proves the recursion of
Definition~\ref{def:contraction-strips} subject to
pre-admissibility, verified below.

\begin{center}\begin{minipage}{\linewidth}\centering
\begin{tikzpicture}[font=\small,line join=round,
   region/.style={draw=blue!40!black,thick,fill=blue!3},
   chosen/.style={teal!80!black,very thick},
   move/.style={red!70!black,thick,->}]
\begin{scope}[x=1.2cm,y=.82cm]
 \path[region] (-1.85,-1)--(1.85,-1)--(0,2)--cycle;
 \draw[chosen] (-1.85,-1)--(1.85,-1);
 \draw[move] (0,0)--(0,-.92);
 \fill (0,0) circle(1.5pt) node[right] {$q$};
 \fill (0,-1) circle(1.5pt) node[below] {$x_0=-1$};
\end{scope}
\begin{scope}[shift={(6.5cm,.45cm)},x=1.55cm,y=.88cm]
 \path[region] (-1,-1.6) rectangle (1.2,1.0);
 \draw[gray,dashed] (-1,0)--(1.2,0) (0,-1.6)--(0,1);
 \draw[chosen] (-1,-1.6)--(-1,1);
 \draw[move] (0,0)--(-.95,-.95);
 \fill (0,0) circle(1.5pt) node[above right] {$y^*$};
 \fill (-1,-1) circle(1.5pt) node[left] {$(-1,-1)$};
 \node[below] at (-1,-1.6) {$y_1=-1$};
 \node[above] at (0,1) {$y_2$};
 \node[right] at (1.2,0) {$y_1$};
\end{scope}
\end{tikzpicture}

{\small How the center changes on fixing a facet. Left, for
$\sum x_i=0$ and zero shifts, fixing $x_0=-1$ raises the common
value of $x_1,x_2$ from $0$ to $1/2$. Right, fixing $y_1=-1$
lowers the fixed minimum from $0$ to $-1$.}
\end{minipage}\end{center}

\paragraph{Restriction to a vertex fiber.}
Fix a face $F$ and count its defining equalities as fixed
levels. We compute integral \v Cech cohomology before using
smoothness of any core. First move the free $x$'s linearly
to $(q_i(y))_{i\in D}$, then move $y$ to $y^*$, then move the remaining
longitudinal levels to interior values, maintaining the
equalities already attained. The sets $I,J$ can only grow,
ending at $D,J_*$. Indeed the first motion preserves the
order of the free shifted coordinates up to the final tie.
In the second, all possible minimizing indices end at the
same value. The strict interval conditions keep $J_*$ constant
as the longitudinal levels vary.

Each nonempty intersection of closed minimum regions therefore
contains the final base point and is preserved by this contraction.
Choose any one of its presentations and keep the angles fixed.
Every forgotten angle stays forgotten, so this retracts the
inverse image onto the same final fiber. By naturality of
Mayer--Vietoris for the finite closed cover, inclusion of that
fiber induces an isomorphism on the whole core. The map on each
intersection is induced by the same inclusion, even though
we chose the lifts separately.

Fix $i_0\in D$. Choose a vertex of $F$ by taking an endpoint
of each remaining longitudinal interval, all free $y$'s at their
upper ends and $x_i$ at its lower bound for $i\in D\setminus\{i_0\}$.
The strict interval conditions keep the path in the $j_0$ region. Let $W$ be the torus of the
angles indexed by $J_*\setminus\{j_0\}$. Suppress unchanged
factors. The map to the final fiber collapses each
$\{\theta\}\times W$ for $\theta\in A_D$ separately. Fixing
the $W$ angles gives a section over $T$ with cofiber
$(T/A_D)\wedge W$, adjoining a base point if $A_D$ is empty.
Thus pullback is the identity on $H^*(T)$ and on the other
summand is induced by
\[
 H^*(T,A_D;\Z)\otimes\widetilde H^*(W;\Z)
       \longrightarrow H^*(T;\Z)\otimes\widetilde H^*(W;\Z).
\]

To compute the first factor we retract $T\setminus A_D$ onto $T_D$.
Subdivide the two periodic tilings by flags of faces,
placing the vertex for $\sigma$ in the common relative interior
of $\sigma$ and $\sigma^\vee$ \cite[\S2, (7)]{gs-pants}.
In each flag the faces contained in the lift of $T_D$ form an
initial segment. Off $A_D$ their barycentric weights have
positive sum by the definition of the dual faces. Retain these
weights, renormalize and interpolate linearly. This gives a
periodic deformation, hence the claimed retraction.

By duality with compact supports, $H^q(T,A_D;\Z)\to H^q(T;\Z)$
corresponds to inclusion of $T_D$ on $H_{a-q}$.
In the coordinates $\theta_i-\theta_{i_0}$, $i\ne i_0$, this is
a coordinate subtorus. Thus the map is injective with image
the ideal generated by
$\prod_{i\in D\setminus\{i_0\}}\alpha_i$, where
$\alpha_i=d(\theta_i-\theta_{i_0})$.

\paragraph{Comparison with monodromy.}
For $j\in J_*\setminus\{j_0\}$ and $i\in D\setminus\{i_0\}$
follow the boundary of the rectangle formed by the $y_j$
interval and the simplex edge $i_0i$, keeping the other free
$y$'s at their upper ends. The minimum switches between
$y_{j_0}$ and $y_j$. Solving the sum for $x_i$ and $x_{i_0}$
on the two sides gives, up to inversion, the shear
$1+(e_i-e_{i_0})\otimes d(y_j-y_{j_0})$, where $e_i$ are
the $x$ coordinate vectors. It adds $\pm\alpha_i$ to $d\phi_j$.
Write an invariant class as $U+d\phi_j\wedge V$ with neither
coefficient involving $d\phi_j$. Then $\alpha_i\wedge V=0$
for every such $i$. Since the $\alpha_i$ are part of an
integral basis, $V$ is divisible by their product. Repeating
for each $j$ puts every invariant in the image just computed.
Parallel transport gives the reverse inclusion.

\paragraph{Freeness and primitives.}
On a proper face $F$ the active moments have smooth pullbacks,
since active $x_i$ cannot maximize. Their flows preserve the
fibers by density and are complete by compactness. Commutation
and periodicity extend by continuity. Prescribe integral
variations of the active coordinates, set $\dot y_j=\dot y_{j_0}$
on $J_*$ and solve the sum using a free $x_i$. This gives
invariant integral classes dual to the normal circles at a
regular vertex. They extend over $K_F$ by the preceding
calculation. Their pullbacks by orbit maps are locally constant,
as one sees by representing the classes by maps to circles.
Since $K_F$ is connected, these pullbacks form a basis everywhere.
Any nontrivial stabilizer, even a finite one, would force
factorization through a proper torus quotient, impossible on
integral $H^1$. Freeness persists nearby by the slice theorem.
Transgression gives $(E)$. The cores are now manifolds with
corners, so ordinary cohomology agrees with the calculation above.

As for the prism, degree-two detection gives a primitive
$\lambda$ near the whole core. For $F=P$ or a facet use the
center of $F$ constructed above as origin $o_v$ in each vertex
chart. These origins agree under transport along the edges
of $F$, since all possible minima on $F$ agree at the center.
Writing $p$ for the action coordinates and using the signed
periods of Section~\ref{subsec:model-cuts}, the family
$[\lambda|_{L_v}]-(p(v)-o_v)$
is parallel by Stokes' theorem. By degree-one surjectivity it
is realized by a closed form $\beta_F$ near $K_F$.
On an incident facet $\ell_i=h_i$ the signed period of
$\lambda-\beta_F$ is $h_i-\ell_i(o_v)$, constant on the connected
incidence by the same cylinder argument. For $P$ the periods
are positive. For a facet its own period is zero and the others
are positive. Averaging as in Lemma~\ref{lem:period-criterion}
preserves these values, giving $(G_\partial)$ and
$(G_{\mathrm{cut}})$.
\end{proof}

\paragraph{Reconstruction.}
Suppose the standing hypotheses hold, including the grading,
and the locality spectral sequence collapses near one regular
fiber. If the hypotheses of Proposition~\ref{prop:unimodular-gs}
hold at every singular value, the proposition and regular
action boxes give the required neighborhood basis.
Theorem~\ref{thm:reconstruction}\textup{(i)--(iii)} then gives
a normal Gorenstein mirror whose Berkovich realization projects
properly onto the base and recovers its regular affine structure.
Compatible normalized BV-closed top classes give \textup{(iv)}.
Identifying this mirror with the generic fiber of a specified
Gross--Siebert degeneration \cite{gs-reconstruction} remains a
separate question.